\documentclass[11pt]{article}
\usepackage{etoolbox}
\makeatletter
\patchcmd{\@part}{\thepart}{\partname~\thepart}%
  {}{\PackageWarning{contents}{Part heading unchanged}}
\makeatother

\usepackage{amssymb}
\usepackage{indentfirst}
\usepackage{amsmath,mathtools,amsthm}
\usepackage{xcolor}
\usepackage{fourier}

\usepackage[colorlinks=true,urlcolor=blue,backref=page]{hyperref}
\usepackage{xurl}
\usepackage{enumitem}
\usepackage{microtype}
\usepackage{bookmark}
\renewcommand*{\backref}[1]{}
\renewcommand*{\backrefalt}[4]{%
  \ifcase #1\relax\or{\footnotesize (p.~#2)}\else{\footnotesize (pp.~#2)}\fi}
\bookmarksetup{color=blue,depth=2}

\makeatletter
\renewcommand*\l@part[2]{%
  \addpenalty{-300}\addvspace{4.5pt}%
  \begingroup\bfseries\@dottedtocline{-1}{0pt}{1.5em}{#1}{#2}\endgroup}
\renewcommand*\l@section[2]{%
  \addpenalty{-200}\addvspace{2pt}%
  \@dottedtocline{1}{0pt}{2.2em}{#1}{#2}\nobreak}
\renewcommand*\l@subsection[2]{%
  \@dottedtocline{2}{2.2em}{3.2em}{#1}{#2}}
\makeatother
\usepackage[a4paper,text={168true mm,249true mm},centering,top=23true mm,head=5true mm,headsep=2.5true mm,foot=8.5true mm]{geometry}

\newtheorem{theoremalph}{Theorem}

\newtheorem{Theorem}{Theorem}[section]
\newtheorem{Proposition}[Theorem]{Proposition}
\newtheorem{Lemma}[Theorem]{Lemma}
\theoremstyle{remark}
\newtheorem{Remark}[Theorem]{Remark}
\theoremstyle{plain}
\newtheorem{Corollary}[Theorem]{Corollary}
\numberwithin{equation}{section}

\newcommand{\R}{\mathbb R}\newcommand{\C}{\mathbb C}
\newcommand{\Z}{\mathbb Z}\newcommand{\N}{\mathbb N}
\newcommand{\Om}{\Omega}\newcommand{\om}{\omega}

\newcommand{\F}{\mathcal F}

\newcommand{\eps}{\varepsilon}\newcommand{\vp}{\varphi}
\newcommand{\bff}{\mathbf f}\newcommand{\ba}{\mathbf A}

\newcommand{\norm}[1]{\lVert #1\rVert}
\newcommand{\un}[1]{\norm{#1}_{\infty}}

\newcommand{\FH}{\mathrm{(H)}}
\newcommand{\Sd}{\mathrm{(S)}}
\newcommand{\wh}{\mathrm{(wH_0)}}\newcommand{\hh}{\mathrm{(H_0)}}
\newcommand{\modu}{\operatorname{mod}}
\newcommand{\supp}{\operatorname{supp}}
\newcommand{\spb}{\operatorname{sp}_{B}}
\newcommand{\dd}{\,\mathrm{d}}

\setlist[enumerate]{label=\textup{(\roman*)},itemsep=3pt,topsep=4pt,parsep=0pt}
\AtBeginDocument{%
  \setlength{\abovedisplayskip}{7pt plus 2pt minus 2pt}%
  \setlength{\belowdisplayskip}{7pt plus 2pt minus 2pt}%
  \setlength{\abovedisplayshortskip}{2pt plus 2pt}%
  \setlength{\belowdisplayshortskip}{4pt plus 2pt minus 2pt}}
\newcommand{\roomfor}[1]{%
  \par\ifdim\dimexpr\pagegoal-\pagetotal\relax<#1\relax\newpage\fi}
\newcommand{\Proofstep}[1]{\par\smallskip\noindent\textit{#1.}\ }

\allowdisplaybreaks[1]
\hypersetup{pdfauthor={Shuqing Liang},pdftitle={Favard separation and prescribed forcing frequencies for almost periodic linear systems}}
\begin{document}

\title{Favard separation and prescribed forcing frequencies\\for almost periodic linear systems}


\author{Shuqing Liang\thanks{School of Mathematics, Jilin University, Changchun 130012, P. R. China. Corresponding author:  \href{mailto:liangshuqing@jlu.edu.cn}{\nolinkurl{liangshuqing@jlu.edu.cn}}}}

\date{}
\makeatletter
\renewcommand{\@maketitle}{%
  \vspace*{-5.5mm}%
  \centering
  {\linespread{1}\LARGE \@title\par}%
  \vspace{.7em}%
  {\large \@author\par}%
  \vspace{-.45em}%
}
\makeatother
\maketitle

\begingroup
\renewcommand{\thefootnote}{}
\makeatletter
\renewcommand{\@makefntext}[1]{\noindent#1}
\makeatother
\footnotetext[0]{%
  \noindent\makebox[5.5em][l]{\textit{MSC2020.}}Primary:~34C27.\quad Secondary:~34A30, 37B20.\par
  \noindent\makebox[5.5em][l]{\textit{Keywords.}}Favard separation, almost periodic solutions, Fourier spectrum, prescribed frequencies.\par
}
\endgroup

\begin{abstract}
Consider $x'=A(t)x+b(t)$ in $\R^N$, with $A$ and $b$ real and
Bohr almost periodic. For fixed $A$, can one choose $b$ so that
the system has a bounded solution on $\R$ but no almost periodic
solution? Such a witness exists precisely when, for some $A_*$
in the hull of $A$, a nonzero bounded solution of $z'=A_*(t)z$
visits every neighborhood of zero with bounded gaps.
Ortega and Tarallo asked whether failure of Favard separation
suffices. For $N=1$ the answer is affirmative. For each $N\ge2$
we construct an entire limit-periodic counterexample.

Whenever witnesses exist, paired returns and an adjoint criterion
yield an entire witness of exponential type below any prescribed
$R>\|A\|_\infty$, with frequencies in the module of $A$.
In the plane we prescribe the infimal band radii $0\le r<s$
for witnesses on a line and for reducing all forcings to it,
respectively, modulo $u'-Au$, with $u,u'$ almost periodic.
For $N=4$ both radii can jump as the line varies.

For $N=1$, given at most countable $E\subseteq(0,\infty)$
and an integer $q\ge2$, we construct a real analytic almost periodic
coefficient for which $\sin(\lambda t+\theta)$, $\lambda>0$, is
a witness exactly when $\lambda\in E$, irrespective of $\theta$.
We classify all trigonometric polynomial witnesses. For every
nonempty open interval $J\subseteq(0,\infty)$, the least number of
positive frequencies among witnesses with spectrum in $J\cup(-J)$ is $1$ if $J$ meets $E$ and $q$ otherwise.
\par\vspace{-1.25em}
\end{abstract}

\begingroup
  \hypersetup{linkcolor=blue,linktoc=all}
  \color{blue}
  \pdfbookmark[1]{Contents}{papercontents}
  \linespread{1}\fontsize{9.5}{10.6}\selectfont
  \tableofcontents
\endgroup
\par\medskip

\begingroup
\linespread{1.00}\selectfont
\setlength{\abovedisplayskip}{5pt plus 2pt minus 2pt}
\setlength{\belowdisplayskip}{5pt plus 2pt minus 2pt}
\section{Introduction}\label{sec:intro}

Consider the linear system
\begin{equation}\label{eq:main}
              x'=A(t)x+b(t),\qquad x\in\R^N,
\end{equation}
where $A:\R\to\R^{N\times N}$ and $b:\R\to\R^N$ are almost
periodic in the sense of Bohr. For fixed $A$, can we choose
$b$ so that \eqref{eq:main} has a bounded solution on $\R$ but
no almost periodic solution? We call such a forcing a
\emph{witness} for $A$ and say that $A$ has the \emph{anti-Favard
property}. For $A=0$ the Bohl--Bohr theorem excludes a witness.
Favard's theorem gives a more general obstruction.

Write $T_sf(t)=f(t+s)$ and let $H_f$ be the closure of the
translates of $f$ in the uniform norm. By Bochner's compactness
criterion~\cite{Bochner}, $H_f$ is compact for almost periodic $f$.
We call $H_f$ the \emph{hull} of $f$ and its elements the \emph{phases}.
For each $A_*\in H_A$, let $\mathcal B(A_*)$ be the space of bounded
solutions on $\R$ of
\begin{equation}\label{eq:hom}
                    z'=A_*(t)z .
\end{equation}
Two bounded solutions at the same phase $(A_*,b_*)\in H_{(A,b)}$
differ by an element of $\mathcal B(A_*)$.

Favard's separation condition is
\begin{equation*}
 \tag{H}
 \forall A_*\in H_A,\quad
 \forall z\in\mathcal B(A_*)\setminus\{0\},\qquad
 \inf_{t\in\R}|z(t)|>0 .
\end{equation*}
The lower bound may depend on $A_*$ and $z$. Under $\FH$,
Favard's theorem~\cite{Fav,OT} ensures that \eqref{eq:main}
has an almost periodic solution whenever it has a bounded one.

Zhikov~\cite{Z75} gave early examples of equations admitting
a witness. In the scalar examples of Zhikov and Levitan~\cite{ZL}
and Johnson~\cite{Joh}, a nonzero homogeneous solution tends to
zero at both ends of the line. See \cite[pp.~403--405]{OT} for
a comparison and \cite{CNO} for related scalar dynamics.
Ortega and Tarallo~\cite[Theorem~2]{OT} proved that a witness
with frequencies in the module of $A$ exists under the condition
\begin{equation*}
 \tag{$\mathrm{H}_0$}
 \exists A_*\in H_A:\quad
 \mathcal B(A_*)\ne\{0\}\quad\text{and}\quad
 \forall z\in\mathcal B(A_*),\qquad \lim_{|t|\to\infty}z(t)=0 .
\end{equation*}
They asked \cite[p.~404]{OT} whether the same conclusion follows
from the negation of $\FH$ alone, namely
\begin{equation*}
 \tag{$\mathrm{wH}_0$}
 \exists A_*\in H_A,\quad \exists\vp\in\mathcal B(A_*)\setminus\{0\}:
                 \quad\inf_{t\in\R}|\vp(t)|=0 .
\end{equation*}
For $N=1$ the answer is affirmative. For each $N\ge2$ we construct a
matrix satisfying $\wh$ for which no witness exists, even if the
frequencies of $b$ are unrestricted.

For a fixed almost periodic forcing with a bounded solution,
Caraballo and Cheban~\cite[Theorem~4.1,
Corollary~4.4 and Remark~4.5]{CC} proved existence and uniqueness
of an almost automorphic solution when every bounded homogeneous
solution tends to zero as $t\to+\infty$. They observed that this solution may fail
to be Bohr almost periodic. See also Campos and Tarallo~\cite{CT14,CT20}
on almost automorphy and barycentric solutions, and
Cheban~\cite[Corollary~5.4]{Che}. Here we fix $A$ and ask which
property of its homogeneous equations permits a choice of $b$
excluding every Bohr almost periodic solution while preserving
bounded solvability.

\subsection{A criterion for the existence of a witness}\label{sub:gaps}

For each bounded $\vp:\R\to\R^N$ and each $\eps>0$, put
\begin{equation}\label{eq:small}
           E_\eps(\vp)=\{t\in\R:|\vp(t)|<\eps\}.
\end{equation}
Under $\wh$, some nonzero bounded solution $\vp$ has
$E_\eps(\vp)\ne\varnothing$ for every $\eps>0$. Under $\hh$,
these sets contain both tails of the line for every bounded
solution at the chosen phase. The following intermediate condition
characterizes the existence of a witness.
\begin{equation*}
 \tag{S}
 \begin{gathered}
 \exists A_*\in H_A,\quad \exists\vp\in\mathcal B(A_*)\setminus\{0\}
      \quad\text{such that}\\
 \forall\eps>0\quad\exists\,\ell>0\quad\forall a\in\R,\qquad
                 [a,a+\ell]\cap E_\eps(\vp)\ne\varnothing .
 \end{gathered}
\end{equation*}
Thus one fixes a single phase $A_*$ and a single nonzero solution
$\vp$. Each $E_\eps(\vp)$ is relatively dense, with a bound on
the gaps that may depend on $\eps$.
For a class of scalar equations over a minimal flow, Campos,
N\'u\~nez and Obaya~\cite[Proposition~2.15 and Theorem~2.16]{CNO}
obtained relatively dense returns to small values on the positive
half-line at almost every base point. Our criterion concerns a
single orbit on the whole line in arbitrary finite dimension.

\pagebreak[3]
For an almost periodic $f$ write
\[
 \widehat f(\xi)=\lim_{T\to\infty}\frac{1}{2T}
     \int_{-T}^T f(t)e^{-i\xi t}\dd t,\quad
 \spb(f)=\{\xi:\widehat f(\xi)\ne0\},\quad
 \modu(f)=\operatorname{span}_{\Z}\spb(f).
\]
For matrices and vectors we take the union of the entry spectra.
We take no closure in forming $\modu(f)$. In particular,
$\modu(A,b)=\modu(A)+\modu(b)$. We use the Euclidean norm and
its induced operator norm.

\begin{theoremalph}\label{th:main}
Let $A$ be a real Bohr almost periodic matrix of order $N$.
The following assertions are equivalent.
\begin{enumerate}
\item There is an almost periodic $b$ for which \eqref{eq:main}
has a bounded solution on $\R$ and no almost periodic solution.
\item Condition $\Sd$ holds.
\item For every $R>\un A$ there is a witness $b$ for $A$ such that
\[
    \modu(b)\subseteq\modu(A),\qquad
    \overline{\spb(b)}\subseteq(-R,R).
\]
The forcing $b$ may be chosen entire of exponential type less than $R$.
\end{enumerate}
If $\Sd$ fails and \eqref{eq:main} has a bounded solution for an
almost periodic $b$, then there is a unique bounded solution $x$ of
least uniform norm. It is almost periodic and
$\modu(x)\subseteq\modu(A,b)$.
\end{theoremalph}

The main step is the construction of a witness from $\Sd$.
At the chosen phase other bounded homogeneous solutions may
stay away from zero. Adding one of them to a bounded particular
solution could in principle produce an almost periodic solution.
The two sequences of returns in Proposition~\ref{pr:code} exclude
all such corrections at once. Even for $N=1$, $\Sd$ may hold
although no nonzero homogeneous solution at any phase decays
at either end of the line (Section~\ref{sec:closure}).

Ortega and Tarallo~\cite[Corollary~3]{OT} obtained a smooth
witness under $\hh$ for coefficients with almost periodic
derivatives of all orders. The entire extension in \textup{(iii)}
requires only Bohr almost periodicity of $A$. Allowing additional
frequencies does not enlarge the class of matrices admitting a
witness.

The next corollary answers the question of Ortega and
Tarallo~\cite[p.~404]{OT}. We prove it after
Proposition~\ref{re:scalarband}.

\begin{Corollary}\label{co:answer}
\begin{enumerate}
\item Let $N=1$. If $\wh$ holds, then for each $R>0$ there is a
witness $b$ with $\modu(b)\subseteq\modu(A)$ and
$\overline{\spb(b)}\subseteq(-R,R)$. No constant is a witness.
\item For every $N\ge2$ there is a real entire limit-periodic
matrix $A$ satisfying $\wh$ for which no witness exists, even if
the frequencies of $b$ are unrestricted.
\end{enumerate}
\end{Corollary}

Tarallo~\cite{T13} characterized $\FH$ by the constancy of
$\dim\mathcal B(A_*)$ on $H_A$. Even the dimensions at all
individual phases do not determine whether a witness exists.
Proposition~\ref{pr:profiles} compares $u'=0$, $v'=a(t)v$ with
$u'=v$, $v'=a(t)v$ for the same entire limit-periodic $a$.
At each $a_*\in H_a$ the spaces of bounded solutions have the same
dimension. Only the uncoupled system admits a witness.

The coupled system answers a question about a prescribed positive
solution raised by Campos, Obaya and Tarallo~\cite[discussion after
Proposition~4.2]{COT2}. The equation $u''=a(t)u'$ admits both the
constant solution $1$ and a bounded solution with positive infimum
that has no continuous representation on $H_a$.
For $u''=a(t)u'+c(t)u$, Proposition~\ref{co:positive} separates
existence from representability of a given solution. If there is
a solution between two positive constants, one can select such
a solution continuously on the hull. At a fixed phase $(a_*,c_*)$,
\emph{every} bounded solution with positive infimum is representable
if and only if $\exp(\int_0^t a_*(s)\dd s)\notin L^1(\R)$.

\subsection{Restrictions on the forcing}\label{sub:range}

We say that $b$ is \emph{represented on $H_A$}, or simply
\emph{on $H_A$}, if $b(t)=G(T_tA)$ for some continuous $G$ on $H_A$.
By Lemma~\ref{le:module} this is equivalent to $b$ being almost
periodic with $\modu(b)\subseteq\modu(A)$. Ortega~\cite[Section~3.5]{Ortega}
constructed scalar examples with frequencies in a prescribed
noncyclic group.

Write $L_Au=u'-Au$. Subtracting $L_Au$ from a forcing preserves
the witness property whenever $u,u'$ are almost periodic.

The Fredholm alternatives of Tarallo~\cite{Tar12} and Campos,
Obaya and Tarallo~\cite{COT} test the solvability of an equation
with a given right-hand side. We allow a correction $b$ and
prescribe both its range and its frequencies.
For which subspaces $V$ of $\R^N$ and symmetric open sets
$U\subseteq\R$ does every almost periodic $g$ admit the following
decomposition?
\begin{equation}\label{eq:target}
 g=L_Au+b,\qquad u,u',b\ \text{almost periodic},\qquad
 b(t)\in V,\qquad \overline{\spb(b)}\ \text{compact in }U.
\end{equation}
Let $P$ be the orthogonal projection onto $V$ and write
$\sigma(f)=\supp\F f$ for the distributional Fourier support.
For almost periodic $f$, $\sigma(f)=\overline{\spb(f)}$ by
\eqref{eq:bohrsupport}. By Theorem~\ref{th:allbands},
\eqref{eq:target} holds for all such $g$ if and only if, for
every $B\in H_A$, each nonzero bounded solution of $y'=-B^Ty$
satisfies
\[
                       \sigma(Py)\cap U\ne\varnothing .
\]
A bounded adjoint solution need not be almost periodic, which
explains the use of the distributional support. No separation
hypothesis is required. The compact set in \eqref{eq:target}
is allowed to depend on $g$. The criterion yields a single
compact set $K\subseteq U$ and a bounded linear choice of
$(u,u',b)$ for all $g$, with $\modu(u,u',b)\subseteq\modu(A,g)$.
The same operator gives the decomposition for bounded continuous
data, with $\sigma(b)\subseteq K$.
A band too small for this reduction may still contain the
spectrum of a $V$-valued witness.

For bands centered at zero we compare two radii. Define
\[
 \begin{aligned}
 R(A,V)&=\inf_b\sup_{\xi\in\spb(b)}|\xi|,\\
 R_{\rm all}(A,V)&=\inf\{R>0:\eqref{eq:target}\text{ holds with }
 U=(-R,R)\text{ for every almost periodic }g\}.
 \end{aligned}
\]
The first infimum is over $V$-valued witnesses $b$ satisfying
$\modu(b)\subseteq\modu(A)$. We take $\inf\varnothing=+\infty$
and put $R_*(A)=R(A,\R^N)$. Under $\Sd$,
\[
 R(A,V)\le R_{\rm all}(A,V),\qquad
 R_*(A)\le R_{\rm all}(A,\R^N)\le\un A .
\]
The last inequality holds for every $A$ and is sharp.
Equation~\eqref{eq:sharpbound} gives a refinement invariant
under constant changes of coordinates.

For fixed $V$ both radii are constant on $H_A$
(Lemma~\ref{le:transfer}). By Proposition~\ref{pr:adjstable},
$R_{\rm all}$ is jointly upper
semicontinuous in $A$ and $V$ for uniform convergence of matrices
and norm convergence of orthogonal projections. For any $\beta>0$, the three-dimensional
example \eqref{eq:linegap} gives a line $V$ with
$R(A,V)=0<\beta=R_{\rm all}(A,V)$.

Theorems~\ref{th:main} and~\ref{th:allbands} also give a
quantitative form of the construction. Assume $\Sd$ and the
adjoint condition. Write $\mathcal P$ for the almost periodic
functions in $C_b(\R,\R^N)$. By Corollary~\ref{co:smallinputs}
there is a compact linear map $c\mapsto b_c$ on bounded real
sequences, with $V$-valued forcings on $H_A$ and spectra in a
common compact subset of $U$, such that
\[
 \min_{\substack{x\in C_b\\ L_Ax=b_c}}\operatorname{dist}(x,\mathcal P)
                  =\limsup_{n\to\infty}|c_n| .
\]
In particular, the minimum can remain one while $\un{b_c}$ tends
to zero. One can choose bounded solutions $x_c$ linearly in $c$
so that each $x_c$ attains this minimum and $[c]\mapsto[x_c]$
is an isometry of $\ell^\infty/c_0$ onto the range of a norm-one
projection in $C_b/\mathcal P$. See \cite{FG} for related embeddings.

\subsection{Prescribed radii and frequencies}

For periodic coefficients, Naito and Minh~\cite{NM} and Luong
and Minh~\cite{LM} gave spectral criteria for almost periodic
solvability. Fischer~\cite{Fischer} studied solutions with prescribed
spectrum for delay equations. Here we construct the coefficients
and ask which forcings are witnesses. We first compare the two
radii, then ask whether witnesses arbitrarily close to a frequency
can be replaced by a sinusoid at that frequency.

For a fixed line, every pair $0\le r<s$ occurs in the plane. By
Theorem~\ref{th:planar} there is a real analytic almost periodic
matrix $A$ of order two such that, for $V=\R e_1$,
\[
 R(A_*,V)=r,\qquad R_{\rm all}(A_*,V)=s\qquad(A_*\in H_A).
\]
At no phase is there a $V$-valued witness with spectrum in
$[-r,r]$, even without a module restriction. For every $\delta>0$ there
is a $V$-valued witness on the hull whose positive frequencies
lie in $(r,r+\delta)$. The infimum is therefore unchanged if
one drops the module restriction. Dimension two is minimal for
this problem, since $R_{\rm all}(A,\R)=0$ for every scalar
coefficient.

We next keep the matrix fixed and vary the line. Put $v_\varepsilon=e_1+\varepsilon e_2$ and
$V_\varepsilon=\R v_\varepsilon$. For any $0\le r<s$,
Theorem~\ref{ex:finitejump} gives one real analytic almost periodic
matrix $A$ of order four such that all the lines $V_\varepsilon$
are fully reachable in the sense of Section~\ref{sec:examples} and
\[
 \big(R(A,V_\varepsilon),R_{\rm all}(A,V_\varepsilon)\big)
   =\begin{cases}
      (0,2s),&\varepsilon=0,\\
      (r,s),&\varepsilon\ne0 .
     \end{cases}
\]
A constant witness attains the first infimum on $V_0$.
No witness attains it on any other line in the family.
For $r>0$ the two radii jump in opposite directions at
$\varepsilon=0$. For $r=0$ the witness radius is identically
zero, yet its attainment still depends on the line. The radius
for reducing all forcings jumps in both cases.

The matrix can also be chosen to prescribe the open sets that
admit a common witness. Put $\ell=2(s-r)$ and choose any
subcollection of the intervals
\[
 I_j=(r+j\ell,r+(j+1)\ell),\qquad j=0,1,\ldots,
\]
that contains $I_0$. An open set $J\subseteq(0,\infty)$ meets a
selected interval if and only if there is a single real scalar
$b$ on $H_A$ with $\sigma(b)$ compact in $J\cup(-J)$ such that
$bv_\varepsilon$ is a witness for every $\varepsilon\in\R$.
If $J$ misses all selected intervals, no line in the family
admits a witness in this band, even without a module restriction.

For any at most countable $E\subseteq(r,\infty)$,
Theorem~\ref{th:exact} gives a second matrix with the same radii
such that, at the original phase $A$,
\[
 \sin(\lambda t)v_\varepsilon\ \text{is a witness}
 \quad\Longleftrightarrow\quad \lambda\in E
 \qquad(\lambda>0,\ \varepsilon\in\R).
\]
At each phase $B\in H_A$, the frequencies $\lambda$ for which
$\sin(\lambda t+\theta)v_\varepsilon$ is a witness for some
$\theta$ and every $\varepsilon$ still form the set $E$.
For $\lambda\in E\cap\{s,2s\}$, the phase $B$ determines the
angle $\theta$ modulo $\pi$. At all other frequencies in $E$
every angle is admissible (Corollary~\ref{co:resphase}).

In every nonempty open interval $J\subseteq(r,\infty)$ there are
distinct $\alpha,\beta\in J\setminus(E\cup\{s,2s\})$ for which
$(\sin(\alpha t)-\sin(\beta t))v_\varepsilon$ is a witness at
$A$ for every $\varepsilon$. Neither sine alone gives a bounded
solution on any of these lines. If even one interval $I_j$ is
omitted, no matrix can satisfy both the open set criterion of
Theorem~\ref{ex:finitejump} and this assertion about differences
of sines. When all intervals are selected, the two tests on
open sets agree. Even then, the particular matrices constructed
in the two proofs have disjoint hulls
(Proposition~\ref{pr:incompatible}).

We do not know whether three dimensions suffice for the
simultaneous prescriptions on a family of lines.

The existence of witnesses with spectra arbitrarily close to
$\{-\lambda,\lambda\}$ does not ensure a sinusoidal witness
of frequency $\lambda>0$. Even for $N=1$
we can prescribe exactly which positive frequencies admit one. Given any at most countable $E\subseteq(0,\infty)$
and an integer $q\ge2$, Theorem~\ref{th:one} gives a real analytic
scalar coefficient $A$, arbitrarily small on a prescribed strip,
such that for every $A_*\in H_A$ and every $\theta\in\R$ the forcing
$\sin(\lambda t+\theta)$ is a witness exactly when $\lambda\in E$.

We may also prescribe a sequence of pairwise disjoint blocks of
$q$ distinct positive frequencies outside $E$. At $A$ a nonzero
real trigonometric polynomial is a witness precisely when it has
mean zero, its positive frequencies lie in $E$ or in the blocks,
and its Fourier coefficients on each block are
$(c,-c,\ldots,(-1)^{q-1}c)$ for some $c\in\C$ depending on the
block. The coefficients on $E$ are arbitrary. Every other nonzero
polynomial gives no bounded solution. At other phases the block
relations acquire the character factors of Corollary~\ref{co:phasetest}.

The space of bounded homogeneous solutions has dimension one
on a dense set of Haar measure zero strictly containing the
orbit of $A$, and dimension zero elsewhere. Condition $\Sd$
holds, yet \eqref{eq:scalarreturn} rules out decay at either end
for every nonzero homogeneous solution at every phase.

Choose the blocks so that each nonempty open interval
$J\subseteq(0,\infty)$ contains a whole block. At every phase
the least number of positive frequencies of a witness with spectrum
in $J\cup(-J)$ is then $1$ if $J$ meets $E$ and $q$ otherwise
(Corollary~\ref{co:count}). For $E=\varnothing$ and $q=2$, every
such $J$ contains distinct $\alpha,\beta$ for which
$\sin(\alpha t)-\sin(\beta t)$ is a witness at $A$, although no
sinusoid of positive frequency gives a bounded solution.

\subsection{Ideas of the proofs}\label{sub:ideas}

Zhikov and Levitan~\cite[p.~142]{ZL} related uniqueness of a
solution of least norm to separation on long intervals.
If two minimizers differ by at least $\delta>0$ on arbitrarily
long intervals, their midpoint contradicts minimality. The same
$\delta$ must work on all these intervals. Applied at every phase,
this argument gives the necessity of $\Sd$ (Section~\ref{sub:midpoint}).

For sufficiency, Lemma~\ref{le:pinch} gives a phase where the
orbit closure of the solution in $\Sd$ has fiber $\{0\}$. This
controls the overlaps of successive truncations. We place two
copies of each truncation with opposite signs at returns to the
same limiting phase. Every bounded homogeneous correction has
the same limit along the two sequences. The difference between
the two values of the constructed solution thus records the
amplitude of the truncation. For a bounded sequence of amplitudes,
an almost periodic solution exists exactly when the amplitudes
tend to zero.

For Theorem~\ref{th:allbands}, compactness on the hull yields
a real even Schwartz kernel $k$ for which $\supp\F k$ is a
compact subset of $U$ and the uniform estimate \eqref{eq:obsnew}
holds. This choice of a single kernel for all the phases is the
key step in Section~\ref{sub:common}.
Localization then extends the $L^2$ construction to bounded
continuous data. In the converse direction a Baire category
argument gives an $L^1$ estimate that excludes any nonzero
bounded adjoint solution $y$ with $\sigma(Py)\cap U=\varnothing$.
For a related use of limit equations see \cite{CW}.

Theorem~\ref{th:allbands} yields the uniform estimate in
Corollary~\ref{pr:reduce}. In the plane we apply it on a
short interval avoiding a resonance of the second scalar equation.
In Lemma~\ref{le:finiteinterp} it allows us to solve finitely many
complex equations with a single real correction. The bound on
this correction makes the successive changes summable. To decide
attainment on the family of lines we also need solvability at
both endpoints of the closed band.

Theorem~\ref{th:tones} supplies the prescribed sinusoidal witnesses.
For Theorem~\ref{th:exact} we exclude the remaining frequencies by
an obstruction to bounded primitives, while preserving selected
differences of sines. In the scalar construction of
Theorem~\ref{th:one}, we use the same interpolation lemma and
test each of the $q-1$ nonconstant discrete Fourier modes of the
signed coefficients on a block infinitely often. Weighted means
detect every failure of a block identity. A separate argument
excludes forcings of nonzero mean.

\medskip
\noindent\textit{Organization of the paper.}
In Part~\ref{part:theory} we fix the matrix $A$. Section~\ref{sec:min} establishes
the necessity of $\Sd$. In Section~\ref{sec:closure} we show that
failure of Favard separation implies $\Sd$ in dimension one and
give a counterexample in dimension two. We construct a witness
under $\Sd$ in Section~\ref{sec:strips} and restrict its frequencies
in Section~\ref{sec:band}, completing the proof of Theorem~\ref{th:main}.
Section~\ref{sec:adjoint} gives the adjoint criterion
(Theorem~\ref{th:allbands}) and a formula for $R_{\rm all}(A,V)$.

In Part~\ref{part:realization} we construct $A$ to meet prescribed
spectral conditions. In Section~\ref{sec:examples} we apply
Theorem~\ref{th:allbands} to realize both radii on a fixed line
in the plane. We then show how they can jump as the line varies
in dimension four (Theorem~\ref{ex:finitejump}). Section~\ref{sec:tones} constructs
common sinusoidal witnesses at the prescribed frequencies. In
Section~\ref{sec:exact} we modify the system so that no other
frequency yields a sinusoidal witness, while both radii remain
unchanged (Theorem~\ref{th:exact}). At the two resonances we determine how the
admissible angles depend on the hull phase. Section~\ref{sec:one}
combines finite interpolation with weighted means to classify
the trigonometric polynomial witnesses for a scalar equation
(Theorem~\ref{th:one}).

\par
\endgroup
\clearpage
\part{Favard separation and frequency bounds for a fixed matrix}\label{part:theory}

\section{Solutions of least norm and the necessity of (S)}\label{sec:min}

If two distinct bounded solutions minimize the uniform norm at
the same phase, their difference visits every neighborhood of
zero with bounded gaps. We prove this assertion on a compact
group. Taking the group to be $H_{(A,b)}$ will then give the
necessity of $\Sd$ even when $b$ has frequencies outside
$\modu(A)$.

\subsection{Hulls and frequency modules}\label{sub:hulls}

Let $\Om$ be a compact metrizable abelian group and
$\Psi:\R\to\Om$ a continuous homomorphism with dense image.
Write $\om\cdot t=\om+\Psi(t)$. The orbit of $\om$ is dense since its closure is
$\om+\overline{\Psi(\R)}=\Om$.
For a compatible metric $d_0$ on $\Om$, set
\[
 D(\om,\eta)=\max_{\zeta\in\Om}d_0(\om+\zeta,\eta+\zeta).
\]
The metric $D$ is invariant under translations. Since $D\ge d_0$ and
addition is uniformly continuous on $\Om^2$, the metrics $D$ and
$d_0$ induce the same topology.

For an almost periodic function $f$ we take $\Om=H_f$,
$\Psi(t)=T_tf$. To define the group operation, put
$T_sf\oplus T_tf=T_{s+t}f$. Translation invariance of the uniform
norm gives
\[
 \begin{aligned}
 \un{T_{s+t}f-T_{p+q}f}
 &\le \un{T_{s+t}f-T_{p+t}f}+\un{T_{p+t}f-T_{p+q}f}\\
 &=\un{T_sf-T_pf}+\un{T_tf-T_qf},\\
 \un{T_{-s}f-T_{-t}f}&=\un{T_sf-T_tf}.
 \end{aligned}
\]
Thus addition and inversion are well defined on the orbit and
extend continuously to $H_f$. By density the group laws hold on the hull, with $f$ as the
identity. Since $f$ is uniformly continuous, $\Psi$ is continuous.
For $h\in H_f$, $h\cdot t=h\oplus T_tf=T_th$. We also use
$+$ for the group law when working on an abstract group or a
product of groups.

For $F\in C(\Om,\mathbb K^m)$, $\mathbb K=\R$ or $\mathbb C$, put
$F_\om(t)=F(\om\cdot t)$. Then
\[
 \un{F_\om-F_\eta}
 \le \max_{D(\zeta,\zeta')\le D(\om,\eta)}|F(\zeta)-F(\zeta')|,
 \qquad T_sF_\om=F_{\om\cdot s}.
\]
All translates thus lie in the compact image of the continuous map
$\eta\mapsto F_\eta$. By Bochner's criterion, $F_\om$ is almost
periodic. Density of the orbit gives $\un{F_\om}=\un F$.

The first part of the following lemma characterizes the functions
that can be represented on a given hull (see also
Tarallo~\cite{T08}). In the second part we eliminate the extra
frequencies of a solution by averaging over the fibers of a
homomorphism.

\begin{Lemma}\label{le:module}
Let $\Om$ and $\Psi$ be as above.
\begin{enumerate}
\item Let $f$ be almost periodic and let $g$ be a function on $\R$,
both with values in finite-dimensional real or complex vector spaces.
There is a continuous map $G$ on $H_f$ with $g(t)=G(T_tf)$ if and
only if $g$ is almost periodic and $\modu(g)\subseteq\modu(f)$.
\item Let $\ba:\Om\to\R^{N\times N}$ and $\bff:\Om\to\R^N$ be
continuous. Set $A(t)=\ba(\Psi(t))$ and $b(t)=\bff(\Psi(t))$.
If \eqref{eq:main} has an almost periodic solution, there is a
continuous map $X:\Om\to\R^N$ such that $t\mapsto X(\om\cdot t)$
solves
\begin{equation}\label{eq:flow}
       \dot x=\ba(\om\cdot t)x+\bff(\om\cdot t)
\end{equation}
for every $\om\in\Om$.
\end{enumerate}
\end{Lemma}

\begin{proof}
\textup{(i)} Each $h\in H_f$ is almost periodic since its translates lie in
the compact set $H_f$. For $\lambda\in\spb(f)$ choose a component $f_j$
with $\widehat f_j(\lambda)\ne0$. On $H_f$ put
\[
 \chi_\lambda(h)=\frac{\widehat h_j(\lambda)}{\widehat f_j(\lambda)},\qquad
 \chi_\lambda(T_tf)=e^{i\lambda t},\qquad
 |\chi_\lambda(h)-\chi_\lambda(k)|
 \le\frac{\un{h_j-k_j}}{|\widehat f_j(\lambda)|}.
\]
Indeed, after the substitution $u=s+t$ in the Bohr mean, shifting
the interval of integration changes the average by at most
$|t|\un{f_j}/T$, which tends to zero for each fixed $t$ as $T\to\infty$.
On the dense orbit, $|\chi_\lambda|=1$ and
$\chi_\lambda(h\oplus k)=\chi_\lambda(h)\chi_\lambda(k)$.
Both identities extend by continuity. In particular, the character
is independent of the component chosen to define it, since its
values on the dense orbit are fixed. For
$\lambda=\sum_{\nu=1}^q n_\nu\lambda_\nu$ with $n_\nu\in\Z$ and
$\lambda_\nu\in\spb(f)$, the character
$\prod_{\nu=1}^q\chi_{\lambda_\nu}^{n_\nu}$ takes the value
$e^{i\lambda t}$ at $T_tf$. Two such products agree on the dense orbit and
hence on $H_f$. Thus $\chi_\lambda$ is well defined for every
$\lambda\in\modu(f)$, with $\chi_0=1$.

Suppose $g$ is almost periodic and $\modu(g)\subseteq\modu(f)$.
By the Bochner--Fej\'er approximation theorem there are
finite sets $F_n\subseteq\spb(g)$ and coefficients $a_{n,\lambda}$ with
\[
 p_n(t)=\sum_{\lambda\in F_n}a_{n,\lambda}e^{i\lambda t}
 \longrightarrow g(t)\quad\text{uniformly on }\R.
\]
Since $F_n\subseteq\modu(f)$, the functions
$G_n=\sum_{\lambda\in F_n}a_{n,\lambda}\chi_\lambda$ are defined
on $H_f$. Density of the orbit gives
\[
 G_n(T_tf)=p_n(t),\qquad
 \un{G_n-G_m}=\un{p_n-p_m}\longrightarrow0 .
\]
The uniform limit $G$ gives the required representation. If $g$ is
real, so is $G$ on the dense orbit, hence on $H_f$.

Conversely, suppose $g(t)=G(T_tf)$ for a continuous $G$.
The compactness argument above with $\Om=H_f$ and $\om=f$ gives
the almost periodicity of $g$. The evaluations
$h\mapsto h_j(s)$, $s\in\R$, separate points of $H_f$. By the Stone--Weierstrass theorem, polynomials in these evaluations
and their conjugates approximate each component of $G$ uniformly. On the
orbit, $h_j(s)=f_j(t+s)$ for $h=T_tf$. Approximate each of the
finitely many translates by Bochner--Fej\'er sums with frequencies
in $\spb(f)$.
Products add frequencies and conjugation changes their signs.
Thus there are trigonometric polynomials $q_n$ with
$\spb(q_n)\subseteq\modu(f)$ and $\un{g-q_n}\to0$. For
$\xi\notin\modu(f)$,
\[
 |\widehat g(\xi)|=|\widehat g(\xi)-\widehat q_n(\xi)|
 \le\un{g-q_n}\longrightarrow0 .
\]
Thus $\modu(g)\subseteq\modu(f)$, with no need to take the closure.

\smallskip\noindent\textup{(ii)} Let $x$ be an almost periodic
solution of \eqref{eq:main}. Form the compact subgroup
\[
 K=\overline{\{(\Psi(t),T_tx):t\in\R\}}\subseteq\Om\times H_x,
 \qquad \pi(\om,y)=\om,\qquad Y(\om,y)=y(0).
\]
Since $\pi(K)$ is compact and contains $\Psi(\R)$, it equals $\Om$.
For $k=(\om,y)\in K$,
\[
 k\cdot t=k+(\Psi(t),T_tx)=(\om\cdot t,T_ty),
 \qquad Y(k\cdot t)=y(t).
\]
Translating the integral equation for $x$ gives
\[
 Y(k\cdot t)-Y(k)=\int_0^t
 \bigl[\ba(\pi(k)\cdot s)Y(k\cdot s)+\bff(\pi(k)\cdot s)\bigr]\dd s
\]
on the orbit of $(0,x)$. The integrand is continuous in $k$
uniformly on compact $s$-intervals, so the identity holds on $K$.

Let $m$ be normalized Haar measure on $L=\ker\pi$ and define
\[
 \widetilde X(k)=\int_L Y(k+\ell)\dd m(\ell).
\]
Uniform continuity of $Y$ gives $\widetilde X\in C(K,\R^N)$.
For $\ell_0\in L$, translation invariance gives
$\widetilde X(k+\ell_0)=\widetilde X(k)$. Thus
$\widetilde X=X\circ\pi$ for a continuous map $X$ on $\Om$, since
$\pi$ is a continuous surjection from a compact space onto a
Hausdorff space and hence a quotient map.

The fiber over $\om=\pi(k)$ is precisely $k+L$. The coefficients
are constant on each fiber at any fixed time. Averaging the
integral equation over $k+\ell$ and using $\pi(k+\ell)=\om$ and $(k+\ell)\cdot s=k\cdot s+\ell$, we get
\[
 \begin{aligned}
 X(\om\cdot t)-X(\om)
 &=\int_0^t\left[\ba(\om\cdot s)
      \int_L Y(k\cdot s+\ell)\dd m(\ell)+\bff(\om\cdot s)\right]\dd s\\
 &=\int_0^t\bigl[\ba(\om\cdot s)X(\om\cdot s)+\bff(\om\cdot s)\bigr]\dd s .
 \end{aligned}
\]
The integrand is continuous on the product of $L$ with the
closed interval joining $0$ to $t$, which justifies the interchange
of integrals. Differentiating the last identity gives \eqref{eq:flow}.
\end{proof}

Following \cite{OT}, we call $X$ a \emph{continuous solution on
$\Om$} and write
\[
 D_\Psi X=\ba X+\bff,\qquad
 D_\Psi X(\om)=\lim_{h\to0}\frac{X(\om\cdot h)-X(\om)}{h}.
\]
An almost periodic solution at any one phase $\eta$ suffices.
Indeed, Lemma~\ref{le:module}\textup{(ii)} applied to
$\ba(\eta+\cdot),\bff(\eta+\cdot)$ gives a continuous solution
$Y$ for those coefficients. Since $(\om-\eta)\cdot t=\om\cdot t-\eta$,
$X(\om)=Y(\om-\eta)$ solves the original family.

\subsection{The midpoint argument}\label{sub:midpoint}

For a fixed $B\in H_A$ and $z\in\mathcal B(B)\setminus\{0\}$,
some $E_\delta(z)$ fails to be relatively dense precisely when
\begin{equation}\label{eq:nots}
 \exists\,\delta>0\quad\forall L>0\quad\exists\,a\in\R,\qquad
                 \min_{a\le t\le a+L}|z(t)|\ge\delta .
\end{equation}
Indeed, the intervals in \eqref{eq:nots} miss $E_\delta(z)$.
Conversely, a gap of length $L+2$ in $E_\delta(z)$ contains a
closed interval of length $L$ on which $|z|\ge\delta$. Thus
$\Sd$ fails if and only if \eqref{eq:nots} holds for every such
$B,z$. The bound $\delta$ may depend on $B,z$ but must be
independent of $L$. A positive lower bound on each fixed compact
interval would follow from uniqueness alone.

Zhikov and Levitan~\cite[p.~142, items~$1^\circ$ and~$2^\circ$]{ZL}
related uniqueness in a ball of least radius to semiseparation
on intervals of increasing length. Here the common bound in
\eqref{eq:nots} gives a fixed decrease in the squared norm of the
midpoint on such intervals. To pass to the limit we first show
that the least norm is independent of the phase.

\begin{Lemma}\label{le:min}
Let $\Om,\Psi,\ba,\bff$ be as in Lemma~\ref{le:module}\textup{(ii)}.
Suppose \eqref{eq:flow} has a bounded solution on $\R$ at some phase.
For each $\om\in\Om$ let $\mathcal X(\om)$ denote the bounded
solutions at $\om$. Then
\[
 r(\om)=\inf_{x\in\mathcal X(\om)}\un x
\]
is finite, attained and independent of $\om$. For two distinct
minimizers $x_1,x_2$ at the same phase, $E_\eps(x_1-x_2)$ is
relatively dense for every $\eps>0$. If the minimizer is unique
at every phase, a continuous map $X:\Om\to\R^N$ represents all
minimizers by $x_\om(t)=X(\om\cdot t)$.
\end{Lemma}

\begin{proof}
Let $x_j$ and $x$ solve \eqref{eq:flow} at $\om_j$ and $\om$,
respectively, where $\om_j\to\om$. Fix $T>0$. Set $M=\un{\ba}$,
$C_T=\max_{|t|\le T}|x(t)|$, and
\[
 e_j=\sup_{t\in\R}\Big(
 \|\ba(\om_j\cdot t)-\ba(\om\cdot t)\|
 +|\bff(\om_j\cdot t)-\bff(\om\cdot t)|\Big).
\]
Uniform continuity and translation invariance of $D$ give
$e_j\to0$. With $z_j=x_j-x$, subtraction gives
\[
 z_j'(t)-\ba(\om_j\cdot t)z_j(t)
 =\big(\ba(\om_j\cdot t)-\ba(\om\cdot t)\big)x(t)
    +\bff(\om_j\cdot t)-\bff(\om\cdot t).
\]
Estimating the right-hand side and then integrating from $0$ to
$\pm s$, we obtain, for $0\le s\le T$,
\[
 \begin{aligned}
 |z_j'(\pm s)-\ba(\om_j\cdot(\pm s))z_j(\pm s)|&\le(1+C_T)e_j,\\
 |z_j(\pm s)|&\le |z_j(0)|+T(1+C_T)e_j
       +M\int_0^s|z_j(\pm v)|\dd v .
 \end{aligned}
\]
Gronwall's inequality gives
\begin{equation}\label{eq:gron}
 \max_{|t|\le T}|x_j(t)-x(t)|
 \le e^{MT}\bigl(|x_j(0)-x(0)|+T(1+C_T)e_j\bigr).
\end{equation}

Fix $x\in\mathcal X(\om)$ and $\eta\in\Om$. Choose $s_j$ with
$\om\cdot s_j\to\eta$. Since $x$ is bounded, we may pass to a
subsequence with $x(s_j)\to\xi$. For the solution $y$
at $\eta$ with $y(0)=\xi$, \eqref{eq:gron} gives
\[
 T_{s_j}x\longrightarrow y\quad\text{locally uniformly},\qquad
 |y(t)|=\lim_j|x(t+s_j)|\le\un x\quad(t\in\R).
\]
Starting from the phase in the hypothesis, we obtain
$\mathcal X(\eta)\ne\varnothing$ for every $\eta$. We can now take
the infimum over $x\in\mathcal X(\om)$ to obtain $r(\eta)\le r(\om)$
for any two phases. Interchanging them yields $r(\eta)=r(\om)=r$.
At a fixed phase choose $x_j\in\mathcal X(\om)$ with $\un{x_j}\to r$.
Since the sequence $x_j(0)$ is bounded, we may pass to a subsequence
with convergent initial values. By \eqref{eq:gron} the solutions
converge locally uniformly to a solution $x$ with
$|x(t)|\le\lim_j\un{x_j}=r$ for every $t$. Hence $\un x=r$.

Let $x_1,x_2$ be distinct minimizers at $\om$. If
$E_\eps(x_1-x_2)$ is not relatively dense for some $\eps>0$,
take $s_j$ to be the midpoint of a closed interval of length $2j$
disjoint from that set. Then
\[
 |x_1(s_j+t)-x_2(s_j+t)|\ge\eps\qquad(|t|\le j).
\]
The midpoint $y=(x_1+x_2)/2$ solves \eqref{eq:flow}. For
$u=s_j+t$ and $|t|\le j$ the parallelogram identity gives
\[
 |y(u)|^2=\frac{|x_1(u)|^2+|x_2(u)|^2}{2}
         -\frac{|x_1(u)-x_2(u)|^2}{4}
 \le r^2-\frac{\eps^2}{4}.
\]
Since $\Om$ is compact and $|y(s_j)|\le r$, we may take a
subsequence with $(\om\cdot s_j,y(s_j))\to(\eta,\xi)$.
By \eqref{eq:gron}, $T_{s_j}y$ converges locally uniformly to a
solution $z$ at $\eta$ with $z(0)=\xi$. Each fixed $t$ belongs to
$[-j,j]$ eventually. Consequently,
\[
 |z(t)|^2\le r^2-\eps^2/4\quad(t\in\R),\qquad
 r(\eta)^2\le\un z^2<r^2,
\]
contrary to $r(\eta)=r$. The same $\eps$ works on all the
intervals, so the strict decrease survives passage to the limit.

Suppose now that the minimizer $x_\om$ is unique at every phase. Put
$X(\om)=x_\om(0)$. If $\om_j\to\om$, the $X(\om_j)$ lie in the
compact ball $\{|\xi|\le r\}$. By \eqref{eq:gron}, any accumulation
point is the initial value of a solution at $\om$ of norm at most
$r$. By uniqueness, every such limit equals $X(\om)$. The whole sequence
therefore converges and $X$ is continuous.
Finally,
\[
 T_tx_\om\in\mathcal X(\om\cdot t),\qquad \un{T_tx_\om}=r
 \quad\Longrightarrow\quad
 T_tx_\om=x_{\om\cdot t},\qquad x_\om(t)=X(\om\cdot t).
 \qedhere
\]
\end{proof}

\subsection{Joint translations and the two radii}\label{sub:joint}

Both radii are independent of the phase.
For an individual forcing one must translate the forcing together
with the coefficient.

\begin{Lemma}\label{le:transfer}
Let $A$ and $f$ be almost periodic and let $T_{t_j}(A,f)\to(B,g)$
uniformly. The equations $L_Ax=f$ and $L_Bx=g$ either both
admit a bounded solution or neither does. The same holds for
almost periodic solutions. Moreover, $\spb(g)=\spb(f)$ and
$\spb(B)=\spb(A)$. For every subspace $V\subseteq\R^N$ we have
\[
 R(B,V)=R(A,V),\qquad R_{\rm all}(B,V)=R_{\rm all}(A,V).
\]
\end{Lemma}

\begin{proof}
Given a bounded solution $x$ of $L_Ax=f$, choose a subsequence
such that $x(t_j)\to x_0$. The integral equation and Gronwall's
inequality give local uniform convergence of $T_{t_j}x$ to the
solution of $L_By=g$ with $y(0)=x_0$. Hence $\un y\le\un x$.
If $x$ is almost periodic, we may choose the subsequence to
converge uniformly on $\R$, so $y$ is almost periodic.
The reverse implications follow from
\[
 \un{T_{-t_j}B-A}=\un{B-T_{t_j}A},\qquad
 \un{T_{-t_j}g-f}=\un{g-T_{t_j}f}.
\]
By continuity of the Bohr coefficient functionals,
\[
 |\widehat g(\xi)|=\lim_j|e^{i\xi t_j}\widehat f(\xi)|
                  =|\widehat f(\xi)| .
\]
The same identity holds entrywise for $A,B$. This proves both
spectral identities and in particular $\modu(B)=\modu(A)$.

Let $b$ be a $V$-valued witness for $A$ with
$\modu(b)\subseteq\modu(A)$. Any uniform limit of a subsequence
of $T_{t_j}b$ is a $V$-valued witness for $B$ with the same
spectrum. Reversing the translations proves equality of the
sets of attainable radii, even if both sets are empty.

Suppose a radius is admissible for reduction at $A$. Given an
arbitrary almost periodic $g_1$, take a subsequence for which
$T_{-t_j}g_1\to f_1$ uniformly. Decompose $f_1=L_Au+b$ at that
radius. Since $T_{t_j}f_1\to g_1$, a joint uniform limit $(v,w,c)$
of a subsequence of $T_{t_j}(u,u',b)$ satisfies
\[
 v(t)-v(0)=\int_0^t w(s)\dd s,\qquad g_1=w-Bv+c.
\]
Thus $g_1=L_Bv+c$ with $c$ taking values in $V$ and
$\sigma(c)=\sigma(b)$. Reversing the translations gives equality
of the sets of admissible radii for reduction.
\end{proof}

If $bv$ is a witness for each vector $v$ in a family, choose one
subsequence along which the scalar functions $T_{t_j}b$ converge.
The limit serves for every $v$, since the subsequences for
the solutions may depend on $v$. If $\modu(b)\subseteq\modu(A)$,
Lemma~\ref{le:module} gives $b(t)=G(T_tA)$ with $G$ continuous.
Then $T_{t_j}b\to G(T_{\cdot}B)$ uniformly along the full sequence.

\section{Orbit closures and the Favard dimension}\label{sec:closure}

\subsection{Bounded solutions at phases of minimal dimension}\label{sub:regular}

Take $\Om=H_A$, $\Psi(t)=T_tA$ and $\ba(\om)=\om(0)$. Denote by
$\Phi(t,\om)$ the fundamental matrix of $\dot z=\ba(\om\cdot t)z$
with $\Phi(0,\om)=I$. Uniqueness and Gronwall's inequality give
\begin{equation}\label{eq:coc}
 \Phi(s+t,\om)=\Phi(t,\om\cdot s)\Phi(s,\om),
\end{equation}
\[
 \Phi(t,\om)^{-1}=\Phi(-t,\om\cdot t),\qquad
 \max\{\|\Phi(t,\om)\|,\|\Phi(t,\om)^{-1}\|\}\le e^{M|t|},
 \quad M=\un{\ba}.
\]
Let $E_b(\om)$ be the subspace of initial values of bounded
homogeneous solutions at $\om$. The subscript stands for boundedness.
Put
\[
 E_b(\om)=\{\xi\in\R^N:\sup_{t\in\R}|\Phi(t,\om)\xi|<\infty\},
 \qquad d=\min_{\om\in\Om}\dim E_b(\om).
\]
By \eqref{eq:coc},
\[
 \sup_t|\Phi(t,\om\cdot s)\Phi(s,\om)\xi|
 =\sup_t|\Phi(t+s,\om)\xi|,
 \qquad \Phi(s,\om)E_b(\om)=E_b(\om\cdot s).
\]
Evaluation at zero identifies $\mathcal B(\om)$ with $E_b(\om)$
by $z(t)=\Phi(t,\om)z(0)$. Thus $\dim E_b$ is constant along
each orbit. The minimum $d$ is the Favard dimension. For its relation to
separation, see Campos and Tarallo~\cite{CT14} and \cite{COT2,T13}.
We first obtain bounds uniform in time and in the phase, provided
the phase has dimension $d$.

\begin{Lemma}\label{le:reg}
There exists $C\ge1$ such that for every $\eta\in\Om$ with
$\dim E_b(\eta)=d$,
\[
 C^{-1}|\xi|\le|\Phi(t,\eta)\xi|\le C|\xi|
              \qquad(\forall t\in\R,\ \forall\xi\in E_b(\eta)).
\]
\end{Lemma}

\begin{proof}
Take $C=1$ if $d=0$. For $d>0$ let $\mathcal V_d$ be the compact
space of orthonormal $d$-frames in $\R^N$. For integers $m\ge1$ put
\[
 F_m=\bigcap_{t\in\R}\left\{
 (\om,e)\in\Om\times\mathcal V_d:
 \max_{1\le i\le d}|\Phi(t,\om)e_i|\le m\right\},
 \qquad K_m=\operatorname{pr}_{\Om} F_m .
\]
By \eqref{eq:gron} with $\bff=0$, each set in the intersection
is closed. Thus $F_m$ and $K_m$ are compact. At each phase choose a $d$-frame in $E_b(\om)$ and take $m$ large
enough to bound the orbits of all $d$ vectors. It follows that $\Om=\bigcup_{m\ge1}K_m$.

By Baire's theorem, $U=\operatorname{int}K_m\ne\varnothing$ for
some $m$. Every orbit meets $U$. By compactness,
\[
 \Om=\bigcup_{j=1}^k U\cdot s_j,\qquad S=\max_{1\le j\le k}|s_j|.
\]
Let $\dim E_b(\eta)=d$ and write $\eta=\om\cdot s_j$ with
$\om\in U$. A frame $e$ with $(\om,e)\in F_m$ spans $E_b(\om)$,
since $\dim E_b(\om)=d$. For $\xi\in E_b(\eta)$,
\[
 \zeta=\Phi(-s_j,\eta)\xi=\sum_{i=1}^d c_i e_i,\qquad
 \sum_{i=1}^d |c_i|\le\sqrt d\,|\zeta|
 \le\sqrt d\,e^{MS}|\xi|.
\]
Using \eqref{eq:coc} gives
\[
 |\Phi(t,\eta)\xi|=|\Phi(t+s_j,\om)\zeta|
 \le m\sum_{i=1}^d|c_i|\le C|\xi|,\qquad C=m\sqrt d\,e^{MS}.
\]
Since $\dim E_b(\eta\cdot t)=d$, the same constant applies at
$\eta\cdot t$. Taking initial value $\Phi(t,\eta)\xi$ and time
$-t$ there, we obtain
\[
 |\xi|=|\Phi(-t,\eta\cdot t)\Phi(t,\eta)\xi|
 \le C|\Phi(t,\eta)\xi|.\qedhere
\]
\end{proof}

If $\dim E_b$ is constant, the lower estimate in
Lemma~\ref{le:reg} holds at every phase, so $\FH$ follows. To prove the converse
in Tarallo's criterion~\cite{T13}, assume $\FH$ and fix a phase
$\om$ with $E=E_b(\om)\ne\{0\}$. For an orthonormal basis
$e_1,\dots,e_k$ of $E$ put
\[
 M_\om=\left(\sum_{i=1}^k\sup_t|\Phi(t,\om)e_i|^2\right)^{1/2},
 \qquad m(\xi)=\inf_t|\Phi(t,\om)\xi|\quad(\xi\in E).
\]
Cauchy--Schwarz gives
\[
 |m(\xi)-m(\zeta)|\le\sup_t|\Phi(t,\om)(\xi-\zeta)|
 \le M_\om|\xi-\zeta|.
\]
By $\FH$ and compactness of the unit sphere in $E$,
$m(\xi)\ge c_\om|\xi|$ for some $c_\om>0$. Choose a phase $\eta$ of minimal dimension and a sequence $s_j$ with $\om\cdot s_j\to\eta$.
The maps $\Phi(s_j,\om)|_E$ have norm at most $M_\om$.
Pass to a subsequence converging to $D_*:E\to\R^N$. For $\xi\in E$,
\[
 |D_*\xi|\ge c_\om|\xi|,\qquad
 |\Phi(t,\eta)D_*\xi|=\lim_j|\Phi(t+s_j,\om)\xi|
       \le M_\om|\xi|\quad(t\in\R)
\]
by \eqref{eq:gron} and \eqref{eq:coc}. Hence $D_*$ embeds $E$
into $E_b(\eta)$, so $\dim E\le d$. The inequality also holds
when $E_b(\om)=\{0\}$. By minimality, $\dim E_b(\om)=d$ everywhere.

Fix a bounded homogeneous solution $\vp$ at $\om_*$. Define
\begin{equation}\label{eq:K}
 K=\overline{\{(\om_*\cdot t,\vp(t)):t\in\R\}},\qquad
 K_\om=\{v:(\om,v)\in K\},\qquad H(\om)=\max_{v\in K_\om}|v|.
\end{equation}
The set $K$ is compact and projects onto $\Om$ by density.
Thus each $K_\om$ is nonempty and compact. By \eqref{eq:coc}
the maps $(\om,v)\mapsto(\om\cdot s,\Phi(s,\om)v)$ preserve
the orbit and, by continuity, its closure. Using $s$ and $-s$ gives
\[
 \Phi(s,\om)K_\om=K_{\om\cdot s},\qquad
 \sup_s|\Phi(s,\om)v|\le\un\vp\quad(v\in K_\om),\qquad
 K_\om\subseteq E_b(\om).
\]
Moreover,
$\{H\ge a\}=\operatorname{pr}_\Om(K\cap\{|v|\ge a\})$
is compact for each $a$, so $H$ is upper semicontinuous.

If $\inf_t|\vp(t)|=0$, compactness gives $(\eta,0)\in K$ at some
phase. Invariance and density then give $\Om\times\{0\}\subseteq K$.
For the construction in Section~\ref{sec:strips} we need a phase
whose fiber consists of zero alone. The next lemma characterizes
this stronger property.

\begin{Lemma}\label{le:pinch}
For a bounded homogeneous solution $\vp$ and its orbit closure
\eqref{eq:K}, the following assertions are equivalent.
\begin{enumerate}
\item $E_\eps(\vp)$ is relatively dense for every $\eps>0$.
\item For every $(\om,v)\in K$, $\inf_{t\in\R}|\Phi(t,\om)v|=0$.
\item $H(\eta)=0$ at every $\eta$ with $\dim E_b(\eta)=d$.
\item $H(\eta)=0$ at some $\eta\in\Om$.
\end{enumerate}
\end{Lemma}

\begin{proof}
\textup{(i)}$\Rightarrow$\textup{(ii)}.
Fix $(\om,v)\in K$. Choose $t_j$ with
$(\om_*\cdot t_j,\vp(t_j))\to(\om,v)$. By \eqref{eq:gron},
$T_{t_j}\vp\to\Phi(\cdot,\om)v$ locally uniformly, so the minima
of the norms on each fixed compact interval converge. Given
$\eps>0$, choose $l>0$ such that every interval of length $l$
meets $E_{\eps/2}(\vp)$. Then
\[
 \inf_{t\in\R}|\Phi(t,\om)v|
 \le\min_{0\le t\le l}|\Phi(t,\om)v|
 =\lim_j\min_{t_j\le s\le t_j+l}|\vp(s)|\le\eps/2 .
\]
Let $\eps\downarrow0$.

\textup{(ii)}$\Rightarrow$\textup{(iii)}$\Rightarrow$\textup{(iv)}.
For $\dim E_b(\eta)=d$ and $v\in K_\eta\subseteq E_b(\eta)$,
Lemma~\ref{le:reg} gives
\[
 C^{-1}|v|\le\inf_t|\Phi(t,\eta)v|=0 .
\]
Thus $K_\eta=\{0\}$ at every phase of minimal dimension. At least
one such phase exists.

\textup{(iv)}$\Rightarrow$\textup{(i)}.
For $\eps>0$ the set $U=\{H<\eps\}$ is nonempty and open.
By density and compactness, there exist $s_1,\ldots,s_k$ with
$\Om=\bigcup_{i=1}^k U\cdot(-s_i)$. Set $p=\min_i s_i$,
$q=\max_i s_i$. For $t\in\R$ choose $i$ with
$\om_*\cdot(t-p)\in U\cdot(-s_i)$. Then
\[
 \tau=t-p+s_i\in[t,t+q-p],\qquad
 |\vp(\tau)|\le H(\om_*\cdot\tau)<\eps .
\]
Taking $t=a+1/2$ yields
$(a,a+1+q-p)\cap E_\eps(\vp)\ne\varnothing$ for every $a\in\R$.
\end{proof}

In particular, \eqref{eq:nots} holds for a given $B,z$ exactly
when some locally uniform limit of translates of $z$ is separated from zero on
the whole line. Indeed, apply \eqref{eq:nots} with $L=2j$ and let
$s_j$ denote the midpoint of the resulting interval. Choose a
subsequence such that $(T_{s_j}B,z(s_j))\to(\om,v)$. By
\eqref{eq:gron},
\[
 T_{s_j}z\longrightarrow\Phi(\cdot,\om)v\quad\text{locally uniformly},
 \qquad |\Phi(t,\om)v|\ge\delta\quad(t\in\R).
\]
Conversely, if a locally uniform limit has norm at least $\delta$
everywhere, then on each $[-L/2,L/2]$ a sufficiently close translate
has norm at least $\delta/2$. This gives \eqref{eq:nots} with
the same lower bound $\delta/2$ for all $L$.

\subsection{When failure of separation suffices}\label{sub:scalar}

If the Favard dimension is zero, the same phase $\eta$ with
$E_b(\eta)=\{0\}$ works in Lemma~\ref{le:pinch}\textup{(iv)}
for every bounded homogeneous solution. Condition $\Sd$ still
requires a \emph{nonzero} such solution at some phase.

\begin{Corollary}\label{co:scalar}
If $d=0$, then $\Sd$ holds if and only if the homogeneous
equation has a nonzero bounded solution at some phase.
If $\dim E_b(\om)\le1$ for every $\om\in\Om$, then $\wh$ and
$\Sd$ are equivalent. In particular, they are equivalent for
scalar first-order equations.
\end{Corollary}

\begin{proof}
For $d=0$, take $\eta$ with $E_b(\eta)=\{0\}$. For any bounded
homogeneous solution $\vp$, Lemma~\ref{le:pinch} gives
\[
 \varnothing\ne K_\eta\subseteq E_b(\eta)=\{0\}
 \quad\Longrightarrow\quad H(\eta)=0
 \quad\Longrightarrow\quad
 E_\eps(\vp)\text{ is relatively dense for every }\eps>0 .
\]
A nonzero $\vp$ therefore gives $\Sd$, and the converse follows
from its definition.

Now assume $\dim E_b(\om)\le1$ everywhere and $\wh$ holds.
If $d=1$, the dimension is one at every phase and Lemma~\ref{le:reg}
contradicts $\wh$. Thus $d=0$. The nonzero bounded solution
in $\wh$ now gives $\Sd$ by the first assertion.
Conversely, $\Sd\Rightarrow\wh$ since each $E_\eps(\vp)$ is
nonempty.
\end{proof}

Even for scalar equations, $\Sd$ need not imply $\hh$.
In the sine series of \cite[Appendix~A.2]{OT}, take both the
amplitude ratio and the frequency ratio equal to $1/2$. Put
\[
 a(t)=-\sum_{j\ge0}2^{-j}\sin(2^{-j}t),\qquad
 \vp(t)=\exp\left(-\sum_{j\ge0}(1-\cos(2^{-j}t))\right).
\]
The series for $a$ converges uniformly on $\R$, so $a$ is almost
periodic. Termwise integration on compact intervals gives
$\vp(t)=\exp(\int_0^t a(s)\dd s)$, $\vp'=a\vp$ and
$0<\vp(t)\le\vp(0)=1$.

For each integer $n\ge0$ let $\tau_n=2\pi\,2^n$. If
$t=\tau_n(1/3+k)$ with $k\in\Z$, then for $0\le j\le n$,
\[
 2^{n-j}\equiv\pm1\pmod3,\qquad
 \cos(2^{-j}t)=\cos(2\pi\,2^{n-j}/3)=-1/2 .
\]
Given $\eps>0$, choose $n$ with $e^{-3(n+1)/2}<\eps$. Then
\[
 t\in\tau_n(1/3+\Z)\ \Longrightarrow\
 \vp(t)\le e^{-3(n+1)/2}<\eps.
\]
Every open interval of length $2\tau_n$ meets this progression,
so $\Sd$ holds.

To rule out $\hh$ we must consider every phase. The terms of $a$
with $j\le n$ have integral zero over any interval of length
$\tau_n$.
For fixed $n$ and either sign, passage to uniform limits of
translates gives
\[
 \sup_{a_*\in H_a}\left|\int_0^{\pm\tau_n}a_*(s)\dd s\right|
 \le\sup_{u\in\R}\left|\int_u^{u+\tau_n}a(s)\dd s\right|
 \le\tau_n\sum_{j>n}2^{-j}=2\pi .
\]
Every nonzero solution of $z'=a_*z$ therefore satisfies
\[
 |z(\pm\tau_n)|=|z(0)|\exp\left(\int_0^{\pm\tau_n}a_*(s)\dd s\right)
 \ge e^{-2\pi}|z(0)|>0 .
\]
Since $\tau_n\to\infty$, no such solution decays at either end.
Hence $\hh$ fails.

\roomfor{15\baselineskip}
\subsection{A planar counterexample}\label{sub:planar}

For the class of second-order equations below, Campos, Obaya and
Tarallo~\cite[Proposition~4.1 and (4.8)]{COT2} proved that the
Favard dimension is one and identified the phases where the space
of bounded solutions has dimension two. In our notation their
condition is that $p_*$ have a bounded primitive. Since $p_*>0$,
this is equivalent to $p_*\in L^1(\R)$. Their result and Tarallo's
criterion~\cite{T13} thus give the characterization of $\wh$ below.
We give a direct proof which also shows why no witness exists.
Even at a phase of dimension two, each nonzero bounded solution
stays away from zero on at least one half-line. This rules out
$\Sd$ at every phase, so Theorem~\ref{th:main} applies.

\begin{Proposition}\label{ex:planar}
Let $a,c$ be real almost periodic functions. Suppose
\[
                   x''=a(t)x'+c(t)x
\]
has a solution $h$ satisfying $0<m\le h(t)\le M$ on $\R$.
At every phase, the absolute value of each nonzero bounded
solution is bounded below by a positive constant on some half-line.
In particular, the system for $(x,x')$ fails to satisfy $\Sd$.
It satisfies $\wh$ if and only if, for some
$(a_*,c_*)\in H_{(a,c)}$,
\[
 p_*(t)=\exp\left(\int_0^t a_*(s)\dd s\right)
 \quad\text{belongs to } L^1(\R).
\]
\end{Proposition}

\begin{proof}
Since the rows of the system matrix are $(0,1)$ and $(c,a)$, we may
identify its hull with $H_{(a,c)}$. Fix a phase $(a_*,c_*)$ and a
bounded real solution $x$ at this phase. For each $t$, the mean
value theorem gives $s\in(t,t+1)$ with $x'(s)=x(t+1)-x(t)$. Since
$(x'/p_*)'=c_*x/p_*$,
\[
 x'(t)=\frac{p_*(t)}{p_*(s)}x'(s)
       -\int_t^s\frac{p_*(t)}{p_*(v)}c_*(v)x(v)\dd v.
\]
For $t\le v\le t+1$ we have
$p_*(t)/p_*(v)=\exp(-\int_t^v a_*(u)\dd u)\le e^{\un a}$. Thus
\[
 |x'(t)|\le e^{\un a}\bigl(2+(s-t)\un c\bigr)\un x
 \le e^{\un a}(2+\un c)\un x .
\]
This bound applies to $h$ at the original phase. Choose $s_j$
with $T_{s_j}(a,c)\to(a_*,c_*)$ and pass to a subsequence on
which $(h(s_j),h'(s_j))$ converges. By \eqref{eq:gron},
\[
 T_{s_j}(h,h')\longrightarrow(h_*,h_*')\quad\text{locally uniformly},
 \qquad h_*''=a_*h_*'+c_*h_*,
 \qquad m\le h_*\le M .
\]
In particular $\un{h_*'}\le e^{\un a}(2+\un c)M$ at each phase.

For any bounded solution $x$ at this phase, put $W=x'h_*-xh_*'$
and $r=x/h_*$. Then
\[
 W'=x''h_*-xh_*''=a_*W,\qquad
 r'(t)=\frac{W(0)p_*(t)}{h_*(t)^2},\qquad
 |r(t)|\le\un x/m .
\]
If $W(0)=0$ and $x\ne0$, then $|x(t)|\ge m|r(0)|>0$.
If $W(0)\ne0$, the bounded function $r$ is strictly monotone.
Its limits $\ell_\pm$ at $\pm\infty$ satisfy
\[
 |\ell_+-\ell_-|\ge |r(1)-r(0)|
 =|W(0)|\int_0^1\frac{p_*(t)}{h_*(t)^2}\dd t>0 .
\]
Choose $\delta\in\{-1,1\}$ so that $\ell_\delta\ne0$. Then
\[
 |(x(t),x'(t))|\ge |x(t)|\ge m|r(t)|\ge m|\ell_\delta|/2
 \qquad(\delta t\ \text{sufficiently large}).
\]
At every phase and for every nonzero bounded solution,
$E_\eps((x,x'))$ therefore misses a half-line for some $\eps>0$.
This rules out $\Sd$.

Suppose $\wh$ holds and choose a phase and a nonzero bounded
solution for which $\inf_t|(x(t),x'(t))|=0$. Then $W(0)\ne0$. Since $r'$
has constant sign,
\[
 \begin{aligned}
 |W(0)|\int_{-T}^{T}p_*(t)\dd t
 &=\int_{-T}^{T}h_*(t)^2|r'(t)|\dd t\\
 &\le M^2|r(T)-r(-T)|\le 2M^2\un x/m .
 \end{aligned}
\]
Since $p_*>0$, monotone convergence gives
$\|p_*\|_1\le 2M^2\un x/(m|W(0)|)<\infty$.

Conversely, suppose $p_*\in L^1(\R)$ at some phase. The preceding
bound on $p_*(t)/p_*(v)$ gives
\[
 0<p_*(t)\le e^{\un a}\int_t^{t+1}p_*(v)\dd v
 \le e^{\un a}\|p_*\|_1,\qquad
 \lim_{|t|\to\infty}p_*(t)=0.
\]
Set
\[
 w(t)=\int_{-\infty}^t\frac{p_*(s)}{h_*(s)^2}\dd s,\qquad
 0<w(t)\le m^{-2}\|p_*\|_1,\qquad x=h_*w .
\]
Direct differentiation yields
\[
 \begin{aligned}
 w'&=p_*h_*^{-2},\qquad w''=(a_*-2h_*'/h_*)w',\\
 x''-a_*x'-c_*x
 &=(h_*''-a_*h_*'-c_*h_*)w+(2h_*'-a_*h_*)w'+h_*w''=0 .
 \end{aligned}
\]
For the nonzero solution
\[
 (x,x')=(h_*w,h_*'w+p_*/h_*)
\]
we have
\[
 |x(t)|+|x'(t)|
 \le \frac{M+\un{h_*'}}{m^2}\int_{-\infty}^t p_*(s)\dd s
      +\frac{p_*(t)}m .
\]
The right-hand side is bounded on $\R$ and tends to zero at
$-\infty$.
Thus $\wh$ holds.
\end{proof}

For the counterexample we impose the integrability condition at
the original phase. Take $c=0$, $h=1$ and
\begin{equation}\label{eq:planar}
 A(t)=\begin{pmatrix}0&1\\0&a(t)\end{pmatrix},\qquad
 p(t)=\exp\left(\int_0^t a(s)\dd s\right).
\end{equation}
As in \cite[Appendix~A.2]{OT}, we use a sine series. Multiplying the
$j$th term of our scalar example by $j+1$ gives the decay we need on
each dyadic interval. Put
\begin{align}
 a(t)&=-\sum_{j=0}^{\infty}(j+1)2^{-j}\sin(2^{-j}t),\label{eq:dyad}\\
 G(t)&=\sum_{j=0}^{\infty}(j+1)(1-\cos(2^{-j}t)),\qquad
 p(t)=e^{-G(t)} .\label{eq:dyadF}
\end{align}
On $|\operatorname{Im}t|\le R$, the series for $a$ is dominated
by $e^R\sum_{j\ge0}(j+1)2^{-j}=4e^R$. Its partial sum through
$j=n$ has period $2\pi\,2^n$. Hence $a$ is entire and
limit-periodic. Termwise integration on compact intervals gives
$G(t)=-\int_0^t a(s)\dd s$.

For $j\ge0$ put $I_j=\{t\in\R:2^{j-1}\pi\le|t|\le2^j\pi\}$.
All summands of $G(t)$ are nonnegative on $\R$, so
\[
 t\in I_j\ \Longrightarrow\
 \frac{\pi}{2}\le 2^{-j}|t|\le\pi
 \ \Longrightarrow\
 G(t)\ge(j+1)(1-\cos(2^{-j}t))\ge j+1 .
\]
Thus $p(t)\to0$ as $|t|\to\infty$. On $[-\pi/2,\pi/2]$ we
have $p\le1$, and outside this interval the sets $I_j$ cover
both tails. Since $|I_j|=2^j\pi$,
\[
 \int_\R p(t)\dd t
 \le\pi+\sum_{j\ge0}|I_j|e^{-(j+1)}
 =\pi+\frac{\pi}{e-2}<\infty .
\]
By Proposition~\ref{ex:planar}, \eqref{eq:planar} satisfies $\wh$
and fails $\Sd$. In fact its solution
\[
 (u(t),v(t))=\left(\int_{-\infty}^t p(s)\dd s,p(t)\right)
\]
has limits $(0,0)$ and $(\|p\|_1,0)$ at $-\infty$ and $+\infty$,
respectively.

\roomfor{11\baselineskip}
Replacing $u'=v$ by $u'=0$ in \eqref{eq:planar} makes a witness
possible while preserving the dimension of the space of bounded
homogeneous solutions at \emph{every} phase.

\begin{Proposition}\label{pr:profiles}
Let $a$ be given by \eqref{eq:dyad}. For $a_*\in H_a$ and
$h=0,1$ put
\[
 B_h(a_*)=\begin{pmatrix}0&h\\0&a_*\end{pmatrix}.
\]
Then $H_{B_h(a)}=\{B_h(a_*):a_*\in H_a\}$ and, for both values of $h$,
\[
 \dim\mathcal B(B_h(a_*))=
 \begin{cases}
  2,& a_*=T_u a\text{ for some }u\in\R,\\
  1,& \text{otherwise}.
 \end{cases}
\]
Both systems fail Favard separation. The system with coefficient
$B_h(a)$ admits a witness if and only if $h=0$.
\end{Proposition}

\begin{proof}
The map $a_*\mapsto B_h(a_*)$ commutes with translations and is
continuous with continuous inverse on its image. This proves the
assertion about the hulls. Put $p_*(t)=\exp(\int_0^t a_*(s)\dd s)$.
The solutions are
\[
 v(t)=v(0)p_*(t),\qquad u(t)=u(0)+h v(0)\int_0^t p_*(s)\dd s .
\]
If $a_*=T_w a$, then $p_*(t)=p(t+w)/p(w)$ is bounded and integrable.
All solutions are therefore bounded.

Suppose now that $a_*$ is not a translate of $a$. Choose
$s_k$ with $T_{s_k}a\to a_*$
and pass to a diagonal subsequence such that
$2^{-j}s_k\to\theta_j$ modulo $2\pi$ for all $j\ge0$, with
$-\pi<\theta_j\le\pi$. Then $2\theta_{j+1}\equiv\theta_j$ modulo $2\pi$.
Uniform convergence in \eqref{eq:dyad} and integration on compact
intervals give
\[
 \log p_*(t)=\sum_{j\ge0}(j+1)
     \{\cos(\theta_j+2^{-j}t)-\cos\theta_j\}.
\]
If $|\theta_j|<\pi/2$ for all $j\ge J$, then
$2\theta_{j+1}=\theta_j$ for $j\ge J$. With $w=2^J\theta_J$ we get
$\theta_j\equiv 2^{-j}w$ also for $j<J$ by the congruences.
The series for $a_*$ would give $a_*=T_w a$.

There are consequently arbitrarily large $n$ with
$|\theta_n|\ge\pi/2$. For these $n$ put
$y=|\theta_{n+1}|$ and $t_n=-2^{n+1}\theta_{n+1}$.
Since $0\le y\le\pi$ and
$\cos(2y)=\cos\theta_n\le0$, we have $\pi/4\le y\le3\pi/4$.
For $j\le n+1$, repeated use of the congruence gives
\[
 \theta_j+2^{-j}t_n=\theta_j-2^{n+1-j}\theta_{n+1}
          \equiv0\pmod{2\pi}.
\]
Hence all these terms in $\log p_*(t_n)$ are nonnegative. By
$|\cos(u+v)-\cos u|\le |v|$, the absolute value of the tail is at most
\[
 y\sum_{j>n+1}(j+1)2^{n+1-j}
   =y\sum_{k\ge1}(n+2+k)2^{-k}=(n+4)y .
\]
Keeping the terms $j=n,n+1$ in the first sum and using
$\cos(2y)\le0$, we obtain
\[
 \begin{aligned}
 \log p_*(t_n)
 &\ge(n+1)(1-\cos(2y))+(n+2)(1-\cos y)-(n+4)y\\
 &\ge(n+1)(2-\cos y-y)-3y .
 \end{aligned}
\]
The function $2-\cos y-y$ has derivative $\sin y-1\le0$ and
its value at $3\pi/4$ is $2+\sqrt{2}/2-3\pi/4>0$. Thus the lower
bound tends to $+\infty$ along these $n$, so $p_*$ is unbounded.
Only the solutions with $v(0)=0$ are bounded, as asserted.

For $h=0$ the solution $(0,p)$ tends to zero at both ends.
Each of its small-value sets contains both tails of the real line
and is therefore relatively dense. Thus $\Sd$ holds. For $h=1$ we have seen that $\wh$ holds and $\Sd$
fails. The last assertion follows from Theorem~\ref{th:main}.
\end{proof}

\roomfor{10\baselineskip}
\subsection{Representability of positive solutions}\label{sub:positive}

For the equation of Proposition~\ref{ex:planar}, let
$\Omega=H_{(a,c)}$. At $B=(a_*,c_*)\in\Omega$ a solution of
$x''=a_*x'+c_*x$ is \emph{representable} if $x(t)=F(T_tB)$
for some $F\in C(\Omega,\R)$. Under $\FH$, Campos, Obaya and
Tarallo~\cite[Proposition~4.2]{COT2} proved that a given bounded
solution with positive infimum is representable, together with
its first two derivatives. They suggested that the separation
hypothesis might be sharp and noted that they had no explicit
counterexample.

For the coefficient in \eqref{eq:dyad} the hull of $(a,0)$
identifies with $H_a$. At the original phase of \eqref{eq:planar},
the equation $x''=a(t)x'$ has the solution
\[
 h(t)=1+\int_{-\infty}^t p(s)\dd s .
\]
Then $h'=p$, $h''=ap=ah'$ and $1\le h\le1+\|p\|_1$. Nevertheless
\[
 h(-\infty)=1,\qquad h(+\infty)=1+\|p\|_1>1 .
\]
In fact, for $\tau_n=2\pi\,2^n$ the first $n+1$ terms of
\eqref{eq:dyad} have period $\tau_n$. Hence
\[
 \un{T_{\pm\tau_n}a-a}\le 2\sum_{j>n}(j+1)2^{-j}\longrightarrow0 .
\]
If $h(t)=F(T_ta)$ with $F\in C(H_a)$, both $h(\tau_n)$ and
$h(-\tau_n)$ would tend to $F(a)$, contrary to the two distinct limits.
Thus the prescribed solution $h$ is not representable. The
constant solution $1$ is representable at every phase. More
generally, one can always select a representable solution between
$m$ and $M$ under the hypotheses of Proposition~\ref{ex:planar}.
Whether \emph{every} bounded solution with positive infimum is
representable can depend on the phase.

\roomfor{14\baselineskip}
\begin{Proposition}\label{co:positive}
Under the hypotheses of Proposition~\ref{ex:planar}, there exists
$H_+\in C(\Omega,[m,M])$ such that at every $B=(a_*,c_*)\in\Omega$
the function $h_B(t)=H_+(T_tB)$ solves $x''=a_*x'+c_*x$.
Its first two derivatives are representable. The almost periodic
solutions at $B$ are precisely the multiples of $h_B$.

At each fixed phase $B$ the following assertions are equivalent.
\begin{enumerate}
\item Every bounded solution is representable on $\Omega$.
\item Every bounded solution with positive infimum is representable
on $\Omega$.
\item $p_*(t)=\exp(\int_0^t a_*(s)\dd s)$ does not belong to $L^1(\R)$.
\end{enumerate}
In particular, \textup{(ii)} holds at every phase if and only if
the planar system satisfies $\FH$.
\end{Proposition}

\begin{proof}
We minimize the uniform norm as in \cite[Proposition~4.2]{COT2}.
Without $\FH$ the space of bounded solutions can have dimension
two. To prove uniqueness of the minimizer we use the lower bound
on a half-line in Proposition~\ref{ex:planar}.

At $B$ let $\mathcal K(B)$ consist of the solutions with
$m\le x\le M$ on $\R$. The proof of Proposition~\ref{ex:planar}
gives $\mathcal K(B)\ne\varnothing$ and
$\un{x'}\le e^{\un a}(2+\un c)M$ for all such solutions.
Set
\[
                   \rho(B)=\inf_{x\in\mathcal K(B)}\un x .
\]
Let $x_j\in\mathcal K(B)$ with $\un{x_j}\to \rho(B)$. The initial
data $(x_j(0),x_j'(0))$ are bounded. Pass to a subsequence on
which they converge. By \eqref{eq:gron} we have local uniform
convergence to a solution $x$ with
$m\le x(t)=\lim_j x_j(t)\le \rho(B)$ for every $t$. Thus $x$ attains
the infimum. Given $C\in\Omega$, density of the orbit gives $s_j$ with
$T_{s_j}B\to C$. The same compactness argument applied to $T_{s_j}x$
gives a solution in $\mathcal K(C)$ of norm at most $\rho(B)$.
Thus $\rho(C)\le \rho(B)$, and interchanging $B$ and $C$ gives a
common value $\rho$.

If $x_1,x_2$ are distinct minimizers at $B$, the quotient argument
in Proposition~\ref{ex:planar} applied to $x_1-x_2$ gives
$|x_1-x_2|\ge\delta>0$ on a half-line. Since the difference cannot change sign there, we may
interchange the indices so that $x_1\le x_2-\delta\le \rho-\delta$
there. Take $s_j$ on this half-line with $|s_j|\to\infty$ and
pass to a subsequence on which
$(T_{s_j}B,x_1(s_j),x_1'(s_j))$ converges. Every fixed compact
interval eventually translates into the half-line. The limit
solution therefore lies between $m$ and $\rho-\delta$ on $\R$,
contrary to the definition of $\rho$ at the limit phase.

Denote the unique minimizer by $h_B$. If $B_j\to B$, each
convergent subsequence of the initial data of $h_{B_j}$ gives
a solution in $\mathcal K(B)$ bounded above by $\rho$, hence $h_B$.
The initial data are bounded, so the whole sequence converges.
Consequently $H_+(B)=h_B(0)$ and $H_1(B)=h_B'(0)$ are continuous.
Translation by $s$ maps $\mathcal K(B)$ bijectively onto
$\mathcal K(T_sB)$ and preserves the uniform norm. By uniqueness
$h_{T_sB}=T_sh_B$. Evaluating this identity and its derivative at
zero gives
\[
 h_B(s)=H_+(T_sB),\qquad h_B'(s)=H_1(T_sB).
\]
The map $B\mapsto a_*(0)H_1(B)+c_*(0)H_+(B)$ is continuous and
represents $h_B''$. In particular all three functions are almost
periodic by Lemma~\ref{le:module}\textup{(i)}.

For a bounded real solution $x$ at $B$ the Wronskian identity
in Proposition~\ref{ex:planar} gives
\[
 \left(\frac{x}{h_B}\right)'=\gamma\,\frac{p_*}{h_B^2},
 \qquad \gamma=x'(0)h_B(0)-x(0)h_B'(0).
\]
Put $v=x/h_B$. Since $v$ is bounded and monotone, it has a
limit $\ell$ at $+\infty$. If $x$ is almost periodic, so is
$v$, since $u\mapsto1/u$ is continuous on $[m,M]$. The
$1/j$-almost periods of $v$ are relatively dense, so we may take
$s_j>j$ with $\un{T_{s_j}v-v}<1/j$.
Then $v(t)=\lim_j v(t+s_j)=\ell$ for every $t$. Hence $x=\ell h_B$.
Conversely every multiple of $h_B$ is representable and therefore
almost periodic by Lemma~\ref{le:module}.

For an arbitrary bounded solution the same derivative formula gives
\[
 |\gamma|\int_{-T}^T p_*(s)\dd s
 =\int_{-T}^T h_B(s)^2|v'(s)|\dd s
 \le M^2|v(T)-v(-T)|\le 2M^2\un x/m .
\]
If $p_*\notin L^1(\R)$, letting $T\to\infty$ gives $\gamma=0$,
so $v$ is constant.
Thus \textup{(iii)} implies \textup{(i)}, which implies \textup{(ii)}.
If $p_*\in L^1(\R)$, put
\[
 x(t)=h_B(t)\left(1+\int_{-\infty}^t
                         \frac{p_*(s)}{h_B(s)^2}\dd s\right).
\]
Writing $w=x/h_B$ gives $w'=p_*/h_B^2$ and
$w''=(a_*-2h_B'/h_B)w'$. Hence
\[
 x''-a_*x'-c_*x=(h_B''-a_*h_B'-c_*h_B)w
                      +(2h_B'-a_*h_B)w'+h_Bw''=0 .
\]
We have $m\le x\le M(1+m^{-2}\|p_*\|_1)$ and $x/h_B$ is
strictly increasing. Since every almost periodic solution at $B$
is a multiple of $h_B$, this $x$ cannot be almost periodic.
Representability would imply almost periodicity by
Lemma~\ref{le:module}\textup{(i)}. This proves \textup{(ii)}$\Rightarrow$\textup{(iii)}.
By Proposition~\ref{ex:planar}, \textup{(iii)} holds at every
phase exactly when $\wh$ fails, that is, when $\FH$ holds.
\end{proof}

For \eqref{eq:dyad} with $c=0$, assertion \textup{(ii)} of
Proposition~\ref{co:positive} fails precisely at translates of $a$. Indeed, for $a_*=T_u a$ we have
$p_*(t)=p(t+u)/p(u)\in L^1(\R)$. At any other phase
Proposition~\ref{pr:profiles} leaves only the constant solutions
among the bounded ones.

\section{Construction of a witness under (S)}\label{sec:strips}

Put $\Om=H_A$, $\Psi(t)=T_tA$ and $\ba(\om)=\om(0)$. In the
construction of Ortega and Tarallo~\cite[pp.~416--417]{OT},
the real line is covered by bounded intervals $I_j$ with
$\sum_j\sup_{I_j}|\vp|<\infty$. This condition forces decay at
both ends, since for each $\eps>0$ the set $\{|\vp|\ge\eps\}$
lies in the union of finitely many $I_j$. In
\cite[Proposition~15]{OT} decay of bounded homogeneous solutions
also precludes removal of a discontinuity by adding such a solution.

Under $\Sd$, decay can fail at both ends. The fiber $\{0\}$
in Lemma~\ref{le:pinch} allows us to control overlaps of supports
without any decay estimate. We choose two sequences of returns to
the same phase along which our particular solution tends to
opposite unit vectors. Every bounded homogeneous solution at the
initial phase has the same limit along the two sequences. Thus
adding any such solution leaves the difference of the limits
unchanged. We carry out the construction for arbitrary bounded
amplitudes, recovering this example when all amplitudes equal one.

\subsection{A cross section and two sequences of returns}\label{sub:cross}

Choose a phase $\theta$ and a nonzero bounded solution
$\psi$ of $\psi'=\theta(t)\psi$ as in $\Sd$. Dividing by
$\un\psi$ merely rescales the radii of the neighborhoods in
$\Sd$, so we may assume $\un\psi=1$. Let $K_0$ be its orbit closure as in \eqref{eq:K}.
Choose $\tau_j$ with $|\psi(\tau_j)|\to1$. Passing to a subsequence
and using invariance of $K_0$ gives
\[
 (\theta\cdot\tau_j,\psi(\tau_j))\to(\om_*,v)\in K_0,\quad |v|=1,\quad
 (\om_*\cdot t,\Phi(t,\om_*)v)\in K_0\quad(t\in\R).
\]
For $\vp(t)=\Phi(t,\om_*)v$ let $K,H$ be as in \eqref{eq:K}. Choose $\eta$ with $\dim E_b(\eta)=d$.
Since $K\subseteq K_0$ and $\dim E_b(\eta\cdot s)=d$,
Lemma~\ref{le:pinch}\textup{(iii)} for $\psi$ yields
\begin{equation}\label{eq:norm}
 \vp(0)=v,\qquad |v|=\un\vp=1,\qquad
 H(\eta\cdot s)=0\quad(s\in\R).
\end{equation}
Indeed, each fiber of $K$ along this orbit is nonempty and lies in
the corresponding fiber $\{0\}$ of $K_0$. By
Lemma~\ref{le:pinch}\textup{(iv)}$\Rightarrow$\textup{(i)},
$\vp$ itself visits every neighborhood of zero with bounded gaps.
Since $H(\om_*)=1$, the orbits of $\eta$ and $\om_*$ are disjoint.
If $\om\cdot p=\om$ for some $\om$ and $p>0$, then $\Psi(p)=0$.
Compactness of $\Psi([0,p])$ and density would give
\[
 \Psi(\R)=\Psi([0,p])=\overline{\Psi(\R)}=\Om ,
\]
so the two orbits would coincide. Thus the flow has no periods.

Following \cite[Section~4]{OT}, we use a character to define a
common time coordinate on nearby orbit segments. Since $A$ is nonconstant,
Bohr uniqueness gives $\alpha\in\spb(A)\setminus\{0\}$.
Lemma~\ref{le:module} and its proof give a character $\gamma$
with $\gamma(T_tA)=e^{i\alpha t}$. Put
\[
 \Sigma=\{\zeta\in\Om:\gamma(\zeta)=\gamma(\om_*)\},\qquad
 P_0=\frac{2\pi}{|\alpha|}.
\]
For $\zeta\in\Sigma$ we have
$\zeta\cdot t\in\Sigma\ \Longleftrightarrow\ t\in P_0\Z$.
The map $\Theta(\zeta,t)=\zeta\cdot t$ from $\Sigma\times\R$
to $\Om$ is open. Fix $\om_0=\zeta_0\cdot t_0$ and choose the branch of the argument
near $1$ with $\arg 1=0$. Put
\[
 t(\om)=t_0+\alpha^{-1}\arg\!\left(\frac{\gamma(\om)}{\gamma(\om_0)}\right),
 \qquad \zeta(\om)=\om\cdot(-t(\om)).
\]
These functions are continuous near $\om_0$, and
\[
 \gamma(\zeta(\om))=\gamma(\om_0)e^{-i\alpha t_0}=\gamma(\om_*),
 \qquad
 \Theta(\zeta(\om),t(\om))=\om .
\]
Thus the image of any neighborhood of $(\zeta_0,t_0)$ contains
a neighborhood of $\om_0$.

Fix $L>0$ and $\zeta_0\in\Sigma$. Either
$S_L=\{s\in P_0\Z:0<|s|\le4L\}$ is empty or
\[
             d_L=\min_{s\in S_L}D(\zeta_0,\zeta_0\cdot s)>0 .
\]
In the first case set $d_L=+\infty$. Choose a relatively open
neighborhood $U$ of $\zeta_0$ in $\Sigma$ with
$\operatorname{diam}\overline U<d_L$. If
$\Theta(\zeta,t)=\Theta(\zeta',t')$ on $\overline U\times[-2L,2L]$,
then
\[
 \zeta'=\zeta\cdot(t-t'),\qquad
 t-t'\in P_0\Z,\qquad
 D(\zeta_0,\zeta_0\cdot(t-t'))=D(\zeta,\zeta')<d_L .
\]
Hence $t=t'$ and $\zeta=\zeta'$. We call
$\Theta(U\times(-2L,2L))$ a \emph{strip}. The restriction of
$\Theta$ to this product is a homeomorphism onto the open strip.

For each $j$ the finite covering argument in
Lemma~\ref{le:pinch}\textup{(iv)}$\Rightarrow$\textup{(i)}, applied
to the open $1/j$-ball about $\om_*$, gives $\lambda_j>j$ with
$D(\eta\cdot\lambda_j,\om_*)<1/j$. In a fixed strip about $\om_*$
we have, for all large $j$,
\[
 \eta\cdot\lambda_j=\Theta(\zeta_j,h_j),\qquad
 (\zeta_j,h_j)\to(\om_*,0),\qquad
 r_j=\lambda_j-h_j,\quad \eta\cdot r_j=\zeta_j\in\Sigma .
\]
Pass to a strictly increasing subsequence of $(r_j)$ and retain the
same notation. If $d>0$, fix a basis
$z_1,\dots,z_d$ of the bounded homogeneous solutions at $\eta$.
The sequence $(z_1(r_j),\ldots,z_d(r_j))$ is bounded in $(\R^N)^d$.
Passing to a further subsequence, we obtain
\begin{equation}\label{eq:probes}
 r_j\nearrow+\infty,\quad \eta\cdot r_j\in\Sigma,\quad
 \eta\cdot r_j\to\om_*,\quad z_i(r_j)\to w_i\quad(1\le i\le d).
\end{equation}
The last condition is vacuous for $d=0$.
For $z=\sum_{i=1}^d a_i z_i$ and any two subsequences
$(s_n),(t_n)$ of $(r_j)$,
\[
 z(s_n)-z(t_n)=\sum_{i=1}^d a_i\big(z_i(s_n)-z_i(t_n)\big)
                  \longrightarrow0 .
\]
For $d=0$ the only such $z$ is zero.

\subsection{Estimates on overlapping strips}\label{sub:overlap}

For continuous $u$ with continuous derivative along the flow,
put $\mathcal Lu=D_\Psi u-\ba u$ and set $\delta_n=2^{-n}$.
Since $\vp$ need not decay at infinity, large gaps between return
times alone give no control over the overlaps. We choose the $i$th
support where $H$ is small, which will bound all later terms on that
support.

\begin{Lemma}\label{le:blocks}
Let $\vp(t)=\Phi(t,\om_*)v$ and let $\eta$ be a phase of minimal
dimension. Assume \eqref{eq:norm} and fix $(r_j)$ as in
\eqref{eq:probes}. There are subsequences $(s_n),(t_n)$ of $(r_j)$
with $s_n<t_n<s_{n+1}$ and continuous maps
$u_n:\Om\to\R^N$ with $D_\Psi u_n$ continuous such that, for
$p_n=\eta\cdot s_n$, $q_n=\eta\cdot t_n$ and $F_n=\supp u_n$,
\begin{align}
 &\un{u_n}\le1,\qquad \un{\mathcal Lu_n}\le\delta_n,\label{eq:block1}\\
 &u_n(p_n)=v,\qquad u_n(q_n)=-v,\qquad
        u_j(p_n)=u_j(q_n)=0\quad(j\ne n),\label{eq:block2}\\
 &|u_n(\om)|\le\delta_i\qquad(\om\in F_i,\ i<n).\label{eq:block3}
\end{align}
\end{Lemma}

\begin{proof}
Choose $\chi\in C_c^\infty(\R)$ with $\supp\chi\subseteq[-1,1]$,
$0\le\chi\le1$ and $\chi(0)=1$. At each stage we also require
\begin{equation}\label{eq:ind}
                      F_i\subseteq\{H<\delta_i\}.
\end{equation}
Suppose the terms with $i<n$ have been chosen to satisfy
\eqref{eq:ind} and the assertions of the lemma for indices less
than $n$. Since $H$ is upper
semicontinuous, $F_i$ and $\{H\ge\delta_i\}$ are disjoint compact
sets. The latter contains $\om_*$. For $i<n$ set
\[
 \rho_i=\tfrac12\operatorname{dist}_D(F_i,\{H\ge\delta_i\})>0 .
\]
Then $D(\om,F_i)<\rho_i$ implies $H(\om)<\delta_i$ and
$D(\om_*,F_i)\ge 2\rho_i$. For $n=1$ there are no such constraints.

Fix $L>1$ with $\un{\chi'}/L\le\delta_n/2$.
Since $D(\zeta\cdot t,\om_*\cdot t)=D(\zeta,\om_*)$, uniform
continuity of $\ba$ gives a neighborhood $V$ of $\om_*$ in
$\Sigma$ such that, for $\zeta\in\overline V$,
\begin{equation}\label{eq:baseclose}
 D(\zeta,\om_*)<\rho_i\quad(i<n),\qquad
 \sup_{t\in\R}\|\ba(\zeta\cdot t)-\ba(\om_*\cdot t)\|\le\delta_n/2.
\end{equation}
In particular $\overline V\cap F_i=\varnothing$ for $i<n$.
For $n>1$, first take $r_j>t_{n-1}+4L$ so far along the
sequence \eqref{eq:probes} that $\eta\cdot r_k\in V$ for all
$k\ge j$. For $n=1$ impose only this last condition. Take
$s_n=r_j$ and then $t_n=r_k>s_n+4L$. Thus
\[
 p_n,q_n\in V,\qquad t_n-s_n>4L,\qquad
 s_n-t_{n-1}>4L\quad\text{if }n>1 .
\]

Write $a_+=p_n$, $a_-=q_n$, $I=[-2L,2L]$ and
$E=\{p_i,q_i:i<n\}$. The orbit is injective. Thus
\[
 (a_+\cdot I)\cap(a_-\cdot I)=\varnothing,\qquad
          a_\pm\cdot I\subseteq\{H<\delta_n\}\setminus E
\]
by \eqref{eq:norm} and the choice of the gaps. The two compact
segments have disjoint open neighborhoods in
$\{H<\delta_n\}\setminus E$. Uniform continuity of $\Theta$
on $\Sigma\times I$ gives relatively open neighborhoods $U_\pm$
of $a_\pm$ with $\overline U_\pm\subseteq V$ and
$\Theta(\overline U_\pm\times I)$ contained in the respective
neighborhoods. Shrink $U_\pm$ as in Section~\ref{sub:cross}
to make each parametrization injective.

Choose $r>0$ with $\overline B_\Sigma(a_\pm,r)\subseteq U_\pm$
and set $\gamma_\pm(\zeta)=\max\{0,1-D(\zeta,a_\pm)/r\}$.
Define
\begin{equation}\label{eq:blockformula}
 u_n(\zeta\cdot t)=\pm\gamma_\pm(\zeta)\chi(t/L)\vp(t)
           \quad(\zeta\in U_\pm,\ |t|<2L)
\end{equation}
and set $u_n=0$ elsewhere. In either strip,
$(\zeta\cdot t)\cdot h=\zeta\cdot(t+h)$ for small $h$, so $D_\Psi$
in these coordinates acts as $\partial_t$. Both the function and
its derivative vanish off
the compact sets $\Theta(\supp\gamma_\pm\times[-L,L])$ inside
the strips. The extension by zero therefore has a continuous derivative along
the flow and satisfies \eqref{eq:ind} for $i=n$.

Differentiating \eqref{eq:blockformula} and using
$\vp'=\ba(\om_*\cdot t)\vp$ gives
\[
 \begin{aligned}
 (\mathcal Lu_n)(\zeta\cdot t)
  &=\pm\gamma_\pm(\zeta)\Big[
       L^{-1}\chi'(t/L)\vp(t)\\
  &\hspace{30mm}
       +\chi(t/L)\big(\ba(\om_*\cdot t)-\ba(\zeta\cdot t)\big)\vp(t)\Big],\\
 \un{u_n}&\le\un\vp=1,\qquad
 \un{\mathcal Lu_n}\le L^{-1}\un{\chi'}+\delta_n/2\le\delta_n .
 \end{aligned}
\]
Here we used \eqref{eq:baseclose}. At the centers
$u_n(a_\pm)=\pm\vp(0)=\pm v$. Since $F_n\cap E=\varnothing$ and $F_i\cap V=\varnothing$ for $i<n$,
the vanishing conditions in \eqref{eq:block2} hold for all earlier
indices $i<n$. At each later stage $p_n,q_n$ belong to the excluded
set $E$.

If $\om\in F_i$ with $i<n$ and $u_n(\om)\ne0$, write
$\om=\zeta\cdot t$ in its strip. Then
\[
 \begin{aligned}
 D(\om_*\cdot t,F_i)
 &\le D(\om_*\cdot t,\zeta\cdot t)=D(\om_*,\zeta)<\rho_i,\\
 |u_n(\om)|&\le|\vp(t)|\le H(\om_*\cdot t)<\delta_i.
 \end{aligned}
\]
This proves \eqref{eq:block3} and closes the induction.
\end{proof}

\subsection{A family of almost periodic forcings}\label{sub:family}

Write $\ell^\infty=\ell^\infty(\N,\R)$ and
$c_0=\{c\in\ell^\infty:c_n\to0\}$. By \eqref{eq:block2} the values
of $\sum_n c_nu_n$ at $p_n$ and $q_n$ determine $c_n$.
The key point is that their difference still determines $c_n$
up to an error tending to zero after any bounded homogeneous
solution has been added along the orbit of $\eta$.

\begin{Proposition}\label{pr:code}
Assume $\Sd$ and put $\Om=H_A$. There is a compact linear map
$T:\ell^\infty\to C(\Om,\R^N)$ with the following properties.
For each $c\in\ell^\infty$ the equation \eqref{eq:flow} with
$\bff=Tc$ has a bounded solution at every phase. It has an almost
periodic solution at some phase if and only if $c\in c_0$. In
that case it has a continuous solution on $\Om$. Moreover,
\[
 c^{(m)}=(c_1,\ldots,c_m,0,\ldots)
 \quad\Longrightarrow\quad
 \un{Tc-Tc^{(m)}}\le2^{-m}\un c\qquad(m\ge1).
\]
\end{Proposition}

\begin{proof}
For the functions of Lemma~\ref{le:blocks} consider the two
series below. We establish pointwise absolute convergence for
the first and uniform absolute convergence for the second.
\begin{equation}\label{eq:series}
 U_c=\sum_{n\ge1}c_nu_n,\qquad Tc=\sum_{n\ge1}c_n\mathcal Lu_n .
\end{equation}
By \eqref{eq:block1},
\[
 \sum_{n>m}|c_n|\,\un{\mathcal Lu_n}
       \le\un c\sum_{n>m}2^{-n}=2^{-m}\un c\qquad(m\ge0).
\]
Thus $Tc$ is continuous. The finite-rank maps $c\mapsto Tc^{(m)}$
converge to $T$ in operator norm, so $T$ is compact.

Fix $\om\in\Om$ and integers $1\le k\le m$. List the indices
in $[k,m]$ for which
$u_n(\om)\ne0$ as $i_1<\cdots<i_r$. If $r\ge1$, then
\[
 |u_{i_1}(\om)|\le1,\qquad
 \om\in F_{i_{j-1}}\ \Longrightarrow\
 |u_{i_j}(\om)|\le\delta_{i_{j-1}}\quad(2\le j\le r)
\]
by \eqref{eq:block3}. We use the immediately preceding index
$i_{j-1}$ in this estimate, so each $\delta_i$ occurs at most
once, however many supports contain $\om$. It follows, including
the case $r=0$, that
\begin{equation}\label{eq:tail}
 \sum_{n=k}^{m}|c_nu_n(\om)|
 \le\sup_{n\ge k}|c_n|\left(1+\sum_{i\ge k}\delta_i\right)
 =(1+2^{1-k})\sup_{n\ge k}|c_n|.
\end{equation}
For $k=1$ this proves pointwise absolute convergence and
$\un{U_c}\le2\un c$. If $c\in c_0$, the right side tends to zero
as $k\to\infty$, uniformly in $\om$ and $m\ge k$. Then $U_c$
is continuous on $\Om$.

Conversely, uniform convergence of the series for $U_c$ would give
$|c_n|=|c_nu_n(p_n)|\le\un{c_nu_n}\to0$. For general $c$ we
verify the differential equation on each orbit by passing to
the limit in a sequence of initial value problems.
Put $U_m=U_{c^{(m)}}$ and $f_m=Tc^{(m)}$. Let $x$ solve
\eqref{eq:flow} at $\om$ with $\bff=Tc$ and $x(0)=U_c(\om)$.
Since $\mathcal LU_m=f_m$, the error $e_m(t)=U_m(\om\cdot t)-x(t)$
satisfies, for each fixed $L>0$,
\[
 \begin{aligned}
 e_m'(t)&=\ba(\om\cdot t)e_m(t)+(f_m-Tc)(\om\cdot t),\\
 \max_{|t|\le L}|e_m(t)|
 &\le e^{L\un{\ba}}\big(|U_m(\om)-U_c(\om)|+L\,2^{-m}\un c\big)
    \longrightarrow0
 \end{aligned}
\]
by Gronwall's inequality for positive and negative times.
The pointwise limit is therefore $x(t)=U_c(\om\cdot t)$ on $\R$.
In particular
\[
 \sup_t |x(t)|\le 2\un c,\qquad
 x'(t)=\ba(\om\cdot t)U_c(\om\cdot t)+(Tc)(\om\cdot t).
\]
For $c\in c_0$ this gives $D_\Psi U_c=\ba U_c+Tc$ with continuous
right-hand side on $\Om$, and $x$ is almost periodic.

For the converse, return to the phase $\eta$ of minimal dimension
in \eqref{eq:probes}. For any bounded solution $x$ at $\eta$,
the difference
$z(t)=U_c(\eta\cdot t)-x(t)$ is a bounded homogeneous solution.
By \eqref{eq:block2},
\begin{equation}\label{eq:read}
 2c_nv=U_c(p_n)-U_c(q_n)=x(s_n)-x(t_n)+z(s_n)-z(t_n).
\end{equation}
The last difference tends to zero for every such $x$, because
$(s_n)$ and $(t_n)$ come from the same sequence in \eqref{eq:probes}.

Suppose now that an almost periodic solution exists at some phase.
By Lemma~\ref{le:module}\textup{(ii)} and the translation argument
following its proof, we can choose in \eqref{eq:read} the particular
solution $x(t)=X(\eta\cdot t)$ with $X$ continuous on $\Om$.
Since $p_n,q_n\to\om_*$ and $|v|=1$, we obtain
\[
 2|c_n|\le |X(p_n)-X(q_n)|+|z(s_n)-z(t_n)|\longrightarrow0 .
\]
Thus $c\in c_0$. The averaging in Lemma~\ref{le:module}\textup{(ii)}
is needed here because the original solution may have frequencies
outside $\modu(A)$.
\end{proof}

In the homoclinic case a bounded homogeneous correction tends
to zero along both sequences of returns. Here the individual
limits may be nonzero. What matters in \eqref{eq:read} is that
the two limits agree for every such correction. In particular
$c=(1,1,\ldots)$ gives a witness $g(t)=(Tc)(T_tA)$ on $H_A$.
We next restrict its frequencies by subtracting $u'-Au$.

\section{Range and frequency restrictions on the forcing}\label{sec:band}

Under $\Sd$, Proposition~\ref{pr:code} gives a witness $g$ on $H_A$.
We seek a witness taking values in a prescribed subspace and
having all its frequencies in a prescribed open set. We first
study reduction with a fixed convolution kernel. In
Section~\ref{sub:common} we determine when a single kernel works
for every forcing.

\subsection{A fixed Fourier cutoff}\label{sub:fixedcut}

Write $L_Bu=u'-Bu$ and $L_B^*y=-y'-B^Ty$ for $B\in H_A$.
If $L_Ax=g$ with $x,g$ bounded, then $x'=Ax+g$ is bounded.
For a Schwartz kernel $k$ we have
\[
 L_A(k*x)(t)=(k*g)(t)+
 \int_\R k(s)\big(A(t-s)-A(t)\big)x(t-s)\dd s .
\]
The integral on the right need not vanish. To change the spectrum
while preserving solvability we use the following identity, valid
whenever $u,u'$ are almost periodic.
\begin{equation}\label{eq:bandshift}
 g=L_Au+b
 \quad\Longrightarrow\quad
 \big(L_Ax=g\ \Longleftrightarrow\ L_A(x-u)=b\big).
\end{equation}
The translation $x\mapsto x-u$ preserves boundedness and almost
periodicity in both directions.

Let $P$ be the orthogonal projection onto a subspace $V$ of $\R^N$.
For a real even Schwartz kernel $k$ put
\[
 Kf=k*f,\qquad C=KP=PK,\qquad
 \widehat k(\xi)=\int_\R k(t)e^{-i\xi t}\dd t .
\]
Thus $\widehat k=\F k$ for a Schwartz kernel, whereas
$\widehat b(\xi)$ denotes the Bohr coefficient of an almost
periodic function $b$. For tempered distributions
we use $\langle\F y,\varphi\rangle=\langle y,\widehat\varphi\rangle$
with the bilinear pairing. We use the spaces
$L^2$, $H^1$ and $C_b$ of $\R^N$-valued functions on $\R$.
We equip $C_b$ with the uniform norm and do not require its elements
to be uniformly continuous.
For $v\in H^1$ we take the locally absolutely continuous
representative and set $\|v\|_{H^1}^2=\|v\|_2^2+\|v'\|_2^2$.
Since $k(-s)=k(s)$ and $P^T=P=P^2$, we have
\[
 \begin{aligned}
 C^2y&=(k*k)*Py,&
 \|C\|_{L^2\to L^2},\ \|C\|_{C_b\to C_b}&\le\|k\|_1,\\
 \langle Cv,w\rangle_2&=\langle v,Cw\rangle_2,&
 \langle L_Bv,w\rangle_2&=\langle v,L_B^*w\rangle_2
                    \qquad(v,w\in H^1).
 \end{aligned}
\]
The bounds follow from Young's inequality. Fubini's theorem and
integration by parts give the two identities on $C_c^\infty$.
By density the first extends to $L^2$ and the second to $H^1$.

In \eqref{eq:bandshift} we can choose the correction $b$.
Taking $b=C^2y$ and $u=L_A^*y$ leads to the formal equation for $y$
and the associated quadratic form
\[
 (L_A L_A^*+C^2)y=g,\qquad
 a_A(y,y)=\|L_A^*y\|_2^2+\|Cy\|_2^2.
\]
We first determine when this form is uniformly coercive on the hull.
We use the localization argument of \cite{CWL,LS} and estimate the
convolution term on the whole line.

\roomfor{10\baselineskip}
\begin{Proposition}\label{pr:band}
Let $A$ be a real Bohr almost periodic matrix of order $N$.
Let $P$ be the orthogonal projection onto a subspace $V$ of $\R^N$.
Fix a real even Schwartz function $k$ with compact Fourier support
and set $Cy=k*Py$.
The following assertions are equivalent.
\begin{enumerate}
\item For every $B\in H_A$, the only bounded solution of
$L_B^*y=0$ with $Cy=0$ is $y=0$.
\item There exists $c>0$ such that for every $B\in H_A$ and every $y\in H^1$,
\begin{equation}\label{eq:obsnew}
 \|y\|_{H^1}\le c\big(\|L_B^*y\|_2+\|Cy\|_2\big).
\end{equation}
\end{enumerate}
Under either condition, every almost periodic $g:\R\to\R^N$
admits a decomposition
\begin{equation}\label{eq:reg}
 g=L_Au+b,\qquad b(t)\in V,\qquad
 \spb(b)\subseteq\supp\widehat k\cap\modu(A,g).
\end{equation}
The functions $u,u',b$ can be chosen almost periodic with modules
contained in $\modu(A,g)$, and every derivative of $b$ is almost
periodic.

A single bounded linear map $g\mapsto(u,u',b)$ from $C_b$ to
$C_b\times C_b\times C_b$ yields this decomposition for almost
periodic data. For every $g\in C_b$ we have
$g=L_Au+b$, $Pb=b$ and $\supp\F b\subseteq\supp\widehat k$ in the
sense of distributions. For any $R>0$ with
$\supp\widehat k\subseteq(-R,R)$, the function $b$ extends to an
entire function of exponential type strictly less than $R$.
\end{Proposition}

\begin{proof}[Proof of the equivalence in Proposition~\ref{pr:band}]
Take a real $\chi\in C_c^\infty(\R)$ with $0\le\chi\le1$,
$\chi=1$ on $[-1,1]$ and $\supp\chi\subseteq[-2,2]$.
Put $\chi_{a,T}(t)=\chi((t-a)/T)$ for $a\in\R$, $T\ge1$ and
write $\|\cdot\|_{a,t}$ for the norm in $L^2(\dd a\,\dd t)$.
Changing variables in $a$ gives, for $y\in L^2$,
\[
 \|\chi_{a,T}y\|_{a,t}=\sqrt T\|\chi\|_2\|y\|_2,\qquad
 \|\chi'_{a,T}y\|_{a,t}=T^{-1/2}\|\chi'\|_2\|y\|_2 .
\]
Here the prime denotes the derivative in $t$.

For $Hf=h*f$ with an integrable matrix kernel $h$, set
$\mu(h)=\int_\R |s|\|h(s)\|\dd s$ and suppose $\mu(h)<\infty$.
The commutator is
\[
 \begin{aligned}
 {}[H,\chi_{a,T}]y(t)
 &=H(\chi_{a,T}y)(t)-\chi_{a,T}(t)Hy(t)\\
 &=\int_\R h(s)y(t-s)D_s(a,t)\dd s,\\
 D_s(a,t)&=\chi_{a,T}(t-s)-\chi_{a,T}(t)
       =-\int_0^s\chi'_{a,T}(t-v)\dd v .
 \end{aligned}
\]
In either variable, the translated derivative in the last integral
has $L^2$ norm $T^{-1/2}\|\chi'\|_2$. Hence Minkowski's
inequality gives
\[
 \sup_t\|D_s(\cdot,t)\|_2,\quad
 \sup_a\|D_s(a,\cdot)\|_2
 \ \le\ |s|T^{-1/2}\|\chi'\|_2 .
\]
Using the first bound with $\|y(\cdot-s)\|_2=\|y\|_2$ and the
second with $|y(t-s)|\le\un y$, we obtain
\begin{align}
 \|[H,\chi_{a,T}]y\|_{a,t}
 &\le \int_\R\|h(s)\|\|y(\cdot-s)\|_2
                        \sup_t\|D_s(\cdot,t)\|_2\dd s
 \notag\\[-2pt]
 &\le T^{-1/2}\|\chi'\|_2\mu(h)\|y\|_2,
                            && y\in L^2,\label{eq:com1}\\
 \sup_a\|[H,\chi_{a,T}]y\|_2
 &\le \un y\int_\R\|h(s)\|\sup_a\|D_s(a,\cdot)\|_2\dd s
 \notag\\[-2pt]
 &\le T^{-1/2}\|\chi'\|_2\mu(h)\un y,
                            && y\in L^\infty.\label{eq:com2}
\end{align}

Assume \textup{(ii)}. If $L_B^*y=0$, $Cy=0$ and $y$ is bounded,
then $y'=-B^Ty$ is bounded. For $\psi=\chi_{0,T}$ we have
\[
 \psi y\in H^1,\qquad L_B^*(\psi y)=-\psi'y,\qquad
 C(\psi y)=[C,\psi]y .
\]
By \eqref{eq:obsnew} and \eqref{eq:com2},
\[
 \begin{aligned}
 \|y\|_{L^2(-T,T)}
 &\le\|\psi y\|_{H^1}
 \le c\big(\|\psi'y\|_2+\|[C,\psi]y\|_2\big)\\
 &\le c T^{-1/2}\|\chi'\|_2\big(1+\mu(kP)\big)\un y
       \longrightarrow0 .
 \end{aligned}
\]
The left side is nondecreasing, so $y=0$.

Conversely, assume \textup{(i)}. Since $y'=-L_B^*y-B^Ty$,
\[
 \|y\|_{H^1}\le (1+\un A)\|y\|_2+\|L_B^*y\|_2 .
\]
If \eqref{eq:obsnew} fails, then
\[
 \inf_{\substack{B\in H_A,\ y\in H^1\\\|y\|_2=1}}
       \big(\|L_B^*y\|_2+\|Cy\|_2\big)=0 .
\]
Indeed, a positive lower bound $\lambda$ would give
\eqref{eq:obsnew} with $c=1+(1+\un A)/\lambda$ by homogeneity.
For each integer $T\ge1$ choose $B_T\in H_A$ and $y_T\in H^1$ with
\[
 \|y_T\|_2=1,\qquad \|L_{B_T}^*y_T\|_2+\|Cy_T\|_2\le T^{-1}.
\]
We localize $y_T$ to an interval of length $4T$, choosing its
center by averaging.
Set $w_a=\chi_{a,T}y_T$. Then
\[
 \begin{aligned}
 L_{B_T}^*w_a&=\chi_{a,T}L_{B_T}^*y_T-\chi'_{a,T}y_T,\\
 Cw_a&=\chi_{a,T}Cy_T+[C,\chi_{a,T}]y_T .
 \end{aligned}
\]
The cutoff identities and \eqref{eq:com1} give
\[
 \begin{aligned}
 \|L_{B_T}^*w_a\|_{a,t}+\|Cw_a\|_{a,t}
 &\le\sqrt T\|\chi\|_2\big(\|L_{B_T}^*y_T\|_2+\|Cy_T\|_2\big)
    \\
 &\quad+\frac{\|\chi'\|_2}{\sqrt T}\big(1+\mu(kP)\big)\\
 &\le \frac{c_1}{\sqrt T},\qquad
 c_1=\|\chi\|_2+\|\chi'\|_2\big(1+\mu(kP)\big).
 \end{aligned}
\]
For $c_2>c_1/\|\chi\|_2$, the triangle inequality in $L^2(\dd a)$ yields
\[
 \left(\int_\R\big(\|L_{B_T}^*w_a\|_2+\|Cw_a\|_2\big)^2\dd a\right)^{1/2}
 \le\frac{c_1}{\sqrt T}
 <\frac{c_2}{T}\left(\int_\R\|w_a\|_2^2\dd a\right)^{1/2},
\]
since $\|w_a\|_{a,t}=\sqrt T\|\chi\|_2$. It follows that for a set of centers $a$ of positive measure,
\[
 \|L_{B_T}^*w_a\|_2+\|Cw_a\|_2<\frac{c_2}{T}\|w_a\|_2 .
\]
Otherwise, squaring and integrating would contradict the preceding
strict inequality.
Fix such an $a=a(T)$. Since $\supp w_a\subseteq[a-2T,a+2T]$,
\[
 0<\|w_a\|_2^2
 \le \int_{a-2T}^{a+2T}\un{w_a}^2\dd t=4T\un{w_a}^2 .
\]
The continuous function $|w_a|$ attains its maximum at some $s_T$.
Set
\[
 v_T=\frac{T_{s_T}w_a}{\un{w_a}},\qquad \widetilde B_T=T_{s_T}B_T.
\]
Translation commutes with convolution, so
\[
 |v_T(0)|=\un{v_T}=1,\qquad
 \|L_{\widetilde B_T}^*v_T\|_2+\|Cv_T\|_2
 \le\frac{c_2\|w_a\|_2}{T\un{w_a}}\le\frac{2c_2}{\sqrt T}.
\]
Write $e_T=L_{\widetilde B_T}^*v_T$. On any compact interval $I$,
\[
 \|v_T'\|_{L^2(I)}\le\|e_T\|_2+\un A |I|^{1/2},\qquad
 |v_T(t)-v_T(s)|\le|t-s|^{1/2}\|v_T'\|_{L^2(I)}
 \quad(s,t\in I).
\]
By compactness of $H_A$ and the Arzel\`a--Ascoli theorem on
$[-m,m]$, $m=1,2,\ldots$, we can choose a diagonal subsequence along
which
$\widetilde B_T\to B\in H_A$ uniformly on $\R$ and $v_T\to y$
locally uniformly. The normalization at the maximum gives $|y(0)|=\un y=1$, so
the limit is nonzero. For $|t|\le m$,
\[
 \begin{aligned}
 v_T(t)-v_T(0)&=-\int_0^t(\widetilde B_T^Tv_T+e_T)(s)\dd s,\\
 \left|\int_0^t e_T(s)\dd s\right|&\le\sqrt m\,\|e_T\|_2\to0,\qquad
 \widetilde B_T^Tv_T\to B^Ty\quad\text{uniformly on }[-m,m].
 \end{aligned}
\]
Thus $y(t)-y(0)=-\int_0^t B(s)^Ty(s)\dd s$ and $L_B^*y=0$.

Let $z_j\in C_b$ converge locally uniformly to $z$, with
$\un{z_j}\le D$. For an integrable matrix kernel $h$ and $m,d>0$,
splitting the convolution at $|s|=d$ gives
\begin{equation}\label{eq:bandtail}
 \sup_{|t|\le m}|(h*z_j-h*z)(t)|
 \le\|h\|_1\sup_{|t|\le m+d}|z_j(t)-z(t)|
      +2D\int_{|s|>d}\|h(s)\|\dd s .
\end{equation}
Let $j\to\infty$ first and then $d\to\infty$. Taking $h=kP$ and
using the subsequence above, we obtain
$Cv_T\to Cy$ locally uniformly. Since
$\|Cy\|_{L^2(-m,m)}=\lim_T\|Cv_T\|_{L^2(-m,m)}=0$ for every $m$,
continuity gives $Cy=0$. This contradicts \textup{(i)}.
\end{proof}

\subsection{The auxiliary system on the line}\label{sub:auxline}

Keeping $u$ as a second unknown avoids differentiating $B$.
We take $f=0$ for the decomposition and allow $f\ne0$ to compare
solutions at different phases.

\begin{Lemma}\label{le:normalline}
Let $A,P,k,C$ be as in Proposition~\ref{pr:band} and assume
\eqref{eq:obsnew}. For each $B\in H_A$ and all $f,g\in C_b$,
the system
\begin{equation}\label{eq:normalnew}
          L_B^*y-u=f,\qquad L_Bu+C^2y=g
\end{equation}
has a unique bounded classical solution $(y,u)$. Moreover,
\begin{equation}\label{eq:bothbound}
 \un y+\un u+\un{y'}+\un{u'}\le K_0(\un f+\un g),
\end{equation}
where $K_0$ is independent of $B,f,g$. If $f$ and $g$ are almost
periodic, then $y,u,y',u'$ are almost periodic and their frequency
modules are contained in $\modu(B,f,g)$.
\end{Lemma}

\begin{proof}
Fix $B\in H_A$. We first take $f,g\in L^2$. For $y,z\in H^1$ put
\[
 a_B(y,z)=\langle L_B^*y,L_B^*z\rangle_2+\langle Cy,Cz\rangle_2 .
\]
Set $M=\un A=\un B$ and $q=\sqrt2 c$, where $c$ is as in
\eqref{eq:obsnew}. Then
\[
 \begin{aligned}
 \|y\|_{H^1}
 &\overset{\eqref{eq:obsnew}}{\le}
 c\big(\|L_B^*y\|_2+\|Cy\|_2\big)\le q\,a_B(y,y)^{1/2},\\
 a_B(y,y)^{1/2}
 &\le\|L_B^*y\|_2+\|Cy\|_2
 \le \|y'\|_2+(M+\|k\|_1)\|y\|_2 .
 \end{aligned}
\]
Thus $a_B$ is an inner product and the induced norm is equivalent
to the $H^1$ norm, uniformly in $B$. Since
\[
 |\langle g,z\rangle_2+\langle f,L_B^*z\rangle_2|
 \le (q\|g\|_2+\|f\|_2)a_B(z,z)^{1/2},
\]
the Riesz representation theorem gives a unique $y\in H^1$ with
\[
 a_B(y,z)=\langle g,z\rangle_2+\langle f,L_B^*z\rangle_2
 \qquad(z\in H^1).
\]
Set $u=L_B^*y-f\in L^2$. The self-adjointness of $C$ gives
\[
          \langle u,L_B^*z\rangle_2=\langle g-C^2y,z\rangle_2
                                    \qquad(z\in H^1).
\]
For $z\in C_c^\infty$ this reads
\[
 -\langle u,z'\rangle_2=\langle Bu+g-C^2y,z\rangle_2.
\]
Thus $u'=Bu+g-C^2y\in L^2$ distributionally, $u\in H^1$ and
\eqref{eq:normalnew} holds almost everywhere. Conversely, for any
$H^1\times H^1$ solution, integration by parts gives
\[
 \begin{aligned}
 a_B(y,z)&=\langle u+f,L_B^*z\rangle_2+\langle C^2y,z\rangle_2\\
         &=\langle g,z\rangle_2+\langle f,L_B^*z\rangle_2 .
 \end{aligned}
\]
Taking $z=y$ gives
\[
 a_B(y,y)\le(q\|g\|_2+\|f\|_2)a_B(y,y)^{1/2}.
\]
With $d_0=\max(1,q)$ and $S_2=\|f\|_2+\|g\|_2$, this yields
$a_B(y,y)^{1/2}\le d_0 S_2$, including the case $y=0$. Hence
\[
 \begin{aligned}
 \|y\|_{H^1}&\le q\,a_B(y,y)^{1/2}\le qd_0 S_2,\\
 \|u\|_2&\le\|L_B^*y\|_2+\|f\|_2\le(d_0+1)S_2,\\
 \|u'\|_2&\le M\|u\|_2+\|g\|_2+\|k\|_1^2\|y\|_2
 \le\big[M(d_0+1)+1+\|k\|_1^2qd_0\big]S_2 .
 \end{aligned}
\]
Here $\|C^2y\|_2\le\|k\|_1^2\|y\|_2$. Summing gives
\begin{equation}\label{eq:pairenergy}
 \|y\|_{H^1}+\|u\|_{H^1}\le K_2 S_2,\qquad
 K_2=(1+\|k\|_1^2)qd_0+(1+M)(d_0+1)+1 .
\end{equation}
For the difference of two solutions with the same data, $S_2=0$.
This proves uniqueness in $H^1\times H^1$.

To deduce a pointwise bound from \eqref{eq:pairenergy}, take
$v\in H^1$ and use its continuous representative. For each
$j\ge1$ choose $s_j\in[-j-1,-j]$ such that
\[
 |v(s_j)|^2\le\int_{-j-1}^{-j}|v(s)|^2\dd s .
\]
Such a point exists by the mean value theorem. The integral
tends to zero since $v\in L^2$. For every $t\in\R$ we obtain
\[
 |v(t)|^2=\lim_{j\to\infty}
 \left(|v(s_j)|^2+2\int_{s_j}^t v\cdot v'\dd s\right)
 \le2\|v\|_2\|v'\|_2\le\|v\|_{H^1}^2 .
\]
Thus $y,u\in C_b$. If $f,g\in L^2\cap C_b$, dominated convergence
gives $C^2y\in C_b$, and
\[
             (y',u')=(-B^Ty-u-f,\,Bu+g-C^2y)
\]
almost everywhere. Both right-hand sides are continuous, so local absolute continuity
gives a classical solution.

For $f,g\in C_b$, truncating the data gives
\[
 \|\chi_{0,n}f\|_2+\|\chi_{0,n}g\|_2
 \le \sqrt n\,\|\chi\|_2(\un f+\un g),
\]
with equality for constant data. Thus the $L^2$ estimate alone
gives no uniform bound as $n\to\infty$. We localize the solution
at a scale $T$ independent of the truncation.

Let $(y,u)$ be any bounded classical solution of \eqref{eq:normalnew}
with $f,g\in C_b$. For $a\in\R$ and $T\ge1$ set
\[
        D=\un y+\un u,\qquad F=\un f+\un g,\qquad
        \psi=\chi_{a,T}.
\]
The pair $(Y,W)=(\psi y,\psi u)$ belongs to $C_c^1\times C_c^1$
and satisfies
\[
 \begin{aligned}
   L_B^*Y-W&=\psi(L_B^*y-u)-\psi'y=\psi f-\psi'y,\\
   L_BW+C^2Y&=\psi(L_Bu+C^2y)+\psi'u+C^2(\psi y)-\psi C^2y\\
             &=\psi g+\psi'u+[C^2,\psi]y .
 \end{aligned}
\]
The commutator need not vanish outside $\supp\psi$. For the
kernel $H_2=(k*k)P$ of $C^2$, Fubini's theorem gives
\[
 m_1=\mu(H_2)
 \le\iint_{\R^2}(|v|+|w|)|k(v)k(w)|\dd v\dd w
 =2\|k\|_1\int_\R |v k(v)|\dd v .
\]
By \eqref{eq:com2} with $h=H_2$,
$\|[C^2,\psi]y\|_2\le T^{-1/2}\|\chi'\|_2m_1\un y$ uniformly
in $a$. Thus both right-hand sides belong to $L^2$ and
\[
 \begin{aligned}
 &\|\psi f-\psi'y\|_2+\|\psi g+\psi'u+[C^2,\psi]y\|_2\\
 &\qquad\le \|\psi\|_2 F+\|\psi'\|_2 D+
                 T^{-1/2}\|\chi'\|_2m_1\un y\\
 &\qquad\le\sqrt T\|\chi\|_2 F+T^{-1/2}\|\chi'\|_2(1+m_1)D .
 \end{aligned}
\]
Since $\psi(a)=1$, the pointwise estimate and \eqref{eq:pairenergy}
give
\[
 \begin{aligned}
 |y(a)|+|u(a)|
 &\le\|Y\|_{H^1}+\|W\|_{H^1}\\
 &\overset{\eqref{eq:pairenergy}}{\le}
 K_2\big(\sqrt T\|\chi\|_2 F+
           T^{-1/2}\|\chi'\|_2(1+m_1)D\big).
 \end{aligned}
\]
The right-hand side is independent of $a$. Taking the supremum
separately for $|y(a)|$ and $|u(a)|$ and adding the bounds gives
\[
 D\le 2K_2\sqrt T\|\chi\|_2F
    +2K_2T^{-1/2}\|\chi'\|_2(1+m_1)D .
\]
Fix $T$ by $\sqrt T=\max\{1,4K_2\|\chi'\|_2(1+m_1)\}$.
With this choice the coefficient of $D$ on the right is at most
$1/2$. Absorbing this term and using \eqref{eq:normalnew} gives
\[
 \begin{aligned}
 D &\le 4K_2\sqrt T\|\chi\|_2F,\\
 \un{y'}+\un{u'}
 &\le (M+\|k\|_1^2)\un y+(M+1)\un u+F\\
 &\le (M+1+\|k\|_1^2)D+F .
 \end{aligned}
\]
Thus \eqref{eq:bothbound} holds with
$K_0=1+4K_2\sqrt T\|\chi\|_2(M+2+\|k\|_1^2)$, independently of
$B,f,g$. For the difference of two bounded solutions $F=0$,
so $D=0$.

To prove existence, take $(f_n,g_n)=\chi_{0,n}(f,g)$. Both functions
belong to $L^2\cap C_b$. The construction above and
\eqref{eq:bothbound} give classical solutions satisfying
\[
 \un{y_n}+\un{u_n}+\un{y_n'}+\un{u_n'}
 \le K_0(\un{f_n}+\un{g_n})\le K_0 F .
\]
The localization scale $T$ was fixed independently of $n$, so
the same $K_0$ works for every truncation. No uniform continuity
of the data is needed.
By the derivative bounds and the Arzel\`a--Ascoli theorem, a common diagonal subsequence,
still indexed by $n$, converges locally uniformly to a bounded pair
$(y,u)$.
For $n\ge m$, $(f_n,g_n)=(f,g)$ on $[-m,m]$. By
\eqref{eq:bandtail} with $h=H_2$ and $D=K_0 F$,
\[
 \limsup_{n\to\infty}\sup_{|t|\le m}|C^2y_n(t)-C^2y(t)|
 \le 2K_0F\int_{|s|>d}|(k*k)(s)|\dd s
 \longrightarrow0 \qquad(d\to\infty).
\]
Passing to the limit in the integral equations on each $[-m,m]$
gives, for all $t\in\R$,
\[
 \begin{aligned}
 y(t)-y(0)&=-\int_0^t (B^Ty+u+f)(s)\dd s,\\
 u(t)-u(0)&=\int_0^t(Bu+g-C^2y)(s)\dd s .
 \end{aligned}
\]
The integrands are continuous, so $(y,u)$ is a classical solution
satisfying \eqref{eq:bothbound}. By local compactness and uniqueness,
every subsequence has a further subsequence converging to $(y,u)$
locally uniformly. The full sequence therefore converges in this
topology. For fixed $B$, uniqueness gives linear dependence on $(f,g)$.

For data $(B_i,f_i,g_i)$ with solutions $(y_i,u_i)$, $i=1,2$,
write $\Delta v=v_1-v_2$. Subtraction gives
\[
 L_{B_1}^*\Delta y-\Delta u=\Delta f+(\Delta B)^T y_2,\qquad
 L_{B_1}\Delta u+C^2\Delta y=\Delta g+(\Delta B)u_2 .
\]
Applying \eqref{eq:bothbound} first to $(\Delta y,\Delta u)$ and
then to $(y_2,u_2)$ yields
\[
 \begin{aligned}
 &\un{\Delta y}+\un{\Delta u}+\un{\Delta y'}+\un{\Delta u'}\\
 &\qquad\le K_0\big(\un{\Delta f}+\un{\Delta g}
                    +\un{\Delta B}(\un{y_2}+\un{u_2})\big)\\
 &\qquad\le K_0(\un{\Delta f}+\un{\Delta g})
       +K_0^2\un{\Delta B}(\un{f_2}+\un{g_2}).
 \end{aligned}
\]
Suppose $f,g$ are almost periodic. Each triple in $H_{(B,f,g)}$
has first component in $H_A$. The preceding estimate shows that
the map $G$ assigning to each triple the values of $y,u,y',u'$
at zero is continuous. For every $s$,
\[
 \begin{aligned}
 L_{T_sB}^*(T_sy)-T_su&=T_s(L_B^*y-u)=T_sf,\\
 L_{T_sB}(T_su)+C^2(T_sy)&=T_s(L_Bu+C^2y)=T_sg ,
 \end{aligned}
\]
since $T_s C=C T_s$. Uniqueness gives
\[
       (y(t),u(t),y'(t),u'(t))=G(T_tB,T_tf,T_tg).
\]
By Lemma~\ref{le:module}\textup{(i)} this representation gives both
almost periodicity and the asserted inclusions of frequency modules.
\end{proof}

\begin{proof}[Completion of the proof of Proposition~\ref{pr:band}]
Apply Lemma~\ref{le:normalline} with $B=A$, $f=0$ and $g\in C_b$. With
$h=k*k$ and $b=C^2y=h*Py$ we have
\[
 g=L_Au+b,\qquad Pb=b,\qquad
 \un u+\un{u'}+\un b\le K_0(1+\|k\|_1^2)\un g .
\]
Thus $g\mapsto(u,u',b)$ is bounded and linear.
For a scalar Schwartz function $\varphi$ we obtain componentwise
\[
 \begin{aligned}
 \langle\F b,\varphi\rangle
 &=\int_\R\!\int_\R h(s)Py(x-s)\widehat\varphi(x)\dd s\dd x\\
 &=\int_\R Py(t)\int_\R h(s)\widehat\varphi(t+s)\dd s\dd t\\
 &=\langle Py,\widehat{\widehat h\,\varphi}\rangle
   =\langle P\F y,\widehat k^{\,2}\varphi\rangle .
 \end{aligned}
\]
The first interchange of integrals is justified by the bound
$\un y\|h\|_1\|\widehat\varphi\|_1$. For fixed $t$, the second is justified by
$\iint |h(s)e^{-i(t+s)\xi}\varphi(\xi)|\dd s\dd\xi
=\|h\|_1\|\varphi\|_1$. Hence $\supp\F b\subseteq\supp\widehat k$.

For almost periodic $g$, Lemma~\ref{le:normalline} gives almost periodic $u,u',y$
with $\modu(u,u',y)\subseteq\modu(A,g)$. On a single exponential,
\[
 C(e^{i\xi t}v)=e^{i\xi t}\widehat k(\xi)Pv,\qquad
 C^2(e^{i\xi t}v)=e^{i\xi t}\widehat k(\xi)^2Pv .
\]
If the Bohr polynomials $p_n\to y$ uniformly, then
\[
 \un{C^2p_n-b}\le\|k\|_1^2\un{p_n-y}\to0,\qquad
 |\widehat p_n(\xi)-\widehat y(\xi)|\le\un{p_n-y}.
\]
Hence $b$ is almost periodic. Passing to the limit in the
coefficient identity for $C^2p_n$ gives
\[
 \widehat b(\xi)=\widehat k(\xi)^2P\widehat y(\xi),\qquad
 \spb(b)\subseteq\supp\widehat k\cap\spb(y).
\]
This proves \eqref{eq:reg}. Since $h^{(j)}\in L^1$ for $j\ge0$,
the same approximation applies to $h^{(j)}*Py$. We verify below
that these are the derivatives of $b$.

Fix $R>0$ with $\supp\widehat k\subseteq(-R,R)$. Choose $0<r<\rho<R$
with $\supp\widehat k\subseteq(-r,r)$. Fourier inversion extends
$h$ to an entire function. For $j\ge0$ and $x,v\in\R$, set
$p_j(\xi)=(i\xi)^j\widehat k(\xi)^2$. Then
\[
 h^{(j)}(x+iv)=\frac1{2\pi}\int_{-r}^r e^{i\xi x}p_j(\xi)e^{-\xi v}\dd\xi .
\]
As $p_j\in C_c^\infty((-r,r))$, two integrations by parts give
\[
 (1+x^2)h^{(j)}(x+iv)=\frac1{2\pi}\int_{-r}^r e^{i\xi x-\xi v}
 \big((1-v^2)p_j+2v p_j'-p_j''\big)(\xi)\dd\xi .
\]
Thus for some $c_j$ depending only on $j,k,r$,
\[
 |h^{(j)}(x+iv)|\le c_j(1+|v|)^2e^{r|v|}(1+|x|)^{-2}.
\]
On each compact set of $z\in\mathbb C$, $|h^{(j)}(z-t)Py(t)|$
is bounded by a constant times $\un y(1+|t|)^{-2}$. Hence
\[
 b(z)=\int_\R h(z-t)Py(t)\dd t,\qquad
 b^{(j)}(z)=\int_\R h^{(j)}(z-t)Py(t)\dd t
\]
by differentiation under the integral. In particular $b$ is entire,
and $\int_\R (1+|x-t|)^{-2}\dd t=2$ gives
\[
 |b(x+iv)|\le 2c_0\un y(1+|v|)^2e^{r|v|}
            \le c_\rho\un y e^{\rho|v|}.
\]
Since $r<\rho<R$, the exponential type is strictly less than $R$.
\end{proof}

\subsection{A uniform bound for the radius}\label{sub:uniformrad}

For $V=\R^N$ we have $P=I$ and $C=K$. Fix a constant real symmetric
matrix $S$ and set $M_S=\un{A-S}$. If $T_{s_j}A\to B$ uniformly,
then
\[
 \un{B^T-S}=\un{B-S}=\lim_j\un{T_{s_j}A-S}=M_S,
\]
by invariance of the Euclidean operator norm under transposition.
Fix any $R>M_S$. Choose $M_S<r<R$ and a real even
$\widehat k\in C_c^\infty((-R,R))$
equal to one on $[-r,r]$. Its inverse Fourier transform $k$ is
a real even Schwartz function. Since
$|\widehat k(\xi)|^2+\xi^2/r^2\ge1$ on $\R$, Plancherel's
theorem gives, for $y\in H^1$,
\[
 \begin{aligned}
 \|y\|_2^2&=\frac1{2\pi}\int_\R|\widehat y(\xi)|^2\dd\xi\\
 &\le\frac1{2\pi}\int_\R \big(|\widehat k(\xi)|^2+\xi^2/r^2\big)
                |\widehat y(\xi)|^2\dd\xi
 =\|Ky\|_2^2+r^{-2}\|y'\|_2^2 .
 \end{aligned}
\]
Here $\widehat y$ is the $L^2$ Fourier transform. Since
$2y'\cdot Sy=(y\cdot Sy)'$, we have $\int_\R y'\cdot Sy=0$
first for $y\in C_c^\infty$ and then by density for $y\in H^1$.
It follows that
\[
 \begin{aligned}
 \|y'\|_2^2+\|Sy\|_2^2
 &=\|-y'-Sy\|_2^2=\|L_B^*y+(B^T-S)y\|_2^2,\\
 \|y'\|_2&\le \|L_B^*y\|_2+M_S\|y\|_2 .
 \end{aligned}
\]
Combining the last inequality with
$r\|y\|_2\le r\|Ky\|_2+\|y'\|_2$ gives
\[
 (r-M_S)\|y\|_2\le r\|Ky\|_2+\|L_B^*y\|_2 .
\]
Since $r>M_S$, we may substitute this bound in the derivative
estimate to obtain
\[
 \|y\|_{H^1}\le
 \|L_B^*y\|_2+\frac{1+M_S}{r-M_S}
                   \big(r\|Ky\|_2+\|L_B^*y\|_2\big).
\]
Thus \eqref{eq:obsnew} holds uniformly in $B$.
Proposition~\ref{pr:band} applies for every $R>M_S$, giving
$R_{\rm all}(A,\R^N)\le M_S$.

For any constant $T\in GL_N(\R)$ we have
\[
 \begin{aligned}
  g=L_A(Tw)+Tb
     &\quad\Longleftrightarrow\quad T^{-1}g=L_{T^{-1}AT}w+b,\\
  \widehat{Tb}(\xi)=T\widehat b(\xi)
     &\quad\Longrightarrow\quad\spb(Tb)=\spb(b).
 \end{aligned}
\]
Since $g\mapsto T^{-1}g$ is a bijection on the almost periodic
functions, the two systems have the same admissible radii. Hence
$R_{\rm all}(A,\R^N)=R_{\rm all}(T^{-1}AT,\R^N)$.
Applying the bound in each coordinate system gives
\begin{equation}\label{eq:sharpbound}
 R_{\rm all}(A,\R^N)\le
 \inf_{\substack{T\in GL_N(\R)\\S=S^T}}
          \sup_t\|T^{-1}A(t)T-S\|\le\un A .
\end{equation}
The last inequality follows by taking $T=I$ and $S=0$.

\subsection{Witnesses with restricted frequencies}\label{sub:mainproof}

\begin{proof}[Proof of Theorem~\ref{th:main}]
We first prove $\textup{(i)}\Rightarrow\textup{(ii)}$ by
contraposition. Suppose $\Sd$ fails and $L_Ax=b$ has a bounded
solution for an almost periodic $b$. On $\Om=H_{(A,b)}$ put
$\ba(B,g)=B(0)$ and $\bff(B,g)=g(0)$.
Lemma~\ref{le:min} gives a minimizer at each phase $(B,g)$.
If there were two distinct minimizers $x_1,x_2$ at that phase, we
would have
\[
 z=x_1-x_2\ne0,\qquad L_Bz=0,\qquad \un z<\infty,\qquad
 E_\eps(z)\ \text{relatively dense for every }\eps>0 .
\]
As $B\in H_A$, this contradicts the failure of $\Sd$.
By uniqueness and Lemmas~\ref{le:min} and~\ref{le:module}\textup{(i)},
the minimizer at $(A,b)$ has the form
\[
 x(t)=X(T_tA,T_tb),\qquad X\in C(H_{(A,b)},\R^N),\qquad
 \modu(x)\subseteq\modu(A,b).
\]
In particular, the solution of least uniform norm is almost periodic.
Uniqueness here refers only to the minimizer. Other bounded
solutions may exist.

For $\textup{(ii)}\Rightarrow\textup{(iii)}$, assume $\Sd$ and take
$c=(1,1,\ldots)$ in Proposition~\ref{pr:code}. Lemma~\ref{le:module}\textup{(i)} applied to $Tc\in C(H_A,\R^N)$ gives
\[
 g(t)=(Tc)(T_tA)\quad\text{almost periodic},\qquad
 \modu(g)\subseteq\modu(A).
\]
Since $c\notin c_0$, $g$ is a witness by Proposition~\ref{pr:code}.
For each $R>\un A$ use $S=0$ in Section~\ref{sub:uniformrad} and
fix the corresponding kernel $k$. Proposition~\ref{pr:band} gives
$g=L_Au+b$ with $u,u',b$ almost periodic and
\[
 \modu(b)\subseteq\modu(A,g)=\modu(A),\qquad
 \overline{\spb(b)}\subseteq\supp\widehat k\subseteq(-R,R).
\]
Moreover $b$ extends to an entire function of exponential type
strictly less than $R$. By \eqref{eq:bandshift} every bounded
solution $x$ for $g$ gives a bounded solution $x-u$ for $b$,
whereas any almost periodic solution $z$ for $b$ would give
an almost periodic solution $z+u$ for $g$. Thus $b$ is a witness.

Finally, \textup{(iii)} with $R=\un A+1$ gives \textup{(i)}.
\end{proof}

\section{The adjoint criterion and its consequences}\label{sec:adjoint}

\subsection{A common compact set of frequencies}\label{sub:common}

Fix a subspace $V\subseteq\R^N$, its orthogonal projection $P$ and
a symmetric open set $U\subseteq\R$. In
Proposition~\ref{pr:band} the kernel is fixed before $g$ is given.
Theorem~\ref{th:allbands} shows that allowing the compact set of
frequencies to depend on $g$ gives exactly the same admissible
pairs $(V,U)$. Its test involves all bounded adjoint solutions
on the hull. Such solutions need not be almost periodic, so we
use Fourier supports in the sense of distributions.

For a vector-valued tempered distribution $y$, let $\sigma(y)$ be
the union of the supports of the components of $\F y$. We use the bilinear pairing
$\langle\F y,\varphi\rangle=\langle y,\widehat\varphi\rangle$,
allowing complex Schwartz functions as tests and kernels. For any
open $U$,
\begin{equation}\label{eq:spectrumtest}
 \sigma(y)\cap U=\varnothing
 \quad\Longleftrightarrow\quad
 h*y=0\quad\text{whenever }\widehat h\in C_c^\infty(U).
\end{equation}
Indeed, if $\sigma(y)\cap U=\varnothing$, then for each Schwartz
test function $\psi$,
\[
 \langle\F(h*y),\psi\rangle
 =\langle\F y,\widehat h\,\psi\rangle=0,\qquad
 \widehat h\,\psi\in C_c^\infty(U).
\]
Here $\F(h*y)=\widehat h\,\F y$ by duality, since
$\int h(s)\widehat\psi(\,\cdot+s)\dd s=\widehat{\widehat h\,\psi}$
in the Schwartz space. Fourier inversion gives $h*y=0$. Conversely, for
$\varphi\in C_c^\infty(U)$ take $\widehat h\in C_c^\infty(U)$
equal to one near $\supp\varphi$. Then
\[
 \langle\F y,\varphi\rangle
 =\langle\widehat h\,\F y,\varphi\rangle
 =\langle\F(h*y),\varphi\rangle=0 .
\]
For almost periodic $y$, uniform approximation by trigonometric
polynomials gives
\[
 h*y\ \text{almost periodic},\qquad
 \widehat{h*y}(\xi)=\widehat h(\xi)\widehat y(\xi).
\]
By Bohr's uniqueness theorem these convolutions all vanish if and
only if
$U\cap\spb(y)=\varnothing$, since at any $\xi\in U$ one may choose
$\widehat h(\xi)=1$. The two closed sets $\sigma(y)$ and
$\overline{\spb(y)}$ therefore meet exactly the same open sets, so
\begin{equation}\label{eq:bohrsupport}
            \sigma(y)=\overline{\spb(y)}
            \qquad(y\ \text{almost periodic}).
\end{equation}

\roomfor{16\baselineskip}
\begin{theoremalph}\label{th:allbands}
Let $A$ be a real Bohr almost periodic matrix of order $N$,
$P$ the orthogonal projection onto a subspace $V$ of $\R^N$, and
$U\subseteq\R$ a symmetric open set, possibly empty.
Write $L_Au=u'-Au$. The following assertions are equivalent.
\begin{enumerate}
\item For each almost periodic $g:\R\to\R^N$ there are almost
periodic $u,u',b$ and a compact set $K_g\subseteq U$ such that
\[
 g=L_Au+b,\qquad Pb=b,\qquad \spb(b)\subseteq K_g .
\]
\item For every $B\in H_A$ and every nonzero bounded solution of
$y'=-B^Ty$,
\[
                         \sigma(Py)\cap U\ne\varnothing .
\]
\item There exist a compact set $K\subseteq U$ and a linear map
$g\mapsto(u,u',b)$, bounded in the uniform norm, such that
for every almost periodic $g$ the triple satisfies \textup{(i)}
with $K_g=K$ and
\[
                  \modu(u,u',b)\subseteq\modu(A,g).
\]
\item For each $g\in C_b(\R,\R^N)$ there are $u,u',b\in C_b$ such that
$g=L_Au+b$, $Pb=b$ and $\sigma(b)$ is a compact subset of $U$.
\end{enumerate}
When these assertions hold, a single bounded linear map
$C_b\to C_b\times C_b\times C_b$ and a single compact set
$K\subseteq U$ suffice in \textup{(iii)} and \textup{(iv)}.
If $A$ has no nonzero period, the four assertions are also
equivalent to \textup{(i)} restricted to those $g$ for which
$\modu(g)\subseteq\modu(A)$.
\end{theoremalph}

\begin{proof}
\Proofstep{A common kernel}
Assume \textup{(ii)}. We seek one real even Schwartz kernel $k$
such that $k*Py\ne0$ for every nonzero bounded adjoint solution
at every phase, with $\supp\widehat k$ compact in $U$. The inclusion
$\supp\widehat k\subseteq U$ alone does not ensure this.
For example, if $A=0$, $P=I$ and $U=(-1,1)$, every nonzero
adjoint solution is constant with Fourier support $\{0\}$.
Then \textup{(ii)} holds, but any such kernel with
$\widehat k(0)=0$ annihilates every constant solution.

One can see the failure of \eqref{eq:obsnew} directly. Choose
$\widehat k\in C_c^\infty(U)$ real, even and nonzero, vanishing
on $(-\delta,\delta)$ for some $\delta>0$. Take a real nonzero
Schwartz function $\phi$ with $\supp\widehat\phi\subseteq[-1,1]$
and a unit vector $v$. For $y_T(t)=T^{-1/2}\phi(t/T)v$,
\[
 \widehat y_T(\xi)=T^{1/2}\widehat\phi(T\xi)v,\qquad
 \|y_T\|_2=\|\phi\|_2,\qquad
 \|L_A^*y_T\|_2=T^{-1}\|\phi'\|_2 .
\]
For $T>1/\delta$, the supports of $\widehat y_T$ and $\widehat k$
are disjoint, so $Cy_T=0$. Letting $T\to\infty$ in
\eqref{eq:obsnew} would give $\|\phi\|_2=0$.

To choose a kernel that works at all phases, put
\[
 J_n=\{\xi\in[-n,n]:\operatorname{dist}(\xi,\R\setminus U)\ge 1/n\},
 \qquad \operatorname{dist}(\xi,\varnothing)=+\infty .
\]
These symmetric compact sets increase with $n$. For $\xi\in U$,
\[
 n>|\xi|,\quad 1/n<\operatorname{dist}(\xi,\R\setminus U)
     \quad\Longrightarrow\quad \xi\in\operatorname{int}J_n .
\]
Thus each compact subset of $U$ lies in $J_n$ for all large $n$.
Choose real cutoffs $\widehat k_n\in C_c^\infty(U)$ equal to one
near $J_n$. Averaging each with its reflection, we may take the
cutoffs even. Then $k_n$ is a real even Schwartz function. For $U=\varnothing$ take $k_n=0$.

Suppose that for infinitely many indices $n$ the kernel $k_n$
fails to satisfy Proposition~\ref{pr:band}\textup{(i)}.
For each such $n$, normalization and
simultaneous translation of the coefficient and solution give
\[
 B_n\in H_A,\qquad L_{B_n}^*y_n=0,\qquad k_n*Py_n=0,\qquad
 \un{y_n}=1,\qquad |y_n(0)|\ge\tfrac12 .
\]
Indeed, $k_n*P(T_sy_n)=T_s(k_n*Py_n)$ and $T_sB_n\in H_A$. We have
$\un{y_n'}\le\un A$. By compactness of $H_A$ and the
Arzel\`a--Ascoli theorem on successive compact intervals, we may
pass to a subsequence with $B_n\to B$ uniformly and $y_n\to y$
locally uniformly.
Passing to the limit yields
\[
 y(t)=y(0)-\int_0^t B(s)^Ty(s)\dd s,\qquad
 \tfrac12\le |y(0)|\le\un y\le 1 .
\]
Fix $\widehat h\in C_c^\infty(U)$. By compactness,
$\supp\widehat h\subseteq J_n$ for all sufficiently large $n$. Hence
\[
 \widehat h\,\widehat k_n=\widehat h,\qquad
 h*Py_n=(h*k_n)*Py_n=h*(k_n*Py_n)=0 .
\]
The integrand in the double integral is bounded by $|h(s)k_n(v)|$
for fixed $n$. To pass to the limit we use
$|h(s)Py_n(t-s)|\le |h(s)|$ uniformly in $n$. Dominated convergence
gives $h*Py=0$ for every such $h$, contrary to \textup{(ii)}
by \eqref{eq:spectrumtest}. Thus for each sufficiently large $n$, Proposition~\ref{pr:band}
gives \eqref{eq:obsnew} with $k=k_n$ and a constant independent
of the phase. Fixing one such $n$, we obtain
\textup{(iii)} and \textup{(iv)} with the same bounded linear map
and $K=\supp\widehat k_n$.

\Proofstep{An estimate independent of the forcing}
Since \textup{(iii)} implies \textup{(i)}, it remains to deduce
\textup{(ii)} from \textup{(i)} or \textup{(iv)}. Write $X$
for the corresponding space of forcings. In the aperiodic case
we also allow the restricted space in \textup{(i)}. All three are
Banach spaces in the uniform norm. Indeed, the almost periodic
functions form a closed subspace of $C_b$, and the additional
restriction on $g$ amounts to
$\widehat g(\xi)=0$ for $\xi\notin\modu(A)$, a family of closed
conditions since $|\widehat g(\xi)|\le\un g$.

For $g\in X$, choose $g=L_Au+b$ as in the hypothesis. By
\eqref{eq:bohrsupport} in case \textup{(i)} and directly in case
\textup{(iv)}, $\sigma(b)$ is a compact subset of $U$. Choose $n$
with $\sigma(b)\subseteq J_n$. Since $1-\widehat k_n$ vanishes on
a neighborhood of this support, we have
\[
 (1-\widehat k_n)\F b=0,\qquad k_n*b=b ,
\]
first in distributions and then pointwise by continuity. In particular
$b=0$ if $U=\varnothing$. For
$w\in C_c^1(\R,\R^N)$ set
\[
 Q_n(w)=\|L_A^*w\|_1+\|k_n*Pw\|_1 .
\]
Integration by parts, $Pb=b$ and evenness of $k_n$ give
\begin{align*}
 \int_\R w\cdot g
 &=\int_\R (L_A^*w)\cdot u+\int_\R Pw\cdot(k_n*b)\\
 &=\int_\R (L_A^*w)\cdot u+\int_\R(k_n*Pw)\cdot b,\\
 \left|\int_\R w\cdot g\right|
 &\le\max\{\un u,\un b\}\,Q_n(w).
\end{align*}
Fubini's theorem applies since the integral of the absolute value is
at most $\|w\|_1\|k_n\|_1\un b$.

Both $n$ and the bound may depend on $g$. For integers $n,p\ge1$ put
\[
 F_{n,p}=\left\{g\in X:
 \left|\int_\R w\cdot g\right|\le pQ_n(w)
       \quad\text{for every }w\in C_c^1(\R,\R^N)\right\}.
\]
For fixed $w$ the functional $g\mapsto\int_\R w\cdot g$ is continuous.
Thus each $F_{n,p}$ is closed, and the preceding estimate gives
$X=\bigcup_{n,p}F_{n,p}$. By Baire's theorem some $F_{n,p}$
contains a closed ball $\overline B_X(g_0,r)$ with $r>0$.
For $\un g\le1$ in $X$,
\[
 2r\left|\int_\R w\cdot g\right|
 =\left|\int_\R w\cdot(g_0+rg)-\int_\R w\cdot(g_0-rg)\right|
 \le 2pQ_n(w).
\]
We have fixed $n$ and the bound $p/r$ for the integral estimate.
For each of the three spaces $X$, we claim that
\[
 \sup_{\substack{g\in X\\ \un g\le1}}\left|\int_\R w\cdot g\right|
      =\|w\|_1.
\]
The inequality $\le$ follows from $|w\cdot g|\le|w|$.

For the reverse inequality, choose a compact interval $I$ with
$\supp w\subseteq\operatorname{int}I$. For each $\eta>0$ the function
\[
  f_\eta(t)=\frac{w(t)}{|w(t)|+\eta}\quad(t\in I)
\]
extends to a member $g_\eta$ of the unit ball of $X$. In $C_b$ use
the same formula on $\R$. For unrestricted almost periodic data we use periodic extension,
since $f_\eta$ vanishes at both endpoints. In the restricted case
the absence of nonzero periods makes $t\mapsto T_tA$ injective,
hence a homeomorphism of $I$ onto a compact subset of $H_A$. Extend
$T_tA\mapsto f_\eta(t)$ componentwise by Tietze's theorem to
$F\in C(H_A,\R^N)$. Lemma~\ref{le:module}\textup{(i)} gives
\[
 g_\eta(t)=\frac{F(T_tA)}{\max\{1,|F(T_tA)|\}}\in X,\qquad
 \un{g_\eta}\le1,\qquad g_\eta|_I=f_\eta .
\]
In all cases, $0\le w\cdot g_\eta\le |w|$. Dominated convergence
and the estimate on the unit ball give
\[
 \|w\|_1=\lim_{\eta\downarrow0}\int_\R\frac{|w|^2}{|w|+\eta}
 \le\sup_{\substack{g\in X\\ \un g\le1}}\left|\int_\R w\cdot g\right|
 \le (p/r)Q_n(w).
\]
For every $B\in H_A$ and every $w\in C_c^1(\R,\R^N)$ we obtain
\begin{equation}\label{eq:lone}
 \|w\|_1\le(p/r)\big(\|L_B^*w\|_1+\|k_n*Pw\|_1\big).
\end{equation}
Indeed, apply the estimate to $T_{-s}w$ and use
\[
 L_A^*T_{-s}w=T_{-s}L_{T_sA}^*w,\qquad
 k_n*PT_{-s}w=T_{-s}(k_n*Pw).
\]
For $B_j=T_{s_j}A\to B$ uniformly,
$\|(L_{B_j}^*-L_B^*)w\|_1\le\un{B_j-B}\|w\|_1\to0$.

\Proofstep{Necessity of the adjoint condition}
If \textup{(ii)} fails, choose $B\in H_A$ and a nonzero bounded
solution of $L_B^*y=0$ with $\sigma(Py)\cap U=\varnothing$. Then
$k_n*Py=0$ by \eqref{eq:spectrumtest}. Fix a smooth cutoff
$0\le\chi\le1$ supported in $[-2,2]$ and equal to one on $[-1,1]$.
For $T\ge1$ set $\chi_T(t)=\chi(t/T)$ and $w_T=\chi_Ty$. We have
\begin{align*}
 L_B^*w_T&=-\chi_T'y,\\
 (k_n*Pw_T)(t)
 &=\int_\R k_n(s)\big(\chi_T(t-s)-\chi_T(t)\big)Py(t-s)\dd s,\\
 \|T_{-s}\chi_T-\chi_T\|_1
 &=\left\|\int_0^s T_{-v}\chi_T'\dd v\right\|_1
 \le |s|\|\chi_T'\|_1=|s|\|\chi'\|_1 .
\end{align*}
Consequently, by Fubini's theorem,
\[
 \begin{aligned}
 \|L_B^*w_T\|_1&\le\|\chi'\|_1\un y,\\
 \|k_n*Pw_T\|_1&\le\un y\int_\R |k_n(s)|\,\|T_{-s}\chi_T-\chi_T\|_1\dd s\\
 &\le\un y\,\|\chi'\|_1\int_\R|s k_n(s)|\dd s .
 \end{aligned}
\]
To prove integrability we first apply \eqref{eq:lone} to $w_T$,
which gives
\[
 \int_{-T}^T|y|\le\|w_T\|_1
 \le(p/r)\un y\,\|\chi'\|_1
             \left(1+\int_\R|s k_n(s)|\dd s\right).
\]
The bound is independent of $T$, so monotone convergence on the
left gives $y\in L^1$. Since $|w_T-y|\le |y|$ and $w_T\to y$
pointwise, dominated convergence gives $\|w_T-y\|_1\to0$. Since
$k_n*Py=0$, Young's inequality gives
\[
 \|k_n*Pw_T\|_1
 =\|k_n*P(w_T-y)\|_1\le\|k_n\|_1\|w_T-y\|_1 .
\]
Now $\|\chi_T'y\|_1\le T^{-1}\un{\chi'}\|y\|_1$. Applying
\eqref{eq:lone} a second time yields
\[
 \|w_T\|_1\le(p/r)\left(
 \frac{\un{\chi'}}{T}\|y\|_1+\|k_n\|_1\|w_T-y\|_1\right)\to0 .
\]
Hence $\|y\|_1\le\|y-w_T\|_1+\|w_T\|_1\to0$, contradicting
the continuity of $y$ and $y\ne0$.
\end{proof}

For $U=\varnothing$, Theorem~\ref{th:allbands}\textup{(ii)} means
that no phase admits a nonzero bounded adjoint solution, and the
only possible correction is $b=0$. Since $H_A$ is compact and
minimal, the condition in this case is precisely noncriticality
of the adjoint flow in the Sacker--Sell dichotomy theorem
\cite{KN,SS}. For example, when $N=1$ and
$A=0$, the constant forcing $g=1$ has no bounded primitive.
For $A=1$ the only bounded adjoint solution is zero. In this case
\[
 u(t)=-\int_0^\infty e^{-s}g(t+s)\dd s
     =-e^t\int_t^\infty e^{-v}g(v)\dd v
\]
satisfies $u'-u=g$ for every $g\in C_b$. For almost periodic $g$,
the first formula and uniform approximation by trigonometric
polynomials give almost periodicity of $u$ and hence of $u'$.

\smallskip\noindent\emph{Why the test involves the whole hull.}
Take the scalar coefficient $a$ and the normalized positive
solution $\vp$ in the example following Corollary~\ref{co:scalar}.
With $\tau_n=2\pi 2^n$ we proved there that
\[
 0<\vp\le1,\qquad \vp(0)=1,\qquad
 \vp(\tau_n/3)\le e^{-3(n+1)/2},\qquad
 \vp(\tau_n)\ge e^{-2\pi}.
\]
Put $A=\operatorname{diag}(0,a)$, $V=\R e_1$ and $U=(-1,1)$.
At the original phase the adjoint solutions are
$(c_1,c_2/\vp)^T$. Boundedness forces $c_2=0$. Hence the
projection of every nonzero bounded adjoint solution has
Fourier support $\{0\}$ and passes the test at this phase.

Nevertheless $g=e_2$ admits no decomposition as in
Theorem~\ref{th:allbands}\textup{(i)}. Indeed, the second
component would give $u_2'-au_2=1$, whence
\[
 \tau_n\le\int_0^{\tau_n}\frac{\dd t}{\vp(t)}
 =\frac{u_2(\tau_n)}{\vp(\tau_n)}-u_2(0)
 \le (e^{2\pi}+1)\un{u_2},
\]
a contradiction. To locate a phase at which the test fails, put
$p=1/\vp$ and let $p$ attain its maximum on $[0,\tau_n]$ at $s_n$.
The bound $|(\log p)'|\le\un a$ and the two endpoint values give
\[
 \un a\,\min\{s_n,\tau_n-s_n\}
 \ge\log p(s_n)-2\pi\ge 3(n+1)/2-2\pi\longrightarrow\infty .
\]
Choose a subsequence such that $T_{s_n}a\to a_*$ uniformly.
For each fixed $t$, eventually $s_n+t\in[0,\tau_n]$, so
\[
 0<y_*(t):=\exp\left(-\int_0^t a_*(v)\dd v\right)
       =\lim_n\frac{p(s_n+t)}{p(s_n)}\le1 .
\]
At the phase $\operatorname{diag}(0,a_*)$, the adjoint solution
$y_* e_2$ is nonzero and bounded, but $P(y_*e_2)=0$.

\smallskip\noindent\emph{Why the frequency set is open.}
The implication from \textup{(ii)} to \textup{(i)} can fail for
a closed set. Let $N=1$, $A=0$, $P=I$ and $U=\{0\}$. All
nonzero adjoint solutions are constants and pass the test.
Consider the uniformly convergent series
\[
                  g(t)=\sum_{n\ge1}2^{-n}\sin(4^{-n}t).
\]
If $g=u'+b$ as in \textup{(i)}, then $b$ is constant by Bohr
uniqueness. Both $g$ and the derivative of the bounded function
$u$ have mean zero, so $b=0$. Integration by parts would give
\[
 \un u\ge|\widehat u(4^{-n})|
 =4^n|\widehat g(4^{-n})|=2^{n-1}
 \qquad(n\ge1),
\]
which is impossible.

\smallskip\noindent\emph{The restriction on periods.}
The hypothesis on periods in the last assertion of
Theorem~\ref{th:allbands} cannot be dropped.
Take
\[
 V=\{0\},\quad U=\varnothing,\qquad
 A=\begin{pmatrix}0&-1\\1&0\end{pmatrix}.
\]
Since $\modu(A)=\{0\}$, the restricted class consists of constant
functions $g$, and
$u=-A^{-1}g$ satisfies $L_Au=g$. For $g(t)=e^{tA}v$, $v\ne0$,
\[
 L_Au=g\quad\Longrightarrow\quad
 (e^{-tA}u)'=v,\qquad |u(t)|=|u(0)+tv|\to\infty
 \quad(|t|\to\infty).
\]
Here $-A^T=A$, so $y(t)=e^{tA}v$ is a nonzero bounded adjoint
solution with $Py=0$.

\subsection{Optimal radii and their stability}\label{sub:radii}

For $U=(-R,R)$ we can express the radius in terms of distances from
the origin to the projected Fourier supports. In fact,
\begin{equation}\label{eq:allrad}
 R_{\rm all}(A,V)=
 \sup_{\substack{B\in H_A,\ y'=-B^Ty\\0<\un y<\infty}}
              \operatorname{dist}(0,\sigma(Py)),
\end{equation}
where $\sup\varnothing=0$, $\sigma(0)=\varnothing$ and
$\operatorname{dist}(0,\varnothing)=+\infty$. Write $d$ for the
right-hand side. Since
\[
 \sigma(Py)\cap(-R,R)\ne\varnothing
 \quad\Longleftrightarrow\quad
 \operatorname{dist}(0,\sigma(Py))<R ,
\]
Theorem~\ref{th:allbands} shows that every $R>d$ is admissible and
no $0<R<d$ is. Taking the infimum gives \eqref{eq:allrad}, including
the cases $d=0$ and $d=+\infty$.

If at least one phase admits a nonzero bounded adjoint solution,
the supremum is attained. For $d=0$ every such solution attains it.
If $0<d<\infty$ and $(-d,d)$ were admissible,
Theorem~\ref{th:allbands}\textup{(iii)} would give
\[
 K\subseteq(-r,r)\subseteq(-d,d),\qquad
 R_{\rm all}(A,V)\le r<d
\]
for some $r>0$, a contradiction. Thus \textup{(ii)} fails for
$(-d,d)$. Some projected support is therefore at distance at least
$d$ from zero, hence at distance exactly $d$. If $d=+\infty$, \textup{(ii)} fails for $U=\R$,
since a common compact set would give a finite radius. Some nonzero
bounded adjoint solution then satisfies $\sigma(Py)=\varnothing$,
equivalently $Py=0$ by Fourier inversion. In particular, if
$0<d<\infty$, the admissible radii form the open interval $(d,\infty)$.

A single cutoff also works for nearby coefficients and projections.

\begin{Proposition}[Stability of the adjoint criterion]\label{pr:adjstable}
Suppose $(A,V,U)$ satisfies Theorem~\ref{th:allbands}\textup{(ii)}.
There is a compact $K\subseteq U$ for which \textup{(iii)} holds
for all real almost periodic $\widetilde A$ and subspaces
$\widetilde V$ with $(\widetilde A,\widetilde P)$ sufficiently close
to $(A,P)$. Here $\widetilde P$ is the orthogonal projection onto
$\widetilde V$, and we use the uniform and operator norms, respectively.
Consequently, for every $A,V$,
\[
 \limsup_{\substack{\widetilde A\to A\\\widetilde P\to P}}
 R_{\rm all}(\widetilde A,\widetilde V)\le R_{\rm all}(A,V).
\]
\end{Proposition}

\begin{proof}
Fix $k$ from the proof of Theorem~\ref{th:allbands} and the constant
$c$ in \eqref{eq:obsnew}. Set
\[
 K=\supp\widehat k,\qquad
 \delta=\un{\widetilde A-A}+\|k\|_1\|\widetilde P-P\|<1/c .
\]
Given $\widetilde B\in H_{\widetilde A}$, choose $s_j$ with
$T_{s_j}\widetilde A\to\widetilde B$. Compactness of $H_A$ gives
$T_{s_j}A\to B\in H_A$ along a subsequence. Both limits are uniform,
so
\[
 \un{\widetilde B-B}
 =\lim_j\un{T_{s_j}(\widetilde A-A)}=\un{\widetilde A-A}.
\]
For $y\in H^1$, Young's inequality gives
\begin{align*}
 \|(L_B^*-L_{\widetilde B}^*)y\|_2
 &\le\un{\widetilde A-A}\|y\|_2,\\
 \|k*((P-\widetilde P)y)\|_2
 &\le\|k\|_1\|P-\widetilde P\|\|y\|_2 .
\end{align*}
Inserting these bounds into \eqref{eq:obsnew} yields
\begin{align*}
 \|y\|_{H^1}
 &\le c\big(\|L_{\widetilde B}^*y\|_2+\|k*(\widetilde P y)\|_2\big)
       +c\delta\|y\|_{H^1},\\
 \|y\|_{H^1}
 &\le\frac{c}{1-c\delta}
       \big(\|L_{\widetilde B}^*y\|_2+\|k*(\widetilde P y)\|_2\big).
\end{align*}
The constant is independent of $\widetilde B$. Thus
Proposition~\ref{pr:band} applies with the same $k$, including the
choice $k=0$ when $U=\varnothing$.

For $R_{\rm all}(A,V)<R<\infty$ take $U=(-R,R)$, which satisfies
\textup{(ii)} by \eqref{eq:allrad}. Choose $0<r<R$ with
$K\subseteq(-r,r)$. Throughout the resulting neighborhood,
\[
                     R_{\rm all}(\widetilde A,\widetilde V)\le r<R.
\]
Taking the upper limit and then letting $R\downarrow R_{\rm all}(A,V)$
proves the assertion. At $R_{\rm all}(A,V)=+\infty$ the inequality
holds automatically.
\end{proof}

Continuity can fail even for constant matrices. Let $A$ be the
generator of the planar rotation group considered above and take
$V=\R^2$. Every nonzero adjoint solution has the form $y(t)=v\cos t+Av\sin t$,
so $\sigma(y)=\{-1,1\}$. Thus
\[
 R_{\rm all}(A,\R^2)=1=\un A ,
\]
which proves sharpness in \eqref{eq:sharpbound} for $R_{\rm all}$.
Since $e^{tA}$ is orthogonal, $\FH$ holds and
there is no witness for this matrix. For matrices admitting a
witness, Proposition~\ref{pr:sharpradius} below gives
$R_*(A)/\un A$ arbitrarily close to one.
Returning to the constant rotation, for $\tau\ne0$ we have
\[
 y'=-(A+\tau I)^Ty
 \quad\Longrightarrow\quad
 y(t)=e^{-\tau t}e^{tA}v,\qquad |y(t)|=e^{-\tau t}|v|.
\]
Only the zero solution is bounded on $\R$. Hence
$R_{\rm all}(A+\tau I,\R^2)=0$ by \eqref{eq:allrad}.

Suppose $\Sd$ holds. To compare the two radii, take a witness $g$ on
$H_A$ as in the proof of Theorem~\ref{th:main}. If $R_{\rm all}(A,V)<\infty$,
for each $R>R_{\rm all}(A,V)$ Theorem~\ref{th:allbands}\textup{(iii)}
gives
\[
 g=L_Au+b,\quad Pb=b,\quad
 \overline{\spb(b)}\subseteq(-R,R),\quad
 \modu(b)\subseteq\modu(A,g)=\modu(A).
\]
We have $L_Ax=g$ if and only if $L_A(x-u)=b$. Since $u$ is almost
periodic, $b$ is again a witness. Taking the infimum in $R$ and using
\eqref{eq:sharpbound}, we obtain
\begin{equation}\label{eq:radiicompare}
 R(A,V)\le R_{\rm all}(A,V),\qquad
 R_*(A)\le R_{\rm all}(A,\R^N)\le\un A .
\end{equation}
The first inequality also holds if $R_{\rm all}(A,V)=+\infty$.

For $N=1$ every nonzero bounded adjoint solution has constant
sign. Its Fourier support must therefore contain zero. This
determines the radius for reduction of all forcings, even when
there is no witness.

\begin{Proposition}\label{re:scalarband}
For every real almost periodic scalar coefficient $a$,
$R_{\rm all}(a,\R)=0$. Suppose in addition that $\Sd$ holds.
Then $R_*(a)=0$. For every $R>0$ one can choose a witness $b$
that extends to an entire function of exponential type less than $R$
and satisfies $\modu(b)\subseteq\modu(a)$ and
$\overline{\spb(b)}\subseteq(-R,R)$.
No constant is a witness.
\end{Proposition}

\begin{proof}
Fix $a_*\in H_a$ and a nonzero bounded solution $y$ of $y'=-a_*y$.
By uniqueness, either $y>0$ or $y<0$ on $\R$. For $\delta>0$ take
a nonzero Schwartz function $h$ with
$\supp\F h\subseteq(-\delta/2,\delta/2)$. Since
\[
 \F(|h|^2)=(2\pi)^{-1}(\F h)*(\F\overline h),\qquad
 \supp\F(|h|^2)\subseteq(-\delta,\delta),
\]
the assumption $\sigma(y)\cap(-\delta,\delta)=\varnothing$ would imply by
\eqref{eq:spectrumtest} that
\[
 0=(|h|^2*y)(0)=\int_\R |h(-s)|^2y(s)\dd s\ne0 .
\]
By closedness, $0\in\sigma(y)$. Formula~\eqref{eq:allrad} now gives
$R_{\rm all}(a,\R)=0$. If no phase admits such a $y$, the same
conclusion follows from the convention for the empty supremum.

Under $\Sd$, the proof of \eqref{eq:radiicompare} gives
$R_*(a)=0$ and a witness on $H_a$ for each $R>0$.
Indeed, in Theorem~\ref{th:allbands} take $U=(-R,R)$ and $P=I$.
The kernel chosen there has $\supp\widehat k\subseteq(-R,R)$, so
Proposition~\ref{pr:band} also gives an entire extension of
exponential type less than $R$.

A forcing with spectrum in $\{0\}$ is constant by Bohr uniqueness.
The zero forcing admits $x=0$, and changing $x$ to $-x$ reverses
the sign of the forcing. It remains to exclude $c>0$.

Choose $a_*$ and a nonzero bounded solution $\vp$ as in $\Sd$.
Replacing $\vp$ by $-\vp$ if necessary, we have $\vp>0$ on $\R$.
To compute the mean, first note that for $\lambda\ne0$,
\[
 \left|\frac1t\int_0^t e^{i\lambda s}\dd s\right|
 =\left|\frac{e^{i\lambda t}-1}{i\lambda t}\right|
 \le\frac{2}{|\lambda t|}\longrightarrow0\qquad(|t|\to\infty).
\]
Each averaging operator has norm one on the space of bounded
continuous functions. Bohr approximation therefore gives
\[
 M=\lim_{t\to+\infty}\frac1t\int_0^t a_*(s)\dd s
  =\lim_{t\to-\infty}\frac1t\int_0^t a_*(s)\dd s=\widehat{a_*}(0).
\]
Since
\[
 \int_0^t a_*(s)\dd s=\log\frac{\vp(t)}{\vp(0)}
 \le\log\frac{\un\vp}{\vp(0)},
\]
division by $t$ gives $M\le0$ as $t\to+\infty$ and $M\ge0$ as
$t\to-\infty$. Thus $M=0$.

If $x'=ax+c$ had a bounded solution, Lemma~\ref{le:min} on $H_a$
would give a bounded solution $x$ of $x'=a_*x+c$. For $t>0$,
\[
 \frac{x(t)}{\vp(t)}
 =\frac{x(0)}{\vp(0)}+c\int_0^t\frac{\dd s}{\vp(s)}
 \ge\frac{x(0)}{\vp(0)}+\frac{ct}{\un\vp}.
\]
Hence $x(t)>0$ for $t\ge t_0$ with $t_0$ sufficiently large.
Integrating $(\log x)'=a_*+c/x$ gives
\[
 \frac{\log x(t)}{t}\ge
 \frac{\log x(t_0)}{t}+\frac1t\int_{t_0}^t a_*(s)\dd s
 +\frac{c}{\un x}\left(1-\frac{t_0}t\right).
\]
Boundedness of $x$ and $M=0$ now imply
\[
 0\ge\limsup_{t\to\infty}\frac{\log x(t)}t
 \ge\liminf_{t\to\infty}\frac{\log x(t)}t
 \ge\frac{c}{\un x}>0 ,
\]
a contradiction.
\end{proof}

\begin{proof}[Proof of Corollary~\ref{co:answer}]
For $N=1$, Corollary~\ref{co:scalar} gives $\wh\Rightarrow\Sd$.
Theorem~\ref{th:main} gives a witness, and
Proposition~\ref{re:scalarband} gives the assertion for all $R>0$
and excludes constants.

For $N=2$ take $A_2$ as in \eqref{eq:planar} with $a$ given by
\eqref{eq:dyad}. The series defining $a$ gives an entire
limit-periodic matrix. By the estimate after \eqref{eq:dyadF},
$\int_\R p\le\pi+\pi/(e-2)$. Thus the solution
\[
        z(t)=\left(\int_{-\infty}^t p(s)\dd s,\,p(t)\right)^T
\]
is bounded and nonzero. Both components tend to zero as
$t\to-\infty$, so $\wh$ holds. Proposition~\ref{ex:planar} with
$h=1$ and $c=0$ rules out $\Sd$ at every phase. By Theorem~\ref{th:main}, no almost periodic
forcing can be a witness for $A_2$.

For $N>2$ set $A_N=A_2\oplus(-I_{N-2})$. This matrix is again
entire and limit-periodic. Translation and uniform
limits preserve the constant block, so
$H_{A_N}=\{B\oplus(-I_{N-2}):B\in H_{A_2}\}$. At every phase
\[
 w'=-w,\quad \un w<\infty
       \quad\Longrightarrow\quad w(t)=e^{-t}w(0)\equiv0 .
\]
The bounded homogeneous solutions are exactly $(z,0)$ with $z$
bounded at the corresponding planar phase. Since $|(z,0)|=|z|$,
$\wh$ holds and $\Sd$ fails. Theorem~\ref{th:main} excludes every
witness.
\end{proof}

The first inequality in \eqref{eq:radiicompare} can be strict even
for a line in $\R^3$. Take a real almost periodic scalar coefficient
$a$ satisfying $\Sd$. We may use \eqref{eq:dyad}, since the
corresponding solution $p$ in \eqref{eq:dyadF} tends to zero at both
ends of the line. Fix $\beta>0$ and put
\[
 D=\begin{pmatrix}0&-1\\1&0\end{pmatrix},\qquad
 A(t)=a(t)\oplus\beta D,\qquad
 e=(1,0)^T,\qquad v=(1,e)\in\R\oplus\R^2,\qquad V=\R v .
\]
Since $H_A=\{a_*\oplus\beta D:a_*\in H_a\}$, adjoining two zero
coordinates to the scalar solution in $\Sd$ gives $\Sd$ for $A$. We
claim that
\begin{equation}\label{eq:linegap}
                R(A,V)=0<\beta=R_{\rm all}(A,V).
\end{equation}

For $0<r<\beta$, Proposition~\ref{re:scalarband} gives a scalar
witness $h$ for $a$ with
\[
 \modu(h)\subseteq\modu(a)=\modu(A),\qquad
 \sigma(h)=\overline{\spb(h)}\subseteq(-r,r).
\]
Choose a real even $\rho\in C_c^\infty((-\beta,\beta))$ equal to
one near $[-r,r]$. Since $\det(i\xi I-\beta D)=\beta^2-\xi^2$,
we may define a vector kernel $k$ by
\[
 \widehat k(\xi)=
 \begin{cases}
   \rho(\xi)(i\xi I-\beta D)^{-1}e,& |\xi|<\beta,\\
   0,&|\xi|\ge\beta .
 \end{cases}
\]
The function $\widehat k$ is smooth with compact support and
satisfies $\widehat k(-\xi)=\overline{\widehat k(\xi)}$. Thus $k$ is
a real Schwartz kernel. The function $z=k*h$ is almost periodic and
satisfies
\[
 z'-\beta Dz=(k'-\beta Dk)*h,\qquad
 \F(z'-\beta Dz)=\rho e\,\F h=e\,\F h .
\]
The last equality uses $\rho=1$ on a neighborhood of $\sigma(h)$.
Thus $z'=\beta Dz+eh$. If $x'=ax+h$ with $x$ bounded, then
$(x,z)$ is a bounded solution for the forcing $hv$. An almost
periodic solution would have an almost periodic first coordinate,
contrary to the choice of $h$. Hence $hv$ is a witness on $H_A$
with values in $V$ and frequencies in $(-r,r)$. Letting $r\downarrow0$
gives $R(A,V)=0$.

Every $B\in H_A$ has the form $a_*\oplus\beta D$ with $a_*\in H_a$.
For a nonzero bounded adjoint solution $y=(q,w)$ we have
\[
 q'=-a_*q,\qquad w(t)=e^{\beta tD}w(0),\qquad
 Py=\tfrac12(q+e\cdot w)v .
\]
If $q\ne0$, the sign argument in Proposition~\ref{re:scalarband}
gives $0\in\sigma(q)$. The Fourier transform of $e\cdot w$ vanishes
on $(-\beta,\beta)$, so $0\in\sigma(Py)$. If $q=0$, write
$w(0)=(w_1,w_2)^T\ne0$. Then
\[
 e\cdot w(t)=w_1\cos(\beta t)-w_2\sin(\beta t),\qquad
 \sigma(Py)=\{-\beta,\beta\}.
\]
Such a solution exists at every phase. Formula~\eqref{eq:allrad}
now gives \eqref{eq:linegap}.

\subsection{Distance to the almost periodic functions}\label{sub:distance}

Let $\mathcal P\subseteq C_b(\R,\R^N)$ be the closed subspace of almost
periodic functions. Since $u\in\mathcal P$ in the reduction $g=L_Au+b$,
$\operatorname{dist}(x-u,\mathcal P)=\operatorname{dist}(x,\mathcal P)$.
For the forcings obtained by reducing those of
Proposition~\ref{pr:code}, we choose bounded solutions linearly
so as to minimize this distance. Brackets denote classes in
$C_b/\mathcal P$ or $\ell^\infty/c_0$.

\roomfor{19\baselineskip}
\begin{Corollary}\label{co:smallinputs}
Let $A$ be a real Bohr almost periodic matrix of order $N$, $V$ a
subspace of $\R^N$ and $U\subseteq\R$ a symmetric open set.
Let $P$ be the orthogonal projection onto $V$. Assume
$\Sd$ and the adjoint condition of Theorem~\ref{th:allbands}\textup{(ii)}
for $(A,V,U)$.
There are a compact set $K\subseteq U$ and bounded linear maps
$c\mapsto b_c$, $c\mapsto x_c$ from $\ell^\infty(\N,\R)$ to $C_b$
such that for every $c\in\ell^\infty(\N,\R)$ the function $b_c$
is almost periodic and
\[
 Pb_c=b_c,\qquad \sigma(b_c)\subseteq K,\qquad
 \modu(b_c)\subseteq\modu(A),\qquad L_Ax_c=b_c .
\]
The map $c\mapsto b_c$ is compact. Moreover,
\begin{equation}\label{eq:distance}
 \min_{\substack{x\in C_b\\L_Ax=b_c}}\operatorname{dist}(x,\mathcal P)
 =\operatorname{dist}(x_c,\mathcal P)=\limsup_{n\to\infty}|c_n|.
\end{equation}
For this choice of solutions, $J[c]=[x_c]$ defines a linear
isometry of $\ell^\infty/c_0$ into $C_b/\mathcal P$. There is
a linear contraction
$Q:C_b/\mathcal P\to\ell^\infty/c_0$ with
\[
 Q[x]=[c]\qquad\text{for every bounded solution of }L_Ax=b_c .
\]
Thus $JQ$ is a projection of norm one onto the range of $J$.
The same $J$ and $Q$ work for all pairs $(V,U)$ satisfying the
adjoint condition.
\end{Corollary}

\begin{proof}
Use $U_c,Tc$ from \eqref{eq:series} and set $h_c(t)=(Tc)(T_tA)$.
Restriction to the dense orbit is isometric. Thus $c\mapsto h_c$
is compact by Proposition~\ref{pr:code}, and
$\modu(h_c)\subseteq\modu(A)$ by Lemma~\ref{le:module}\textup{(i)}.
Apply Theorem~\ref{th:allbands}\textup{(iii)} to obtain
\[
 h_c=L_Au_c+b_c,\qquad Pb_c=b_c,\qquad
 \sigma(b_c)=\overline{\spb(b_c)}\subseteq K,\qquad
 \modu(b_c)\subseteq\modu(A,h_c)=\modu(A).
\]
The map $h_c\mapsto(u_c,b_c)$ is bounded and linear, so $c\mapsto b_c$
is compact. Although $U_c$ need not be continuous on $H_A$, the
orbit equation in the proof of Proposition~\ref{pr:code} yields
\[
 \frac{\mathrm d}{\mathrm dt}U_c(T_tA)
      =A(t)U_c(T_tA)+h_c(t),\qquad
 \sup_t|U_c(T_tA)|\le 2\un c .
\]
Subtracting the almost periodic correction gives a bounded classical
solution
\[
 x_c(t)=U_c(T_tA)-u_c(t),\qquad
 L_Ax_c=h_c-L_Au_c=b_c,\qquad
 \un{x_c}\le2\un c+\un{u_c}.
\]
Linearity follows from pointwise absolute convergence in
\eqref{eq:series} and linearity of $c\mapsto u_c$.

For $c^{(m)}=(c_1,\ldots,c_m,0,\ldots)$, $U_{c^{(m)}}$ is continuous
on $H_A$. Hence $t\mapsto U_{c^{(m)}}(T_tA)-u_c(t)$ belongs to
$\mathcal P$. Applying \eqref{eq:tail} with first index $m+1$ and
letting the upper index tend to infinity gives
\begin{align*}
 \operatorname{dist}(x_c,\mathcal P)
 &\le\sup_{t\in\R}|U_c(T_tA)-U_{c^{(m)}}(T_tA)|\\
 &\le\left(1+\sum_{i>m}2^{-i}\right)\sup_{n>m}|c_n|
 =(1+2^{-m})\sup_{n>m}|c_n|.
\end{align*}
Letting $m\to\infty$ gives the upper bound in \eqref{eq:distance}.
If $c\in c_0$, then $x_c\in\mathcal P$ since $\mathcal P$ is closed. Hence
$J[c]=[x_c]=[\,t\mapsto U_c(T_tA)\,]$ is well defined and
independent of $(V,U)$.

For the lower bound we must treat every bounded solution, and
the almost periodic functions used to approximate it may have
frequencies outside $\modu(A)$. We first average out these
frequencies on a joint hull.
For each real scalar trigonometric polynomial $f$ put
\[
 G_f(B)=\sum_{\lambda\in\spb(f)\cap\modu(A)}
       \widehat f(\lambda)\chi_\lambda(B),\qquad B\in H_A ,
\]
where $\chi_\lambda(T_tA)=e^{i\lambda t}$ as in the proof of
Lemma~\ref{le:module}\textup{(i)}. Conjugate symmetry makes $G_f$ real.

To estimate $\un{G_f}$, write $\pi:H_{(A,f)}\to H_A$ for the
projection and $m$ for normalized Haar measure on $\ker\pi$.
For $\lambda\in\spb(f)$ let $\gamma_\lambda$ be the character of
$H_{(A,f)}$ representing $e^{i\lambda t}$. Then
\[
 \gamma_\lambda|_{\ker\pi}=1
 \quad\Longleftrightarrow\quad \lambda\in\modu(A).
\]
Indeed, a character trivial on $\ker\pi$ descends to a continuous
function on $H_A$ since $\pi$ is a continuous surjection from a
compact space onto a Hausdorff space. Lemma~\ref{le:module}\textup{(i)}
then gives $\lambda\in\modu(A)$. Conversely, for such $\lambda$,
$\gamma_\lambda=\chi_\lambda\circ\pi$ by density.
If $\gamma_\lambda(a)\ne1$ for some $a\in\ker\pi$, then
\[
 \int_{\ker\pi}\gamma_\lambda\dd m
 =\int_{\ker\pi}\gamma_\lambda(a+\ell)\dd m(\ell)
 =\gamma_\lambda(a)\int_{\ker\pi}\gamma_\lambda\dd m ,
\]
so the integral vanishes. For $Y(B,f_*)=f_*(0)$, equality on the
dense orbit gives $Y=\sum_{\lambda\in\spb(f)}\widehat f(\lambda)
\gamma_\lambda$. Integrating this finite sum yields
\[
 G_f(\pi(k))=\int_{\ker\pi}Y(k+\ell)\dd m(\ell),\qquad
 |G_f(\pi(k))|\le\un f\qquad(k\in H_{(A,f)}).
\]
Since $\pi$ is onto and the coefficient formula is linear,
$\un{G_f-G_g}\le\un{f-g}$ for all such polynomials.
By Bohr approximation, $f\mapsto G_f$ extends to a linear
contraction from the space of real almost periodic functions to
$C(H_A,\R)$.

For the phase $\eta$ in \eqref{eq:norm} define $\Lambda f=G_f(\eta)$.
Since $\widehat{T_sf}(\lambda)=e^{i\lambda s}\widehat f(\lambda)$,
we have $\Lambda(T_sf)=G_f(\eta\cdot s)$ first for polynomials
and then by continuity.
If $f(t)=F(T_tA)$ for $F\in C(H_A,\R)$, its Bohr approximants may
be taken with frequencies in $\modu(A)$ by Lemma~\ref{le:module}\textup{(i)}.
For each such polynomial $p$, $G_p(T_tA)=p(t)$. Uniform approximation
and density yield $G_f=F$. In particular, $\Lambda 1=1$ and
$\|\Lambda\|=1$.

By the Hahn--Banach theorem we may extend $\Lambda$ to $C_b(\R,\R)$
without increasing its norm.
Since $\Lambda 1=1$ and $\|\Lambda\|=1$, for $0\le h\in C_b(\R,\R)$
we have
\[
 \Lambda h=\un h-\Lambda(\un h\,1-h)
 \ge\un h-\big\|\un h\,1-h\big\|_\infty\ge0 .
\]
For $f(t)=F(T_tA)$ as above and $w\in C_b(\R,\R)$,
\[
 -\un w\,|f-F(\eta)|\le(f-F(\eta))w\le\un w\,|f-F(\eta)|.
\]
Positivity and evaluation at $\eta$ give
\[
 |\Lambda(fw)-F(\eta)\Lambda w|
 \le\un w\,\Lambda(|f-F(\eta)|)
 =\un w\,|F(\eta)-F(\eta)|=0 .
\]
Applying $\Lambda$ componentwise still gives a contraction, since
\[
 |\Lambda w|=\sup_{|e|=1}|\Lambda(e\cdot w)|
 \le\sup_{|e|=1}\un{e\cdot w}\le\un w .
\]

For $x\in C_b$ put $W_x(s)=\Lambda(T_sx)$. Then
$\sup_s|W_x(s)|\le\un x$, even if $s\mapsto T_sx$ is not norm
continuous. With $s_n,t_n,v$ from Lemma~\ref{le:blocks}, put
\[
 (\mathcal Qx)_n=\tfrac12 v\cdot\big(W_x(s_n)-W_x(t_n)\big),\qquad
 |(\mathcal Qx)_n|\le\tfrac12\big(|W_x(s_n)|+|W_x(t_n)|\big)\le\un x .
\]
For $f\in\mathcal P$, take $G_f$ componentwise. Since
$p_n,q_n\to\om_*$, we have
$W_f(s_n)-W_f(t_n)=G_f(p_n)-G_f(q_n)\to0$.
Thus $\mathcal Q(\mathcal P)\subseteq c_0$. The induced map
$Q[x]=[\mathcal Qx]$ is independent of $(V,U)$ and satisfies
\[
 \|Q[x]\|=\inf_{a\in c_0}\un{\mathcal Qx-a}
 \le\inf_{f\in\mathcal P}\un{\mathcal Q(x-f)}
 \le\inf_{f\in\mathcal P}\un{x-f}=\|[x]\|.
\]

Suppose $L_Ax=b_c$ and $x$ is bounded. Setting $w=x+u_c$, we have
$[w]=[x]$ and $w'=Aw+h_c$. For $r\in\R$ we have
\[
 \un{T_rw-w}\le |r|\un{w'},\qquad
 \un{T_rw'-w'}\le\un A\,\un{T_rw-w}+
             \un w\,\un{T_rA-A}+\un{T_rh_c-h_c}.
\]
Uniform continuity of $A$ and $h_c$ makes the last bound tend to
zero as $r\to0$. Thus, uniformly in $s\in\R$,
\[
 \left\|\frac{T_{s+h}w-T_sw}{h}-T_sw'\right\|_\infty
 \le\sup_{|r|\le|h|}\un{T_r w'-w'}\longrightarrow0\qquad(h\to0).
\]
Since $(T_sA)(t)=(T_tA)(s)$ and $(T_sh_c)(t)=(Tc)((T_tA)\cdot s)$,
the product identity for $\Lambda$ applies entry by entry. It gives
\[
 W_w'(s)=\Lambda(T_sw')
 =\Lambda((T_sA)(T_sw))+\Lambda(T_sh_c)
 =\eta(s)W_w(s)+(Tc)(\eta\cdot s).
\]
Consequently $z(s)=U_c(\eta\cdot s)-W_w(s)$ is a bounded homogeneous
solution at $\eta$. Write $z=\sum_{i=1}^d a_i z_i$ in the basis used in
\eqref{eq:probes}, with the empty sum for $d=0$. Both subsequences give the same limit $\sum_i a_i w_i$
for $z$. Applying \eqref{eq:read} with $x=W_w$ and using $|v|=1$ gives
\[
 (\mathcal Qw)_n-c_n
 =\tfrac12v\cdot\big(W_w(s_n)-W_w(t_n)-2c_nv\big)
 =-\tfrac12v\cdot\big(z(s_n)-z(t_n)\big)\longrightarrow0 .
\]
Thus $Q[x]=Q[w]=[c]$ for every bounded solution of $L_Ax=b_c$.
In particular $QJ[c]=[c]$.

For $a\in c_0$,
\[
 \limsup_n|c_n|=\limsup_n|c_n-a_n|\le\un{c-a},\qquad
 \inf_m\un{c-c^{(m)}}=\limsup_n|c_n|.
\]
Since $c^{(m)}\in c_0$, taking infima gives
$\|[c]\|=\limsup_n|c_n|$. Hence
\[
 \operatorname{dist}(x,\mathcal P)=\|[x]\|
 \ge\|Q[x]\|=\|[c]\|=\limsup_n|c_n|.
\]
Together with the upper bound this proves \eqref{eq:distance} and
the isometry of $J$. Since $QJ=I$, we have $(JQ)^2=JQ$,
$(JQ)J=J$ and $\|JQ\|\le\|J\|\|Q\|\le1$. The unit vector
$J[(1,1,\ldots)]$ is fixed, so $\|JQ\|=1$.
\end{proof}

The identity $Q[x]=[c]$ does not imply $[x]=[x_c]$ for every
bounded solution. For example, take $A=a$ from \eqref{eq:dyad},
$V=\R$ and $U=(-1,1)$. The function $p$ in \eqref{eq:dyadF}
tends to zero at both ends, so $\Sd$ holds. The adjoint condition
follows from Proposition~\ref{re:scalarband} and
\eqref{eq:allrad}. For $c=0$, linearity gives $b_0=x_0=0$.
Yet $p$ also solves $L_a x=0$ and $[p]\ne[0]$. Indeed, if $p$
were almost periodic, some $\tau_j\to+\infty$ would satisfy
$p(\tau_j)\to p(0)=1$, whereas $p(\tau_j)\to0$.

Fix $(V,U)$ as in Corollary~\ref{co:smallinputs}. For each
$m\ge1$ take the sequence $c$ with $c_n=\mathbf 1_{\{n>m\}}$.
Its truncation $c^{(m)}$ vanishes. Thus
Proposition~\ref{pr:code}, \eqref{eq:tail} and boundedness of
$h_c\mapsto(u_c,b_c)$ give, uniformly in $m$,
\[
 \un{h_c}\le2^{-m},\qquad
 \max\{\un{u_c},\un{b_c}\}\le C2^{-m},\qquad
 \un{x_c}\le 1+(1+C)2^{-m}.
\]
Thus $b_c\to0$ uniformly with $\sigma(b_c)\subseteq K$, while
the minimum in \eqref{eq:distance} remains equal to one.

\clearpage
\part{Prescribing the two radii and the forcing frequencies}\label{part:realization}

\section{Prescribed radii and common witnesses}\label{sec:examples}

For a single line, every pair $0\le r<s$ occurs in the plane
(Theorem~\ref{th:planar}). In dimension four we keep the matrix fixed,
vary the line and prescribe the open sets of frequencies in which
one scalar forcing works on all the lines. Both constructions
require a solvability estimate valid at the two endpoints of a
frequency interval.

For the upper bound on $R_{\rm all}$ we use the uniform estimate
from Theorem~\ref{th:allbands}. For a lower bound we use a
nonzero almost periodic adjoint solution at the original phase.
If its projection has no frequencies in the prescribed open set,
the solution itself is a forcing that admits no such reduction. By \eqref{eq:bohrsupport},
$\sigma(b)=\overline{\spb(b)}$ for an almost periodic $b$.
We write $K\Subset U$ if $\overline K$ is compact and contained in $U$.

\begin{Corollary}\label{pr:reduce}
Let $B$ be a real almost periodic matrix of order $N$,
$P$ the orthogonal projection onto a subspace $V$ of $\R^N$ and
$U$ a symmetric open subset of $\R$, possibly empty.
\begin{enumerate}
\item Assume that for every $B_*\in H_B$ and every nonzero bounded solution
of $y'=-B_*^Ty$ one has $\sigma(Py)\cap U\ne\varnothing$.
There exist a compact set $K\subseteq U$ and a constant $C>0$,
depending only on $B,P,U$, such that every almost periodic
$g:\R\to\R^N$ admits a decomposition
\begin{equation}\label{eq:cut}
 g=L_Bu+b,\qquad Pb=b,\qquad \sigma(b)\subseteq K,\qquad
 \un u+\un{u'}+\un b\le C\un g ,
\end{equation}
where $u,u',b$ are almost periodic with modules contained in
$\modu(B,g)$.

\item If $y'=-B^Ty$
has a nonzero real \emph{almost periodic} solution $y$ with
$\sigma(Py)\cap U=\varnothing$, then $g=y$ cannot be written as
$L_Bu+b$ with $u,u',b$ almost periodic, $Pb=b$ and $\sigma(b)\subseteq U$.
\end{enumerate}
\end{Corollary}

\begin{proof}
Part \textup{(i)} follows from Theorem~\ref{th:allbands}\textup{(ii)}--\textup{(iii)}
and \eqref{eq:bohrsupport}, with $C$ the sum of the three operator
norms. In \textup{(ii)} the almost periodicity of $y$ permits us
to take $g=y$. Suppose $y=L_Bu+b$ as stated and let
$\mathfrak m$ denote the Bohr mean.
Since $y'=-B^Ty$ and $y\cdot u$ is bounded,
\[
 \mathfrak m(y\cdot L_Bu)
 =\lim_{T\to\infty}\frac{(y\cdot u)(T)-(y\cdot u)(-T)}{2T}=0 .
\]
Take trigonometric polynomials $p_n\to b$ uniformly with
$\spb(p_n)\subseteq\spb(b)$. For $\xi\in\spb(p_n)$ we have
$-\xi\in U$ by symmetry. Hence
\[
 \mathfrak m(Py\cdot p_n)
 =\sum_{\xi\in\spb(p_n)}\widehat{Py}(-\xi)\cdot\widehat{p_n}(\xi)=0.
\]
We extend the dot product bilinearly to complex vectors.
Since $P=P^T$ and $Pb=b$,
\[
 |\mathfrak m(y\cdot b)|=|\mathfrak m(Py\cdot(b-p_n))|
 \le\un y\,\un{b-p_n}\longrightarrow0 .
\]
Using $y=L_Bu+b$ and the Cauchy--Schwarz inequality, we obtain
\[
 |\widehat y(\xi)|^2\le\mathfrak m(|y|^2)
 =\mathfrak m(y\cdot L_Bu)+\mathfrak m(y\cdot b)=0
 \qquad(\xi\in\R).
\]
Bohr uniqueness contradicts $y\ne0$.
\end{proof}

Let $\Phi(t,\om)$ solve $\Phi'=\om(t)\Phi$, $\Phi(0,\om)=I$, at
the phase $\om\in H_A$. For a subspace $V$ of $\R^N$ set
\[
 \mathcal R_V(\om)=\operatorname{span}_{\R}
       \{\Phi(t,\om)^{-1}v:t\in\R,\ v\in V\}.
\]
We say that $V$ is \emph{fully reachable} if
$\mathcal R_V(\om)=\R^N$ for every $\om\in H_A$. Since
\[
 \xi\cdot\Phi(t,\om)^{-1}v=(\Phi(t,\om)^{-T}\xi)\cdot v ,
\]
this means that for every $\om\in H_A$ and every nonzero solution
$y$ of $y'=-\om(t)^Ty$, there is a $t\in\R$ with $y(t)\notin V^\perp$.
This test involves all adjoint solutions, including unbounded ones.
Only bounded adjoint solutions enter the estimate for $R_{\rm all}$.

\pagebreak[3]
Here and in Section~\ref{sec:tones} we start with the system
\begin{equation}\label{eq:basefour}
         x_1'=z,\quad x_2'=0,\quad z'=0,\quad w'=aw+gz .
\end{equation}
Write $A_0$ for its matrix in the basis $e_1,e_2,e_z,e_w$.
We shall choose $g$ to be a witness for $a$. For the forcings
considered below, any bounded primitive $z$ is almost periodic.
Boundedness of $x_1$ then fixes the mean of $z$ and hence the
constant of integration.

\begin{theoremalph}\label{ex:finitejump}
Let $0\le r<s$ and put $\ell=2(s-r)$.
Given a set $\Lambda$ of nonnegative integers containing $0$,
there exists a real analytic almost periodic matrix $A$ of order
four with the following properties.
\begin{enumerate}
\item For every $\varepsilon\in\R$ the line $V_\varepsilon=\R v_\varepsilon$,
where $v_\varepsilon=e_1+\varepsilon e_2$, is fully reachable and
\[
 \big(R(A,V_\varepsilon),R_{\rm all}(A,V_\varepsilon)\big)
  =\begin{cases}
      (0,2s),&\varepsilon=0,\\
      (r,s),&\varepsilon\ne0 .
    \end{cases}
\]
For $\varepsilon=0$, a constant forcing attains the infimum defining $R$.
For $\varepsilon\ne0$, no $V_\varepsilon$-valued witness has
Fourier support in $[-r,r]$, even without a module restriction.

The following criterion holds for every $\varepsilon\in\R$.
Let $b$ be real and almost periodic with $\sigma(b)\subseteq[-r,r]$,
and put $m=\widehat b(0)$. The equation $L_Ax=bv_\varepsilon$
has a bounded solution if and only if $\varepsilon m=0$ and $b-m$
has an almost periodic primitive. In that case it has an almost
periodic solution if and only if $m=0$.

\item For every open set $J\subseteq(0,\infty)$ the following conditions are equivalent.
\begin{enumerate}[label=\textup{(\alph*)}]
\item There exists a real scalar almost periodic function $b$ satisfying
\begin{equation}\label{eq:prescribed}
 \modu(b)\subseteq\modu(A),\qquad
 \spb(b)\Subset J\cup(-J)
\end{equation}
such that $bv_\varepsilon$ is a witness for every $\varepsilon\in\R$.
\item The set $J$ meets
\begin{equation}\label{eq:cells}
       \mathcal W_\Lambda=\bigcup_{j\in\Lambda}(r+j\ell,r+(j+1)\ell).
\end{equation}
\end{enumerate}
In fact, \textup{(b)} follows as soon as some real almost
periodic $b$ satisfies $\spb(b)\subseteq J\cup(-J)$ and
$bv_\varepsilon$ is a witness for at least one $\varepsilon\in\R$.
No module restriction is needed for this implication.
\end{enumerate}
If $r/s$ is rational, $A$ can be chosen limit-periodic.
\end{theoremalph}

For $r>0$, the two radii jump in opposite directions at
$\varepsilon=0$. For $r=0$, the first radius is zero on every
line, yet only $V_0$ admits a witness attaining it. In both cases
the same open sets $J$ work on every line.

\subsection{The scalar equation and the two endpoints}
We first take $s=\nu\ge6$ and $r=\nu-6$. For $p'=-ap$, $p(0)=1$,
the last equation in \eqref{eq:basefour} becomes $(pw)'=pgz$.
We shall arrange that $\sigma(pg)=[-6,6]$ and that $L_aw=gz$
has an almost periodic solution whenever $z$ is almost periodic
and $\sigma(z)\cap(-6,6)=\varnothing$. Part~\textup{(i)} requires
this assertion even when $\sigma(z)$ contains $6$ or $-6$.

Set
\[
 q(t)=(5-\cos t)/4,\qquad p(t)=\prod_{j\ge0}q(2^{-j}t),
 \qquad a=-p'/p .
\]
Since $q(z)-1=O(z^2)$ at zero, the series
$\sum_{j\ge0}|q(2^{-j}z)-1|$ converges uniformly on compact sets.
Thus $p$ is entire.
On the strip $\cosh|\operatorname{Im}t|<2$ each factor has real
part at least $3/4$. Its principal logarithm is $O(4^{-j})$ as
$j\to\infty$, uniformly on compact subsets of the strip. Thus
$p$ has no zeros there and
\[
 \frac{p'(t)}{p(t)}=\sum_{j\ge0}2^{-j}
                     \frac{q'(2^{-j}t)}{q(2^{-j}t)} .
\]
The summands are bounded by $C2^{-j}$ throughout the strip. The partial sums through index $n$ have period $2\pi2^n$ and converge uniformly to $-a$. In particular, $a$ is analytic and limit-periodic. For all $s,t\in\R$ we have
\begin{equation}\label{eq:pratio}
 \frac{p(t+s)}{p(t)}\le C(1+|s|)^{\log_2(3/2)} .
\end{equation}
Indeed, each index with $2^{-j}|s|\ge1$ contributes a factor of at most $3/2$ to the ratio.
For $|s|\ge1$ there are at most $1+\log_2|s|$ such indices.
For each remaining index the logarithm of the factor has modulus
at most $2^{-j}|s|/4$, since $|(\log q)'|\le1/4$ on $\R$. The sum
of these bounds is at most $1/2$.
Interchanging $t$ and $t+s$ gives the same bound for the reciprocal.

On $2\pi 2^n/3+2\pi 2^n\Z$ we have $\cos(2^{-j}t)=-1/2$ for $0\le j\le n$,
since $2^{n-j}\equiv\pm1\pmod3$. Hence
$p(t)\ge(11/8)^{n+1}$ there. Thus $1/p$ visits every neighborhood
of zero with bounded gaps. In particular $p$ is unbounded, although
\eqref{eq:pratio} gives $p(t)\le C(1+|t|)^{\log_2(3/2)}$.

Since $\log_2(3/2)<1$, the next lemma applies to
$u(t)=e^{-i\lambda t}p(t)$. We shall also use it in Section~\ref{sec:tones}.

\begin{Lemma}[An isolated frequency]\label{le:isolated}
Suppose $u$ is continuous on $\R$ and $|u(t)|\le C(1+|t|)^\alpha$
for some $0\le\alpha<1$. Then zero cannot be an isolated point of
$\sigma(u')$, where $u'$ denotes the distributional derivative.
\end{Lemma}
\begin{proof}
Suppose $\sigma(u')\cap(-\delta,\delta)=\{0\}$ for some $\delta>0$.
Choose $\chi\in C_c^\infty((-\delta,\delta))$ equal to one near zero
and put $K=\F^{-1}\chi$, $K_R(t)=R^{-1}K(t/R)$. For each $R\ge1$,
$\chi(R\,\cdot)-\chi$ vanishes on a neighborhood of $\sigma(u')$.
Hence $\chi(R\,\cdot)\F u'=\chi\F u'\ne0$.
The inverse transform is $K_R'*u$. On the other hand,
\[
 |(K_R'*u)(t)|\le \frac{C}{R}\int_\R |K'(v)|(1+|t-Rv|)^\alpha\dd v
 \le CR^{\alpha-1}\int_\R |K'(v)|(1+|t|+|v|)^\alpha\dd v .
\]
For fixed $t$ the last integral is finite. Since $\alpha<1$,
the bound tends to zero, contradicting the fact that $K_R'*u$
is independent of $R$ and not identically zero.
\end{proof}

We next determine the Fourier support of the adjoint solution
at every phase.

\begin{Lemma}[The adjoint equation]\label{le:adjointsupport}
For $a_*\in H_a$ let $p_*$ solve $p_*'=-a_*p_*$, $p_*(0)=1$.
Then $\sigma(p_*)=[-2,2]$ at every phase.
Moreover, if $g$ is almost periodic and
$(a_*,g_*)\in H_{(a,g)}$, then $\sigma(p_*g_*)=\sigma(pg)$.
\end{Lemma}

\begin{proof}
Consider first the original phase. On $\R$ the partial products
lie between $1$ and $p$. By \eqref{eq:pratio} with $t=0$, they satisfy a common polynomial bound. Testing against Schwartz functions and applying dominated
convergence, we obtain convergence to $p$ in the sense of tempered
distributions. The frequencies of every partial product lie in $[-2,2]$ since $\sum_{j\ge0}2^{-j}=2$. Testing outside this interval gives $S=\sigma(p)\subseteq[-2,2]$.

Put $\mu=\F p$. If $S$ missed $(0,2)$, symmetry would give
$S\subseteq\{-2,0,2\}$. For $\lambda\in S$ apply Lemma~\ref{le:isolated} to $u(t)=e^{-i\lambda t}p(t)$. As $\sigma(u')$ is finite,
it misses a neighborhood of zero. Thus $(\xi-\lambda)\mu$ vanishes
near $\lambda$, and so does $(e^{i\pi\xi}-1)\mu$, since
$e^{i\pi\xi}-1$ is a smooth multiple of $\xi-\lambda$ there.
Consequently $(e^{i\pi\xi}-1)\mu=0$ on $\R$. This would imply
$p(t+\pi)=p(t)$, contrary to unboundedness.

Now
\[
 p(t)=\tfrac54 p(t/2)-\tfrac18 e^{it}p(t/2)-\tfrac18 e^{-it}p(t/2).
\]
For $x\in S\cap(0,2)$ the point $1+x/2$ belongs to the support
of the transform of the second term. The other two supports lie
in $[-2,1]$. Thus $1+x/2\in S$. The iterates of this map at $x$
are $2-2^{-n}(2-x)$. They increase to $2$, so by symmetry
\begin{equation}\label{eq:edge}
 S\cap(2-\delta,2)\ne\varnothing,\qquad
 S\cap(-2,-2+\delta)\ne\varnothing\qquad(\delta>0).
\end{equation}

We show next that
\begin{equation}\label{eq:full}
                         S=[-2,2].
\end{equation}
Ruch and Wang~\cite[Theorem~4]{RW} deduced full support and local
linear independence from global linear independence of the integer
translates of a compactly supported refinable distribution.
We need only the local independence of $\mu(x)$ and $\mu(x-2)$
on $(0,2)$. We prove it directly using the two-scale matrices
of Daubechies and Lagarias~\cite{DL}.

For $\alpha,\beta\in\R$ with $\alpha\ne0$, our convention is
\[
 \langle\mu(\alpha\,\cdot+\beta),\psi\rangle
   =|\alpha|^{-1}\langle\mu,\psi((\cdot-\beta)/\alpha)\rangle.
\]
For $\delta=0,\pm1$, substituting $t=2v$ in the pairing with
a Schwartz function $\psi$ gives
\[
 \langle\F(e^{i\delta t}p(t/2)),\psi\rangle
 =\langle\mu,\psi(\delta+\cdot/2)\rangle
 =2\langle\mu(2\,\cdot-2\delta),\psi\rangle .
\]
The Fourier transform of the identity for $p$ therefore gives
\[
 4\mu(x)=10\mu(2x)-\mu(2x-2)-\mu(2x+2).
\]
On $I_0=(0,2)$ put
\[
 Y(x)=\binom{\mu(x)}{\mu(x-2)},\qquad
 F_0(x)=x/2,\qquad F_1(x)=1+x/2 .
\]
Substitute $x/2,x/2-2,1+x/2,-1+x/2$ in the preceding identity.
On $I_0$ we may omit terms whose supports are disjoint from
$I_0$. This gives
\[
 4Y(F_j(x))=M_jY(x),\qquad
 M_0=\begin{pmatrix}10&-1\\0&-1\end{pmatrix},
 \qquad M_1=\begin{pmatrix}-1&0\\-1&10\end{pmatrix}.
\]

For an open set $I\subseteq I_0$ let $E(I)$ be the complex
span of the columns $\langle Y,\psi\rangle$ with
$\psi\in C_c^\infty(I)$. Testing $4Y(F_j(x))=M_jY(x)$ against $\psi$ introduces the factor $|F_j^{\prime}|^{-1}=2$. Thus
$8\langle Y,\psi\circ F_j^{-1}\rangle=M_j\langle Y,\psi\rangle$.
As $\psi$ varies, $\psi\circ F_j^{-1}$ runs through all test functions on $F_j(I)$.
Thus $E(F_j(I))=M_j E(I)$.
By \eqref{eq:edge}, $\mu$ does not vanish on $I_0$, so $E(I_0)\ne0$.
Since $F_j(I_0)\subseteq I_0$, it follows that $M_j E(I_0)\subseteq E(I_0)$.
If $E(I_0)$ were a proper subspace, it would be an eigenline
for both matrices. The eigenlines of $M_0$ are spanned by $(1,0)$ and $(1,11)$, and those of $M_1$ by $(0,1)$ and $(11,1)$.
There is no common eigenline, so $E(I_0)=\C^2$.

Both matrices have determinant $-10$. It follows by induction that
$E(I)=\C^2$ for every image of $I_0$ under a composition of the
two maps. At step $n$ these images are exactly the intervals
$(k2^{1-n},(k+1)2^{1-n})$ for $0\le k<2^n$. Indeed, the two
maps send the preceding subdivision to its left and right halves. Every nonempty open $I\subseteq I_0$
contains such an interval, so $E(I)=\C^2$ by inclusion.
Consequently no nontrivial linear combination of $\mu(x)$ and
$\mu(x-2)$ vanishes on any open subinterval of $(0,2)$. In particular
$(0,2)\subseteq S$. Symmetry and closedness give \eqref{eq:full}.

To pass to an arbitrary phase, choose $t_j$ with
$T_{t_j}(a,g)\to(a_*,g_*)$ uniformly on $\R$. The ratios
\[
 \frac{p(t+t_j)}{p(t_j)}
    =\exp\left(-\int_0^t a(v+t_j)\dd v\right)
\]
converge to $p_*(t)$ uniformly on compact intervals. By
\eqref{eq:pratio} they have a common polynomial bound. Therefore
\[
 \frac{p(t+t_j)g(t+t_j)}{p(t_j)}
          \longrightarrow p_*(t)g_*(t)
\]
in tempered distributions. The Fourier support of every term on
the left is $\sigma(pg)$, since translation multiplies the Fourier
transform by a nowhere vanishing exponential. Testing outside this
closed set gives $\sigma(p_*g_*)\subseteq\sigma(pg)$.

For the reverse inclusion, we have
\[
 \frac{p_*(t+s)}{p_*(t)}
 =\lim_{j\to\infty}\frac{p(t+t_j+s)}{p(t+t_j)}
 \overset{\eqref{eq:pratio}}{\le} C(1+|s|)^{\log_2(3/2)}
 \qquad(s,t\in\R).
\]
Moreover,
\[
 \|T_{-t_j}(a_*,g_*)-(a,g)\|_\infty
       =\|(a_*,g_*)-T_{t_j}(a,g)\|_\infty\longrightarrow0.
\]
Consequently $p_*(t-t_j)/p_*(-t_j)$ converges to $p(t)$ locally
uniformly, with the same polynomial bound. Multiplying by
$g_*(t-t_j)$ and testing in tempered distributions gives the
reverse inclusion. Taking $g=1$ we obtain $\sigma(p_*)=[-2,2]$.
\end{proof}

We now solve $L_aw=c$ when $\sigma(c)$ misses the interior of
$[-2,2]$. The estimate must hold uniformly up to both endpoints.
We shall also use it in Sections~\ref{sec:tones} and~\ref{sec:one}.

\begin{Lemma}[Solvability at the endpoints]\label{le:endinv}
For any real or complex almost periodic $c$,
\begin{equation}\label{eq:endinv}
 \sigma(c)\cap(-2,2)=\varnothing
 \quad\Longrightarrow\quad L_a w=c\ \text{has an almost periodic solution}.
\end{equation}
On the subspace of almost periodic functions $c$ satisfying
$\sigma(c)\cap(-2,2)=\varnothing$, the solutions $w$ can be chosen
linearly in $c$. This choice preserves real values and satisfies
\[
 \un w\le C\un c,\qquad \un{w'}\le (1+C\un a)\un c .
\]
\end{Lemma}

\begin{proof}
Let $b$ be a real trigonometric polynomial with no exponents in
$(-2,2)$. Denote by $b_+$ the sum of its terms at positive
frequencies. We first prove
\begin{equation}\label{eq:height}
 \sup_{t\in\R}|b_+(t+iy)|\le C\un b
 \begin{cases}
  y^{-1/2},&0<y<1,\\
  e^{-2y},&y\ge1 .
 \end{cases}
\end{equation}
We apply a multiplier to $b$ to avoid estimating $\un{b_+}$ at $y=0$.
Choose a smooth function $0\le\chi\le1$ which vanishes on
$(-\infty,-1]$ and equals one on $[0,\infty)$. For $y>0$ set
\[
 s=\max(1,y),\qquad \delta=y/s,\qquad
 \phi_\delta(v)=\chi(v)e^{-\delta v},\qquad
 m_y(\xi)=e^{-2y}\phi_\delta(s(\xi-2)).
\]
For $\xi\ge2$ we have $m_y(\xi)=e^{-y\xi}$, including the endpoint $\xi=2$.
For $\xi\le-2$ the multiplier vanishes. Thus
$b_+(\cdot+iy)=K_y*b$, where
\[
 K_y(t)=\F^{-1}m_y(t)
       =e^{-2y} e^{2it}s^{-1}(\F^{-1}\phi_\delta)(t/s).
\]
Since $0<\delta\le1$, integrating on $[-1,\infty)$ gives
\[
 \|\phi_\delta\|_2^2\le e^{2\delta}/(2\delta),\qquad
 \|\phi_\delta'\|_2\le e\|\chi'\|_2+\delta\|\phi_\delta\|_2.
\]
By Cauchy--Schwarz with weight $(1+t^2)^{-1}$ and Plancherel's theorem,
\[
 \|K_y\|_1=e^{-2y}\|\F^{-1}\phi_\delta\|_1
 \le C e^{-2y}(\|\phi_\delta\|_2+\|\phi_\delta'\|_2)
 \le C' e^{-2y}\delta^{-1/2}.
\]
As $\delta=\min(y,1)$ this proves \eqref{eq:height}, uniformly in $b$.

At frequency $2$ the factor $e^{-2y}$ in \eqref{eq:height}
exactly cancels the exponential growth allowed for $p$. We need
the following additional decay, uniform in $t\in\R$.
\[
          |p(t+iy)|/p(t)\le C e^{2y}(1+y)^{-2},\qquad y\ge0.
\]
For $x\in\R$ and $u\ge0$, the bounds $q(x)\ge1$ and $|\cos(x+iu)|\le\cosh u$ give
\[
 e^{-u}|q(x+iu)|/q(x)\le 5e^{-u}/4+(1+e^{-2u})/8.
\]
For $u\ge u_0=\log 16$ the right side is at most
$5/64+(1+1/256)/8<1/4$.
For $0\le u<u_0$ we use the bound $1+Cu$, which follows from $q(x)\ge1$ and
\[
 |q(x+iu)-q(x)|\le u\sup_{|\operatorname{Im}z|\le u_0}|q'(z)|.
\]
Put $v_j=2^{-j}y$ and let $m$ be the number of indices with
$v_j\ge u_0$. Since $\sum_j v_j=2y$ and $\sum_{j\ge m}v_j\le 2u_0$,
multiplication gives
\[
 e^{-2y}\frac{|p(t+iy)|}{p(t)}
 \le 4^{-m}\prod_{j\ge m}(1+Cv_j)\le 4^{-m}e^{2Cu_0}.
\]
For $y\ge u_0$, $m=1+\lfloor\log_2(y/u_0)\rfloor$ and
$4^{-m}\le(y/u_0)^{-2}$. For $0\le y<u_0$, $4^{-m}=1$.
In both cases $4^{-m}\le(1+u_0)^2(1+y)^{-2}$.

We can therefore set
\[
 U_b(t)=-i\int_0^\infty \frac{p(t+iy)}{p(t)}b_+(t+iy)\dd y .
\]
By \eqref{eq:height} the integral converges uniformly in $t$, with
\[
 \un{U_b}\le C\un b\left(\int_0^1 y^{-1/2}\dd y
                     +\int_1^\infty(1+y)^{-2}\dd y\right).
\]

Let $U_{b,M}$ be given by the same formula with upper limit $M$. For $0\le y\le M$, we have
\[
 \left|\frac{q(2^{-j}(t+iy))}{q(2^{-j}t)}-1\right|\le C_M2^{-j}
\]
since $q\ge1$ on $\R$ and $q'$ is bounded on the strip.
The finite products of these ratios are periodic in $t$, depend
continuously on $y$ in the uniform norm and converge uniformly on
$\R\times[0,M]$ to $p(t+iy)/p(t)$. Multiplication by $b_+(t+iy)$
therefore gives a continuous map of $[0,M]$ into the space of almost
periodic functions with the uniform norm. Its Riemann integral is almost periodic. Hence so are $U_{b,M}$ and its uniform limit $U_b$.

For $F=pb_+$ we have
\[
 p(t)L_a U_{b,M}(t)=(pU_{b,M})'(t)
 =-i\int_0^M F'(t+iy)\dd y=F(t)-F(t+iM).
\]
In the last equality we used $\partial_y F(t+iy)=iF'(t+iy)$.
For $M\ge1$, the preceding estimates give $|F(t+iM)|/p(t)\le C\un b(1+M)^{-2}$.
It follows that
\[
 \un{U_{b,M}'-aU_b-b_+}
 \le \un a\,\un{U_{b,M}-U_b}+C\un b(1+M)^{-2}\longrightarrow0 .
\]
Passing to the limit in
$U_{b,M}(t)-U_{b,M}(0)=\int_0^tU_{b,M}'(v)\dd v$ gives $L_aU_b=b_+$.
Since $b$ is real and has zero mean, $w_b=U_b+\overline{U_b}$ solves $L_aw_b=b$.
The map $b\mapsto w_b$ is real linear. Thus for two real
polynomials with the stated spectral gap,
\[
 \un{w_b-w_{\tilde b}}\le 2C\un{b-\tilde b},\qquad
 \un{w_b'-w_{\tilde b}'}\le(1+2C\un a)\un{b-\tilde b}.
\]
Now let $c$ be real and almost periodic with the same gap. Take
real Bohr polynomials $b_n\to c$ uniformly with
$\spb(b_n)\subseteq\spb(c)$. The two estimates give uniform limits
$w_{b_n}\to w$ and $w_{b_n}'\to aw+c$, independent of the choice
of the polynomials. Passing to the limit in the integral equation
gives $L_aw=c$. This extends the real linear map continuously to
the stated subspace.
For complex $c$, the spectra of $\operatorname{Re}c$ and
$\operatorname{Im}c$ lie in $\sigma(c)\cup(-\sigma(c))$,
which still misses $(-2,2)$.
Applying the real operator to each part gives a complex linear
extension of norm at most twice the original norm. The derivative bound follows from $w'=aw+c$.
\end{proof}

We record two consequences of the multiplier argument. If $v$ is
almost periodic and $\sigma(v)$ misses $(-h,h)$, $h>0$, then $v$
has a mean-zero almost periodic primitive $v_0$ with
\[
 \sigma(v_0)=\sigma(v),\qquad \un{v_0}\le Ch^{-1}\un v .
\]
For existence see also Dieu, Duc, Siegmund and
Minh~\cite[Lemma~4.6 in the preprint]{Dieu}. To obtain the
norm estimate, choose a smooth odd, purely imaginary function $m$
equal to zero on $[-1/2,1/2]$ and to $1/(i\xi)$ for $|\xi|\ge1$.
Since $m,m'\in L^2$, the argument used for \eqref{eq:height}
gives $K=\F^{-1}m\in L^1$.
The kernel $K(h\,\cdot)$ has norm $\|K\|_1/h$ and multiplier
$h^{-1}m(\xi/h)=1/(i\xi)$ on $\sigma(v)$. Convolution with it
gives the desired primitive, first for approximating polynomials
with exponents in $\spb(v)$ and then by uniform passage to the
limit in the integral equation. Since $m(0)=0$ and
$i\xi\widehat{v_0}(\xi)=\widehat v(\xi)$ for $\xi\ne0$, the mean
of $v_0$ vanishes and $\spb(v_0)=\spb(v)$.

If $\sigma(v)\subseteq K$ with $K$ compact, choose $\chi\in C_c^\infty$
equal to one near $K$ and put $R=\F^{-1}\chi$. By Bohr uniqueness,
$v=R*v$ on $\R$. For $h>0$, the $L^1$ norms of $e^{-y\xi}\chi(\xi)$
and its first two derivatives are bounded uniformly for $|y|\le h$.
Two integrations by parts give
\[
 |R(t+iy)|\le C_{K,h}(1+|t|)^{-2}\qquad (|y|\le h).
\]
Thus $\int_\R R(z-t)v(t)\dd t$ extends $v$ to an entire function
with $\sup_{|\operatorname{Im}z|\le h}|v(z)|\le 2C_{K,h}\un v$.
Each derivative on $\R$ is almost periodic, being the convolution
of $v$ with a derivative of the Schwartz kernel $R$.

\Proofstep{The choice of a scalar witness}
The logarithmic derivative of $p$ gives
$\un a\le\frac14\sum_{j\ge0}2^{-j}=1/2$. We also have
\[
 \modu(a)=\Z[1/2]=\{m2^{-j}:m\in\Z,\ j=0,1,\ldots\}.
\]
To see this, put $\rho=5-\sqrt{24}$ and write
$q(t)=(1-2\rho\cos t+\rho^2)/(8\rho)$. The logarithmic series
for the two factors $1-\rho e^{\pm it}$ gives
\[
 a(t)=-2\sum_{j\ge0}2^{-j}\sum_{l\ge1}\rho^l\sin(l2^{-j}t).
\]
The series converges absolutely and all its frequencies are dyadic.
At frequency $2^{-j}$ the term with $l=1$ has a nonzero sine
coefficient and every other contribution has the same sign.
This proves the asserted equality of modules.

To choose $g$ we need only one scalar witness. In
Section~\ref{sec:tones} we shall need a sequence for which every
nontrivial finite real linear combination is again a witness.

\begin{Lemma}[Independent scalar forcings]\label{le:dyadicwitness}
There exist a compact set $K\subseteq(-1,1)$ and real almost
periodic functions $f_j$, $j\ge0$, such that
\[
 \modu(f_j)\subseteq\Z[1/2],\qquad \sigma(f_j)\subseteq K .
\]
Every nontrivial finite real linear combination of the $f_j$ is
a witness for $a$. Each $f_j$ belongs to the uniform closure of
the set of $L_a u$ with $u,u'$ real and almost periodic.
\end{Lemma}

\begin{proof}
Since $p\ge1$ and $1/p$ visits every neighborhood of zero
with bounded gaps, $1/p$ is a nonzero bounded solution of
$x'=ax$ satisfying $\Sd$. Every nonzero bounded adjoint solution
on the hull has zero in its Fourier support, by the sign argument
in Proposition~\ref{re:scalarband}. Thus Corollary~\ref{co:smallinputs}
applies with $V=\R$ and $U=(-1,1)$. Let $c\mapsto b_c$
be the map constructed in that corollary. In particular, $\modu(b_c)\subseteq\modu(a)$
and a common compact $K\subseteq U$ contains $\sigma(b_c)$.

Partition $\N$ into disjoint infinite sets $I_j$, $j\ge0$,
and put $f_j=b_{\mathbf 1_{I_j}}$. If the real coefficients
$d_0,\ldots,d_l$ are not all zero, then
\[
 c=\sum_{j=0}^l d_j\mathbf 1_{I_j},\qquad
 b_c=\sum_{j=0}^l d_j f_j,\qquad
 \limsup_n|c_n|=\max_{0\le j\le l}|d_j|>0 .
\]
Since $L_ax_c=b_c$ with $x_c$ bounded, \eqref{eq:distance}
shows that $b_c$ is a witness.
To prove the approximation assertion, observe that $b_{c^{(m)}}$
admits an almost periodic solution since $c^{(m)}\in c_0$.
In the proof of Corollary~\ref{co:smallinputs}, $b_c$ is obtained
by applying a bounded linear operator to $t\mapsto (Tc)(T_t a)$.
Writing $C$ for the operator norm, Proposition~\ref{pr:code} gives
\[
 \un{b_c-b_{c^{(m)}}}\le C\un{Tc-Tc^{(m)}}\le C2^{-m}\un c .
\]
If $c=\mathbf 1_{I_j}$, choose an almost periodic solution $u_m$
for $b_{c^{(m)}}$. Then $u_m'=au_m+b_{c^{(m)}}$ is almost
periodic and $L_a u_m\to f_j$ uniformly on $\R$.
\end{proof}

\roomfor{16\baselineskip}
\subsection{The least dimension for a fixed line}

Consider first a single input line. We prescribe both the
pair $(r,s)$ and the union of open intervals in \eqref{eq:cells}.
Every real almost periodic input on the line whose positive
frequencies avoid this union admits an almost periodic solution,
even when its spectrum contains endpoints of the intervals.

\begin{Theorem}\label{th:planar}
Let $0\le r<s$, $\ell=2(s-r)$ and $V=\R e_1\subseteq\R^2$.
For a set $\Lambda$ of nonnegative integers containing $0$, put
\[
 I_j=(r+j\ell,r+(j+1)\ell),\qquad
 \mathcal W_\Lambda=\bigcup_{j\in\Lambda} I_j .
\]
There exists a real analytic almost periodic matrix $A$ of order
two such that $V$ is fully reachable and
\[
 \modu(A)=\tfrac{s-r}{2}\Z[1/2]+s\Z .
\]
For every $A_*\in H_A$ the following assertions hold.
\begin{enumerate}
\item We have $R(A_*,V)=r$ and $R_{\rm all}(A_*,V)=s$.
No witness on $V$ attains the first infimum.
\item If $b$ is real and almost periodic and $\spb(b)\cap\mathcal W_\Lambda=\varnothing$,
then $L_{A_*}x=be_1$ has an almost periodic solution.
\item An open set $J\subseteq(0,\infty)$ meets $\mathcal W_\Lambda$
if and only if there exists a witness $be_1$ for $A_*$ with
\[
 \modu(b)\subseteq\modu(A_*),\qquad \sigma(b)\Subset J\cup(-J).
\]
\end{enumerate}
If $r/s$ is rational, $A$ is limit-periodic. Two is the least
dimension in which this pair of radii can occur for a line.
\end{Theorem}

\begin{proof}
Set $\kappa=(s-r)/2$ and take $a(t)=\kappa a_0(\kappa t)$,
$\Gamma=\kappa\Z[1/2]$. Here $a_0$ denotes the scalar coefficient of
Lemma~\ref{le:dyadicwitness}. Translation of $a$ by $v$ corresponds
to translation of $a_0$ by $\kappa v$.
Thus $H_a=\{\kappa b(\kappa\,\cdot):b\in H_{a_0}\}$,
$\modu(a)=\Gamma$ and $\un a\le\kappa/2$. The solution of the
normalized adjoint equation at the corresponding phase is obtained
by composition with $t\mapsto\kappa t$. Its Fourier support is
$[-2\kappa,2\kappa]$ by Lemma~\ref{le:adjointsupport}.
We shall also use the scaled form of Lemma~\ref{le:endinv}.
For every real or complex almost periodic $v$,
\begin{equation}\label{eq:kappa}
 \sigma(v)\cap(-2\kappa,2\kappa)=\varnothing
 \quad\Longrightarrow\quad v=L_a u\quad\text{with $u,u'$ almost periodic}.
\end{equation}
Indeed, $v(\cdot/\kappa)/\kappa$ has Fourier support
$\kappa^{-1}\sigma(v)$, which misses $(-2,2)$. Apply
\eqref{eq:endinv} to this forcing and the coefficient $a_0$.
If $w$ is the resulting solution, then $u(t)=w(\kappa t)$ satisfies
\[
 L_a u=v,\qquad \un u\le(C/\kappa)\un v,\qquad
 \un{u'}\le\un v+\un a\un u\le(1+C/2)\un v .
\]

\Proofstep{The change of variables}
Write $\beta_j=s+j\ell$, so that
$I_j=(\beta_j-2\kappa,\beta_j+2\kappa)$. Set
\[
 c(t)=\sum_{j\in\Lambda}3^{-j}\cos(\beta_jt),\qquad
 d(t)=\sin(st),\qquad F=\frac{e^d}{c^2+d^2},\qquad
 T=\begin{pmatrix} c&-dF\\ d&cF\end{pmatrix}.
\]
On the real axis,
\[
 \sqrt{c^2+d^2}\ge1-|c-\cos(st)|
      \ge1-\sum_{j\ge1}3^{-j}=\tfrac12 .
\]
For $h>0$ with $\ell h<\log3$ the series for $c,c'$ converge
uniformly on $|\operatorname{Im}t|\le h$, since
$\sum_{j\ge0}(1+\beta_j)3^{-j}e^{\beta_jh}<\infty$.
Thus $(c^2+d^2)'$ is bounded on this strip. Integrating on vertical
segments and decreasing $h$ if necessary gives $|c^2+d^2|\ge1/8$
there. We also require $\cosh(\kappa h)<2$, so that $a$ is
bounded and holomorphic there. As $\det T=e^d$, the matrices
$T,T^{-1},T'$ are bounded and holomorphic on the same strip.

Put
\[
 D_\mu=\begin{pmatrix}a&0\\0&-\mu\end{pmatrix},\qquad
 B_\mu=T^{-1}(D_\mu T-T')\quad(\mu=0,1),\qquad A=B_0 .
\]
Since $\ell=4\kappa$, all $\beta_j$ belong to $\Gamma+s\Z$.
The functions $c,d$ and their derivatives are almost periodic with
modules contained in this group. Uniform polynomial approximation
of the reciprocal on $[1/4,4]$, which contains the range of $c^2+d^2$, and of the exponential on $[-1,1]$ gives the same conclusion for
$F$. The formula $F'=F(d'-(c^2+d^2)'/(c^2+d^2))$ gives it also
for $F'$. Hence $T,T^{-1},T'$ and $B_\mu$ are almost periodic.
By approximation with trigonometric polynomials,
$\modu(B_\mu)\subseteq\Gamma+s\Z$. Using cyclicity of the trace
and $\operatorname{tr}(T^{-1}T')=(\det T)'/\det T$, we obtain
\[
 \operatorname{tr}A=a-(\log\det T)'=a-s\cos(st).
\]
Since $a$ is odd and real, $\widehat a(s)$ is purely imaginary.
Thus the coefficient of the trace at $s$ has real part $-s/2$,
so $s\in\modu(A)$. Recovering $a$ from the trace now gives
$\Gamma=\modu(a)\subseteq\modu(A)$. If $r/s$ is rational, $s$
and $\kappa$ are commensurable. Every finite subset of
$\Gamma+s\Z$ then lies in a cyclic subgroup of $\R$, so the
approximating Bohr polynomials for $A$ are periodic.

For $X=Tx$ we have $X'-D_\mu X=T L_{B_\mu}x$. Thus
$L_{B_\mu}x=be_1$ becomes
\begin{equation}\label{eq:planarinput}
             w'=aw+cb,\qquad z'=-\mu z+db,\qquad X=(w,z)^T .
\end{equation}
Both $T$ and $T^{-1}$ preserve boundedness and almost periodicity.
We use $\mu=1$ to find $b$ for the first equation
and then solve the second equation with $\mu=0$.

\Proofstep{The adjoint equations}
At any phase of $B_\mu$, take a sequence of translates tending
to that phase. Pass to a subsequence
along which the translates of $a$ converge uniformly to $a_*$
and the translation parameters multiplied by $s,\ell$ converge
modulo $2\pi$ to $\alpha,\theta$, respectively. The corresponding
limits of $c,d$ are
\[
 c_*(t)=\sum_{j\in\Lambda}3^{-j}
               \cos(\beta_jt+\alpha+j\theta),\qquad
 d_*(t)=\sin(st+\alpha).
\]
The summable bounds for $c,c'$ give uniform convergence of the
translates and of their derivatives by truncation. Since
$c_*^2+d_*^2\ge1/4$, the translates of $T,T^{-1},T'$ converge
uniformly to $T_*,T_*^{-1},T_*'$ given by the same formulas.
Let $p_*'=-a_*p_*$, $p_*(0)=1$.
Differentiating $y=T_*^TY$ and using
$T_*'=D_{\mu,*}T_*-T_*B_{\mu,*}$ gives
\[
 y'+B_{\mu,*}^Ty=T_*^T(Y'+D_{\mu,*}^TY).
\]
Consequently all adjoint solutions and their first components are
\[
 y=T_*^T(Cp_*,De^{\mu t})^T,\qquad
 y_1=Cp_*c_*+De^{\mu t}d_*,\qquad C,D\in\R .
\]

We have $\sigma(p_*)=[-2\kappa,2\kappa]$. By \eqref{eq:pratio} the growth
of $p_*$ is at most polynomial. Thus multiplying the partial sums
of $c_*$ by $p_*$ gives convergence to $p_*c_*$ in tempered
distributions, by dominated convergence against Schwartz functions.
Writing $\alpha_j=\alpha+j\theta$ we obtain
\[
 2\F(p_*c_*)(\xi)
 =\sum_{j\in\Lambda}3^{-j}
 \left(e^{i\alpha_j}(\F p_*)(\xi-\beta_j)
             +e^{-i\alpha_j}(\F p_*)(\xi+\beta_j)\right).
\]
The two terms of index $j$ have supports $\overline I_j$ and
$-\overline I_j$. On any compact set only finitely many of these
supports occur. On $I_j$ only the positive shift of index $j$
contributes, and its restriction to every nonempty open subinterval
of $I_j$ is nonzero. The same holds on $-I_j$ by reflection.
Taking closures gives
\[
 \sigma(p_*c_*)=\overline{\mathcal W_\Lambda\cup(-\mathcal W_\Lambda)} .
\]
In particular, common endpoints of adjacent intervals cannot be
lost. This includes zero when $r=0$.

For $\mu=0$ the term $Dd_*$ has support in $\{-s,s\}$. Hence,
if $C\ne0$, the support of $y_1$ contains $I_0\setminus\{s\}$
and by closedness contains $[r,2s-r]$. It misses $(-r,r)$.
If $C=0$ and $D\ne0$, the support of $y_1$ is exactly $\{-s,s\}$.
Thus for $A_*=B_{0,*}$ no nonzero adjoint solution has $y_1\equiv0$,
which proves full reachability.

Hence $\operatorname{dist}(0,\sigma(y_1))\le s$ for every nonzero
bounded adjoint solution. Equality holds for $T_*^Te_2$.
If $T_{t_j}A\to A_*$, then
$\un{T_{-t_j}A_*-A}=\un{A_*-T_{t_j}A}\to0$.
Thus the hulls agree. By \eqref{eq:allrad},
$R_{\rm all}(A_*,V)=s$ at every phase. At the endpoint $s$
one can see the obstruction directly. Take $g=y=T_*^Te_2$.
If $g=L_{A_*}u+be_1$ with $u,u',b$ almost periodic and
$\sigma(b)\subseteq(-s,s)$, then
\[
 0<\mathfrak m(|y|^2)
   =\mathfrak m\big((y^Tu)'\big)+\mathfrak m(y_1b)=0 ,
\]
since $y_1$ has only the frequencies $\pm s$.

\Proofstep{Forcings outside the open intervals}
First work at $A$. If $\spb(b)\cap\mathcal W_\Lambda=\varnothing$,
reality gives $\spb(b)\cap(-\mathcal W_\Lambda)=\varnothing$.
For every $\xi\in\spb(b)$ and $j\in\Lambda$,
\[
 \min\{|\xi-\beta_j|,|\xi+\beta_j|\}
           =\big||\xi|-\beta_j\big|\ge2\kappa .
\]
Each product $b\cos(\beta_jt)$ has exponents only in the two
translates $\spb(b)\pm\beta_j$. Thus all coefficients in
$(-2\kappa,2\kappa)$ vanish for the products of $b$ with finite
partial sums of $c$. They still vanish for $cb$ by uniform
convergence. The same conclusion holds for $db$ since
$\beta_0=s$ and $0\in\Lambda$. Taking closures, both $\sigma(cb)$
and $\sigma(db)$ miss $(-2\kappa,2\kappa)$.
By \eqref{eq:kappa}, the first equation in \eqref{eq:planarinput}
has an almost periodic solution even when $\sigma(cb)$ contains
one or both of the endpoints $\pm2\kappa$. The primitive estimate
following Lemma~\ref{le:endinv} gives an almost periodic solution
of $z'=db$, the second equation for $\mu=0$. Transforming back
by $T^{-1}$ proves \textup{(ii)} at $A$ without any restriction
on $\modu(b)$.

\Proofstep{Construction inside a prescribed interval}
Suppose $J\cap I_j\ne\varnothing$ for some $j\in\Lambda$. Choose
a nonempty open interval $Q$ with
$\overline Q\subseteq (J\cap I_j)\setminus\{s\}$ and put
$U=Q\cup(-Q)$. For $\mu=1$, boundedness of $y$ implies boundedness
of $T_*^{-T}y$ and hence $D=0$. Every nonzero bounded adjoint
solution for every phase of $B_1$ therefore has $C\ne0$, and
$\sigma(y_1)$ meets $Q$ by the support computation above.

Take a real witness $f$ for $a$ with $\modu(f)\subseteq\Gamma$.
Such a witness is $\kappa f_0(\kappa\,\cdot)$ with $f_0$ from
Lemma~\ref{le:dyadicwitness}, since rescaling time carries
solutions for $f_0$ bijectively to solutions for $f$.
Put $g=T^{-1}(f,0)^T$. Corollary~\ref{pr:reduce}\textup{(i)}
applied to $B_1,V,U$ gives
\[
 \begin{gathered}
 g=L_{B_1}u+be_1,\qquad \sigma(b)\Subset U,\\
 \modu(b)\subseteq\modu(B_1,g)\subseteq\Gamma+s\Z=\modu(A)
 \end{gathered}
\]
with $u,u',b$ real and almost periodic. Multiplying by $T$ and
taking the first component gives
\[
                   cb=f-L_a((Tu)_1).
\]
Subtracting $(Tu)_1$ from the solutions for $f$ gives all the
solutions for $cb$. Thus $cb$ is a witness for $a$. Also
$\operatorname{dist}(\overline U,\{-s,s\})>0$, so $\sigma(db)$
misses a neighborhood of zero. Taking an almost periodic primitive
of $db$ solves the second equation of \eqref{eq:planarinput} for
$\mu=0$. The first equation has a bounded solution and no almost
periodic one. This proves sufficiency in \textup{(iii)} at $A$.
Necessity follows from \textup{(ii)}.

\Proofstep{Passage to the hull}
We apply Lemma~\ref{le:transfer} in both directions.
Take $T_{t_j}A\to A_*$ uniformly. For \textup{(ii)} fix an input
$b$ at $A_*$ and pass to a subsequence with $T_{-t_j}b\to b_0$
uniformly. Since
\[
 \un{T_{-t_j}A_*-A}=\un{A_*-T_{t_j}A},\qquad
 \un{T_{t_j}b_0-b}=\un{b_0-T_{-t_j}b},
\]
we have $T_{t_j}(A,b_0)\to(A_*,b)$. Now $\spb(b_0)=\spb(b)$,
so \textup{(ii)} at $A$ gives an almost periodic solution for
$b_0e_1$, which transfers to one for $be_1$ at $A_*$.

For sufficiency in \textup{(iii)}, take the input $b$ constructed
at $A$ and pass to a subsequence with $T_{t_j}b\to b_*$ uniformly.
Then $b_*e_1$ is a witness at $A_*$, with the same spectrum and
module as $be_1$. Also $\modu(A_*)=\modu(A)$. Necessity at $A_*$
follows from \textup{(ii)} there.

By \textup{(ii)} no $V$-valued witness has Fourier support in
$[-r,r]$, irrespective of its module. Since $0\in\Lambda$,
$(r,r+\delta)$ meets $I_0$ for every $\delta>0$. Part \textup{(iii)}
therefore gives a witness $be_1$ on $H_{A_*}$ with
$\sup_{\xi\in\spb(b)}|\xi|<r+\delta$. Letting $\delta$ decrease to zero gives $R(A_*,V)=r$.
The exclusion of the closed band proves nonattainment even
without the module restriction. Finally, for every
real scalar coefficient the universal radius for the whole line
is zero by the sign of the nonzero adjoint solutions. Since $s>0$,
the dimension cannot be reduced.
\end{proof}

We can also compute both radii when the forcing takes values in
the whole plane. In the following example the two radii agree.

\begin{Proposition}\label{pr:sharpradius}
Let $a$ be the unscaled coefficient of Lemma~\ref{le:dyadicwitness},
$J=\left(\begin{smallmatrix}0&-1\\1&0\end{smallmatrix}\right)$ and
$A_n=aI+nJ$, where $n\ge3$ is an integer. Then
\[
 R(A_n,\R^2)=R_{\rm all}(A_n,\R^2)=n-2,\qquad
 \lim_{n\to\infty}\frac{R(A_n,\R^2)}{\un{A_n}}=1 .
\]
The first infimum is not attained.
\end{Proposition}

\begin{proof}
Set $O_n(t)=e^{ntJ}=I\cos(nt)+J\sin(nt)$. For $x=O_n u$,
\[
 L_{A_n}x=O_n(u'-au),\qquad O_n^{-1}=O_n^T .
\]
Thus $g=O_n(f_0,0)^T$ is a witness, with $f_0$ as in
Lemma~\ref{le:dyadicwitness}. Indeed, in the coordinates $u$
we can take a bounded solution for $f_0$ and zero for the second
component, and an almost periodic solution would give one for
$f_0$. Since $n\in\Z[1/2]$, $\modu(g)\subseteq\modu(A_n)=\Z[1/2]$.

If $\sigma(b)\subseteq[-(n-2),n-2]$, every exponent of $O_n^Tb$
is obtained by adding $n$ or $-n$ to an exponent of $b$, hence
has modulus at least two. Lemma~\ref{le:endinv} applied to both
components gives an almost periodic solution for $b$. This excludes
all witnesses in the closed band. It also rules out reduction of
$g$ to any smaller band, since subtracting $L_{A_n}u$ with $u,u'$
almost periodic preserves the witness property.

At a phase $a_*I+nJ$ every adjoint solution has the form
$y=p_*O_n v$, where $p_*'=-a_*p_*$, $p_*(0)=1$ and $v\in\R^2$.
For $v\ne0$,
\[
 2\F y(\xi)=(v-iJv)(\F p_*)(\xi-n)+(v+iJv)(\F p_*)(\xi+n).
\]
The constant vectors are nonzero and by
Lemma~\ref{le:adjointsupport} the two supports are the disjoint
intervals $[n-2,n+2]$ and $[-n-2,-n+2]$. Thus every nonzero
bounded adjoint solution meets the condition of
Corollary~\ref{pr:reduce}\textup{(i)} with $P=I$ and $U=(-R,R)$
for each $R>n-2$. This gives the upper bound for $R_{\rm all}$.
Applying part~\textup{(i)} to $g$ gives a witness on $H_{A_n}$
in the same band, proving the other upper bound. Finally
$A_n^TA_n=(n^2+a^2)I$, so
$(n-2)/\un{A_n}=(n-2)/\sqrt{n^2+\un a^2}\to1$.
Thus no constant smaller than one can bound the ratio uniformly,
although it is strictly less than one for every $A_n$.
\end{proof}

\subsection{One forcing for a family of lines}
We return to the unscaled $a,p$ and to the proof of
Theorem~\ref{ex:finitejump}. The line in Theorem~\ref{th:planar}
has the pair $(r,s)$ at every phase. We now vary the line while
keeping the matrix fixed. In \eqref{eq:oldinput} the product $hb$ shifts
frequencies. The equation for $x_1$ fixes the integration constant
in $z$ and that for $x_2$ distinguishes $V_0$ from the other
lines. The last equation determines whether a bounded solution
can be almost periodic. In \eqref{eq:gated} we shall change the
first equation to exclude the unwanted sinusoids without changing
the two radii.

Take $f=f_0$ from Lemma~\ref{le:dyadicwitness}. Since the Fourier
support $\sigma(f)$ is compact, the convolution formula following
Lemma~\ref{le:endinv} extends $f$ to an entire function.
Its Bohr exponents are dyadic,
so it can be approximated uniformly by functions of period
$2\pi 2^n$. By adding two cosines to a multiple of $f$, we can
prescribe the Fourier support of $pg$ in \eqref{eq:basefour}.

\begin{Lemma}[Choice of the coupling]\label{le:coupling}
Let $g_0(t)=\cos 2t+\cos 4t$. For all $\lambda\in\R$ outside an at most countable
exceptional set, the function
\begin{equation}\label{eq:coupling}
      g=g_0+\lambda f
\end{equation}
is a witness for $a$ on $H_a$ and satisfies
\begin{equation}\label{eq:weighted}
       \sigma(g)\subseteq[-4,4],\qquad \sigma(pg)=[-6,6].
\end{equation}
\end{Lemma}

\begin{proof}
Since $2,4\in\modu(a)$ and $\modu(f)\subseteq\modu(a)$,
\eqref{eq:coupling} gives $\modu(g)\subseteq\modu(a)$. Also $\sigma(g)\subseteq[-4,4]$.
By \eqref{eq:endinv} there is an almost periodic solution of $L_a u=g_0$.
Adding this solution to $\lambda$ times a bounded solution for $f$ gives a bounded solution for $g$.
Conversely, if $\lambda\ne0$, an almost periodic solution for $g$ would give one for $f$.

It remains to determine the Fourier support. On the intervals
$(0,2)$, $(2,4)$ and $(4,6)$ the distribution $2\F(pg_0)$
is given, respectively, by
\[
       \mu(x-2),\qquad \mu(x-2)+\mu(x-4),\qquad \mu(x-4).
\]
Here $\mu=\F p$ and $Y=(\mu(\cdot),\mu(\cdot-2))^T$
as in the proof of \eqref{eq:full}. In particular the middle expression
is the product of the row $(1,1)$ with $Y(x-2)$.
If the product vanished on a nonempty open interval $I\subseteq(2,4)$,
the row $(1,1)$ would annihilate $E(I-2)=\C^2$.
The first and third expressions cannot vanish on any open
subinterval by \eqref{eq:full}.
By symmetry and closedness we obtain $\sigma(pg_0)=[-6,6]$.

To prove $\sigma(pf)\subseteq[-3,3]$, approximate $f$ uniformly
by trigonometric polynomials with frequencies in $[-1,1]$. Each product
with $p$ has spectrum in $[-1,1]+[-2,2]$.
By \eqref{eq:pratio} these products converge to $pf$ in tempered distributions.
In each open subinterval of $(-6,6)$ with rational endpoints,
choose a test function $\psi$ with $\langle\F(pg_0),\psi\rangle\ne0$.
The affine function
$\lambda\mapsto\langle\F(pg_0),\psi\rangle+\lambda\langle\F(pf),\psi\rangle$
has at most one real zero.
Exclude zero and the possible roots for all intervals with
rational endpoints. Only countably many values have been excluded.
For each remaining $\lambda$, the support of $\F(pg)$ meets
every nonempty open subinterval of $(-6,6)$, since each contains
one with rational endpoints. The inclusion $\sigma(pg)\subseteq[-6,6]$
and closedness give
\eqref{eq:weighted}.
\end{proof}

Fix $\lambda$ as in Lemma~\ref{le:coupling}. By
Lemma~\ref{le:adjointsupport}, $\sigma(p_*g_*)=[-6,6]$ for every
$(a_*,g_*)\in H_{(a,g)}$. We use this identity to choose a factor
$d$ with Fourier support in a prescribed pair of intervals such
that $gd$ is again a witness for $a$.

\begin{Lemma}[An input in a given interval]\label{le:interval}
For every nonempty open interval $I$ with $I\Subset(0,6)$ or
$I\Subset(-6,0)$, there exists a real almost periodic function
$d$ such that
\begin{equation}\label{eq:scalarwindow}
 \sigma(d)\Subset I\cup(-I),\qquad \modu(d)\subseteq\modu(a),
 \qquad gd\ \text{is a witness for }a .
\end{equation}
\end{Lemma}

\begin{proof}
Consider the matrix
\[
 B=\begin{pmatrix}-1&0\\g&a\end{pmatrix},\qquad V=\R e_1.
\]
Every phase of $B$ corresponds to a joint phase
$(a_*,g_*)\in H_{(a,g)}$. A bounded adjoint solution there
satisfies $y_2=c p_*$ and $y_1'=y_1-cg_*p_*$. For $c=0$ we have
$y_1'=y_1$, so boundedness on $\R$ gives $y_1=0$.
For $c\ne0$ we obtain
\[
       (i\xi-1)\F y_1=-c\,\F(g_*p_*).
\]
Since $i\xi-1$ has no real zero, $\sigma(y_1)=[-6,6]$.
Thus every nonzero bounded adjoint solution has a projection
onto $V$ whose spectrum meets $U=I\cup(-I)$.
By Corollary~\ref{pr:reduce}\textup{(i)} we can therefore reduce
the forcing $(0,f)$ to $V$ and $U$. Writing the remainder as
$(\beta,0)$ gives
\[
       0=u_1'+u_1+\beta,\qquad f=L_a u_2-gu_1,
\]
where $\sigma(\beta)\Subset I\cup(-I)$ and all modules are contained in $\modu(B,f)=\modu(a)$.
Put $d=-u_1$. Taking Bohr coefficients of $d'+d=\beta$ gives
$(1+i\xi)\widehat d(\xi)=\widehat\beta(\xi)$.
Since $1+i\xi\ne0$ for real $\xi$, we obtain
$\spb(d)=\spb(\beta)$ and hence $\sigma(d)=\sigma(\beta)$.
The second equation gives $gd=f-L_a u_2$.
Subtracting $u_2$ from a solution for $f$ gives one for $gd$,
and adding $u_2$ gives the converse. Both operations preserve
boundedness and almost periodicity.
\end{proof}

The equations used below have the same form for inputs with
spectrum in the closed band. We give the precise solvability
condition, including the possible constant term.

\begin{Lemma}\label{le:closedline}
Let $0\le r<s$ and let $a,g,h,k,H,b$ be real almost periodic
functions. Suppose that $g$ is a witness for $a$,
$\sigma(h)\cap(-s,s)=\varnothing$ and $\sigma(b)\subseteq[-r,r]$.
Fix $\varepsilon\in\R$ and put $m=\widehat b(0)$.
Let $z_0$ denote the unique mean-zero almost periodic primitive
of $hb$, which exists by the spectral gap $s-r>0$.
Assume that $Hb$ has an almost periodic primitive and that
$L_a w=gz_0+kb$ has an almost periodic solution.
Then the system
\begin{equation}\label{eq:generalband}
 \begin{aligned}
 x_1'&=z+(1+H)b,& x_2'&=(\varepsilon+\cos(2st))b,\\
 z'&=hb,& w'&=aw+gz+kb
 \end{aligned}
\end{equation}
has a bounded solution if and only if
\begin{equation}\label{eq:closedrule}
 \varepsilon m=0,\qquad
 b-m\ \text{has an almost periodic primitive}.
\end{equation}
When \eqref{eq:closedrule} holds, system \eqref{eq:generalband}
has an almost periodic solution if and only if $m=0$.
\end{Lemma}

\begin{proof}
Products of approximating Bohr polynomials show that
$\sigma(hb)$ misses $(-(s-r),s-r)$ and that
$\sigma(b\cos(2s\,\cdot))$ misses $(-(2s-r),2s-r)$.
Indeed each sum of exponents has modulus at least the corresponding
difference, and uniform limits preserve the vanishing of each
coefficient in the open interval. Thus $z_0$ exists, has the
same gap as $hb$ and itself has an almost periodic primitive.
So does $b\cos(2s\,\cdot)$.

Every third component has the form $z=z_0+C$. If $x_1,x_2$
are bounded, the means of their derivatives vanish. Indeed,
$(x_i(T)-x_i(-T))/(2T)\to0$ as $T\to\infty$ for $i=1,2$.
Since $z_0$, $Hb$ and $b\cos(2s\,\cdot)$ have bounded primitives,
their means also vanish. Taking means in the first two equations
therefore gives
\[
             0=C+m,\qquad 0=\varepsilon m .
\]
It follows that $x_1'=z_0+(b-m)+Hb$. Subtracting almost periodic
primitives of $z_0$ and $Hb$ from $x_1$ gives a bounded primitive
of $b-m$. By Favard's theorem for the zero coefficient this
primitive is almost periodic. Conversely, if \eqref{eq:closedrule}
holds, set $z=z_0-m$. The first two equations now read
\[
 x_1'=z_0+(b-m)+Hb,\qquad
 x_2'=\varepsilon(b-m)+b\cos(2st).
\]
Each term on the right has an almost periodic primitive.

Choose an almost periodic $w_0$ with $L_a w_0=gz_0+kb$. The
remaining equation reads
\[
                 L_a(w-w_0)=-mg .
\]
It has a bounded solution for every $m$, since $g$ is a witness.
For $m=0$ take $w=w_0$. If $m\ne0$, every bounded solution
has the same third component $z_0-m$ by the mean calculation.
An almost periodic $w$ would therefore make $(w_0-w)/m$ an
almost periodic solution for $g$, a contradiction.
\end{proof}

\begin{proof}[Proof of Theorem~\ref{ex:finitejump}]
We first take $r=\nu-6$ and $s=\nu$, where $\nu\ge6$.
Put $\mu_j=\nu+12j$. The intervals in \eqref{eq:cells} are
then $(\mu_j-6,\mu_j+6)$. We realize them and their reflections
by translating the interval $(-6,6)$ by $\pm\mu_j$.

\Proofstep{The four-dimensional system}
Let $A_0$ be the matrix in \eqref{eq:basefour} with the coefficient
$a$ and the coupling $g$ of Lemma~\ref{le:coupling}. Put
\[
 h(t)=\sum_{j\in\Lambda}2^{-j}\cos(\mu_jt),\qquad
 T(t)=I+\big(e_2\cos(2\nu t)+e_z h(t)\big)e_1^T .
\]
On $|\operatorname{Im}t|\le\delta<(\log 2)/12$ the $j$th term has modulus at most $e^{\nu\delta}(e^{12\delta}/2)^j$. Differentiating $m$ times only introduces a factor $\mu_j^m$. Thus $h$ is analytic, with all derivatives almost periodic. Since $(T-I)^2=0$, we have $T^{-1}=2I-T$. Define
\begin{equation}\label{eq:newmatrix}
                A=T^{-1}(A_0T-T').
\end{equation}
The change of variables $X=Tu$ takes $u'=Au$ into $X'=A_0 X$.
In fact the first row of $T^{-1}$ is $e_1^T$ and the last is
$e_w^T$. The first and last rows of $A_0T-T'$ are
$e_z^T+h e_1^T$ and $a e_w^T+g(e_z^T+h e_1^T)$, respectively.
Thus $A_{11}=h$, $A_{ww}=a$ and $A_{wz}=g$.
The positive exponents $\mu_j$ of $h$ are distinct, so $\modu(A)$
contains every $\mu_j$ with $j\in\Lambda$, in particular $\mu_0=\nu$.
It also contains $\modu(a)$ and $\modu(g)$. Since $2\nu\in\modu(A)$,
Lemma~\ref{le:module} shows that $T,T^{-1}$ and $A_0$ are
represented on $H_A$.

The matrix $A$ is real analytic and almost periodic by \eqref{eq:newmatrix}.
If $\nu=m/l$ is rational, $h,h'$ and $\cos(2\nu t)$ have common period $2\pi l$.
Combining them with approximants of $a,g$ of period $2\pi2^n$ gives approximants of $A$ of period $2\pi l2^n$.
In this case $A$ is therefore limit-periodic.

With input $bv_\varepsilon$, the equations for $X$ become
\begin{equation}\label{eq:oldinput}
 \begin{aligned}
 x_1'&=z+b, &x_2'&=(\varepsilon+\cos(2\nu t))b,\\
 z'&=hb, &w'&=aw+gz.
 \end{aligned}
\end{equation}
Indeed, $Tv_\varepsilon=(1,\varepsilon+\cos(2\nu t),h,0)^T$.
Since $T$ and $T^{-1}$ are almost periodic, the change of variables
preserves both boundedness and almost periodicity in either direction.

\Proofstep{The universal radius and reachability}
Fix $A_*\in H_A$ and let $T_{t_n}A\to A_*$ uniformly.
Since $\Lambda$ is countable, compactness and a diagonal argument
give a common subsequence along which
$T_{t_n}(a,g)\to(a_*,g_*)$ uniformly and $\mu_jt_n\to\alpha_j$
modulo $2\pi$ for every $j\in\Lambda$. The absolute bounds $2^{-j}$ and $2^{-j}\mu_j$ for the terms
of $h$ and $h'$ are summable and independent of the translations.
We may therefore pass to the limit in \eqref{eq:newmatrix}.
Thus the two nonconstant entries of $T_*$ are
\[
 h_*(t)=\sum_{j\in\Lambda}2^{-j}\cos(\mu_jt+\alpha_j),
 \qquad\cos(2\nu t+2\alpha_0).
\]
Let $A_{0,*}$ be the matrix of \eqref{eq:basefour} with
coefficients $a_*,g_*$. The identity
$T_*'=A_{0,*}T_*-T_*A_*$ gives
\[
 \widetilde y'+A_*^T\widetilde y
   =T_*^T(y'+A_{0,*}^Ty),\qquad \widetilde y=T_*^Ty.
\]
This identity gives a bijection between the two spaces of adjoint
solutions. Since $T_*^T$ and $T_*^{-T}$ are bounded, corresponding
solutions are either both bounded or both unbounded.
In the coordinates of \eqref{eq:basefour},
\[
 y_1,y_2\text{ are constant},\qquad
 y_w=c p_*,\qquad y_z'=-y_1-c p_*g_*.
\]
The bound \eqref{eq:pratio} at the phase $a_*$ gives
\[
 p_*(t)\le C(1+|t|)^{\log_2(3/2)},\qquad
 |y_z(t)|\le |y_z(0)|+|t|\big(|y_1|+C|c|\un g(1+|t|)^{\log_2(3/2)}\big).
\]
For $v_\varepsilon=e_1+\varepsilon e_2$ we have
\[
 \widetilde y\cdot v_\varepsilon
 =y_1+\varepsilon y_2+y_2\cos(2\nu t+2\alpha_0)
                       +y_z(t)h_*(t).
\]
Since the orthogonal projection is
$P_{V_\varepsilon}\widetilde y
=v_\varepsilon(\widetilde y\cdot v_\varepsilon)/(1+\varepsilon^2)$,
its spectrum is exactly that of this scalar observation.

To prove reachability we must include unbounded adjoint solutions.
The polynomial bounds allow us to take their Fourier transforms
as tempered distributions. We consider only nonzero solutions.

Suppose $c\ne0$. Away from zero, $\F y_z$ and $\F y_z'$ have
the same support, and the term $-y_1$ in $y_z'$ contributes only
at zero. Hence $\sigma(y_z)=[-6,6]$ by the joint phase identity
for $p_*g_*$ and closedness. The partial sums of $h_*$ converge
uniformly and $y_z$ has polynomial growth. Hence $\F(h_*y_z)$ is
the sum of the translates of $\F y_z$ by $\pm\mu_j$ with coefficients
$2^{-j-1}e^{\pm i\alpha_j}$. The sum is locally finite since
the supports lie in $\pm\mu_j+[-6,6]$.
On $(\nu-6,\nu)$ the transform of the observation reduces to
\[
             \tfrac12 e^{i\alpha_0}(\F y_z)(\xi-\nu).
\]
Indeed, the next possible positive interval begins at $\nu+6$,
the negative shifts have support in $(-\infty,0]$, and the other
terms are supported in $\{0,\pm2\nu\}$. The displayed distribution
is nonzero on every open subinterval of $(\nu-6,\nu)$, since
$(-6,0)\subseteq\sigma(y_z)$. By closedness the observed spectrum
contains $\nu-6$. When $\nu=6$ the two innermost intervals touch
at zero. The argument on the open interval gives the endpoint
even in this case.

Suppose $c=0$. Then $y_z=C-y_1t$. If this affine function is
nonzero, its transform is a nonzero linear combination of the
mass at zero and its derivative. The first cosine in $h_*$ shifts
it to $\nu$ with coefficient $e^{i\alpha_0}/2$. No other term
contributes at $\nu$, even if some $\mu_j$ equals $2\nu$.
Thus the observed spectrum contains $\nu$.
If $y_z=0$, then $y_1=0$ and $y_2\ne0$. The observation reduces
to $y_2(\varepsilon+\cos(2\nu t+2\alpha_0))$. Its spectrum has
distance zero from the origin for $\varepsilon\ne0$ and distance
$2\nu$ for $\varepsilon=0$.

In particular, the distance is at most $\nu$ for
$\varepsilon\ne0$ and at most $2\nu$ for $\varepsilon=0$.
Both bounds are attained by bounded adjoint solutions.
For $\varepsilon\ne0$, take $y=e_z$, whose observation is $h_*$
with smallest positive exponent $\nu$. For $\varepsilon=0$ take
$y=e_2$. In each case $\widetilde y=T_*^Ty$ is bounded.
At the original phase both of these transformed solutions are
almost periodic, since $T$ is. Thus \eqref{eq:allrad} gives
\[
 R_{\rm all}(A,V_\varepsilon)=
 \begin{cases}2\nu,&\varepsilon=0,\\ \nu,&\varepsilon\ne0.\end{cases}
\]
In all three cases the observation has nonempty spectrum. Thus
$V_\varepsilon$ is fully reachable.

\Proofstep{Necessity of the frequency condition}
We shall use the implication
\begin{equation}\label{eq:far}
 z\ \text{almost periodic},\quad \sigma(z)\cap(-6,6)=\varnothing
 \quad\Longrightarrow\quad L_aw=gz\ \text{has an almost periodic solution}.
\end{equation}
Indeed, approximate each factor uniformly by Bohr polynomials
using only exponents of that factor. This gives $\sigma(gz)\subseteq[-4,4]+\sigma(z)$.
The sum on the right is closed since the first set is compact.
For $|\xi|\le4$ and $|\zeta|\ge6$,
$|\xi+\zeta|\ge|\zeta|-|\xi|\ge2$, so \eqref{eq:endinv} applies.

Let $b$ be a real almost periodic forcing of mean zero with no
exponent in
\[
             \bigcup_{j\in\Lambda}\big(\{\pm\mu_j\}+(-6,6)\big).
\]
Assume that \eqref{eq:oldinput} has a bounded solution. Its component $z$ is a bounded primitive of $hb$, hence almost periodic. Here we apply Favard's theorem~\cite{Fav} with zero coefficient. It provides
an almost periodic primitive whenever a bounded one exists.
All primitives then differ from it by constants.
Integrating the first equation and dividing by the length of the interval gives $\widehat z(0)=-\widehat b(0)=0$.
For $\xi\ne0$, integration by parts and the uniform convergence of the series for $h$ give
\[
 i\xi\widehat z(\xi)=\sum_{j\in\Lambda}2^{-j-1}
       \big(\widehat b(\xi-\mu_j)+\widehat b(\xi+\mu_j)\big).
\]
The boundary term after averaging on $[-L,L]$ has modulus at most $\un z/L$.
For $0<|\xi|<6$ the right side vanishes. Since $\widehat z(0)=0$, we have
$\sigma(z)=\overline{\spb(z)}\subseteq\R\setminus(-6,6)$.
The first two components are bounded primitives of almost periodic
functions, hence almost periodic. Keeping $x_1,x_2,z$ and applying
\eqref{eq:far} to the last equation gives an almost periodic solution.

Suppose $J\cap\mathcal W_\Lambda=\varnothing$ and
$\spb(b)\subseteq J\cup(-J)$. Such a $b$ has mean zero and no
exponent in the indicated union, and therefore cannot be a witness
on any of the lines. This proves necessity in \textup{(ii)}, even when
$\spb(b)$ is unbounded or accumulates at zero.

Now take any $b$ with $\sigma(b)\subseteq[-(\nu-6),\nu-6]$.
Apply Lemma~\ref{le:closedline} with $s=\nu$, $r=\nu-6$ and
$H=k=0$. Indeed, $\sigma(h)$ misses $(-\nu,\nu)$, so the
mean-zero primitive $z_0$ of $hb$ has spectrum disjoint from
$(-6,6)$. Formula \eqref{eq:far} provides the required almost
periodic solution for $gz_0$. Thus \eqref{eq:closedrule} proves
the assertion on the closed band, including the case $\nu=6$
in which $b$ is constant. In particular, for
$\varepsilon\ne0$ boundedness of a solution there implies the
existence of an almost periodic solution. For $\varepsilon=0$, $b=-1$ has
$m=-1$ and $b-m=0$, so $-e_1$ is a constant witness on $H_A$.

\Proofstep{One forcing for all the input lines}
For the converse in \textup{(ii)}, suppose $J$ meets
$(\mu_j-6,\mu_j+6)$ for some $j\in\Lambda$. Since this intersection
is open and nonempty, it contains an open interval $J'$ such that
\[
 \overline{J'}\subseteq J\cap(\mu_j-6,\mu_j+6),\qquad
 \mu_j,2\nu\notin\overline{J'} .
\]
Put $I=J'-\mu_j$. Its closure lies either in $(-6,0)$ or in $(0,6)$.
By Lemma~\ref{le:interval} choose $d$ satisfying
\eqref{eq:scalarwindow} for this $I$. To obtain a witness in
the last equation, it suffices by \eqref{eq:far} to arrange
that $z=d+W$ with
$\sigma(W)$ disjoint from $[-6,6]$. We therefore choose $b$
so that $hb-d'$ has no frequencies in $[-6,6]$.
Choose a real $m\in C_c^\infty(I)$ equal to one near $\sigma(d)\cap I$
and put $Z=(\F^{-1}m)*d$. Since $I\cap(-I)=\varnothing$ and $d$ is real,
\[
 \widehat{Z+\overline Z}(\xi)
 =m(\xi)\widehat d(\xi)+m(-\xi)\overline{\widehat d(-\xi)}
 =\big(m(\xi)+m(-\xi)\big)\widehat d(\xi)=\widehat d(\xi).
\]
Thus $d=Z+\overline Z$ and $\sigma(Z)\Subset I$. In particular $Z'$
is almost periodic. Also $Z\ne0$, since $gd$ is a witness.
Define
\begin{equation}\label{eq:commoninput}
           b=2^{j+1}\big(e^{i\mu_jt}Z'+e^{-i\mu_jt}\overline{Z'}\big).
\end{equation}
Since $\sigma(Z)\Subset I$ and $I+\mu_j=J'$, we have $\sigma(b)\Subset J'\cup(-J')$.
Moreover, $\modu(b)\subseteq\modu(A)$ since neither the multiplier nor differentiation introduces new frequencies and $\mu_j\in\modu(A)$.

The factor $2^{j+1}$ cancels the Fourier coefficient $2^{-j-1}$
at $\mu_j$ and at $-\mu_j$, giving
\[
 2^{-j}\cos(\mu_jt)b
   =d'+e^{2i\mu_jt}Z'+e^{-2i\mu_jt}\overline{Z'} .
\]
To see that all frequencies of $hb-d'$ have modulus strictly
greater than six, consider the translates of the spectrum of
$Z'$. Their frequencies have the form
\[
       \xi+\mu_j\pm\mu_k,\qquad \xi\in\sigma(Z),\quad k\in\Lambda .
\]
The term with $k=j$ and the minus sign, together with its conjugate,
is precisely $d'$.
Every other shift has modulus at least $12$, since
$\mu_j+\mu_k\ge2\nu\ge12$ and $|\mu_j-\mu_k|\ge12$ for $k\ne j$.
Put $\delta=6-\max_{\xi\in\sigma(Z)}|\xi|>0$. For all these shifts,
\[
 |\xi+\mu_j\pm\mu_k|\ge|\mu_j\pm\mu_k|-|\xi|
 \ge 12-(6-\delta)=6+\delta .
\]
The same bound holds for the conjugate terms, uniformly in $k$.
Passing to the uniform limit in each Bohr coefficient gives $\sigma(hb-d')\cap(-6-\delta,6+\delta)=\varnothing$.
Let $W$ be the mean-zero almost periodic primitive of $hb-d'$ and set $z=d+W$.
Then $z'=hb$ and $\sigma(W)$ misses $[-6,6]$. By \eqref{eq:far} the equation $L_aw=gW$ has an almost periodic solution.

Since the spectra of $d,W,b$ avoid a neighborhood of zero, $z+b$ has an almost periodic primitive.
So does $(\varepsilon+\cos(2\nu t))b$, as $\overline{J'}$ avoids $2\nu$ and zero.
We take these primitives as $x_1,x_2$ for each $\varepsilon$.
Adding the almost periodic solution for $gW$ to a bounded solution
for $gd$ gives a bounded last component. Conversely, subtracting
it from an almost periodic solution for $gz$ would give one for
$gd$, contradicting \eqref{eq:scalarwindow}.
To exclude a different almost periodic solution, observe that
any other third component has the form $z+C$. Taking means in
$x_1'=z+C+b$ forces $C=0$ for every bounded solution, since both
$z$ and $b$ have mean zero.
Hence a single $b$, given by \eqref{eq:commoninput}, makes
$bv_\varepsilon$ a witness for every $\varepsilon\in\R$.

For $\varepsilon\ne0$ and $\eta>0$ take $J=(\nu-6,\nu-6+\eta)$.
Since $0\in\Lambda$, the preceding construction gives a witness
with $\sigma(b)\Subset J\cup(-J)$. Combining this with the
exclusion of the closed band gives
\[
 \nu-6\le R(A,V_\varepsilon)
 \le\sup_{\xi\in\spb(b)}|\xi|<\nu-6+\eta .
\]
Letting $\eta\downarrow0$ proves equality with $\nu-6$.
The infimum is unattained. On $V_0$ the constant witness
$-e_1$ gives $R(A,V_0)=0$ and attains the infimum.

\Proofstep{Change of time scale}
For the prescribed $0\le r<s$ put $\tau=(s-r)/6$ and $\nu=s/\tau$.
Then $\nu\ge6$, $\tau(\nu-6)=r$ and $\tau\nu=s$. Replace $A$ by
$A_\tau(t)=\tau A(\tau t)$. The map $x(t)\mapsto x(\tau t)$
takes the equation for $b$ to that for $b_\tau(t)=\tau b(\tau t)$.
It preserves boundedness and almost periodicity in both directions.
For $u_\tau(t)=u(\tau t)$ we have
$L_{A_\tau}u_\tau(t)=\tau(L_Au)(\tau t)$.
A change of variables in the mean gives $\widehat{b_\tau}(\xi)=\tau\widehat b(\xi/\tau)$.
The same identity holds entrywise for $A_\tau$.
Thus both modules scale by $\tau$, and the decomposition
$g=L_Au+b$ becomes $g_\tau=L_{A_\tau}u_\tau+b_\tau$,
where $g_\tau(t)=\tau g(\tau t)$. Applying the same argument with
$1/\tau$ gives
\[
 R(A_\tau,V)=\tau R(A,V),\qquad
 R_{\rm all}(A_\tau,V)=\tau R_{\rm all}(A,V).
\]
The map $B\mapsto B_\tau$ is a homeomorphism of $H_A$ onto
$H_{A_\tau}$, since
\[
 T_t(B_\tau)=(T_{\tau t}B)_\tau,\qquad
 \un{B_\tau-C_\tau}=\tau\un{B-C}.
\]
At corresponding phases the fundamental matrices satisfy
$\Phi_\tau(t,B_\tau)=\Phi(\tau t,B)$ by differentiation and
uniqueness. As $\tau\R=\R$, the defining spans of the reachable
spaces agree. A constant witness remains constant, and the excluded
closed band scales to $[-r,r]$. Also $\widehat{b_\tau}(0)=\tau\widehat b(0)$
and a primitive of $b-\widehat b(0)$ becomes one of
$b_\tau-\widehat{b_\tau}(0)$ by composition with $t\mapsto\tau t$.
Thus \eqref{eq:closedrule} is preserved. Since
\[
 \tau(\mu_j-6,\mu_j+6)=(r+j\ell,r+(j+1)\ell),
\]
applying the unscaled result to $\tau^{-1}J$ proves both directions
of part~\textup{(ii)}. Finally, if $r/s$ is rational, so is
$\nu=6s/(s-r)$, and the change of time preserves limit-periodicity.
\end{proof}

\section{Interpolation at countably many frequencies}\label{sec:tones}

Fix $0\le r<s$ and an at most countable set $E\subseteq(r,\infty)$.
We retain the radii of Theorem~\ref{ex:finitejump} and prescribe
$\sin(\lambda t)v_\varepsilon$ as a witness at the original phase
for every $\lambda\in E$ and every $\varepsilon\in\R$.
Theorem~\ref{th:tones} also treats finite linear combinations of
these sinusoids and identifies the two resonances. The exclusion
of frequencies outside $E$ requires a further construction in
Section~\ref{sec:exact}.

At each step we approximate a new forcing by a function $L_a u$.
We then correct the error by solving finitely many equations
with a single real function. The norm estimate for this correction
may depend on the finite list of frequencies. Choosing the accuracy
of the approximation after fixing the list allows the frequencies
to be arbitrarily close.

The following lemma gives a sufficient condition for approximation
in terms of return times.
For related results on approximation and invariant sections of
isometric cocycles, see Coronel, Navas and
Ponce~\cite{CNP} and Ponce~\cite{Pon}.

\begin{Lemma}\label{le:returns}
Let $a$ be a real almost periodic scalar function. Suppose that
there is a sequence $\tau_m>0$ such that
\[
 \|T_{\tau_m}a-a\|_\infty\longrightarrow0,\qquad
 \sup_{m,t}\left|\int_t^{t+\tau_m}a(v)\dd v\right|<\infty .
\]
Let $\xi\in\R$ be such that $e^{i\xi\tau_m}$ does not converge to
$1$. For every $H\in C(H_a,\C)$ the function $e^{i\xi t}H(A_t)$,
where $A_t=T_t a$, is a uniform limit on $\R$ of functions $L_a u$
with $u,u'$ complex almost periodic.
\end{Lemma}

\begin{proof}
On $K=H_a$ put $R_t\omega=\omega\cdot t$, $\mathbf a(\omega)=\omega(0)$
and write $D$ for differentiation along the flow. For $U,DU\in C(K,\C)$
the function $u(t)=e^{i\xi t}U(A_t)$ satisfies
\[
 L_a u(t)=e^{i\xi t}[(D+i\xi-\mathbf a)U](A_t).
\]
Both $u$ and $u'$ are almost periodic. Thus it suffices to prove
that the range of $D+i\xi-\mathbf a$ is dense in $C(K,\C)$.

If the range were not dense, the Hahn--Banach and Riesz
representation theorems would give a nonzero finite complex
measure $\mu$ annihilating it.
For $F\in C(K,\C)$ set
\[
 P_t(\omega)=\exp\left(-\int_0^t\mathbf a(R_v\omega)\dd v\right),
 \qquad S_tF=e^{i\xi t}P_t(F\circ R_t).
\]
The identity $P_{t+h}=P_h(P_t\circ R_h)$ gives $S_hS_t=S_{t+h}$.
Put $U=\int_0^t S_vF\dd v$. By continuity in the uniform norm,
\[
 \frac{S_hU-U}{h}
 =\frac1h\left(\int_t^{t+h}S_vF\dd v-\int_0^hS_vF\dd v\right)
 \longrightarrow S_tF-F .
\]
Since $(e^{i\xi h}P_h-1)/h\to i\xi-\mathbf a$ uniformly,
subtracting $h^{-1}(e^{i\xi h}P_h-1)(U\circ R_h)$ shows that
$DU$ exists, is continuous and satisfies
$(D+i\xi-\mathbf a)U=S_tF-F$. Hence
$\int S_tF\dd\mu=\int F\dd\mu$ for every $F$ and $t$.

Write $\mu=\theta m$, where $m=|\mu|$ and $|\theta|=1$ almost
everywhere with respect to $m$. The integral identity gives the
first equality below. Taking total variations gives the second,
since $R_t$ is invertible and $P_t>0$.
\[
 \mu=(R_t)_*(e^{i\xi t}P_t\mu),\qquad m=(R_t)_*(P_t m).
\]
Pulling $\mu=\theta m$ back by $R_t$, we obtain
$(\theta\circ R_t)P_t m=e^{i\xi t}\theta P_t m$. Since $P_t>0$,
\begin{equation}\label{eq:polar}
      \theta(R_t\omega)=e^{i\xi t}\theta(\omega)
        \qquad\text{for $m$-almost every $\omega$, for each fixed $t$.}
\end{equation}
Take $t=\tau_j$ in \eqref{eq:polar}. If $T_{s_l}a\to\omega$,
then for each fixed $j$,
\[
 \left|\int_0^{\tau_j}\omega(v)\dd v\right|
 =\lim_{l\to\infty}\left|\int_{s_l}^{s_l+\tau_j}a(v)\dd v\right|
 \le C ,
\]
where $C$ is the supremum in the hypothesis. Thus
$P_{\tau_j}\ge c=e^{-C}>0$ for all $j$ and $\omega$. For $U\in L^1(m)$,
\[
 \int |U\circ R_{\tau_j}|\dd m
 \le c^{-1}\int |U\circ R_{\tau_j}|P_{\tau_j}\dd m
 =c^{-1}\int |U|\dd m .
\]
The maps $R_{\tau_j}$ converge uniformly to the identity. Indeed,
$\|T_{\tau_j}\omega-\omega\|_\infty=\|T_{\tau_j}a-a\|_\infty$
first on the orbit and then on its closure by continuity. For continuous $U$,
\[
 \|\theta\circ R_{\tau_j}-\theta\|_{L^1(m)}
 \le (1+c^{-1})\|\theta-U\|_{L^1(m)}
       +\|U\circ R_{\tau_j}-U\|_{L^1(m)}.
\]
Let $j\to\infty$ with $U$ fixed and then approximate $\theta$
in $L^1(m)$ by continuous functions. We obtain
\[
 |e^{i\xi\tau_j}-1|m(K)
 \overset{\eqref{eq:polar}}{=}
 \|\theta\circ R_{\tau_j}-\theta\|_{L^1(m)}\longrightarrow0.
\]
Since $m(K)>0$, this contradicts the choice of $\xi$.
\end{proof}

For the coefficient $a$ used below, Lemma~\ref{le:returns} gives
uniform approximation at every frequency outside $\modu(a)$.
We use the estimate in Lemma~\ref{le:finiteinterp} to pass from
this approximation to exact interpolation.

\begin{Theorem}\label{th:tones}
Let $0\le r<s$ and let $E\subseteq(r,\infty)$ be at most countable.
There exists a real analytic almost periodic matrix $A$ of order four
with the following properties.
\begin{enumerate}
\item For every $\varepsilon\in\R$ the line
$V_\varepsilon=\R(e_1+\varepsilon e_2)$ is fully reachable and
\begin{equation}\label{eq:tonesrad}
 (R(A,V_\varepsilon),R_{\rm all}(A,V_\varepsilon))=
 \begin{cases}(0,2s),&\varepsilon=0,\\(r,s),&\varepsilon\ne0.\end{cases}
\end{equation}
For $\varepsilon=0$ a constant forcing attains the first radius.
For every $\varepsilon\ne0$, no $V_\varepsilon$-valued witness has
spectrum in $[-r,r]$, even without a module restriction.

\item We have $E\subseteq\modu(A)$. At the original phase $A$,
$\sin(\lambda t)(e_1+\varepsilon e_2)$ is a witness for every
$\lambda\in E$ and every $\varepsilon\in\R$.
More generally, let $b$ be any nonzero real trigonometric polynomial
\begin{equation}\label{eq:tonespoly}
 b(t)=\sum_{\lambda\in F}
       (c_\lambda\cos(\lambda t)+s_\lambda\sin(\lambda t)),
 \qquad F\subseteq E\text{ finite}.
\end{equation}
Set $c_\lambda=s_\lambda=0$ for $\lambda\notin F$. If $c_s=c_{2s}=0$,
then $b(e_1+\varepsilon e_2)$ is a witness for all $\varepsilon$.
If $c_s\ne0$ or $c_{2s}\ne0$, there is no bounded solution for any $\varepsilon$.
\end{enumerate}
\end{Theorem}

We prove Theorem~\ref{th:tones}\textup{(ii)} for a larger set.
The extra frequencies will allow us to approach $r$ from above
even if $E$ is empty. Choose a countable
dense set $\widetilde E\subseteq(r,\infty)$ containing $E\cup\{s,2s\}$.
Enumerate $\widetilde E$ without repetition, starting with
$\lambda_1=s,\lambda_2=2s$.
Let $G$ be the additive group generated by $\widetilde E$.
Choose $\kappa>0$ so that
\begin{equation}\label{eq:free}
          3\kappa<s-r,\qquad
          \Gamma=\kappa\Z[1/2],\qquad \Gamma\cap G=\{0\}.
\end{equation}
The condition $\Gamma\cap G=\{0\}$ excludes only countably
many choices of $\kappa$, namely the positive ratios of elements
of $G$ to nonzero dyadic rationals. In particular,
the cosets $\pm\lambda_j+\Gamma$ are pairwise distinct. Indeed,
a difference of two distinct signed frequencies lies in
$G\setminus\{0\}$.

Denote the unscaled functions of Section~\ref{sec:examples} by
$a_0,p_0$ and put $a(t)=\kappa a_0(\kappa t)$,
$p(t)=p_0(\kappa t)$. The scale in \eqref{eq:free} is independent
of the choice made for the planar system. The scaling argument
in the proof of Theorem~\ref{th:planar} gives
$\modu(a)=\Gamma$, $\un a\le\kappa/2$ and \eqref{eq:kappa}.
At every phase the normalized adjoint solution has Fourier
support $[-2\kappa,2\kappa]$.

Let $\mathcal M$ be the uniform closure of the set of $L_a u$
with $u,u'$ complex almost periodic. We shall use the implication
\begin{equation}\label{eq:offgroup}
      v\text{ almost periodic},\quad\spb(v)\cap\Gamma=\varnothing
       \quad\Longrightarrow\quad v\in\mathcal M .
\end{equation}
For $\tau_m=2\pi 2^m/\kappa$ the first $m+1$ factors of
$p(t+\tau_m)$ and $p(t)$ coincide. The corresponding terms in
$a$ also coincide. Since $|(\log q)'|\le1/4$,
\[
 \begin{aligned}
 \un{T_{\tau_m}a-a}
 &\le \tfrac{\kappa}2\sum_{j>m}2^{-j}
 =\kappa 2^{-m-1},\\
 \left|\int_t^{t+\tau_m}a(v)\dd v\right|
 &=\left|\log\frac{p(t+\tau_m)}{p(t)}\right|
 \le \tfrac14\kappa\tau_m\sum_{j>m}2^{-j}=\tfrac\pi2 .
 \end{aligned}
\]
Suppose $e^{i\xi\tau_m}\to1$. Write
$2^m\xi/\kappa=k_m+\delta_m$ with $k_m\in\Z$ and $\delta_m\to0$.
Then $\delta_{m+1}-2\delta_m=2k_m-k_{m+1}$ is an integer tending
to zero. For some $m_0$ we have $\delta_{m_0+l}=2^l\delta_{m_0}$
for every $l\ge0$. Thus $\delta_{m_0}=0$ and
$\xi=\kappa2^{-m_0}k_{m_0}\in\Gamma$. For $\xi\notin\Gamma$,
Lemma~\ref{le:returns} with $H=1$ gives $e^{i\xi t}\in\mathcal M$.
Approximate $v$ uniformly by Bohr polynomials with exponents
in $\spb(v)$. If $\spb(v)\cap\Gamma=\varnothing$, all these
polynomials belong to $\mathcal M$. This proves
\eqref{eq:offgroup}, even when $\overline{\spb(v)}$ meets $\Gamma$.

Rescale the independent forcings $f_j$ of Section~\ref{sec:examples}
by $f_j(t)\mapsto\kappa f_j(\kappa t)$. Write $g$ for the rescaled
$f_0$ and retain the notation $f_j$ for $j\ge1$.
Since $L_a(u(\kappa\,\cdot))=\kappa(L_{a_0}u)(\kappa\,\cdot)$,
this invertible change preserves boundedness, almost periodicity
and uniform approximation. Thus the new forcings belong to
$\mathcal M$, and every nontrivial finite real linear combination
is a witness for $a$. They are represented on $H_a$ and have
spectra in a common compact subset of $(-\kappa,\kappa)$.
In particular, they extend to entire functions by the strip estimate in
Section~\ref{sec:examples}.

\Proofstep{A common coefficient for the prescribed frequencies}
In the coordinates of \eqref{eq:basefour} the desired system will take the form
\begin{equation}\label{eq:shear}
 \begin{aligned}
  x_1'&=z+b, &x_2'&=(\varepsilon+\cos(2st))b,\\
  z'&=\cos(st)b, & w'&=aw+gz+kb .
 \end{aligned}
\end{equation}
We seek a real analytic almost periodic function $k$ satisfying
\begin{equation}\label{eq:sheargap}
             \un k<\eta,\qquad
             \sigma(k)\cap(-r-2\kappa,r+2\kappa)=\varnothing .
\end{equation}
The construction works for any $\eta>0$. The estimate for
the adjoint equation below will determine $\eta$ in terms of
$a,g,r,s$ alone.
For $E_j(t)=e^{i\lambda_jt}$ put
\[
 Z_j(t)=\frac12
 \sum_{\substack{\delta\in\{-s,s\}\\\lambda_j+\delta\ne0}}
 \frac{e^{i(\lambda_j+\delta)t}}{i(\lambda_j+\delta)},\qquad
 F_j=f_{2j-1}+i f_{2j}.
\]
Thus $Z_j'=\cos(st)E_j-\tfrac12\mathbf1_{\{j=1\}}$. Our aim is to solve
\begin{equation}\label{eq:interpolate}
          gZ_j+kE_j=F_j-L_a U_j\qquad(j\ge1),
\end{equation}
with $U_j,U_j'$ complex almost periodic. When $j=1$ we have
removed the constant term of $\cos(st)E_1$ before integrating.
In fact $Z_1=e^{2ist}/(4is)$, so
$(\operatorname{Im}Z_1)'=\cos(st)\sin(st)$, whereas
$\cos^2(st)$ has mean $1/2$ and has no bounded primitive.
A second resonance, at $2s$, occurs in the equation for $x_2$.
We need no bound on $U_j,U_j'$ independent of $j$.

We first solve finitely many equations with a common real
correction $l$. This step requires only that the frequencies be
distinct and greater than $r$. The lemma allows frequencies in $\Gamma$. In
Section~\ref{sec:one} we take $r=0$, with all interpolation
frequencies outside $\Gamma$. Proposition~\ref{pr:sharpinterp}
gives the exact conditions for a list of real frequencies.

\begin{Lemma}[Finite interpolation]\label{le:finiteinterp}
Let $a(t)=\kappa a_0(\kappa t)$, $\kappa>0$, be the scalar coefficient
above. For $r\ge0$ let $\lambda_1,\ldots,\lambda_n$ be \emph{any}
pairwise distinct frequencies greater than $r$, where $n\ge1$.
Put $E_j(t)=e^{i\lambda_jt}$.
There exist a compact set $K_n\subseteq\{\xi:|\xi|>r+2\kappa\}$ and
a constant $C_n>0$, both depending only on $\kappa,r$ and
$\lambda_1,\ldots,\lambda_n$, such that any complex almost periodic
functions $H_1,\ldots,H_n$ admit a decomposition
\begin{equation}\label{eq:finiteinterp}
     H_j=L_a v_j+E_j l,\qquad 1\le j\le n ,
\end{equation}
with the same real function $l$ for all $j$. The functions
$l,l',v_j,v_j'$ are almost periodic, $\sigma(l)\subseteq K_n$ and
\[
 \un l+\sum_{j=1}^n(\un{v_j}+\un{v_j'})
       \le C_n\max_{j\le n}\un{H_j}.
\]
\end{Lemma}

\begin{proof}
Let $c(t)$ be the column formed by the pairs
$(\cos\lambda_jt,\sin\lambda_jt)$, $1\le j\le n$, and put
\[
 B=\begin{pmatrix}-1&0\\c&a I_{2n}\end{pmatrix},\qquad V=\R e_1 .
\]
Set $U=\{\xi:|\xi|>r+2\kappa\}$. We verify the hypothesis of
Corollary~\ref{pr:reduce}\textup{(i)}. Each phase of $B$ has the
same block form, with $a_*\in H_a$ and a column $c_*$ whose
$j$th pair is
$(\cos(\lambda_jt+\theta_j),\sin(\lambda_jt+\theta_j))$.
Indeed, all $n$ sequences $e^{i\lambda_jt_m}$ converge along a
common subsequence of the translates $T_{t_m}B$ defining the phase.
No independence of the angles is required.

Write a nonzero bounded real adjoint solution as $y=(y_1,Y)$.
The two block equations are
\[
 Y'=-a_*Y,\qquad y_1'=y_1-c_*\cdot Y.
\]
Thus $Y=p_*d$, where $d=Y(0)\in\R^{2n}$ and $p_*(0)=1$. If $d=0$,
then $y_1(t)=e^t y_1(0)$, contrary to boundedness and $y\ne0$.
Among the indices with $(d_{2j-1},d_{2j})\ne0$, choose $j$
for which $\lambda_j$ is largest.
Since the $\lambda_i$ are distinct and positive,
\[
 \widehat{c_*\cdot d}(\lambda_j)
 =e^{i\theta_j}(d_{2j-1}-id_{2j})/2\ne0.
\]
Put $S=\spb(c_*\cdot d)$ and $\xi_0=\lambda_j+2\kappa$.
The transform of $p_*(c_*\cdot d)$ is the finite sum
\[
 \sum_{\nu\in S}\widehat{c_*\cdot d}(\nu)\,\F p_*(\,\cdot-\nu).
\]
By the scaled support formula, the summand indexed by $\nu$
has support $[\nu-2\kappa,\nu+2\kappa]$. To isolate its right
endpoint for $\nu=\lambda_j$, set
\[
 \delta=\tfrac12\min\big(\{\lambda_j-r\}\cup
       \{\lambda_j-\nu:\nu\in S,\ \nu\ne\lambda_j\}\big)>0.
\]
For every $\nu\in S\setminus\{\lambda_j\}$,
\[
 \nu+2\kappa\le\xi_0-2\delta,\qquad
 \xi_0-\delta\ge r+2\kappa+\delta.
\]
On $(\xi_0-\delta,\xi_0+\delta)\subseteq U$ only the summand
corresponding to $\lambda_j$ can contribute. Since its support
contains $\xi_0$, it is nonzero in every neighborhood of $\xi_0$.
This argument concerns the support of a distribution and requires
no pointwise value of $\F p_*$ at $2\kappa$. The equation for $y_1$ gives
\[
 (i\xi-1)\F y_1=-\F\big(p_*(c_*\cdot d)\big).
\]
We may divide by $i\xi-1$ locally on $\R$. Thus
$\xi_0\in\sigma(y_1)\cap U$, as required.

Apply Corollary~\ref{pr:reduce}\textup{(i)} with the real forcing
\[
 G=(0,\operatorname{Re}H_1,\operatorname{Im}H_1,\ldots,
             \operatorname{Re}H_n,\operatorname{Im}H_n)^T .
\]
Write $G=L_Bu+\beta e_1$. The compact set $K_n\subseteq U$
and the bound $M_n$ in \eqref{eq:cut} are fixed by $B,V,U$,
independently of $G$. Denote the first component of $u$ by $u_0$
and write each successive pair of remaining components as
$(\operatorname{Re}v_j,\operatorname{Im}v_j)$. Since $a$ and
$u_0$ are real, the block equations give
\[
 \begin{aligned}
 0&=u_0'+u_0+\beta,\\
 H_j&=L_a\operatorname{Re}v_j-u_0\cos(\lambda_jt)
       +i\big(L_a\operatorname{Im}v_j-u_0\sin(\lambda_jt)\big)\\
    &=L_a v_j-E_j u_0 .
 \end{aligned}
\]
Thus the same real function $l=-u_0$ satisfies
\eqref{eq:finiteinterp} for every $j$, and $l'+l=\beta$.
Integration by parts gives
$(1+i\xi)\widehat l(\xi)=\widehat\beta(\xi)$, so
$\sigma(l)=\sigma(\beta)\subseteq K_n$.

Finally, $|G(t)|^2=\sum_j|H_j(t)|^2$. Pointwise, $|v_j|$ and
$|v_j'|$ are bounded by $|u|$ and $|u'|$, respectively.
Also $|l|\le |u|$. Hence
\[
 \un l+\sum_{j=1}^n(\un{v_j}+\un{v_j'})
 \le(n+1)(\un u+\un{u'})
 \le(n+1)M_n\sqrt n\,\max_{j\le n}\un{H_j}.
\]
Thus we may take $C_n=(n+1)\sqrt n\,M_n$.
\end{proof}

The cosets of $\Gamma$ are dense in $\R$. We shall need to retain
exactly the exponents in finitely many of them.

\begin{Lemma}[Projection onto cosets]\label{le:coset}
Let $a$ be an almost periodic scalar function and put
$\Gamma=\modu(a)$. For a union $D$ of $m$ distinct cosets
of $\Gamma$ there is a linear projection
$\Pi_D$ on the complex almost periodic functions such that
\[
  \widehat{\Pi_Dv}(\xi)=\mathbf1_D(\xi)\widehat v(\xi),\qquad
  \un{\Pi_Dv}\le m\un v .
\]
If $D=-D$, the projection preserves real values. For
$\mathcal E_\lambda(t)=e^{i\lambda t}$ it satisfies
\[
 \Pi_{D+\lambda}(\mathcal E_\lambda v)=\mathcal E_\lambda\Pi_Dv,\qquad
 L_a\Pi_Dv=\Pi_D L_av,
\]
where the second identity requires $v,v'$ almost periodic.
\end{Lemma}

\begin{proof}
For an almost periodic function $v$, let $L$ be the kernel of
the projection $H_{(a,v)}\to H_a$. Denote its normalized Haar
measure by $m_L$ and let $V$ represent $v$ on the joint hull. Put
\[
 (\Pi_\Gamma v)(t)=\int_L V(T_t(a,v)\oplus\omega)\dd m_L(\omega).
\]
A character $\chi$ of the joint hull restricts on the orbit to
some $e^{i\xi t}$. Haar invariance gives
\[
 \int_L\chi\dd m_L=\chi(\omega_0)\int_L\chi\dd m_L
                         \qquad(\omega_0\in L).
\]
Thus the average is zero unless $\chi|_L=1$, in which case it is
one. This last condition says that $\chi$ factors through $H_a$.
By Lemma~\ref{le:module} this is equivalent to $\xi\in\Gamma$.
Indeed, if $\xi\in\Gamma$, the representative of $e^{i\xi t}$ on
$H_a$ pulled back to the joint hull agrees with $\chi$ on the
dense orbit. Averaging over $L$ is a contraction in the uniform
norm. Approximate $v$ by Bohr polynomials with exponents in
$\spb(v)$ and lift them to the joint hull. Their lifts converge
uniformly to $V$ by density of the orbit. It follows that
\[
 \widehat{\Pi_\Gamma v}(\xi)=
 \begin{cases}\widehat v(\xi),&\xi\in\Gamma,\\0,&\xi\notin\Gamma.\end{cases}
\]
By Bohr uniqueness, enlarging the joint hull does not change
$\Pi_\Gamma v$. Linearity follows by applying the formula on a common hull
for two functions. For a coset put
\[
 (\Pi_{\gamma+\Gamma}v)(t)
    =e^{i\gamma t}\big(\Pi_\Gamma(e^{-i\gamma\,\cdot}v)\big)(t).
\]
For a finite union $D$ of cosets let $\Pi_D$ be the sum of
the projections onto its distinct cosets. Its norm is at most
the number of these cosets. The coefficient formula and Bohr
uniqueness give $\Pi_D^2=\Pi_D$, and $\Pi_Dv=v$ whenever
$\spb(v)\subseteq D$. Here we use the exponents themselves,
since even one coset can be dense. If $D$ is symmetric,
conjugate symmetry is preserved. We also obtain
\[
 \Pi_D T_t=T_t\Pi_D,\qquad \Pi_{D+\lambda}(\mathcal E_\lambda v)=\mathcal E_\lambda\Pi_D v .
\]
Since $D+\gamma=D$ for every $\gamma\in\Gamma$, $\Pi_D$
commutes with multiplication by $e^{i\gamma t}$ and hence, by
uniform approximation, with multiplication by $a$.
For $v,v'$ almost periodic, the uniform continuity of $v'$ gives
\[
 \left\|\frac{T_h v-v}{h}-v'\right\|_\infty
   \le\sup_{|s|\le |h|}\|T_s v'-v'\|_\infty\longrightarrow0.
\]
Applying $\Pi_D$ to the difference quotients and using translation
invariance gives
\[
 (\Pi_Dv)'=\Pi_Dv',\qquad L_a\Pi_Dv=\Pi_D L_a v .
\]

More generally, if $\Gamma=\modu(B)$ for an almost periodic
matrix $B$, we use the projection $H_{(B,v)}\to H_B$ in the
same integral. Its effect on the coefficients is unchanged.
The argument with exponentials shows that $\Pi_D$ commutes with
multiplication by every scalar function whose exponents lie
in $\Gamma$, and hence entry by entry with multiplication by $B$.
\end{proof}

\begin{proof}[Proof of Theorem~\ref{th:tones}]
At step $n$ we solve \eqref{eq:interpolate} for the first $n$
frequencies with a common coefficient $k_n$. To apply
\eqref{eq:offgroup} at the next step we also restrict the Bohr
exponents of $k_n$ to a finite union of cosets.

\Proofstep{The recursion}
Put $k_0=0$, $\mathcal D_0=\varnothing$ and
\[
    \mathcal D_n=\bigcup_{j\le n}\big((\lambda_j+\Gamma)\cup(-\lambda_j+\Gamma)\big).
\]
Suppose that $k_{n-1}$ is real, $\spb(k_{n-1})\subseteq \mathcal D_{n-1}$
and
\[
 L_a\sum_{i=j}^{n-1}v_{i,j}+E_j k_{n-1}=F_j-gZ_j
                         \qquad(1\le j<n).
\]
For $n=1$ there are no equations to preserve.
Since $\lambda_1=s$, $\mathcal D_n$ contains both $s+\Gamma$ and
$-s+\Gamma$ for $n\ge1$. Put
\[
              H=F_n-gZ_n-E_n k_{n-1}.
\]
We claim that $\spb(H)\subseteq \mathcal D_n+\lambda_n$ and
$H\in\mathcal M$. For the first inclusion we have
\[
 \begin{aligned}
 \spb(F_n)&\subseteq\Gamma\subseteq \mathcal D_n+\lambda_n,\\
 \spb(gZ_n)&\subseteq
   \bigcup_{\delta\in\{-s,s\},\,\lambda_n+\delta\ne0}
                   (\lambda_n+\delta+\Gamma)\subseteq \mathcal D_n+\lambda_n,\\
 \spb(E_n k_{n-1})&\subseteq \mathcal D_{n-1}+\lambda_n
                                 \subseteq \mathcal D_n+\lambda_n .
 \end{aligned}
\]
Each $\lambda_n+\delta$ in the union is a nonzero element of $G$,
as is each $\lambda_n\pm\lambda_j$ with $j<n$. By \eqref{eq:free},
none of the corresponding cosets meets $\Gamma$. This is why we
omitted the constant term in $Z_1$. It follows from \eqref{eq:offgroup}
that $gZ_n,E_n k_{n-1}\in\mathcal M$. Since $F_n\in\mathcal M$ by
construction, we obtain $H\in\mathcal M$.

Apply Lemma~\ref{le:finiteinterp} to the list
$\lambda_1,\ldots,\lambda_n$ to fix $K_n$ and $C_n$.
The strip estimate in Section~\ref{sec:examples} then fixes
$C_{K_n,1}$. With these constants choose $\delta>0$ so that
\[
 2nC_n\max\{1,2C_{K_n,1}\}\delta<\eta\,2^{-n-1}.
\]
No uniform bound in $n$ or lower bound on the separation
of the frequencies is needed. Since $H\in\mathcal M$, we can
now choose $v$ with $v,v'$ complex almost periodic and
$\un{H-L_a v}<\delta$.
In \eqref{eq:finiteinterp} take the data to be $0$ for $j<n$
and $H-L_a v$ for $j=n$. With the resulting $v_j,l$, put
\[
 l_n=\Pi_{\mathcal D_n}l,\qquad
 v_{n,j}=\Pi_{\mathcal D_n+\lambda_j}(v_j+\mathbf1_{\{j=n\}}v).
\]
The equations before projection read
\[
 L_a(v_j+\mathbf1_{\{j=n\}}v)+E_jl=\mathbf1_{\{j=n\}}H.
\]
Apply $\Pi_{\mathcal D_n+\lambda_j}$ from Lemma~\ref{le:coset}. It commutes
with $L_a$ and takes $E_jl$ to $E_j l_n$. For $j=n$ it fixes $H$,
even though it need not fix $L_a v$. We obtain
\begin{equation}\label{eq:step}
 L_a v_{n,j}+E_j l_n=
  \begin{cases}0,&j<n,\\ H,&j=n.\end{cases}
\end{equation}
For $j<n$, adding \eqref{eq:step} to the equation already obtained
at stage $n-1$ preserves its right-hand side. For $j=n$, inserting
$H=F_n-gZ_n-E_n k_{n-1}$ gives the new identity with $k_{n-1}+l_n$.
Since $\mathcal D_n$ is symmetric, $l_n$ is real. Taking closures in
$\spb(l_n)\subseteq\spb(l)$ gives $\sigma(l_n)\subseteq K_n$.
Both $\mathcal D_n$ and $\mathcal D_n+\lambda_j$ consist of $2n$ cosets, so
each projection has norm at most $2n$. Only $v_{n,n}$ involves
the approximant $v$, for which we have no norm bound. For the
remaining terms, commutation with differentiation and the finite
interpolation estimate give
\[
 \begin{aligned}
  \un{l_n}+\sum_{j<n}(\un{v_{n,j}}+\un{v_{n,j}'})
  &\le 2n\left(\un l+\sum_{j<n}(\un{v_j}+\un{v_j'})\right)\\
  &\le 2n C_n\un{H-L_a v}<2n C_n\delta .
 \end{aligned}
\]

Since $\sup_{|\operatorname{Im}z|\le1}|l_n(z)|
\le 2C_{K_n,1}\un{l_n}$, the choice of $\delta$ gives
\[
 \sup_{|\operatorname{Im}z|\le1}|l_n(z)|
    +\sum_{j<n}(\un{v_{n,j}}+\un{v_{n,j}'})<\eta\,2^{-n-1}.
\]
Put $k_n=k_{n-1}+l_n$. Its exponents lie in $\mathcal D_n$, completing the induction.

\Proofstep{Passage to the limit}
The series $k=\sum_{n\ge1}l_n$ converges uniformly on
$|\operatorname{Im}z|\le1$, and $\un k\le\eta/2$.
Cauchy's formula on circles of radius $1/2$ gives
\[
 \un{l_n'}\le 2\sup_{|\operatorname{Im}z|\le1}|l_n(z)|
              \le\eta\,2^{-n}.
\]
Thus $k$ is analytic in the open strip and both $k$ and
$k'=\sum_{n\ge1}l_n'$ are uniform limits on $\R$ of almost periodic
functions. Each summand has compact Fourier support in
$\{\xi:|\xi|>r+2\kappa\}$. For $|\xi|\le r+2\kappa$ we have
$\widehat k(\xi)=\sum_{n\ge1}\widehat{l_n}(\xi)=0$.
Taking the closure of $\spb(k)$ therefore leaves the open
interval $(-r-2\kappa,r+2\kappa)$ disjoint from $\sigma(k)$,
as required in \eqref{eq:sheargap}. The exponents may still
accumulate at either endpoint.

Fix $j$ and put $S_{m,j}=\sum_{n=j}^m v_{n,j}$ for $m\ge j$.
The term $v_{j,j}$ and its derivative are bounded for this
fixed $j$, although the bounds may depend on $j$. They do not
occur in the tail, since $n>m$ implies $j<n$. Thus the estimate
at step $n$ applies to every $v_{n,j}$ in the tail.
Summing the geometric series gives
\begin{equation}\label{eq:tailsteps}
 \sum_{n>m}\left(\un{l_n}+\un{v_{n,j}}+\un{v_{n,j}'}\right)
 \le \eta\,\frac{2^{-m-2}}{1-1/2}=\eta\,2^{-m-1}.
\end{equation}
Thus $S_{m,j}$ and $S_{m,j}'$ converge uniformly to almost periodic
functions $U_j$ and $V_j$. Passing to the limit in
$S_{m,j}(t)-S_{m,j}(0)=\int_0^t S_{m,j}'(v)\dd v$ gives $U_j'=V_j$.
In particular,
\[
 \un{k-k_m}+\un{U_j-S_{m,j}}+\un{U_j'-S_{m,j}'}
 \overset{\eqref{eq:tailsteps}}{\le}\eta\,2^{-m-1}
 \qquad(1\le j\le m).
\]
For fixed $j$, sum \eqref{eq:step} from $n=j$ to $n=m$.
Only the term at $n=j$ can contribute on the right. Hence
\[
 \begin{aligned}
 L_a S_{m,j}+E_j(k_m-k_{j-1})&=F_j-gZ_j-E_j k_{j-1},\\
 L_a S_{m,j}+E_j k_m&=F_j-gZ_j .
 \end{aligned}
\]
Letting $m\to\infty$ in the uniform norm gives \eqref{eq:interpolate}
for each $j$ with the same function $k$.

\Proofstep{The matrix and its module}
Take the matrix $A_0$ of \eqref{eq:basefour} with the present
$a,g$ and define $A$ by \eqref{eq:newmatrix} with
\[
 T=I+\big(e_2\cos(2st)+e_z\cos(st)+e_w k(t)\big)e_1^T.
\]
Since $(T-I)^2=0$, we have $T^{-1}=2I-T$. The entries of
$A_0,T,T^{-1}$ and $T'$ are real analytic and almost periodic,
and so are those of $A$.
For the input $b(e_1+\varepsilon e_2)$ the substitution $X=Tu$
gives \eqref{eq:shear} and preserves boundedness and almost
periodicity in both directions. By \eqref{eq:newmatrix},
\[
 e_1^TA=e_z^T+\cos(st)e_1^T,\qquad
 Ae_w=ae_w,\qquad Ae_z=T^{-1}(e_1+ge_w).
\]
Thus $A_{11}=\cos(st)$, $A_{ww}=a$ and $A_{wz}=g-k$.
It follows that $M=\modu(A)$ contains $s$ and $\Gamma$.
Since $\modu(g)\subseteq\Gamma$, we also have $\modu(k)\subseteq M$.

Suppose $\lambda_j\notin M$. Then
$\spb(gZ_j+kE_j)\subseteq\lambda_j+M$ and $(\lambda_j+M)\cap M=\varnothing$.
Define $\Pi_M$ by the same averaging as $\Pi_\Gamma$, using $A$
in place of $a$. Since $\spb(F_j)\cup\spb(a)\subseteq\Gamma\subseteq M$,
\[
 0=\Pi_M(gZ_j+kE_j)
   \overset{\eqref{eq:interpolate}}{=}F_j-L_a(\Pi_M U_j).
\]
Taking real parts gives $f_{2j-1}=L_a(\operatorname{Re}\Pi_M U_j)$,
contrary to the choice of $f_{2j-1}$. Thus
$E\subseteq\widetilde E\subseteq M$, whence $G+\Gamma\subseteq M$.
In fact
\[
                              M=G+\Gamma .
\]
For the reverse inclusion $M\subseteq G+\Gamma$, observe that
$\spb(k_n)\subseteq \mathcal D_n\subseteq G+\Gamma$ for every $n$.
For each $\xi\notin G+\Gamma$, uniform convergence gives
$\widehat k(\xi)=0$, and $\widehat{k'}(\xi)=i\xi\widehat k(\xi)$.
All entries of $A_0,T,T^{-1}$ and $T'$ thus have exponents in
$G+\Gamma$. Bohr approximation in \eqref{eq:newmatrix} gives the
inclusion, since $G+\Gamma$ is closed under addition.

\Proofstep{The trigonometric inputs}
Let $b$ have the form \eqref{eq:tonespoly}, allowing any finite
$F\subseteq\widetilde E$. Since $\widehat b(0)=0$ and
\[
 \widehat{b\cos(\omega\,\cdot)}(0)
   =\tfrac12\big(\widehat b(\omega)+\widehat b(-\omega)\big)
   =c_\omega/2\qquad(\omega>0),
\]
the means of $z'$ and $x_2'$ in \eqref{eq:shear} are $c_s/2$
and $c_{2s}/2$. Boundedness requires both to vanish. Conversely,
suppose $c_s=c_{2s}=0$. Set
\[
 z=\sum_{\lambda_j\in F}
       \big(c_{\lambda_j}\operatorname{Re} Z_j+s_{\lambda_j}\operatorname{Im} Z_j\big).
\]
Since $c_s=0$, the formula for $Z_j'$ gives $z'=\cos(st)b$.
All the exponentials in $Z_j$ have nonzero frequencies.
Hence both $z$ and $b$ have mean zero. Since $c_{2s}=0$ as well,
the right-hand sides of the first two equations are trigonometric
polynomials of mean zero. Integrating each exponential of
frequency $\xi\ne0$ by division by $i\xi$ gives trigonometric
polynomials $x_1,x_2$. Replacing $z$ by $z+C$ adds $Ct$ to
$x_1$, up to an additive constant. Thus the displayed $z$ is
forced by boundedness of $x_1$.

For the last equation, take real and imaginary parts in
\eqref{eq:interpolate}. Since $a,g,k$ are real,
\[
 \begin{aligned}
 gz+kb
 &=\sum_{\lambda_j\in F}
       (c_{\lambda_j}f_{2j-1}+s_{\lambda_j}f_{2j})\\
 &\quad-L_a\sum_{\lambda_j\in F}
      (c_{\lambda_j}\operatorname{Re}U_j
                 +s_{\lambda_j}\operatorname{Im}U_j).
 \end{aligned}
\]
Since $b\ne0$ and the frequencies are distinct, the first sum
is a nontrivial finite real combination of the $f_j$. It is
therefore a witness for $a$. Subtracting the almost periodic
function inside $L_a$ from each solution for this sum gives
all the solutions for $gz+kb$. Together with the uniquely
determined $z$ and the trigonometric primitives $x_1,x_2$, this
proves Theorem~\ref{th:tones}\textup{(ii)} for $\widetilde E$.

\Proofstep{The closed band}
Let $b$ be any real almost periodic function with
$\sigma(b)\subseteq[-r,r]$ and put $m=\widehat b(0)$. Apply
Lemma~\ref{le:closedline} to \eqref{eq:shear} with $h(t)=\cos(st)$ and $H=0$.
The mean-zero primitive $z_0$ of $hb$ satisfies
\[
 i\xi\widehat{z_0}(\xi)=
   \tfrac12\big(\widehat b(\xi-s)+\widehat b(\xi+s)\big),
 \qquad \operatorname{dist}(0,\sigma(z_0))\ge s-r .
\]
For each product, Bohr approximation as in \eqref{eq:far} gives
\[
   \operatorname{dist}(0,\sigma(gz_0))\ge s-r-\kappa>2\kappa,\qquad
   \operatorname{dist}(0,\sigma(kb))\ge (r+2\kappa)-r=2\kappa.
\]
Here we used $\sigma(g)\subseteq(-\kappa,\kappa)$ and
\eqref{eq:sheargap}. The second estimate may be an equality.
In particular $\sigma(gz_0+kb)$ misses $(-2\kappa,2\kappa)$,
even when $2\kappa$ or $-2\kappa$ is a limit of exponents.
This is precisely the endpoint case allowed by \eqref{eq:kappa},
which gives an almost periodic solution for $gz_0+kb$.
By Lemma~\ref{le:closedline} the existence of a bounded solution
is equivalent to \eqref{eq:closedrule}. For $\varepsilon\ne0$,
bounded solvability forces $m=0$ and gives
an almost periodic solution. For $\varepsilon=0$, $b=-1$
satisfies \eqref{eq:closedrule} with $m=-1$. It is a witness
and $R(A,V_0)=0$. This argument includes $r=0$, when the
closed band admits only constants by Bohr uniqueness.

By density, choose $\lambda_{j_m}\downarrow r$ in $\widetilde E$.
Each forcing $\sin(\lambda_{j_m}t)v_\varepsilon$ satisfies
the two resonance conditions. It is a witness by the preceding
argument and is represented on $H_A$ since
$\widetilde E\subseteq\modu(A)$. For $\varepsilon\ne0$ the
closed band test and these witnesses give, respectively,
\[
 r\le R(A,V_\varepsilon)\le\lambda_{j_m}\qquad(m\ge1).
\]
Letting $m\to\infty$ gives $R(A,V_\varepsilon)=r$. The exclusion
of the closed band proves nonattainment, also when $r=0$.

\Proofstep{The universal radii and full reachability}
It remains to choose $\eta$ in \eqref{eq:sheargap}.
Fix $A_*\in H_A$ and choose $t_j$ with $T_{t_j}A\to A_*$.
By almost periodicity we may take a common subsequence along
which the translates of $a,g,k,k'$ converge uniformly and
$e^{ist_j}\to e^{i\alpha}$. Denote the limits of the first
three translates by $a_*,g_*,k_*$. Passing to the limit in
\[
 k(t_j+t)-k(t_j)=\int_0^t k'(t_j+v)\dd v
\]
identifies the fourth limit with $k_*'$. The two cosines in
$T_*$ are $\cos(st+\alpha)$ and $\cos(2st+2\alpha)$.
As in the proof of Theorem~\ref{ex:finitejump}, the adjoint
solutions at this phase are precisely the functions
$\widetilde y=T_*^Ty$ with $y'=-A_{0,*}^Ty$.
This correspondence preserves boundedness in both directions.
The scalar observation $\widetilde y\cdot(e_1+\varepsilon e_2)$ is
\begin{equation}\label{eq:obspert}
 y_1+\varepsilon y_2+y_2\cos(2st+2\alpha)
       +y_z\cos(st+\alpha)+c p_* k_* ,
\end{equation}
where $y_1,y_2,c$ are constants, $y_w=c p_*$ and
$y_z'=-y_1-cp_*g_*$. By \eqref{eq:pratio} after scaling,
$|p_*(t)|\le C(1+|t|)^\gamma$ uniformly in the phase, with
$\gamma=\log_2(3/2)<1$. Integration gives
\[
 |y_z(t)|\le |y_z(0)|+|y_1t|+C|c|\un g\,|t|(1+|t|)^\gamma .
\]
Thus we can take Fourier transforms even for unbounded adjoint
solutions.

Suppose $c\ne0$. We shall show that the Fourier support of
\eqref{eq:obspert} meets $(r,s)$ at every phase provided $\un k$
is small enough. Take a bounded
solution $x$ of $L_a x=g$. Then $(px)'=pg$, and by
\eqref{eq:pratio} the growth of $px$ is at most of order
$(1+|t|)^{\log_2(3/2)}$. Lemma~\ref{le:isolated} shows that $\sigma(pg)$ cannot be
$\{0\}$. This support is nonempty since $p>0$ and $g\ne0$.
It is symmetric since $pg$ is real, and is contained in
$[-3\kappa,3\kappa]$ by Bohr approximation of $g$ and
$\sigma(p)=[-2\kappa,2\kappa]$. Thus it contains a negative
point in $(r-s,0)$, since $3\kappa<s-r$.

To see that this point persists at every joint phase, observe that
\[
 \frac{p(t+t_j)}{p(t_j)}g(t+t_j)
  =\exp\Big(-\int_0^t a(t_j+v)\dd v\Big)g(t+t_j)
  \longrightarrow p_*(t)g_*(t)
\]
locally uniformly. The uniform polynomial bound in
\eqref{eq:pratio} gives convergence in tempered distributions.
Each expression on the left has Fourier support $\sigma(pg)$,
so $\sigma(p_*g_*)\subseteq\sigma(pg)$. Applying the same
argument to $p_*,g_*$ with shifts $-t_j$ gives the reverse
inclusion, since $T_{-t_j}(a_*,g_*)\to(a,g)$ uniformly.
Fix an open interval
$I$ with $\overline I\subseteq(r-s,0)$ meeting $\sigma(pg)$.
The same interval works at every phase.

On $s+I$ only the positive shift of $y_z$ and the term $c p_* k_*$
can contribute. Indeed, the equation for $y_z'$ gives
$\sigma(y_z)\subseteq[-3\kappa,3\kappa]$, so the negative shift
has support in $[-s-3\kappa,-s+3\kappa]\subseteq(-\infty,-r)$.
The other terms are supported at $0$ and $\pm2s$. Away from
zero the transform of $y_z$ equals $-c\,\F(p_*g_*)/(i\xi)$.
Hence on $s+I$ the transform of the unperturbed observation,
divided by $c$, is
\[
         -\frac{e^{i\alpha}}{2i(\xi-s)}
                       \F(p_*g_*)(\xi-s).
\]
This distribution is nonzero on $s+I$ at every phase, since
$\sigma(p_*g_*)$ meets $I$ and the multiplier is smooth and
nonvanishing on $s+I$.

We choose $\eta$ uniformly in the phase. Write $\Psi_*$ for
the displayed distribution on $s+I$. For each
$\psi\in C_c^\infty(s+I)$ the pairing $\langle\Psi_*,\psi\rangle$
depends continuously on $(a_*,g_*,e^{i\alpha})$ in the joint hull
of $a,g,e^{ist}$. Indeed, uniform convergence of the coefficients
implies local uniform convergence of
$p_*(t)=\exp(-\int_0^t a_*(v)\dd v)$. The function
$\varphi(\xi)=\psi(\xi+s)/\xi$ extends by zero to a smooth function
supported in $I$. In the identity
\[
 \langle\Psi_*,\psi\rangle
 =-\frac{e^{i\alpha}}{2i}\int_\R
                   p_*(t)g_*(t)\F\varphi(t)\dd t
\]
the integrand is bounded by $C\un g(1+|t|)^\gamma|\F\varphi(t)|$,
which is integrable. Dominated convergence proves the assertion.

At each phase choose a test function with nonzero pairing.
Its modulus stays above half its value on a neighborhood of the phase.
A finite subcover of the hull of $(a,g,e^{ist})$ therefore
gives $\psi_1,\ldots,\psi_m$ and a $\delta>0$ such that
\[
 \max_{1\le j\le m}|\langle\Psi_*,\psi_j\rangle|\ge\delta
                    \quad\text{at every phase}.
\]
On the other hand, with the same $C$,
\[
 \max_{1\le j\le m}|\langle\F(p_*k_*),\psi_j\rangle|
 \le B\un k,\qquad
 B=C\max_{1\le j\le m}\int_\R
          (1+|t|)^\gamma|\F\psi_j(t)|\dd t <\infty .
\]
Choose $\eta>0$ with $B\eta\le\delta/2$ and use this value in
the construction of $k$. After division by $c$, the transform
of \eqref{eq:obspert} on $s+I$ is $\Psi_*+\F(p_*k_*)$.
Its pairing with at least one $\psi_j$ has modulus at least
$\delta/2$. The hull used to choose the $\psi_j$ and $\delta$ is independent
of $k$. Thus the same $\eta$ works at every phase for every $\varepsilon$.

If $c=0$, then $y_z=C-y_1t$. Unless $C-y_1t$ vanishes identically,
its transform is a nonzero distribution supported at zero.
Multiplication by $\cos(st+\alpha)$ gives a nonzero contribution
at $s$ in \eqref{eq:obspert}, where all other terms vanish.
If $C=y_1=0$, the observation reduces to
$y_2(\varepsilon+\cos(2st+2\alpha))$. Thus no nonzero adjoint
solution has identically zero observation, even if we allow unbounded
solutions. The orthogonality criterion of Section~\ref{sec:examples}
gives full reachability.

For $v_\varepsilon=e_1+\varepsilon e_2$ the projection onto
$V_\varepsilon$ is
$P\widetilde y=(\widetilde y\cdot v_\varepsilon)v_\varepsilon/(1+\varepsilon^2)$.
Its Fourier support is exactly that of \eqref{eq:obspert}.
For every nonzero bounded adjoint solution this support
therefore meets $[-s,s]$ if $\varepsilon\ne0$ and $[-2s,2s]$ otherwise.
Indeed, the observation has nonzero mean if only $y_2$ is nonzero and
$\varepsilon\ne0$. At the original phase the constant adjoint
solutions $e_z,e_2$ for $A_0$ give almost periodic solutions
$T^Te_z,T^Te_2$ with observations $\cos(st)$ and
$\varepsilon+\cos(2st)$. The first support is $\{-s,s\}$. The second is
$\{-2s,2s\}$ if $\varepsilon=0$ and $\{-2s,0,2s\}$ otherwise.
Thus for $\varepsilon\ne0$ the distance of the first support from
zero is $s$. For $\varepsilon=0$ the distance of the second is $2s$.
It follows from \eqref{eq:allrad} that
\[
 R_{\rm all}(A,V_\varepsilon)=
 \begin{cases}2s,&\varepsilon=0,\\s,&\varepsilon\ne0.\end{cases}
\]
Together with the constant witness on $V_0$ and the calculation
of $R(A,V_\varepsilon)$ using $\lambda_{j_m}\downarrow r$ for
$\varepsilon\ne0$, this proves \eqref{eq:tonesrad}.
\end{proof}

\section{Excluding the remaining sinusoids}\label{sec:exact}

The proof of Theorem~\ref{th:tones} uses a countable dense set
$\widetilde E$ containing $E$ to obtain witnesses arbitrarily
close to $r$. It gives no exclusion at frequencies outside $E$.
To prescribe the sinusoidal witnesses exactly, we must exclude
these frequencies while retaining the upper bound for the first
radius. We change
only the first equation of \eqref{eq:shear}. At each frequency
$\lambda>r$ outside $E$, the new equation precludes bounded
solutions for every nonzero sinusoid, regardless of its angle.
Certain differences of two such sinusoids still give witnesses
on all the lines. Both radii remain unchanged.

For $v\in\R^N\setminus\{0\}$, $\lambda>0$ and $\mathbf{c}=(d,e)\in\R^2$
write $b_{\lambda,\mathbf{c}}(t)=d\cos(\lambda t)+e\sin(\lambda t)$. Put
\begin{equation}\label{eq:tonesets}
 \begin{aligned}
 W_{\sin}(A,v)&=\{\lambda>0:\sin(\lambda t)v\text{ is a witness}\},\\
 W(A,v)&=\{\lambda>0:b_{\lambda,\mathbf{c}}v\text{ is a witness for some }\mathbf{c}\ne0\}.
 \end{aligned}
\end{equation}

\subsection{An obstruction to bounded primitives}\label{sub:grids}

Suppose we add $Hb$ to the right-hand side of the first equation
in \eqref{eq:shear}. If $Hb$ has an almost periodic primitive,
subtracting it from $x_1$ restores the original equation.
We choose $H$ so that this is possible for each prescribed
difference of two sines, although the product with either sine
alone has no bounded primitive. The distinction between
$\spb(H)$ and its closure will matter at the endpoints of the
closed band.

\begin{Lemma}\label{le:grid}
Let $r\ge0$ and let $E\subseteq(r,\infty)$ be at most countable.
Choose pairs $(\alpha_j,\beta_j)$, $j\ge1$, with all entries
distinct and in $(r,\infty)\setminus E$. There is a real analytic
almost periodic function $H$ with $H'$ almost periodic,
$\un H<1/2$ and $\spb(H)\cap[-r,r]=\varnothing$ such that the
following assertions hold.
\begin{enumerate}
\item For every real almost periodic $b$ with
$\sigma(b)\subseteq[-r,r]$, the product $Hb$ has an almost
periodic primitive. For every $\mathbf{c}\in\R^2$, the same holds for
$H b_{\lambda,\mathbf{c}}$ with $\lambda\in E$ and for
$H(b_{\alpha_j,\mathbf{c}}-b_{\beta_j,\mathbf{c}})$ with $j\ge1$.
\item If $\lambda>r$, $\lambda\notin E$ and $\mathbf{c}\in\R^2\setminus\{0\}$,
then $H b_{\lambda,\mathbf{c}}+P$ has no bounded primitive for any
trigonometric polynomial $P$.
\end{enumerate}
\end{Lemma}

\begin{proof}
By Section~\ref{sec:examples}, every trigonometric polynomial
$f$ with no exponents in $(-h,h)$, $h>0$, has a trigonometric
polynomial primitive of norm at most $C\un f/h$, independently
of the number of exponents.

To control the norm of $H$ as the number of frequencies grows,
we use the signs of the Rudin--Shapiro polynomials~\cite{Rud}.
Put $P_0=Q_0=1$ and
\[
 P_{l+1}=P_l+z^{2^l}Q_l,\qquad Q_{l+1}=P_l-z^{2^l}Q_l .
\]
The powers in the two summands are disjoint. Thus at step
$l$ each polynomial has $N=2^l$ coefficients, all equal to $\pm1$.
On $|z|=1$ the parallelogram identity shows that the sum of the
squared moduli doubles at each step. Thus $|P_l|^2+|Q_l|^2=2N$.
Applying the maximum principle to $P_l(z)$ and $z^{N-1}P_l(1/z)$
in the disk gives $|P_l(z)|\le\sqrt{2N}\max(1,|z|^{N-1})$ on $\C$.

\Proofstep{The intervals}
Take finite sets $E_n\subseteq E_{n+1}$ with union $E$ and put
$F_n=E_n\cup\{\alpha_j,\beta_j:j\le n\}$, $n\ge1$. Choose nested
compact intervals $[a_n,b_n]$ exhausting $(r,\infty)$ with
$F_n\subseteq(a_n,b_n)$. Write $\operatorname{sep}F$ for the least
distance between distinct points of a finite set $F$ with at
least two elements. Choose $h_n\downarrow0$ so that
\[
 0<4h_n<\min\{1,a_n-r,\operatorname{dist}(F_n,\{a_n,b_n\}),
                  \operatorname{sep}F_{n+1}\}.
\]
The pairs ensure that $\operatorname{sep}F_{n+1}$ is defined even
when $E=\varnothing$. We use $F_{n+1}$ here to compare consecutive
stages in the proof of \textup{(ii)}.

Remove the open intervals of radius $h_n$ about the points of
$E_n$. Subdivide the remaining set at $\alpha_j\pm h_n$ and
$\beta_j\pm h_n$ for $j\le n$. By the choice of $h_n$ the
resulting closed intervals have positive length and disjoint
interiors. In particular, the two intervals of radius $h_n$
centered at $\alpha_j$ and $\beta_j$ remain intact and have the
same length. We use the same mesh on both.

Use the same $N=2^l$ and the same $\theta\in(0,1)$ on all
intervals at stage $n$. On each interval $[a,b]$ put
$d=(b-a)/N$ and set
\begin{equation}\label{eq:blockgrid}
 B(t)=n d\, e^{i(a+\theta d)t}P_l(e^{idt}),\qquad 0<\theta<1 .
\end{equation}
The frequencies $a+(j+\theta)d$, $0\le j<N$, lie in $(a,b)$.
Every point of $[a,b]$ lies within $d$ of one of these frequencies.
Each coefficient has modulus $nd$. Since
$a+(\theta+N-1)d<b$, the bound for $P_l$ gives, on
$|\operatorname{Im}t|\le1$,
\[
 |B(t)|\le n(b-a)e^{b}\sqrt{2/N}.
\]
Add the blocks and their reflections $\overline{B(\overline t)}$
to obtain $H_n$. The subdivision is finite and independent of $N$,
so we can take $N$ large enough that every mesh is less than $1/n$ and
\begin{equation}\label{eq:gridsmall}
 \sup_{|\operatorname{Im}t|\le1}|H_n(t)|\le 2^{-n-2} h_n .
\end{equation}
This bound is uniform in $\theta$.

Denote the positive frequencies at this stage by $S_n$ and those
at earlier stages by $S_{<n}$. Choose $\theta$ so that $S_n$ is
disjoint from both $\bigcup_j F_j$ and $S_{<n}$ and satisfies
\begin{equation}\label{eq:nohit}
 (S_n+(S_n\cup S_{<n}))\cap(S_{<n}+S_{<n})=\varnothing .
\end{equation}
Each new frequency is a strictly increasing affine function of
$\theta$, and so is every sum on the left of \eqref{eq:nohit}.
All earlier frequencies are fixed.
Thus each of the countably many forbidden equalities rules out
at most one $\theta$. The new nodes are distinct since they have
different indices or lie in disjoint interiors.

A real number has only finitely many representations as a sum
of two positive nodes. If it first occurs as a sum at stage $m$,
apply \eqref{eq:nohit} at the last stage of any proposed later
representation. This rules out every node outside the finite set
$\bigcup_{i\le m}S_i$.

By \eqref{eq:gridsmall}, $H=\sum_nH_n$ converges uniformly on the
strip and $\un H<1/2$. Cauchy's formula on circles of radius $1/2$
gives uniform convergence of the derivatives on $\R$. Hence $H$ is
real analytic and $H,H'$ are almost periodic. No node occurs
twice. By continuity of the Bohr coefficients, the positive
exponents of $H$ are precisely the points of $\bigcup_n S_n$,
and $|\widehat H(\omega)|=nd$ for a node $\omega$ in an interval
of mesh $d$ at stage $n$. All positive exponents exceed $r$,
although they may accumulate at $r$. Thus
$\spb(H)\cap[-r,r]=\varnothing$ without any gap between the two sets
being required.

\Proofstep{Proof of (i)}
For $\sigma(b)\subseteq[-r,r]$ the product $H_n b$ has spectrum
outside $(-(a_n-r),a_n-r)$, since each term of $H_n$ shifts the
spectrum by at least $a_n$ in absolute value. As $a_n-r>4h_n$,
the primitive estimate following Lemma~\ref{le:endinv} gives an
almost periodic primitive $Y_n$ satisfying
\[
 \un{Y_n}\le\frac{C}{a_n-r}\un{H_n}\un b
     \le C2^{-n-4}\un b .
\]
The series of primitives converges uniformly. Integration over any
compact interval shows that its sum has derivative $Hb$. This
includes $b=1$. No gap between $\sigma(H)$ and $[-r,r]$ is needed.

For the remaining factors in \textup{(i)}, if
$\lambda\in E_n$, every exponent of $H_n b_{\lambda,\mathbf{c}}$ has
modulus at least $h_n$, since we removed the interval about $\lambda$.
For $j\le n$, let $B_\alpha,B_\beta$ denote the two polynomials
on the intervals centered at $\alpha_j,\beta_j$. The two polynomials have
the same mesh, shift and signs. Hence
\[
 e^{-i\alpha_jt}B_\alpha(t)
 =nd\,e^{i(-h_n+\theta d)t}P_l(e^{idt})
 =e^{-i\beta_jt}B_\beta(t).
\]
For $\mathbf{c}=(d_0,e_0)$ the coefficients of these two terms in
$H_n(b_{\alpha_j,\mathbf{c}}-b_{\beta_j,\mathbf{c}})$ are $(d_0+ie_0)/2$ and
$-(d_0+ie_0)/2$, respectively. They cancel, as do their conjugates.
Every node outside the interval centered at $\alpha_j$ is at
distance at least $h_n$ from $\alpha_j$, and the same holds for
$\beta_j$. Thus the remaining differences have modulus at least
$h_n$, and sums of positive frequencies are at least $a_n>h_n$.

Fix one of these trigonometric factors $b$. The
product has no exponents of modulus less than $h_n$
for all sufficiently large $n$. For such $n$ there is a
trigonometric polynomial $Y_n$ with
\[
 Y_n'=H_n b,\qquad
 \un{Y_n}\le C h_n^{-1}\un{H_n b}
         \overset{\eqref{eq:gridsmall}}{\le}C2^{-n-2}\un b .
\]
The finitely many earlier products have mean zero. Indeed, all
positive exponents of $b$ lie in $\bigcup_j F_j$, which is
disjoint from $S_n$. For these products we find $Y_n$ by
termwise integration. The series $Y=\sum_nY_n$ converges
uniformly on $\R$ to an almost periodic function. On every finite
interval uniform convergence gives
\[
 Y(t)-Y(0)=\sum_n\int_0^t H_n(v)b(v)\dd v=\int_0^t H(v)b(v)\dd v .
\]

\Proofstep{Proof of (ii)}
Fix $\lambda>r$ outside $E$ and $\mathbf{c}=(d,e)\ne0$.
The intervals $[a_n,b_n]$ exhaust $(r,\infty)$, so they contain
$\lambda$ from some stage on. For infinitely many $n$ the point
survives the deletions.
Otherwise, for every sufficiently large $n$ we could choose
$\nu_n\in E_n$ with $|\lambda-\nu_n|<h_n$. Then
$|\nu_n-\nu_{n+1}|<2h_n$, and both points belong to $F_{n+1}$.
By the choice of $h_n$ we have $\nu_n=\nu_{n+1}$. Thus $\nu_n$ is
eventually constant, and $h_n\to0$ would imply $\lambda\in E$.

At each stage $n$ at which $\lambda$ survives, choose a remaining
interval containing $\lambda$. Denote its mesh by $d_n$ and take a node
$\omega_n\in S_n$ in it with $|\omega_n-\lambda|\le d_n$.
This is possible even at an endpoint. Since the $\omega_n$ are
distinct, we may discard the one equal to $\lambda$, if any.
For all large $n$ we have $\omega_n<2\lambda$ since $d_n<1/n$.
If $2\lambda-\omega_n$ is an exponent of $H$, then
$2\lambda=\omega_n+(2\lambda-\omega_n)$ is a sum of two positive
nodes. By \eqref{eq:nohit} this happens for only finitely many $n$.
Discard those indices as well. Along the remaining
infinite subsequence put
$\xi_n=\omega_n-\lambda$. Then $0<|\xi_n|\le d_n<1/n$ and
\[
 \widehat{H b_{\lambda,\mathbf{c}}}(\xi_n)=
 \tfrac12(d+ie)\widehat H(\omega_n)+
 \tfrac12(d-ie)\widehat H(\omega_n-2\lambda).
\]
Here $\widehat b_{\lambda,\mathbf{c}}(-\lambda)=(d+ie)/2$ and
$\widehat b_{\lambda,\mathbf{c}}(\lambda)=(d-ie)/2$.
Since $\widehat H(\omega_n-2\lambda)=
\overline{\widehat H(2\lambda-\omega_n)}$, the second term vanishes.
The nonzero frequencies $\xi_n$ are distinct, so only finitely
many can occur in a fixed polynomial $P$. Consequently, for all
sufficiently large indices in the subsequence,
\[
 \left|\widehat{H b_{\lambda,\mathbf{c}}+P}(\xi_n)\right|
    =\tfrac12 |\mathbf{c}|\,n d_n\ge\tfrac12 |\mathbf{c}|\,n|\xi_n|.
\]
If $Y'=H b_{\lambda,\mathbf{c}}+P$ with $Y$ bounded, integration by parts gives
\[
  \left|\frac1{2T}\int_{-T}^{T}Y'(t)e^{-i\xi t}\dd t\right|
  \le \frac{\un Y}{T}+|\xi|\un Y.
\]
Letting $T\to\infty$, we find $|\widehat{Y'}(\xi)|\le|\xi|\un Y$.
Only boundedness of $Y$ was used. Taking $\xi=\xi_n$ and
dividing by $|\xi_n|>0$, we get $|\mathbf{c}|n/2\le\un Y$ for arbitrarily
large indices, contrary to $\mathbf{c}\ne0$.
\end{proof}

\begin{Remark}[The Fourier support of $H$]\label{re:supportH}
Every $H$ satisfying Lemma~\ref{le:grid} has
\[
 \sigma(H)=(-\infty,-r]\cup[r,\infty).
\]
Indeed, the inclusion from left to right follows by taking the
closure of $\spb(H)$. Suppose $\lambda>r$, $\lambda\notin E$
and $\lambda\notin\sigma(H)$. Since $H$ is real, both $\lambda$
and $-\lambda$ have neighborhoods disjoint from $\sigma(H)$.
The two translates $\sigma(H)\pm\lambda$ then miss a common
neighborhood of zero. The primitive estimate following
Lemma~\ref{le:endinv} gives an almost periodic primitive of
$H(t)\cos(\lambda t)$, contrary to Lemma~\ref{le:grid}\textup{(ii)}
with $P=0$. The set $(r,\infty)\setminus E$ is dense in
$[r,\infty)$ because $E$ is at most countable. Closedness and
symmetry give the reverse inclusion. In particular, when $r=0$,
$\sigma(H)=\R$ although $\widehat H(0)=0$.
\end{Remark}

\roomfor{25\baselineskip}
\subsection{The four-dimensional system}\label{sub:realize}

We choose the pairs in Lemma~\ref{le:grid} so that every nonempty
open interval in $(r,\infty)$ contains both members of some pair.
We first apply Theorem~\ref{th:tones} to a set enlarged by these
frequencies. Lemma~\ref{le:grid} then allows us to exclude each
sine separately while retaining the differences as witnesses,
even when $E$ is empty.

\begin{theoremalph}\label{th:exact}
Let $0\le r<s$ and let $E\subseteq(r,\infty)$ be at most countable,
possibly empty. There exists a real analytic almost periodic
matrix $A$ of order four such that $E\subseteq\modu(A)$ and, at
the original phase $A$, for every $\varepsilon\in\R$,
\begin{equation}\label{eq:exact}
 W_{\sin}(A,v_\varepsilon)=W(A,v_\varepsilon)=E,\qquad
 v_\varepsilon=e_1+\varepsilon e_2 .
\end{equation}
For every $\varepsilon\in\R$, every $\lambda>0$ and every
$\mathbf{c}=(d,e)\in\R^2\setminus\{0\}$, the following alternatives hold
at $A$ for the forcing $b_{\lambda,\mathbf{c}}v_\varepsilon$.
\begin{enumerate}
\item If $\lambda\in E$, the forcing is a witness unless
$\lambda\in\{s,2s\}$ and $d\ne0$. In these exceptional cases
there is no bounded solution.
\item For $\lambda>r$ outside $E$ there is no bounded solution.
\item For $0<\lambda\le r$ there exists an almost periodic solution.
\end{enumerate}
The lines $V_\varepsilon=\R v_\varepsilon$ are fully reachable and
have the radii in \eqref{eq:tonesrad}. For every $\varepsilon\ne0$,
no $V_\varepsilon$-valued witness has spectrum in $[-r,r]$, even
without a module restriction. For $\varepsilon=0$ a constant
attains the first radius.

For every $\varepsilon\in\R$ and every real almost periodic $b$
with $\sigma(b)\subseteq[-r,r]$, put $m=\widehat b(0)$.
For the forcing $bv_\varepsilon$ a bounded solution exists if and
only if $\varepsilon m=0$ and $b-m$ has an almost periodic primitive.
In this case an almost periodic solution exists precisely when $m=0$.

There is a countable family of pairs $(\alpha,\beta)$ with all
entries distinct and in
$((r,\infty)\cap\modu(A))\setminus(E\cup\{s,2s\})$.
Every nonempty open interval in $(r,\infty)$ contains both entries
of some pair. For every pair in this family, the forcing
\begin{equation}\label{eq:twosine}
     (\sin(\alpha t)-\sin(\beta t))v_\varepsilon
\end{equation}
is a witness at $A$ for all $\varepsilon$. The same holds for
$(b_{\alpha,\mathbf{c}}-b_{\beta,\mathbf{c}})v_\varepsilon$ with any $\mathbf{c}\ne0$.

At every $B\in H_A$ we have $W(B,v_\varepsilon)=E$ for all
$\varepsilon$. Corollary~\ref{co:resphase} determines
$W_{\sin}(B,v_\varepsilon)$.
\end{theoremalph}

\begin{Remark}[Two frequencies in one interval]
Even when $E=\varnothing$, every nonempty open interval in
$(r,\infty)$ contains both frequencies of a pair selected in
Theorem~\ref{th:exact}. For each such pair the difference
\eqref{eq:twosine} is a witness at $A$ on every $V_\varepsilon$,
although neither sine alone admits a bounded solution on any
of these lines.
\end{Remark}

\begin{proof}[Proof of Theorem~\ref{th:exact}]
Enumerate the bounded open intervals with rational endpoints
whose closures lie in $(r,\infty)$. In the $j$th interval choose
distinct $\alpha_j,\beta_j$ avoiding $E\cup\{s,2s\}$ and all
previous choices. This excludes only countably many points.
Every nonempty open interval in $(r,\infty)$ contains an interval
on the list and hence one of the pairs.

Apply Theorem~\ref{th:tones} to
$E^+=E\cup\{\alpha_j,\beta_j:j\ge1\}$ and retain the functions
$a,g,k$ from its proof. Apply Lemma~\ref{le:grid} with $E$ itself
and the chosen pairs. The use of $E^+$ in the first construction
ensures solvability for the differences. The use of $E$ in the
second excludes each of their individual frequencies.

\Proofstep{The change in the first equation}
For the function $H$ of Lemma~\ref{le:grid} put
\[
 D=1+H,\qquad u=(H,\cos(2st),\cos(st),k)^T,\qquad T=I+ue_1^T .
\]
Since $e_1^Tu=H$ and $1/2<D<3/2$, we have
\[
 T(I-ue_1^T/D)=I+(1-1/D-H/D)ue_1^T=I .
\]
Moreover $D^{-1}=\sum_{j\ge0}(-H)^j$ uniformly on $\R$.
Thus $T,T^{-1}$ are real analytic and almost periodic, as are
their first derivatives since $(D^{-1})'=-H'/D^2$. With this
$T$ and the preceding $A_0$, formula \eqref{eq:newmatrix} gives
$A=T^{-1}(A_0T-T')$, a real analytic almost periodic matrix.
In the equation $Y'=AY+bv_\varepsilon$ put $X=TY$. Then
$X'=A_0X+bTv_\varepsilon$. Since
$T v_\varepsilon=v_\varepsilon+u$, the transformed system is
\begin{equation}\label{eq:gated}
 \begin{aligned}
 x_1'&=z+Db, & x_2'&=(\varepsilon+\cos(2st))b,\\
 z'&=\cos(st)b, & w'&=aw+gz+kb .
 \end{aligned}
\end{equation}
Only the first equation has changed from \eqref{eq:shear}.
The $z$ and $w$ columns of $A_0T-T'$ are
$e_1+g e_w$ and $a e_w$, respectively. In particular,
\[
 A_{1z}=1/D,\quad A_{zz}=-\cos(st)/D,\quad A_{ww}=a,\quad
 A_{wz}=g-k/D .
\]
Since $1/2<D<3/2$, the entry $A_{1z}$ is bounded away from zero
on $H_A$. Hence $D=1/A_{1z}$, $\cos(st)=-DA_{zz}$ and $a=A_{ww}$
are continuous functions of the phase. The same holds for $g$
since $\modu(g)\subseteq\modu(a)$. In particular,
$k=D(g-A_{wz})$ and $\cos(2st)=2\cos^2(st)-1$ are represented
on $H_A$. Thus $M=\modu(A)$ contains $s$, $\Gamma=\modu(a)$ and
$\spb(k)$. If some $\lambda_j$ of the interpolation were outside
$M$, all exponents of $gZ_j+kE_j$ would lie in $\lambda_j+M$,
disjoint from $M$. Applying $\Pi_M$ to \eqref{eq:interpolate} and
taking real parts would give $f_{2j-1}=L_a(\operatorname{Re}\Pi_M U_j)$,
an impossibility since $f_{2j-1}$ is a witness. This proves
$E^+\subseteq M$.

\Proofstep{Individual frequencies and selected differences}
Whenever $Hb$ has an almost periodic primitive $V$, replacing
$x_1$ by $x_1-V$ takes \eqref{eq:gated} into \eqref{eq:shear},
preserving boundedness and almost periodicity in both directions.
For $b=b_{\lambda,\mathbf{c}}$ with $\lambda\in E$, such a primitive
exists by Lemma~\ref{le:grid}\textup{(i)}. In \eqref{eq:shear}
the means of $z'$ and $x_2'$ are respectively
$\tfrac12 d\,\mathbf1_{\{\lambda=s\}}$ and
$\tfrac12 d\,\mathbf1_{\{\lambda=2s\}}$. Thus
Theorem~\ref{th:tones}\textup{(ii)} gives precisely the
alternatives in Theorem~\ref{th:exact}\textup{(i)}.

For each selected pair $\alpha_j,\beta_j$, both frequencies
belong to $E^+$ and avoid $s,2s$. Hence every difference
$b=b_{\alpha_j,\mathbf{c}}-b_{\beta_j,\mathbf{c}}$ with $\mathbf{c}\ne0$ is nonzero
and satisfies both resonance conditions in
Theorem~\ref{th:tones}\textup{(ii)}. Lemma~\ref{le:grid}\textup{(i)}
again supplies a primitive of $Hb$, so $bv_\varepsilon$ is a
witness for every $\varepsilon$. The choice $\mathbf{c}=(0,1)$ gives
\eqref{eq:twosine}.

Now let $\lambda>r$, $\lambda\notin E$, and take $b=b_{\lambda,\mathbf{c}}$
with $\mathbf{c}\ne0$. If \eqref{eq:gated} had a bounded solution, the
trigonometric polynomial $z'=\cos(st)b$ would have mean zero,
since $(z(T)-z(-T))/(2T)\to0$. Termwise integration, including
the arbitrary constant, would give a trigonometric polynomial
$z$. Thus $P=z+b$ would be a trigonometric polynomial and
$x_1$ a bounded primitive of $Hb+P$. This contradicts
Lemma~\ref{le:grid}\textup{(ii)} and proves
Theorem~\ref{th:exact}\textup{(ii)}.

\Proofstep{The closed band}
Let $b$ be real almost periodic with $\sigma(b)\subseteq[-r,r]$
and put $m=\widehat b(0)$. By Lemma~\ref{le:grid}\textup{(i)},
$Hb$ has an almost periodic primitive $V$ even if the Bohr
exponents of $H$ accumulate at either endpoint.
The substitution $x_1\mapsto x_1-V$ again reduces
\eqref{eq:gated} to \eqref{eq:shear}. The closed band argument
in the proof of Theorem~\ref{th:tones} applies without change,
since $a,g,k$ and $z'=\cos(st)b$ are unchanged. Bounded
solvability is therefore equivalent to
\eqref{eq:closedrule}. In that case an almost periodic solution
exists exactly when $m=0$. In particular, for $\varepsilon\ne0$
the closed band contains no witness. If $0<\lambda\le r$, then
$b_{\lambda,\mathbf{c}}$ has mean zero and the almost periodic primitive
$(d\sin(\lambda t)-e\cos(\lambda t))/\lambda$. Hence it gives an
almost periodic solution for every $\varepsilon$. This proves
Theorem~\ref{th:exact}\textup{(iii)}. The three alternatives
give \eqref{eq:exact}, since a pure sine has $d=0$ even at
$\lambda=s$ and $\lambda=2s$.

For each $\delta>0$ choose a pair $(\alpha,\beta)$ in
$(r,r+\delta)$ from the family in \eqref{eq:twosine}.
Its two frequencies belong to $\modu(A)$. For $\varepsilon\ne0$
the closed band test and this witness give
\[
 r\le R(A,V_\varepsilon)\le\max\{\alpha,\beta\}<r+\delta.
\]
Hence $R(A,V_\varepsilon)=r$ and the infimum is not attained.
For $\varepsilon=0$ the constant $b=-1$ satisfies
\eqref{eq:closedrule} with $m=-1$. Thus $-v_0$ is a witness
attaining $R(A,V_0)=0$. In particular, when $r=0$ the first
radius is zero on every line, but only $V_0$ admits a witness
attaining it.

\Proofstep{Reachability and the universal radius}
Fix $A_*\in H_A$ and let $T_{\tau_j}A\to A_*$ uniformly.
By compactness we may pass to a subsequence, denoted as before,
along which the translates of $a,g,H,k,A_0,T,T'$ converge
uniformly and $e^{is\tau_j}\to e^{i\theta}$. Integrating $T'$
over compact intervals identifies its limiting translate with
$T_*'$. Since $D_*=1+H_*\ge1/2$, the explicit inverse formula
shows that $T_*^{-1}$ is bounded. Thus
$T_*'=A_{0,*}T_*-T_*A_*$ gives the same bounded invertible
correspondence $\widetilde y=T_*^Ty$ of adjoint solutions as in
Theorem~\ref{ex:finitejump}. Taking the scalar product of $y$
with $T_*v_\varepsilon$, we find
\begin{equation}\label{eq:diagobs}
 \widetilde y\cdot v_\varepsilon
 =D_* y_1+(\varepsilon+\cos(2st+2\theta))y_2+
      y_z\cos(st+\theta)+c p_* k_* .
\end{equation}
Here $y_1,y_2,c$ are constant, $y_w=cp_*$ and $y_z'=-y_1-cp_*g_*$.

Suppose the observation is bounded. We do not assume that the
adjoint solution is bounded. Let $w$ be a bounded solution of
$L_aw=g$. For the same translates, pass to a subsequence with
$w(\tau_j)\to w_0$. Continuous dependence on compact intervals gives
\[
 T_{\tau_j}w\longrightarrow w_* \ \text{locally uniformly},\qquad
 L_{a_*}w_*=g_*,\quad w_*(0)=w_0,\quad \un{w_*}\le\un w .
\]
Since $(p_*w_*)'=p_*g_*$ and $p_*(0)=1$,
\[
 y_z(t)=y_z(0)-y_1t-c\{p_*(t)w_*(t)-w_*(0)\}.
\]
By the scaled form of \eqref{eq:pratio},
$p_*(t)=O((1+|t|)^\gamma)$ with $\gamma=\log_2(3/2)<1$.
In particular $p_*k_*$ and $p_*w_*$ are $o(t)$ as $t\to+\infty$.
Put $t_n=(2\pi n-\theta)/s$ for $n$ large enough that $t_n>0$.
Both cosines equal one at $t_n$, so
\[
 \begin{aligned}
 \frac{\widetilde y(t_n)\cdot v_\varepsilon}{t_n}
 &=-y_1+
 \frac{D_*(t_n)y_1+(\varepsilon+1)y_2+y_z(0)+c w_*(0)}{t_n}\\
 &\quad+\frac{c\,p_*(t_n)}{t_n}
              \big(k_*(t_n)-w_*(t_n)\big)
 \longrightarrow -y_1 .
 \end{aligned}
\]
The left-hand side tends to zero since the observation is
bounded. Hence $y_1=0$ both for bounded adjoint solutions and
for all solutions with identically zero observation.

With $y_1=0$ the observation \eqref{eq:diagobs} coincides with
\eqref{eq:obspert}. The same translates give a joint phase of
$a,g,k,e^{ist}$. If $c\ne0$, the uniform estimate in the proof
of Theorem~\ref{th:tones} again gives a frequency in $(r,s)$.
If $c=0$, a nonzero constant $y_z$ gives the frequency $s$.
Finally, if $y_z=0$ as well, the observation of a nonzero solution
is $y_2(\varepsilon+\cos(2st+2\theta))$ with $y_2\ne0$. Its
frequency $2s$ cannot disappear, even when $\varepsilon=0$.
Thus no nonzero adjoint solution is orthogonal to $V_\varepsilon$
for all $t$, proving full reachability.

For every nonzero bounded adjoint solution, the distance from zero
to the spectrum of the observation is at most $s$ if $\varepsilon\ne0$
and at most $2s$ otherwise. At the original phase the almost
periodic adjoint solutions $T^Te_z$ and $T^Te_2$ have observations
$\cos(st)$ and $\varepsilon+\cos(2st)$. The first attains the
bound $s$ when $\varepsilon\ne0$, and the second attains $2s$
when $\varepsilon=0$. Formula \eqref{eq:allrad} therefore gives
$R_{\rm all}(A,V_\varepsilon)=s$ for $\varepsilon\ne0$ and
$R_{\rm all}(A,V_0)=2s$. Together with the values of $R$ proved
above using the selected pairs and the constant forcing, this
establishes \eqref{eq:tonesrad} for the new matrix.

Finally, suppose $T_{t_j}A\to B$. Along a subsequence the
translates of a fixed nonzero sinusoid converge uniformly to a
sinusoid of the same frequency and amplitude.
Lemma~\ref{le:transfer} takes a witness at $A$ to one at
$B$, possibly with a different angle. Thus
$W(A,v_\varepsilon)\subseteq W(B,v_\varepsilon)$. Since
$T_{-t_j}B\to A$, the reverse inclusion follows in the same way.
This proves $W(B,v_\varepsilon)=E$.
\end{proof}

\roomfor{8\baselineskip}
\subsection{The phase of a sinusoidal forcing}\label{sub:phase}

In \eqref{eq:exact} the origin of time for the sine is fixed.
To recover the angle at a different phase we need the characters
of the hull. For any almost periodic matrix $A$ and
$B\in H_A$ put
\begin{equation}\label{eq:phasechar}
 \chi_B(\xi)=\lim_{j\to\infty}e^{i\xi t_j}
 \qquad(\xi\in\modu(A),\ T_{t_j}A\to B).
\end{equation}
For $\xi\in\spb(A)$ the limit is the quotient
$\widehat B_{kl}(\xi)/\widehat A_{kl}(\xi)$ for any entry with
nonzero denominator. Products and conjugates give the limit for
every $\xi\in\modu(A)$. Thus it is independent of the sequence,
continuous in $B$ and of modulus one. In particular
$\chi_{T_t B}(\xi)=e^{i\xi t}\chi_B(\xi)$.

To test a fixed almost periodic $b$ at $B$, let $T_{t_j}A\to B$
and pass to a subsequence with $T_{-t_j}b\to b_0$ uniformly.
Then $T_{t_j}(A,b_0)\to(B,b)$, $\sigma(b_0)=\sigma(b)$ and
$\widehat b_0(0)=\widehat b(0)=m$. Apply Lemma~\ref{le:transfer}
with zero coefficient to $b_0-m$ and $b-m$. Either both admit
almost periodic primitives or neither does. Thus $b_0$ satisfies
\eqref{eq:closedrule} if and only if $b$ does. It follows that the
closed band test in Theorems~\ref{ex:finitejump} and~\ref{th:exact}
holds at every phase, even for $b$ with unrestricted module.

\roomfor{12\baselineskip}
\begin{Corollary}[The two resonances]\label{co:resphase}
Let $A$ be the matrix of Theorem~\ref{th:exact}, $B\in H_A$ and
$e^{i\theta_\xi}=\chi_B(\xi)$ for $\xi\in\modu(A)$.
For every $\varepsilon\in\R$, every $\lambda\in E\cap\{s,2s\}$
and every $\mathbf{c}=(d,e)\ne0$, the forcing
$b_{\lambda,\mathbf{c}}v_\varepsilon$ is a witness at $B$ if and only if
\begin{equation}\label{eq:resphase}
                d\cos\theta_\lambda-e\sin\theta_\lambda=0 .
\end{equation}
Otherwise there is no bounded solution at this resonance.
At all other positive frequencies the alternatives of
Theorem~\ref{th:exact} are unchanged. Thus for every $\varepsilon$,
\[
 \begin{aligned}
 W(B,v_\varepsilon)&=E,\\
 W_{\sin}(B,v_\varepsilon)&=E\setminus
 \{\lambda\in E\cap\{s,2s\}:\operatorname{Im}\chi_B(\lambda)\ne0\}.
 \end{aligned}
\]
Fix any pair $(\alpha,\beta)$ in the family specified in
Theorem~\ref{th:exact}. The function
\[
  \{\sin(\alpha t+\theta_\alpha)-\sin(\beta t+\theta_\beta)\}
       v_\varepsilon
\]
is a witness at $B$ for every $\varepsilon$. The unshifted
difference in \eqref{eq:twosine} is a witness at $B$ exactly
when $\chi_B(\alpha)=\chi_B(\beta)$. If these two values differ,
the unshifted difference gives no bounded solution on any of
these lines.
\end{Corollary}

\begin{proof}
Take $T_{t_j}A\to B$. Since $\cos(st)=-A_{zz}/A_{1z}$ in
\eqref{eq:gated}, $s\in\modu(A)$ and
$\theta_{2s}\equiv2\theta_s$ modulo $2\pi$. For
$\lambda\in\modu(A)$, translation by $-t_j$ gives
\[
 \begin{aligned}
 T_{-t_j}b_{\lambda,\mathbf{c}}\longrightarrow{}&
 (d\cos\theta_\lambda-e\sin\theta_\lambda)\cos(\lambda t)\\
 &+(d\sin\theta_\lambda+e\cos\theta_\lambda)\sin(\lambda t).
 \end{aligned}
\]
This rotation preserves $d^2+e^2$. At $s$ the mean of the product
of the limit with $\cos(st)$ is half its cosine coefficient.
At $2s$ the same holds with $\varepsilon+\cos(2st)$.
By \eqref{eq:gated} a nonzero mean makes $z$ or $x_2$ unbounded.
If the cosine coefficient vanishes and $\lambda\in E$, the limit
is a nonzero multiple of the pure sine and gives a witness at $A$.
Lemma~\ref{le:transfer} proves \eqref{eq:resphase}. The allowed
functions are precisely the nonzero multiples of
$\sin(\lambda t+\theta_\lambda)$. Indeed for
$\sin(\lambda t+\varphi)$ one has $(d,e)=(\sin\varphi,\cos\varphi)$,
and \eqref{eq:resphase} reads $\sin(\varphi-\theta_\lambda)=0$.

At each $\lambda>0$ outside $E\cap\{s,2s\}$ the conclusion at
$A$ is independent of the angle by Theorem~\ref{th:exact}.
For $\lambda\notin\modu(A)$ take a subsequence along which
$e^{i\lambda t_j}$ converges. In either case the limiting rotation
preserves the amplitude, and Lemma~\ref{le:transfer} gives the
same conclusion at $B$. Taking $d=0$, $e=1$ at the two resonances
gives the formula for $W_{\sin}$. Finally $\alpha,\beta\in\modu(A)$,
so translating \eqref{eq:twosine} by $t_j$ gives the stated
difference of sines at $B$ for the same sequence of translates.

Translating the unshifted difference back to $A$ gives the scalar
forcing
\[
 b=b_{\alpha,\mathbf{c}_\alpha}-b_{\beta,\mathbf{c}_\beta}
   =(b_{\alpha,\mathbf{c}_\alpha}-b_{\beta,\mathbf{c}_\alpha})
       +b_{\beta,\mathbf{c}_\alpha-\mathbf{c}_\beta},
 \qquad \mathbf{c}_\xi=(-\sin\theta_\xi,\cos\theta_\xi).
\]
The map $\theta\mapsto(-\sin\theta,\cos\theta)$ is injective
modulo $2\pi$. Since $|\mathbf{c}_\alpha|=1$, Theorem~\ref{th:exact}
shows that $(b_{\alpha,\mathbf{c}_\alpha}-b_{\beta,\mathbf{c}_\alpha})v_\varepsilon$
is a witness at $A$.
If $\chi_B(\alpha)=\chi_B(\beta)$, then $\mathbf{c}_\alpha=\mathbf{c}_\beta$ and
the last term vanishes. Otherwise $\mathbf{c}_\alpha-\mathbf{c}_\beta\ne0$ and
$b_{\beta,\mathbf{c}_\alpha-\mathbf{c}_\beta}v_\varepsilon$ admits no bounded solution
by Theorem~\ref{th:exact}\textup{(ii)}, since $\beta>r$ and
$\beta\notin E$. A bounded solution for $bv_\varepsilon$ would
give one for this last term by subtraction of a bounded solution
for the first difference. This proves the assertion at $A$, and
Lemma~\ref{le:transfer} transfers it to $B$.
\end{proof}

For instance, at $B=T_{\pi/(2s)}A$ the pure sine at $s$ translates
back to $-\cos(st)$, so $z'=-\cos^2(st)$ precludes a bounded
solution even if $s\in E$. The sine at $2s$ translates back to
$-\sin(2st)$ and is a witness precisely when $2s\in E$.
At $T_{\pi/(4s)}A$ neither resonant frequency admits a pure sine
witness. In particular,
\[
 \bigcap_{B\in H_A}W_{\sin}(B,v_\varepsilon)=E\setminus\{s,2s\},
 \qquad
 \bigcup_{B\in H_A}W_{\sin}(B,v_\varepsilon)=E .
\]

In fact $W_{\sin}(B,v_\varepsilon)=E\setminus\{s,2s\}$ for Haar
almost every $B$, simultaneously for all $\varepsilon$.
For $\lambda=s,2s$ the image of normalized Haar measure under
$B\mapsto\chi_B(\lambda)$ is invariant under every rotation
$e^{i\lambda t}$, and hence gives measure zero to $\{1,-1\}$.
Outside the union of the two inverse images, both imaginary parts
are nonzero.

For each chosen pair $\alpha,\beta$, the phases for which the
unshifted difference is a witness also have Haar measure zero.
Indeed $\chi_B(\alpha)=\chi_B(\beta)$ amounts to
$\chi_B(\alpha-\beta)=1$, and $\alpha-\beta\ne0$.

\subsection{Comparison of the two four-dimensional systems}

\begin{Proposition}\label{pr:incompatible}
Fix $0\le r<s$, put $\ell=2(s-r)$ and let
$0\in\Lambda\subseteq\{0,1,\ldots\}$. Let $E\subseteq(r,\infty)$
be at most countable, possibly empty. Denote by $A_\Lambda$ and
$A_E$ the matrices constructed in the proofs of
Theorems~\ref{ex:finitejump} and~\ref{th:exact} for $\Lambda$ and
$E$, respectively.
\begin{enumerate}
\item If a nonnegative integer $j$ is missing from $\Lambda$,
no matrix $A$ satisfying
Theorem~\ref{ex:finitejump}\textup{(ii)} admits distinct
$\alpha,\beta\in(r+j\ell,r+(j+1)\ell)\cap\modu(A)$ for which
\eqref{eq:twosine} is a witness at $A$ for every $\varepsilon\in\R$.
In particular, the conclusion of Theorem~\ref{th:exact} about
differences of sines in every open interval is then impossible.

If $\Lambda=\{0,1,\ldots\}$, the criteria for open sets agree
for $A_\Lambda$ and $A_E$. At every phase of either matrix an open set
$J\subseteq(0,\infty)$ admits a common witness as in
\eqref{eq:prescribed} if and only if $J\cap(r,\infty)\ne\varnothing$.
\item For every $\Lambda$ and $E$ as above,
$H_{A_\Lambda}\cap H_{A_E}=\varnothing$. More precisely, let
$\lambda=r+j\ell>2s$ with $j$ a nonnegative integer. For every
$\varepsilon\in\R$ and $\mathbf{c}\in\R^2\setminus\{0\}$, the forcing
$b_{\lambda,\mathbf{c}}v_\varepsilon$ admits an almost periodic solution
at every phase of $A_\Lambda$. At every phase of $A_E$ it is a
witness if $\lambda\in E$ and admits no bounded solution if
$\lambda\notin E$.
\end{enumerate}
\end{Proposition}

\begin{proof}
Put $I_j=(r+j\ell,r+(j+1)\ell)$ and take $j\notin\Lambda$.
If a matrix $A$ satisfying Theorem~\ref{ex:finitejump}\textup{(ii)}
admitted such a pair in $I_j$, then \eqref{eq:prescribed} would
hold with $J=I_j$ and $b(t)=\sin(\alpha t)-\sin(\beta t)$.
But $I_j\cap\mathcal W_\Lambda=\varnothing$, contradicting
Theorem~\ref{ex:finitejump}\textup{(ii)}. Every nonempty open interval contained in $I_j$ is therefore
excluded as well.

For the matrix $A_E$ and any phase, a common witness as in
\eqref{eq:prescribed} exists for an open set $J\subseteq(0,\infty)$
exactly when $J\cap(r,\infty)\ne\varnothing$. Indeed, any open
interval in this intersection contains both entries of a selected
pair. The phase shifts in Corollary~\ref{co:resphase} give a
common witness whose frequencies lie in the module and whose
spectrum is a compact subset of $J\cup(-J)$. Conversely, if
the intersection is empty, every $b$ satisfying
\eqref{eq:prescribed} has zero mean and $\sigma(b)\subseteq[-r,r]$.
By the closed band test, whenever $bv_\varepsilon$ admits a
bounded solution it admits an almost periodic one.
For $A_\Lambda$ the criterion of
Theorem~\ref{ex:finitejump}\textup{(ii)} transfers to every phase
by Lemma~\ref{le:transfer} and the observation following it.
If all indices are present, $\bigcup_{j\ge0}I_j$ is dense in
$(r,\infty)$, so an open set meets this union exactly when it
meets $(r,\infty)$. This proves \textup{(i)}.

To prove \textup{(ii)}, we use the particular construction of
$A_\Lambda$. Let $\lambda=r+j\ell>2s$, with no restriction on
whether $j$ belongs to $\Lambda$. Before the change of time in
Theorem~\ref{ex:finitejump}, the frequency is
\[
 L=\lambda/\tau=\nu-6+12j>2\nu,\qquad
 \tau=(s-r)/6,\qquad \nu=s/\tau .
\]
For every $k\in\Lambda$,
$|L-\mu_k|=|12(j-k)-6|\ge6$ and $L+\mu_k\ge6$.
Thus for a sinusoid $b$ at $L$ the absolutely convergent series
for $hb$ has all frequencies outside $(-6,6)$. Dividing its
coefficients by the corresponding $i\xi$ gives an almost periodic
primitive $z$ of mean zero. A second division gives a primitive of
$z$. Hence $z+b$ has an almost periodic primitive, as does
$(\varepsilon+\cos(2\nu t))b$ since $L>2\nu$.
Finally \eqref{eq:far} gives an almost periodic solution of
$L_aw=gz$. This solves \eqref{eq:oldinput}. Under the inverse change
of variables and the change of time
the forcing becomes $\tau b(\tau t)v_\varepsilon$. As $b$ varies,
this gives every sinusoid on $V_\varepsilon$ of frequency $\lambda$.
At a given phase, translating the forcing back along a subsequence
produces another sinusoid of the same frequency at the original
phase. Lemma~\ref{le:transfer} therefore gives the claim for every
phase and every angle.

For $A_E$, the inequality $\lambda>2s$ excludes both resonances.
By Theorem~\ref{th:exact} and Corollary~\ref{co:resphase}, at every
phase each nonzero sinusoid of frequency $\lambda$ is a witness
if $\lambda\in E$ and admits no bounded solution if $\lambda\notin E$.
In neither case is there an almost periodic solution. Since
$\ell>0$, there is a grid point above $2s$. A phase common to
the two hulls would give contradictory conclusions at that
frequency. Thus the two hulls are disjoint, even for the full grid.
\end{proof}

\roomfor{15\baselineskip}

\section{Scalar equations with trigonometric forcing}\label{sec:one}

For every real almost periodic scalar coefficient $A$ we have
$R_{\rm all}(A,\R)=0$ (Proposition~\ref{re:scalarband}).
This does not determine which frequencies can occur alone.
We construct a single coefficient for which the Fourier
coefficients of a trigonometric polynomial determine bounded
solvability through explicit relations on disjoint frequency blocks.
We use $W_{\sin}$ and $W$ as in \eqref{eq:tonesets}.
Throughout this section $q$ is an integer.

\roomfor{34\baselineskip}
\begin{theoremalph}\label{th:one}
Let $E\subseteq(0,\infty)$ be at most countable, possibly empty,
and let $q\ge2$ be an integer. Fix pairwise distinct numbers
$\lambda_{i,k}\in(0,\infty)\setminus E$ for $i\ge1$ and $0\le k<q$.
Put
\[
 \Lambda_i=\{\lambda_{i,k}:0\le k<q\},\qquad
 \mathcal T=E\cup\bigcup_{i\ge1}\Lambda_i .
\]
Given $h,\epsilon>0$, there is a real almost periodic coefficient
$A$ which extends holomorphically to a neighborhood of the strip
$|\operatorname{Im}z|\le h$ and satisfies
$\sup_{|\operatorname{Im}z|\le h}|A(z)|<\epsilon$.
For this $A$ and every nonzero real trigonometric polynomial $b$,
the equation
\[
                  x'=A(t)x+b(t),\qquad x\in\R,
\]
has a bounded solution on $\R$ if and only if
\begin{equation}\label{eq:polytest}
 \begin{gathered}
 \widehat b(0)=0,\qquad \spb(b)\cap(0,\infty)\subseteq\mathcal T,\\
 (-1)^k\widehat b(\lambda_{i,k})=\widehat b(\lambda_{i,0})
          \qquad(i\ge1,\ 0\le k<q).
 \end{gathered}
\end{equation}
When \eqref{eq:polytest} holds, every solution at the original
phase $A$ is bounded and none is almost periodic.
Moreover,
\[
       \mathcal T\subseteq\modu(A),\qquad
       W_{\sin}(A,1)=W(A,1)=E.
\]

All solutions of $z'=A(t)z$ are bounded.
At every phase $A_*\in H_A$, each bounded solution $z$ of
$z'=A_*(t)z$ has the property that $\{t:|z(t)|<\delta\}$ is
relatively dense for every $\delta>0$. There are a constant
$c>0$ and a sequence $\tau_m\to+\infty$, independent of $A_*$,
such that \emph{every} solution of $z'=A_*(t)z$ satisfies
\begin{equation}\label{eq:scalarreturn}
             |z(t\pm\tau_m)|\ge c|z(t)|
             \qquad(t\in\R,\ m\ge0).
\end{equation}
In particular, at no phase does a nonzero homogeneous solution
tend to zero at either end of the real line.

For $B\in H_A$ let $d_B$ be the dimension of the space of
bounded solutions of $z'=B(t)z$. There exists $\kappa>0$ with
$\kappa_j=\kappa 2^{-j}\in\spb(A)$ for all $j\ge0$ such that
\[
 d_B=1\quad\Longleftrightarrow\quad
 \exists\,u\in\R\quad\forall j\ge0,\qquad
                  \chi_B(\kappa_j)=e^{i\kappa_j u}.
\]
Here $\chi_B$ is given by \eqref{eq:phasechar}. The set of phases with $d_B=1$ strictly contains the orbit of
$A$ and is dense, of first category and of Haar measure zero.
Its complement, the set of phases with $d_B=0$, is a dense
$G_\delta$ of full Haar measure.
\end{theoremalph}

For the class $\mathcal R_m$ of scalar coefficients studied by Campos,
N\'u\~nez and Obaya~\cite[Proposition~2.15 and Theorem~2.16]{CNO},
the homogeneous equation has a nonzero bounded solution at almost
every base point for the specified ergodic measure $m$.
In Theorem~\ref{th:one} these phases form a dense set of Haar
measure zero. Only the dyadic characters enter this
dimension test. The test for a fixed polynomial involves the
relative characters within each block (Corollary~\ref{co:phasetest}).

For $q=2$, write $\alpha_i=\lambda_{i,0}$ and
$\beta_i=\lambda_{i,1}$. The last condition in \eqref{eq:polytest}
reduces to $\widehat b(\alpha_i)+\widehat b(\beta_i)=0$.
Thus neither $\sin(\alpha_i t)$ nor $\sin(\beta_i t)$ gives a
bounded solution, but their difference is a witness. For arbitrary
$q$, one nonzero coefficient on $\Lambda_i$ determines the other
$q-1$ coefficients there. No choice of the coefficients outside
$\Lambda_i\cup(-\Lambda_i)$ can compensate for a failure of this
condition.

The test \eqref{eq:polytest} concerns the original phase $A$.
At $B\in H_A$ the same test applies after multiplying each
coefficient at $\lambda_{i,k}$ by
$\overline{\chi_B(\lambda_{i,k})}$ (Corollary~\ref{co:phasetest}). The sufficient condition of Ortega and
Tarallo~\cite[Theorem~2]{OT} fails at every phase, even though the
original homogeneous equation has nonzero bounded solutions taking
arbitrarily small values with bounded gaps.

Write $\mathcal E_\lambda(t)=e^{i\lambda t}$ and set
\[
 \psi_i=\sum_{k=0}^{q-1}(-1)^k \mathcal E_{\lambda_{i,k}},\qquad
 \mathcal C=\{\mathcal E_\lambda:\lambda\in E\}\cup\{\psi_i:i\ge1\}.
\]
By conjugate symmetry, \eqref{eq:polytest} says precisely that
$b$ is a finite real linear combination of the real and imaginary
parts of the functions in $\mathcal C$. Indeed, the terms with
frequencies in $\Lambda_i\cup(-\Lambda_i)$ add up to
$2\operatorname{Re}(\widehat b(\lambda_{i,0})\psi_i)$.

We construct $A$ in the form $a-D'/D$, where $a$ is a rescaling
of the coefficient in Section~\ref{sec:examples} and $D$ stays
uniformly close to one on a strip.
Then $y=Dx$ satisfies
\[
                         L_a y=D L_Ax=Db .
\]
For each $\psi\in\mathcal C$ we want $D\psi=F_\psi-L_aU_\psi$
with $F_\psi$ prescribed and $U_\psi,U_\psi'$ almost periodic.
We construct $D$ by successive approximations. At each stage
we first interpolate at the individual frequencies. We then add
a function $J_n$ to exclude polynomials with other frequencies
or coefficients. For a block $\Lambda_i$ it suffices to put
$J_n\psi_i$ in the range of $L_a$ on almost periodic functions.
The individual products $J_n\mathcal E_{\lambda_{i,k}}$ need not belong
to this range. On the $q$ intervals centered at the points of $\Lambda_i$
we use translates of a single finite arithmetic progression. The coefficients are chosen so that the small
frequencies of $B_n\psi_i$ cancel, where $B_n$ is the polynomial
used to define $J_n$. For the converse we recover, one at a time,
all the nonconstant discrete Fourier coefficients of the vector
$\big((-1)^k\widehat b(-\lambda_{i,k})\big)_{0\le k<q}$.

\subsection{Estimates for the finite products}
Put $h_*=h+2$ and write $\|\cdot\|_{h_*}$ for the supremum norm on
$|\operatorname{Im}z|\le h_*$. Let $G$ be the additive group generated
by $\mathcal T$. For $\kappa>0$ set
\[
 Q(t)=(5-\cos t)/4,\qquad p(t)=\prod_{i\ge0}Q(\kappa 2^{-i}t),
 \qquad a=-p'/p,\qquad\Gamma=\kappa\Z[1/2].
\]
We choose $\kappa$ with $\Gamma\cap G=\{0\}$, $\cosh(\kappa h_*)<2$
and $\|a\|_{h_*}<\epsilon/2$. As in \eqref{eq:free}, the first condition
rules out only countably many values. The other two hold for
all sufficiently small $\kappa>0$ since
\[
 \|a\|_{h_*}\le 2\kappa\sup_{|\operatorname{Im}z|\le\kappa h_*}|Q'(z)/Q(z)|
             \longrightarrow0 \quad\text{as }\kappa\to0.
\]
The product for $p$ converges locally uniformly, since on each
compact set $Q(\kappa 2^{-i}z)-1=O(4^{-i})$. On the strip the
real part of each factor is at least $(5-\cosh(\kappa h_*))/4>3/4$.
The series of principal logarithms therefore converges locally
uniformly there, so $p$ has no zero on the strip.
The logarithmic derivatives converge there uniformly by the
geometric bound above. The sine series in Section~\ref{sec:examples}
gives $\modu(a)=\Gamma$.
Put $\rho=5-\sqrt{24}$ and fix $0<\eta<1/4$ with
$2\eta<\rho$ and $\eta/(1-\eta)<\epsilon/2$.

For $m\ge0$ let $\kappa_m=\kappa 2^{-m}$ and put
\[
 P_m(t)=\prod_{0\le i<m}Q(\kappa_i t),\qquad
 a_m(t)=2^{-m}a(2^{-m}t),\qquad c_*=5/4.
\]
On $\R$ we have $P_0=1$ and $P_m\ge1$. On the strip each factor has
modulus at least $(5-\cosh(\kappa h_*))/4>3/4$, so $\|1/P_m\|_{h_*}\le(4/3)^m$.
Since $p(t)=P_m(t)p(2^{-m}t)$,
\begin{equation}\label{eq:prefix}
 a=-P_m'/P_m+a_m,\qquad L_a(u/P_m)=(L_{a_m}u)/P_m.
\end{equation}

Let $\mathfrak m$ denote the Bohr mean. For $M\ge m$ we have
\[
 \mathfrak m(P_M/P_m)=c_*^{M-m},\qquad
 \spb(P_M/P_m)\subseteq\Gamma\cap[-2\kappa_m,2\kappa_m].
\]
Indeed, $\sum_{i=m}^{M-1}\kappa_i<2\kappa_m$. In any term of the product expansion involving at least
one nonconstant factor, let $i$ be the first index at which we
select a frequency $\pm\kappa_i$. The resulting frequency has
modulus at least
\[
 \kappa_i-\sum_{j=i+1}^{M-1}\kappa_j=2\kappa_M>0 .
\]
Only the product of the constant terms contributes to the mean,
giving $c_*^{M-m}$. For $M=m$ the product is one.

For $\delta\in\R$ and almost periodic $f$ put
\[
       \mathcal A_{M,\delta}(f)=c_*^{-M}\mathfrak m(P_M \mathcal E_{-\delta} f).
\]
The weight $P_M$ is positive. Taking $m=0$ in the formula for the mean, we obtain
\[
 |\mathcal A_{M,\delta}(f)|
 \le c_*^{-M}\mathfrak m(P_M)\un f=\un f
 \qquad (M\ge0,\ \delta\in\R).
\]

\begin{Lemma}[Estimates for the finite products]\label{le:finiteweights}
If a complex trigonometric polynomial $f$ has no frequencies in
$(-2\kappa_m,2\kappa_m)$, there are almost periodic $v,v'$ with
\begin{equation}\label{eq:tailbound}
 L_a v=c_*^m f/P_m,\qquad
 \un v+\un{v'}\le C_m\un f .
\end{equation}
Here $C_m$ depends only on $m$ and $\kappa$.
If $f$ is almost periodic and $y$ is a bounded solution of $L_a y=f$,
then for every $M\ge0$ and $\delta\in\R$,
\begin{equation}\label{eq:weightmean}
 |\mathcal A_{M,\delta}(f)|
     \le (|\delta|+\un{a_M})\un y .
\end{equation}
\end{Lemma}

\begin{proof}
Write $a^\circ$ for the unscaled coefficient of
Section~\ref{sec:examples}. We have $a_m(t)=\kappa_m a^\circ(\kappa_m t)$
and $\sigma(f)=\spb(f)$ since $f$ is a trigonometric polynomial.
Thus \eqref{eq:kappa} at scale $\kappa_m$ gives $L_{a_m}u=f$ with
$u,u'$ almost periodic and $\un u\le C\un f/\kappa_m$. The estimate includes
the endpoints $\pm2\kappa_m$.
Set $v=c_*^m u/P_m$. Since $1/P_m$ is periodic, $v$ is almost
periodic. By \eqref{eq:prefix} and $P_m\ge1$ on $\R$,
\[
 L_a v=c_*^m f/P_m,\quad
 \un v\le c_*^m C\un f/\kappa_m,\quad
 \un{v'}\le\un a\un v+c_*^m\un f .
\]
In particular $v'=av+c_*^m f/P_m$ is almost periodic, and
\eqref{eq:tailbound} holds with
$C_m=c_*^m[1+(1+\un a)C/\kappa_m]$.

For the second assertion we use $P_M'/P_M=a_M-a$ from
\eqref{eq:prefix} together with $y'=ay+f$. This gives
\[
 (P_M \mathcal E_{-\delta}y)'=P_M \mathcal E_{-\delta}(f+(a_M-i\delta)y).
\]
Fix $M$ and $\delta$. Integration over $[-T,T]$ gives
\[
 \left|\frac{1}{2Tc_*^M}\int_{-T}^T P_M \mathcal E_{-\delta}f\dd t\right|
 \le\frac{\un{P_M}\un y}{Tc_*^M}
 +(\un{a_M}+|\delta|)\un y
    \frac{1}{2Tc_*^M}\int_{-T}^T P_M\dd t .
\]
As $T\to\infty$, the boundary term tends to zero and the last
average tends to one. This proves \eqref{eq:weightmean} without
assuming that $y$ has a mean.
\end{proof}

Once $m$ is fixed in \eqref{eq:tailbound}, we can vary the
frequencies and the number of terms in $f$ without changing
$C_m$. For $M\ge m$ we have
\[
 \mathcal A_{M,\delta}(c_*^m f/P_m)
    =\widehat{R_{M,m}f}(\delta),\qquad R_{M,m}=c_*^{m-M}P_M/P_m .
\]
Thus $R_{M,m}$ is positive, has mean one and has all its exponents in
$\Gamma\cap[-2\kappa_m,2\kappa_m]$, independently of $M\ge m$.

The second estimate also gives the converse to the finite
interpolation lemma. Since the correction is real, opposite
frequencies impose a compatibility condition on the data.

\begin{Proposition}[Finite interpolation at real frequencies]\label{pr:sharpinterp}
Let $a(t)=\kappa a_0(\kappa t)$, $\kappa>0$, $r\ge0$ and
$\lambda_1,\ldots,\lambda_n\in\R$, $n\ge1$. The conclusion of
Lemma~\ref{le:finiteinterp}, including the common compact set
$K_n$ and the norm estimate for arbitrary complex almost periodic
data, holds if and only if
\[
 |\lambda_j|>r\quad(1\le j\le n),\qquad
 |\lambda_j|\ne|\lambda_k|\quad(j\ne k).
\]
\end{Proposition}

\begin{proof}
Under these conditions apply Lemma~\ref{le:finiteinterp} at the
frequencies $|\lambda_j|$, with datum $\overline{H_j}$ if
$\lambda_j<0$ and $H_j$ otherwise. Conjugate each equation
corresponding to a negative frequency. Since $a$ and $l$ are real,
we recover \eqref{eq:finiteinterp} with the same $l$, the same
$K_n$ and unchanged norms.

For necessity, observe that the proof of \eqref{eq:weightmean}
uses only the finite products and \eqref{eq:prefix}, so it holds
at every scale $\kappa>0$. With $\delta=0$ it gives
\[
 |\mathcal A_{M,0}(L_a v)|\le 2^{-M}\un a\,\un v,\qquad
 \mathcal A_{M,0}(1)=1 .
\]
Thus $L_av=1$ has no bounded solution. If $|\lambda_j|\le r$,
prescribe $H_j=1$ and all other data zero. Every exponent of
$\mathcal E_{\lambda_j}l$ has modulus greater than $2\kappa$,
whereas each exponent of $P_M$ has modulus at most
$\sum_{i=0}^{M-1}\kappa_i=2\kappa-2\kappa_M$. Hence
$\mathcal A_{M,0}(\mathcal E_{\lambda_j}l)=0$ by the definition
of the Bohr mean. Applying $\mathcal A_{M,0}$ to the $j$th equation
would give $1\le 2^{-M}\un a\,\un{v_j}$ for every $M$.

Finally let $|\lambda_j|=|\lambda_k|$ with $j\ne k$. Prescribe
$H_j=1$ and all other data zero. If $\lambda_j=\lambda_k$,
subtraction gives $L_a(v_j-v_k)=1$. If $\lambda_j=-\lambda_k$,
subtract the conjugate of the $k$th equation to obtain
$L_a(v_j-\overline{v_k})=1$. Both identities are impossible.
\end{proof}

\subsection{Construction of the coefficient}
\Proofstep{The first correction}
Let $\mathcal M$ be the uniform closure of the range of $L_a$ on
complex almost periodic functions with almost periodic derivative.
Enumerate $\mathcal T$ without repetition as $(\nu_j)_{j\ge1}$.
Take the independent real forcings of Lemma~\ref{le:dyadicwitness}
and replace each $f_j(t)$ by $\kappa f_j(\kappa t)$ as in
Section~\ref{sec:tones}. Retaining the notation $f_j$ for these
rescaled functions, put $F^{\nu_j}=f_{2j-1}+i f_{2j}$.
Then $F^{\nu_j}\in\mathcal M$ and $\spb(F^{\nu_j})\subseteq\Gamma$.
Every nontrivial finite real linear combination of their real and
imaginary parts is a witness for $a$. This construction and
\eqref{eq:offgroup} apply at every scale $\kappa>0$.

Choose finite sets $E_n\subseteq E_{n+1}$ with union $E$.
For finite $E$, including $E=\varnothing$, we may take $E_n=E$
for every $n$. Put $\mathcal T_0=\varnothing$ and, for $n\ge1$,
\[
 \begin{aligned}
 \mathcal T_n&=E_n\cup\bigcup_{i=1}^n\Lambda_i,\\
 \mathcal C_n&=\{\mathcal E_\lambda:\lambda\in E_n\}\cup\{\psi_i:1\le i\le n\}.
 \end{aligned}
\]
Fix these sets once and for all. Starting from $D_0=1$ and
$\zeta_1=\eta/4$, we construct
\[
 D_n=D_{n-1}+l_n+J_n,\qquad \|l_n\|_{h_*}+\|J_n\|_{h_*}<\zeta_n,
\]
where $l_n$ and $J_n$ are real on $\R$. We choose $\zeta_{n+1}>0$
once the two corrections have been made.

Let $S_i$ be the set of positive frequencies (nodes) of the
polynomial $B_i$ used below to define $J_i$. For a finite set $F$ put
\[
 \Delta(F)=\Gamma\ \cup\!\!\bigcup_{\nu\in F}
                   \big((\nu+\Gamma)\cup(-\nu+\Gamma)\big).
\]
Assume that $\spb(D_{n-1})\subseteq
\Delta(\mathcal T_{n-1}\cup\bigcup_{i<n}S_i)$ and that
$S_i\cap(G+\Gamma)=\varnothing$ for $i<n$. Both conditions hold
at $n=1$. Put $\Delta_n=\Delta(\mathcal T_n\cup\bigcup_{i<n}S_i)$.

The two corrections have different tasks. We use $l_n$ to
interpolate at every new frequency separately. The correction
$J_n$ will preserve the required combinations on complete blocks
and detect a violation of any block relation. We first choose
$l_n$ with compact Fourier support and
$\spb(l_n)\subseteq\Delta_n$ so that
\begin{equation}\label{eq:insert}
 L_a v_{n,\lambda}+\mathcal E_\lambda l_n=
 \begin{cases}
 F^\lambda-\mathcal E_\lambda D_{n-1},&\lambda\in \mathcal T_n\setminus \mathcal T_{n-1},\\
 0,&\lambda\in \mathcal T_{n-1},
 \end{cases}
 \qquad \lambda\in \mathcal T_n,
\end{equation}
where $v_{n,\lambda},v_{n,\lambda}'$ are almost periodic and
\[
 \|l_n\|_{h_*}+\sum_{\lambda\in \mathcal T_{n-1}}
       (\un{v_{n,\lambda}}+\un{v_{n,\lambda}'})<\zeta_n/2 .
\]
Only the frequencies in $\mathcal T_{n-1}$ enter this sum.

Denote the right-hand side of \eqref{eq:insert} by $H_\lambda$.
For $\lambda\in\mathcal T_n\setminus\mathcal T_{n-1}$, the exponents
of $\mathcal E_\lambda D_{n-1}$ belong to cosets of $\Gamma$ represented by
\[
 \lambda,\qquad \lambda\pm\nu\quad(\nu\in\mathcal T_{n-1}),\qquad
 \lambda\pm\omega\quad(\omega\in S_i,\ i<n).
\]
The representatives in the first two groups belong to
$G\setminus\{0\}$ and hence lie outside $\Gamma$.
If $\lambda\pm\omega\in\Gamma$, then $\omega\in G+\Gamma$,
contrary to the induction hypothesis. Thus
$\mathcal E_\lambda D_{n-1}\in\mathcal M$ by \eqref{eq:offgroup}.
Also $\spb(F^\lambda)\subseteq\Gamma$ and
$\Gamma\subseteq\lambda+\Delta_n$, since $-\lambda+\Gamma$
is one of the cosets in $\Delta_n$. For $\lambda\in\mathcal T_{n-1}$
we have $H_\lambda=0$. Thus in both cases
\[
 H_\lambda\in\mathcal M,\qquad \spb(H_\lambda)\subseteq\lambda+\Delta_n.
\]

All $|\mathcal T_n|=|E_n|+nq$ frequencies are distinct and
positive. We can thus use Lemma~\ref{le:finiteinterp} with $r=0$.
Denote the compact set and the constant in
\eqref{eq:finiteinterp} by $K_n$ and $C_n^{\mathrm{int}}\ge1$,
increasing the constant if necessary.
For $\tau>0$ choose almost periodic $u_\lambda,u_\lambda'$ with
\[
 \max_{\lambda\in\mathcal T_n}\un{H_\lambda-L_a u_\lambda}<\tau,
 \qquad u_\lambda=0\quad(\lambda\in\mathcal T_{n-1}).
\]
Applying \eqref{eq:finiteinterp} to these residuals gives a single
real $l$ with $\sigma(l)\subseteq K_n$ and almost periodic
$w_\lambda,w_\lambda'$ such that
\[
 H_\lambda=L_a(u_\lambda+w_\lambda)+\mathcal E_\lambda l,\qquad
 \un l+\sum_{\lambda\in\mathcal T_n}
 (\un{w_\lambda}+\un{w_\lambda'})\le C_n^{\mathrm{int}}\tau .
\]

Let $q_n$ be the number of distinct cosets in $\Delta_n$.
By Lemma~\ref{le:coset},
\[
 \Pi_{\lambda+\Delta_n}H_\lambda=H_\lambda,\quad
 \Pi_{\lambda+\Delta_n}(\mathcal E_\lambda l)=\mathcal E_\lambda\Pi_{\Delta_n}l,\quad
 \Pi_{\lambda+\Delta_n}L_a=L_a\Pi_{\lambda+\Delta_n}.
\]
Consequently \eqref{eq:insert} holds with
\[
 l_n=\Pi_{\Delta_n}l,\qquad
 v_{n,\lambda}=\Pi_{\lambda+\Delta_n}(u_\lambda+w_\lambda).
\]
In particular the same $l_n$ works for every $\lambda$.
It is real since $\Delta_n=-\Delta_n$. Projection only deletes
Bohr exponents, so $\sigma(l_n)\subseteq\sigma(l)\subseteq K_n$.
The strip estimate of Section~\ref{sec:examples} gives
$\|l_n\|_{h_*}\le C_{n,h_*}\un{l_n}$, with $C_{n,h_*}=2C_{K_n,h_*}$.
Both projections have norm at most $q_n$ and commute with
differentiation. Since $u_\lambda=0$ for $\lambda\in\mathcal T_{n-1}$,
\[
 \begin{aligned}
 \|l_n\|_{h_*}+\sum_{\lambda\in\mathcal T_{n-1}}
       (\un{v_{n,\lambda}}+\un{v_{n,\lambda}'})
 &\le q_n\left(C_{n,h_*}\un l+\sum_{\lambda\in\mathcal T_{n-1}}
                      (\un{w_\lambda}+\un{w_\lambda'})\right)\\
 &\le q_n\max(1,C_{n,h_*})C_n^{\mathrm{int}}\tau .
 \end{aligned}
\]
The sets $K_n,\Delta_n$ and the constants in this estimate are independent of
$\tau$. We may therefore take
\[
 \tau=\frac{\zeta_n}{4q_n\max(1,C_{n,h_*})C_n^{\mathrm{int}}}.
\]
The resulting bound is $\zeta_n/4<\zeta_n/2$. A newly added
frequency $\lambda$ may require a large $v_{n,\lambda}$. For
each fixed $\lambda$ this happens only once, and the estimate
applies at every later stage.

\Proofstep{The second correction}
We use the subdivision in Lemma~\ref{le:grid} with $r=0$.
Choose nested intervals $[A_n^-,A_n^+]$
exhausting $(0,\infty)$ with $\mathcal T_n\subseteq(A_n^-,A_n^+)$.
Since $\mathcal T_{n+1}$ is finite and has at least two elements,
we can take $h_n\downarrow0$ with
\[
 4h_n<\min\left\{
 A_n^-,\ \operatorname{dist}(\mathcal T_n,\{A_n^-,A_n^+\}),\
 \min_{\substack{\mu,\nu\in\mathcal T_{n+1}\\\mu\ne\nu}}|\mu-\nu|
 \right\}.
\]
Delete from $[A_n^-,A_n^+]$ the open intervals of radius $h_n$
about the points of $E_n$. Subdivide the remaining set at the endpoints of
\[
 I_{i,k}=[\lambda_{i,k}-h_n,\lambda_{i,k}+h_n]
                \qquad(1\le i\le n,\ 0\le k<q).
\]
The resulting closed intervals form a family $\mathcal I_n$
with disjoint interiors. By the choice of $h_n$ all have positive
length, and every endpoint of an $I_{i,k}$ also belongs to one
of the remaining intervals. Fix an integer
$m=m_n\ge0$ with $2\kappa_m<h_n$.

Let $W_0=\operatorname{span}_{\mathbb Q}(\Gamma\cup G)$. Once
$S_i$ has been chosen, put
$W_i=\operatorname{span}_{\mathbb Q}(W_{i-1}\cup S_i)$.
Each of these spaces is countable. To keep the nodes out of
$W_{n-1}$ we vary both the mesh and the offset in \eqref{eq:blockgrid}.
For a common power of two $N$, to be fixed below, place $N$ nodes
in each interval $[u,v]\in\mathcal I_n$ of length
$L=v-u$ by setting
\[
          \omega=u+\theta+jd,\qquad 0\le j<N,\qquad
          \frac{L}{N+1}<d<\frac{L}{N},\qquad L-Nd<\theta<d .
\]
The two end gaps $\theta$ and $L-Nd+d-\theta$ belong to $(0,d)$.
Thus each point of $[u,v]$ lies at distance less than $d$ from a node.
Use a common mesh and offset on the intervals
$I_{i,0},\ldots,I_{i,q-1}$ for each $i$. Subject to these identifications,
choose the meshes and offsets linearly independent over $\mathbb Q$
modulo the rational span of $W_{n-1}$ and the endpoints.
For each distinct pair $(d,\theta)$ choose $d$ first, then $\theta$.
At each choice we omit the rational span of $W_{n-1}$, the
endpoints and the parameters already chosen. This set is countable,
and the intervals of choice are nonempty since $0<L-Nd<d$.

Let $S_n$ be the set of these nodes. Then
\begin{equation}\label{eq:fresh}
 S_n\cap W_{n-1}=(S_n+S_n)\cap W_{n-1}=\varnothing,\qquad
 \omega-\omega'\notin\Gamma\quad(\omega,\omega'\in S_n,\ \omega\ne\omega').
\end{equation}
Indeed, in a node or a sum of two nodes at least one offset
occurs, and all offsets occur with positive coefficients.
In a difference the offsets cancel only within a single interval
or between intervals $I_{i,k}$ with the same $i$. Distinct
indices $j$ then leave a nonzero multiple of $d$. Thus two distinct nodes
whose difference belongs to $W_{n-1}$ have the same index in
$I_{i,k}$ and $I_{i,k'}$, with $k\ne k'$. Their difference
$\lambda_{i,k}-\lambda_{i,k'}$ belongs to $G\setminus\{0\}$
and hence lies outside $\Gamma$.

Put $\chi=e^{2\pi i/q}$. To test every nonconstant Fourier
mode infinitely often, set
$\ell_n=1+((n-1)\bmod(q-1))$. Thus $1\le\ell_n<q$, and for each
$1\le l<q$ we have $\ell_n=l$ whenever $n=l+j(q-1)$, $j\ge0$.
In particular, $\ell_n=1$ for all $n$ when $q=2$.
For $I=[u,v]\in\mathcal I_n$ set
\[
 \chi_I=
 \begin{cases}
 (-1)^k\chi^{-\ell_n k}, & I=I_{i,k},\\
 1, &\text{otherwise},
 \end{cases}
 \qquad
 B_I(z)=nd\,\chi_I e^{i(u+\theta)z}
                    \sum_{j=0}^{N-1}\sigma_j e^{ijdz},
\]
where the $\sigma_j$ are the Rudin--Shapiro signs from the proof
of Lemma~\ref{le:grid}. We use the same sequence of signs on every
interval at this stage. Put
\[
 B_n(z)=\sum_{I\in\mathcal I_n}
             \big(B_I(z)+\overline{B_I(\overline z)}\big).
\]
The nodes are distinct and positive, so at $\omega=u+\theta+jd$
we have
\[
 \widehat B_n(\omega)=nd\,\sigma_j\chi_I,\qquad
 \widehat B_n(-\omega)=nd\,\sigma_j\overline{\chi_I}.
\]
Since $|\chi_I|=1$, the estimate in the proof of
Lemma~\ref{le:grid} gives, for $|y|\le h_*$,
\[
 \begin{aligned}
 |B_I(t+iy)|
 &\le nd\sqrt{2N}\max\{e^{-(u+\theta)y},e^{-(u+\theta+(N-1)d)y}\}\\
 &\le nL e^{h_*v}\sqrt{2/N} .
 \end{aligned}
\]
Here $Nd<L$ and both extreme nodes lie in $(u,v)$. The reflection
has the same norm. Set
\[
     J_n=c_*^m B_n/P_m,\qquad D_n=D_{n-1}+l_n+J_n .
\]
For $m\ge1$ the function $1/P_m$ has period $2\pi/\kappa_{m-1}$.
For $m=0$ it is constant. Hence
\[
 \spb(J_n)\subseteq(S_n\cup(-S_n))+\Gamma,\qquad
 \spb(D_n)\subseteq\Delta\Big(\mathcal T_n\cup\bigcup_{i\le n}S_i\Big).
\]
By \eqref{eq:fresh}, $S_n$ is disjoint from $G+\Gamma\subseteq W_{n-1}$.
This verifies the two induction hypotheses for the next step.

For every $\psi\in\mathcal C_n$ we have
$\spb(B_n\psi)\cap(-h_n,h_n)=\varnothing$. Indeed, the sums of
positive frequencies exceed $A_n^->4h_n$. If $\psi=\mathcal E_\lambda$
with $\lambda\in E_n$, then $|\lambda-\omega|\ge h_n$ for every
node $\omega$ by the deletion of the open intervals. If
$\psi=\psi_i$, a term of frequency in $(-h_n,h_n)$ must come
from $\mathcal E_{\lambda_{i,k}}$ and the negative of a node of $I_{i,k}$.
For the nodes $\omega_k=\lambda_{i,k}-h_n+\theta+jd$ with a
common index $j$, the difference
$\lambda_{i,k}-\omega_k=h_n-\theta-jd$ is independent of $k$.
Different indices give distinct differences since $d>0$.
At this frequency the contribution from the negative nodes is
\[
 \begin{aligned}
 \widehat{B_n\psi_i}(h_n-\theta-jd)
 &=\sum_{k=0}^{q-1}(-1)^k\widehat B_n(-\omega_k)\\
 &=nd\,\sigma_j\sum_{k=0}^{q-1}(-1)^k
                    \overline{(-1)^k\chi^{-\ell_n k}}\\
 &=nd\,\sigma_j\sum_{k=0}^{q-1}\chi^{\ell_n k}
 =nd\,\sigma_j\frac{1-\chi^{\ell_n q}}{1-\chi^{\ell_n}}=0 .
 \end{aligned}
\]
The denominator is nonzero for $1\le\ell_n<q$. No coprimality
assumption on $\ell_n$ and $q$ is needed.
The spectral gap concerns $B_n\psi$ before division by $P_m$.
Division could introduce small frequencies. We therefore apply
Lemma~\ref{le:finiteweights} to the polynomial $B_n\psi$.
Since $2\kappa_m<h_n$ and $\un\psi\le q$, this gives almost
periodic $w_{n,\psi},w_{n,\psi}'$
satisfying
\[
 L_a w_{n,\psi}=J_n\psi,\qquad
 \un{w_{n,\psi}}+\un{w_{n,\psi}'}\le qC_m\un{B_n}.
\]
Combining these estimates with $\|1/P_m\|_{h_*}\le(4/3)^m$, we obtain
\[
 \begin{aligned}
 \|B_n\|_{h_*}&\le 2n\sqrt{2/N}
       \sum_{[u,v]\in\mathcal I_n}(v-u)e^{h_*v},\\
 \|J_n\|_{h_*}+\sum_{\psi\in\mathcal C_n}
 (\un{w_{n,\psi}}+\un{w_{n,\psi}'})
 &\le\big[(4c_*/3)^m+q|\mathcal C_n|C_m\big]\|B_n\|_{h_*} .
 \end{aligned}
\]
At this point $q,n,m,\mathcal I_n$ and $\zeta_n$ are fixed.
The constant $C_m$ need not be bounded as $m\to\infty$.
For this $m$ the factor in brackets is independent of $N$, the
meshes and the offsets. Choose a power of two $N$ large enough to make the
last bound less than $\zeta_n/2$ and ensure $L/N<1/n$ on each
interval. Now choose the meshes and offsets as above, denote
the smallest mesh by $d_n^*>0$ and put
\[
 \zeta_{n+1}=\min\{\zeta_n/2,d_n^*/16\}.
\]
Every subsequent stage can be carried out with this new bound,
however small it is. Indeed, we choose the interpolation error
$\tau$ after fixing $K_n,\Delta_n$, and choose $N$ after fixing
$m_n$. Neither choice imposes a positive lower bound on the
size of the correction. We shall divide a weighted mean by the
mesh of the interval containing its node. This accounts for
$d_n^*$ in the choice of $\zeta_{n+1}$.

\Proofstep{Passage to the limit}
For $k>n\ge0$ we have
\[
 \|D_k-D_n\|_{h_*}
 \le\sum_{j=n+1}^k(\|l_j\|_{h_*}+\|J_j\|_{h_*})
 \le\zeta_{n+1}\sum_{j=0}^{k-n-1}2^{-j}\le2\zeta_{n+1}.
\]
Thus $D_n$ converges uniformly on $|\operatorname{Im}z|\le h_*$
to a function $D$. Since $D_0=1$ and $2\zeta_1=\eta/2$, for
$n\ge1$ we obtain
\begin{equation}\label{eq:budget}
 \|D-1\|_{h_*}<\eta,\qquad
 \|D-D_n\|_{h_*}\le2\zeta_{n+1}\le d_n^*/8 .
\end{equation}
In \eqref{eq:finiteinterp} both $l$ and $l'$ are almost periodic.
Since $\Pi_{\Delta_n}$ commutes with differentiation, the same
holds for $l_n$ and $l_n'=\Pi_{\Delta_n}l'$. Also $J_n,J_n'$
are almost periodic since $B_n$ is a trigonometric polynomial
and $1/P_m$ is smooth and periodic. Cauchy's estimate on circles
of radius $1/2$ gives
\[
 \sup_{|\operatorname{Im}z|\le h+1}|D_k'(z)-D_n'(z)|
 \le 2\|D_k-D_n\|_{h_*}\le4\zeta_{n+1}\qquad(k>n).
\]
Thus $D$ is holomorphic for $|\operatorname{Im}z|<h_*$, and
$D$ and $D'$ are almost periodic on $\R$.

Fix $\psi\in\mathcal C$ and let $n$ be the first index for which
$\psi\in\mathcal C_n$. If $\psi=\mathcal E_\lambda$, put $F_\psi=F^\lambda$
and $v_{j,\psi}=v_{j,\lambda}$ for $j\ge n$. If $\psi=\psi_i$,
then $n=i$ and we put
\[
 F_\psi=\sum_{k=0}^{q-1}(-1)^k F^{\lambda_{i,k}},\qquad
 v_{j,\psi}=\sum_{k=0}^{q-1}(-1)^k v_{j,\lambda_{i,k}}
                         \quad(j\ge n).
\]
Every frequency of $\psi$ first appears at stage $n$, since
the $\Lambda_i$ are disjoint from $E$ and from one another.
By \eqref{eq:insert} and the equation for $w_{j,\psi}$,
\[
 \begin{aligned}
 L_a(v_{n,\psi}-w_{n,\psi})
 &=F_\psi-D_{n-1}\psi-l_n\psi-J_n\psi=F_\psi-D_n\psi,\\
 L_a(v_{j,\psi}-w_{j,\psi})
 &=-l_j\psi-J_j\psi=-(D_j-D_{j-1})\psi\qquad(j>n).
 \end{aligned}
\]
Set $U_{j,\psi}=v_{j,\psi}-w_{j,\psi}$. Summation gives
\[
 L_a\sum_{j=n}^k U_{j,\psi}
 =F_\psi-D_n\psi-\sum_{j=n+1}^k(D_j-D_{j-1})\psi
 =F_\psi-D_k\psi\qquad(k\ge n).
\]
The summand with $j=n$ is fixed and has finite norm.
For $j>n$ every frequency of $\psi$ belongs to $\mathcal T_{j-1}$.
Since the coefficients of $v_{j,\lambda}$ in $v_{j,\psi}$ are
$1$ or $-1$, the estimate following \eqref{eq:insert} gives
\[
 \un{v_{j,\psi}}+\un{v_{j,\psi}'}
 \le\sum_{\lambda\in\spb(\psi)}
      (\un{v_{j,\lambda}}+\un{v_{j,\lambda}'})<\zeta_j/2 .
\]
The sum on the right is already covered by the estimate for
all old frequencies. Using the bound for
$w_{j,\psi}$ as well, we obtain, for $k\ge n$,
\[
 \sum_{j>k}\big(\un{U_{j,\psi}}+\un{U_{j,\psi}'}\big)
 \le\sum_{j>k}(\zeta_j/2+\zeta_j/2)\le 2\zeta_{k+1}.
\]
Thus $\sum_{j\ge n}U_{j,\psi}$ and $\sum_{j\ge n}U_{j,\psi}'$
converge uniformly on $\R$ to almost periodic functions $U_\psi$
and $V_\psi$, respectively. Integrating on the segment from $0$ to
$t$ gives
\[
 U_\psi(t)-U_\psi(0)
 =\lim_{k\to\infty}\int_0^t\sum_{j=n}^k U_{j,\psi}'(s)\dd s
 =\int_0^t V_\psi(s)\dd s .
\]
Hence $U_\psi'=V_\psi$. For $k\ge n$ the identity for the
finite sum and \eqref{eq:budget} give
\[
 \begin{aligned}
 \un{L_aU_\psi+D\psi-F_\psi}
 &\le \sum_{j>k}\big(\un{U_{j,\psi}'}+\un a\,\un{U_{j,\psi}}\big)
       +\un{D-D_k}\,\un\psi\\
 &\le 2(1+\un a+q)\zeta_{k+1}\longrightarrow0 .
 \end{aligned}
\]
Thus for every $\psi\in\mathcal C$,
\begin{equation}\label{eq:kept}
           D\psi=F_\psi-L_a U_\psi,\qquad U_\psi,U_\psi'\text{ almost periodic}.
\end{equation}

\subsection{Weighted means and exclusion of frequencies}
For a trigonometric polynomial $b$ and a bounded solution of
$L_a y=Db$, \eqref{eq:weightmean} gives
\[
 \limsup_{M\to\infty}|\mathcal A_{M,\delta}(Db)|
       \le |\delta|\un y\qquad(\delta\in\R).
\]
If a frequency or block condition in \eqref{eq:polytest} fails,
the differences $\delta=\omega-\lambda$ between nodes and a
fixed frequency give a contradiction to this bound. The next
lemma isolates the contribution of $J_n$ even when $-\lambda$
is absent from $b$.

\begin{Lemma}\label{le:nodemean}
Fix $\lambda>0$ and a trigonometric polynomial $b$. Let
$\mathcal N\subseteq\N$ be an infinite set of positive integers.
Suppose one of the following alternatives holds throughout
$\mathcal N$.
\begin{enumerate}
\item At each of these stages $\lambda$ belongs to an interval
$I\in\mathcal I_n$ distinct from all the $I_{i,k}$. Put $L=\{\lambda\}$.
\item For a fixed $i$, $\lambda=\lambda_{i,0}$, $n\ge i$ and
$I=I_{i,0}$. Put $L=\Lambda_i$.
\end{enumerate}
For a node $\omega=u+\theta+jd$ of $I=[u,v]$ put
$\delta=\omega-\lambda$. For all sufficiently large $n\in\mathcal N$,
the following identities hold for every such node and every
$M\ge m_n$.
\begin{equation}\label{eq:nodevalue}
 \begin{aligned}
 \mathcal A_{M,\delta}((D_{n-1}+l_n)b)&=0,\\
 \mathcal A_{M,\delta}(J_n b)&=nd\,\sigma_j
 \begin{cases}
 \widehat b(-\lambda), &\text{in case \textup{(i)}},\\[2pt]
 \displaystyle\sum_{k=0}^{q-1}(-1)^k\chi^{-\ell_n k}
             \widehat b(-\lambda_{i,k}), &\text{in case \textup{(ii)}} .
 \end{cases}
 \end{aligned}
\end{equation}
\end{Lemma}

\begin{proof}
Put $\Omega_b=\spb(b)$ and $m=m_n$.
The node $\omega$ depends on $n$, but the sums $\lambda+\nu$,
$\nu\in\Omega_b$, form a fixed finite set. Since
$W_{n-1}\subseteq W_n$, the differences
$W_n\setminus W_{n-1}$ are pairwise disjoint. At most
$|\Omega_b|$ of them meet $\lambda+\Omega_b$. After discarding
these indices we have
\[
 (\lambda+\Omega_b)\cap W_n\subseteq W_{n-1}.
\]

For every $M\ge m$ we have
\[
 \spb\big(P_M(D_{n-1}+l_n)\big)
 \subseteq\Gamma+\Delta_n=\Delta_n\subseteq W_{n-1}.
\]
We use the Bohr exponents here. The group $W_{n-1}$ is countable
and dense in $\R$, so passing to closures would lose the restriction.
Expanding $b$ gives
\[
 \mathcal A_{M,\delta}((D_{n-1}+l_n)b)=
 c_*^{-M}\sum_{\nu\in\Omega_b}\widehat b(\nu)
       \widehat{P_M(D_{n-1}+l_n)}(\omega-\lambda-\nu).
\]
A nonzero contribution would require
$\omega-\lambda-\nu\in W_{n-1}$ for some $\nu\in\Omega_b$.
Since $\omega\in W_n$, this would give $\lambda+\nu\in W_n$,
hence $\lambda+\nu\in W_{n-1}$ and $\omega\in W_{n-1}$, contrary
to \eqref{eq:fresh}.

For the second mean, $c_*^{-M}P_MJ_n=R_{M,m}B_n$. Thus
\[
 \mathcal A_{M,\delta}(J_nb)=
 \sum_{\xi\in S_n\cup(-S_n)}\sum_{\nu\in\Omega_b}
 \widehat B_n(\xi)\widehat b(\nu)
 \widehat R_{M,m}(\omega-\lambda-\nu-\xi).
\]
A nonzero summand requires
\[
 \begin{aligned}
 \tau&=\omega-\lambda-\nu-\xi\in
          \Gamma\cap[-2\kappa_m,2\kappa_m],\\
 \lambda+\nu&=\omega-\xi-\tau\in(\lambda+\Omega_b)\cap W_n
                                    \subseteq W_{n-1},\\
 \omega-\xi&=\lambda+\nu+\tau\in W_{n-1}.
 \end{aligned}
\]
If $\xi<0$, then $\omega-\xi\in S_n+S_n$, contrary to \eqref{eq:fresh}.
If $\xi>0$, the description following \eqref{eq:fresh} leaves
only $\xi=\omega$ in case~\textup{(i)}. In case~\textup{(ii)} the possibilities are
$\xi=\omega+\lambda_{i,k}-\lambda$ for $0\le k<q$.
In either case $\xi=\omega+t-\lambda$ with $t\in L$ and
$\tau=-t-\nu$.
Since $L$ and $\Omega_b$ are fixed finite sets,
\[
 \Delta_b=\min\big(\{1\}\cup
 \{|t+\nu|:t\in L,\ \nu\in\Omega_b,\ t+\nu\ne0\}\big)>0 .
\]
For all large $n\in\mathcal N$,
$|t+\nu|=|\tau|\le 2\kappa_m<h_n<\Delta_b$.
Thus $\tau=0$ and $\nu=-t$.

Conversely, for each $t\in L$ the point $\xi=\omega+t-\lambda$
is a positive node. In case~\textup{(i)} this is $\omega$. In case~\textup{(ii)} it is
the node $t-h_n+\theta+jd$ of the interval centered at $t$,
with the same $j,d,\theta$ as in $I_{i,0}$. For $\nu=-t$,
\[
 \omega-\lambda-\nu-\xi
  =\omega-\lambda+t-(\omega+t-\lambda)=0,\qquad
 \widehat R_{M,m}(0)=c_*^{m-M}c_*^{M-m}=1 .
\]
With $\widehat b(-t)=0$ for $-t\notin\Omega_b$, this gives
\[
 \mathcal A_{M,\delta}(J_nb)
 =\sum_{t\in L}\widehat B_n(\omega+t-\lambda)\widehat b(-t).
\]
In case~\textup{(i)} the only factor from $B_n$ is $nd\,\sigma_j$.
In case~\textup{(ii)} the node for $t=\lambda_{i,k}$ has coefficient
$nd\,\sigma_j(-1)^k\chi^{-\ell_n k}$. Thus the positive nodes in $B_n$ pair with the
frequencies $-\lambda_{i,k}$ of $b$. The cancellation in
$B_n\psi_i$ used the negative nodes and hence the conjugate
factors $\chi^{\ell_n k}$. This proves \eqref{eq:nodevalue}. The discarded
indices depend only on $\lambda+\Omega_b$, $L$ and $\Omega_b$.
In particular the lower bound on $n$ is independent of $M$ and
of the choice of the node in $I$.
\end{proof}

\begin{Lemma}[Exclusion of the remaining polynomials]\label{le:polyexclude}
Let $b$ be a real trigonometric polynomial for which either a
positive exponent lies outside $\mathcal T$ or one of the
identities on a block $\Lambda_i$ in \eqref{eq:polytest} fails.
Then $L_a y=Db$ has no bounded solution.
\end{Lemma}

\begin{proof}
Put $\Omega_b=\spb(b)$. We choose $\lambda>0$ and $\gamma_b\ne0$
independently of the stage $n$.

\smallskip\noindent\emph{Case 1.}
Suppose $\lambda\in\Omega_b\cap(0,\infty)$ lies outside $\mathcal T$.
Take $\gamma_b=\widehat b(-\lambda)=\overline{\widehat b(\lambda)}\ne0$.
There are infinitely many $n$ for which
\[
 \lambda\in[A_n^-,A_n^+],\qquad
 \operatorname{dist}(\lambda,\mathcal T_n)\ge h_n.
\]
Indeed, $\lambda$ belongs to $[A_n^-,A_n^+]$ for all large $n$.
If the second inequality failed for all large $n$, we could choose
$\lambda_n\in\mathcal T_n$ with $|\lambda-\lambda_n|<h_n$. Then
\[
 \lambda_n,\lambda_{n+1}\in\mathcal T_{n+1},\qquad
 |\lambda_n-\lambda_{n+1}|<h_n+h_{n+1}\le2h_n.
\]
Distinct points of $\mathcal T_{n+1}$ are more than $4h_n$ apart, so
$\lambda_n=\lambda_{n+1}$ for all large $n$. As $h_n\to0$, the
common value must be $\lambda$, contrary to $\lambda\notin\mathcal T$.
For each such $n$ choose an interval in $\mathcal I_n$ that
contains $\lambda$ and is distinct from all the $I_{i,k}$.
This is possible even at an endpoint of one of the $I_{i,k}$.
Thus alternative~\textup{(i)} of Lemma~\ref{le:nodemean} applies.

\smallskip\noindent\emph{Case 2.}
Suppose all positive exponents of $b$ belong to $\mathcal T$.
The condition on the coefficients must then fail. By conjugate
symmetry there is an $i$ for which the numbers
$c_k=(-1)^k\widehat b(-\lambda_{i,k})$ are not all equal.
For $0\le j,k<q$, the ratio $\chi^{k-j}$ is one precisely
when $k=j$. Summing the geometric progression gives
\[
 \frac1q\sum_{l=0}^{q-1}\chi^{l(k-j)}
 =\begin{cases}
  1,& k=j,\\[2pt]
  \displaystyle\frac{1-\chi^{q(k-j)}}{q(1-\chi^{k-j})}=0,
               &0<|k-j|<q .
 \end{cases}
\]
Multiplying by $c_j$ and summing over $j$, we obtain
\[
 \begin{aligned}
 c_k
 &=\sum_{j=0}^{q-1}c_j\left(\frac1q\sum_{l=0}^{q-1}\chi^{l(k-j)}\right)\\
 &=\frac1q\sum_{j=0}^{q-1}c_j+
   \frac1q\sum_{l=1}^{q-1}\chi^{lk}
                  \sum_{j=0}^{q-1}\chi^{-lj}c_j .
 \end{aligned}
\]
If every inner sum vanished, all $c_k$ would equal their mean.
Fix $1\le l<q$ for which
\[
 \gamma_b=\sum_{k=0}^{q-1}\chi^{-lk}c_k
         =\sum_{k=0}^{q-1}(-1)^k\chi^{-lk}
                        \widehat b(-\lambda_{i,k})\ne0 .
\]
Set $\lambda=\lambda_{i,0}$ and choose $I_{i,0}$ at the
infinitely many stages $n\ge i$ for which $\ell_n=l$. To detect every possible violation we must test
all $q-1$ nonconstant modes in this argument. For instance,
when $q=4$ the vector $(1,-1,1,-1)$ has zero Fourier coefficient
at $l=1$ but coefficient $4$ at $l=2$. The reference
coefficient $\widehat b(-\lambda)$ itself may vanish.
This is alternative~\textup{(ii)} of Lemma~\ref{le:nodemean}, and
the sum there equals $\gamma_b$ at every selected stage.

\smallskip
In either case let $\mathcal N$ be the infinite set of selected
stages. For each $n\in\mathcal N$ there is a node
$\omega=u+\theta+jd$ in the chosen
interval with $|\omega-\lambda|<d$, since both end gaps are less
than $d$. With $\delta=\omega-\lambda$, \eqref{eq:nodevalue} gives
\[
                  \mathcal A_{M,\delta}(D_nb)=nd\,\sigma_j\gamma_b
                  \qquad(M\ge m_n)
\]
for all sufficiently large $n\in\mathcal N$. Here $j,d,\delta$
may depend on $n$ and $\gamma_b\ne0$ is fixed.

Suppose $y$ is a bounded solution of $L_a y=Db$. Fix
$n\in\mathcal N$ large enough for \eqref{eq:nodevalue} to hold.
For $M\ge m_n$ we have $0<d_n^*\le d$ and
\[
 \begin{aligned}
 |\mathcal A_{M,\delta}((D-D_n)b)|
 &\le\un{D-D_n}\,\un b\le\|D-D_n\|_{h_*}\,\un b\\
 &\overset{\eqref{eq:budget}}{\le}d_n^*\un b/8\le d\un b/8.
 \end{aligned}
\]
Consequently,
\[
 \begin{aligned}
 nd|\gamma_b|
 &=|\mathcal A_{M,\delta}(D_nb)|\\
 &\le |\mathcal A_{M,\delta}(Db)|+d\un b/8\\
 &\overset{\eqref{eq:weightmean}}{\le}
        (|\delta|+2^{-M}\un a)\un y+d\un b/8 .
 \end{aligned}
\]
The average in \eqref{eq:weightmean} was taken with $n,M$ fixed.
Keep $n$, and hence $d,\delta,m_n$, fixed. In the resulting bound
on $nd|\gamma_b|$ only $2^{-M}$ depends on $M$. We can let $M\to\infty$
without requiring the weighted means themselves to converge. We obtain
\[
 nd|\gamma_b|\le|\delta|\un y+d\un b/8,\qquad
 n|\gamma_b|\le\frac{|\delta|}{d}\un y+\un b/8
            \le\un y+\un b/8 .
\]
Division by $d>0$ is valid also for $\delta=0$. Since the
limit in $M$ precedes this division, we need no comparison
between $2^{-m_n}$ and $d$. The last bound is independent of $n$. Letting $n$ tend to infinity
through $\mathcal N$ contradicts $\gamma_b\ne0$.
\end{proof}

\subsection{The scalar equation on the hull}

\begin{proof}[Proof of Theorem~\ref{th:one}]
Set $A=a-D'/D$. By \eqref{eq:budget}, $|D|\ge1-\eta$ throughout
the strip $|\operatorname{Im}z|\le h_*$. For $|\operatorname{Im}z|\le h+1$,
Cauchy's estimate for $D-1$ on circles with radii increasing to one
gives $|D'(z)|\le\|D-1\|_{h_*}$. Hence
\[
 \sup_{|\operatorname{Im}z|\le h+1}|A(z)|
 \le\|a\|_{h_*}+\frac{\eta}{1-\eta}<\epsilon .
\]
Since $a$ and $D$ are holomorphic for $|\operatorname{Im}z|<h_*$
and $D$ has no zero there, $A$ is holomorphic on this open strip.
On $\R$ the series for $1/D$ and $\log D$ in powers of $D-1$
converge uniformly. Hence $1/D$, $\log D$ and $A$ are almost
periodic. The identity
\[
 L_a(Dx)=D x'+(D'-aD)x=D L_A x
\]
identifies the solutions of $L_Ax=b$ with those of $L_a y=Db$.
Both $D$ and $1/D$ are bounded and almost periodic, so the
correspondence preserves both properties in either direction.
For any two solutions of the first equation,
\[
 \big(pD(x_1-x_2)\big)'=0,\qquad
 |x_1(t)-x_2(t)|=\frac{D(0)|x_1(0)-x_2(0)|}{p(t)D(t)}
 \le\frac{1+\eta}{1-\eta}|x_1(0)-x_2(0)|.
\]
Here $p(0)=1$ and $p(t)\ge1$. Thus one bounded solution suffices
for all solutions to be bounded. In particular this holds for
$b=0$.

\Proofstep{Homogeneous solutions on the hull}
Put $\tau_m=2\pi/\kappa_m$ for $m\ge0$ and
$K=(1+\eta)/(1-\eta)$. The first $m+1$ factors of $p$ have common
period $\tau_m$. For the remaining factors the estimate
$|(\log Q)'|\le1/4$ on $\R$ gives, for all $t,w\in\R$,
\[
 \left|\log\frac{p(t+w)}{p(t)}
      -\log\frac{P_{m+1}(t+w)}{P_{m+1}(t)}\right|
 \le\frac{|w|}{4}\sum_{j>m}\kappa_j
 =\frac{\kappa_m|w|}{4}.
\]
Since $A=-(\log(pD))'$ on $\R$, taking $w=\pm\tau_m$ yields
\[
 \left|\int_t^{t\pm\tau_m} A(v)\dd v\right|
   =\left|\log\frac{p(t)D(t)}{p(t\pm\tau_m)D(t\pm\tau_m)}\right|
   \le\pi/2+\log K .
\]
The bound is uniform in $t$, so it holds for every translate of
$A$. For each fixed $m$ we may pass to a uniform limit of translates.
For every solution of $z'=A_*z$ we therefore have
\[
 |z(t\pm\tau_m)|
 =|z(t)|\exp\left(\int_t^{t\pm\tau_m} A_*(v)\dd v\right)
 \ge K^{-1}e^{-\pi/2}|z(t)|.
\]
This proves \eqref{eq:scalarreturn}. For a nonzero solution,
fix $t$ with $z(t)\ne0$. Both sequences $|z(t+\tau_m)|$ and
$|z(t-\tau_m)|$ have the same strictly positive lower bound.
This argument applies even if $z$ is unbounded.

Fix $s\in\R$ and $m\ge0$. Let $T_{\alpha_j}A\to A_*$ uniformly
and choose $t_j\in[s,s+\tau_m]$ with
$t_j+\alpha_j\in\tau_m\Z$. Put $w=\tau_m/3$. For $0\le k\le m$
we have $\kappa_k w=2\pi 2^{m-k}/3$ and hence
$\cos(\kappa_k w)=-1/2$. Thus
\[
 P_{m+1}(t_j+\alpha_j)=1,\qquad
 P_{m+1}(t_j+\alpha_j+w)=(11/8)^{m+1}.
\]
The logarithmic estimate for the remaining factors gives
\[
 \exp\left(\int_{t_j}^{t_j+w} (T_{\alpha_j}A)(v)\dd v\right)
 =\frac{p(t_j+\alpha_j)D(t_j+\alpha_j)}
        {p(t_j+\alpha_j+w)D(t_j+\alpha_j+w)}
 \le K e^{\pi/6}(8/11)^{m+1}.
\]
Along a subsequence $t_j\to t_0\in[s,s+\tau_m]$. Replacing
$T_{\alpha_j}A$ by $A_*$ and $t_j$ by $t_0$ changes the integral by
at most $w\un{T_{\alpha_j}A-A_*}+2\un{A_*}|t_j-t_0|$, which tends
to zero. For any bounded solution $z$ at this phase we obtain
\begin{equation}\label{eq:scalarsmall}
 \min_{s\le t\le s+2\tau_m}|z(t)|
 \le |z(t_0+w)|
 \le K e^{\pi/6}(8/11)^{m+1}\un z .
\end{equation}
For a given $\delta>0$ choose $m$ so that the right-hand side is
less than $\delta$. This choice works for all $s\in\R$ and proves
relative density.

\Proofstep{Sufficiency}
Let $b\ne0$ satisfy \eqref{eq:polytest}. Write $b$ as a finite real
linear combination of the real and imaginary parts of the functions
in $\mathcal C$. Since $D$ and $a$ are real, taking the same
combination in \eqref{eq:kept} gives
\[
              Db=F-L_aU,\qquad U,U'\text{ almost periodic}.
\]
The functions in $\mathcal C$ have pairwise disjoint spectra.
For a term $\alpha\operatorname{Re}\psi_i+\beta\operatorname{Im}\psi_i$
in $b$, the corresponding term in $F$ is
\[
 \sum_{k=0}^{q-1}(-1)^k
 \big(\alpha\operatorname{Re}F^{\lambda_{i,k}}
        +\beta\operatorname{Im}F^{\lambda_{i,k}}\big).
\]
No other term involves $F^{\lambda_{i,0}}$. For $\lambda\in E$,
the coefficients of $\cos(\lambda t)$ and $\sin(\lambda t)$ in
$b$ are precisely those of $\operatorname{Re}F^\lambda$ and
$\operatorname{Im}F^\lambda$ in $F$. Thus $b\ne0$ gives a
nontrivial real linear combination of the independent forcings,
so $F$ is a witness for $a$.
The equivalence
\[
 L_a y=Db\quad\Longleftrightarrow\quad L_a(y+U)=F
\]
gives a bounded solution and excludes almost periodic solutions.

\Proofstep{Necessity}
Suppose $y$ is a bounded solution of $L_a y=Db$.
Lemma~\ref{le:polyexclude} gives the last two conditions in
\eqref{eq:polytest}, so
$b_0=b-\widehat b(0)$ satisfies all three. If $b_0\ne0$, the first
part of the proof gives a bounded solution $y_0$ of $L_a y_0=Db_0$.
If $b_0=0$,
take $y_0=0$. In both cases $L_a(y-y_0)=D\widehat b(0)$.
Since $D\ge1-\eta$ on $\R$ and $P_M/c_*^M$ is positive of mean one,
\[
 (1-\eta)|\widehat b(0)|
 \le |\widehat b(0)\mathcal A_{M,0}(D)|
 \overset{\eqref{eq:weightmean}}{\le} 2^{-M}\un a\,\un{y-y_0}.
\]
Letting $M\to\infty$ gives $\widehat b(0)=0$.

A nonzero sinusoid has only one positive exponent. Since $q\ge2$,
it satisfies \eqref{eq:polytest} precisely when its frequency
belongs to $E$, irrespective of its phase. Thus
$W_{\sin}(A,1)=W(A,1)=E$.

\Proofstep{The frequency module}
Let $\Lambda=\modu(A)$. We first show that passing from $a$ to
$A$ preserves every dyadic exponent $\kappa_j$. The rescaled
sine series of Section~\ref{sec:examples} is
\[
 a(t)=-2\sum_{k\ge0}\kappa_k\sum_{l\ge1}\rho^l\sin(l\kappa_k t).
\]
Its coefficients are absolutely summable, since
$\sum_k\kappa_k=2\kappa$ and $\sum_{l\ge1}\rho^l=\rho/(1-\rho)$.
At $\kappa_j$ a term can occur only for $l\kappa_k=\kappa_j$,
that is, $k\ge j$ and $l=2^{k-j}$. All such terms have the
same sign in the imaginary part. Hence
\[
 \widehat a(\kappa_j)=i\sum_{k\ge j}\kappa_k\rho^{\,2^{k-j}},
 \qquad |\widehat a(\kappa_j)|\ge\kappa_j\rho .
\]
The bound
$\un{\log D}\le-\log(1-\eta)\le\eta/(1-\eta)\le2\eta<\rho$
follows from \eqref{eq:budget}. Integration by parts in the Bohr
mean, with boundary term bounded by $\un{\log D}/T$, gives
$\widehat A(\xi)=\widehat a(\xi)-i\xi\widehat{\log D}(\xi)$ for
every $\xi\in\R$. In particular,
\[
 |\widehat A(\kappa_j)|
 \ge |\widehat a(\kappa_j)|-\kappa_j\un{\log D}
 \ge(\rho-2\eta)\kappa_j>0 .
\]
The numbers $\kappa_j$ generate $\Gamma$, so
$\Gamma\subseteq\Lambda$. If $\xi\notin\Lambda$, then
$\xi\ne0$ and
$i\xi\widehat{\log D}(\xi)=\widehat a(\xi)-\widehat A(\xi)=0$.
Thus $\modu(\log D)\subseteq\Lambda$. The uniformly convergent
exponential series for $D$ gives $\modu(D)\subseteq\Lambda$.

As in Lemma~\ref{le:coset}, let $\Pi_\Lambda$ be the projection
onto $\Lambda$ obtained by averaging over the kernel of the map
from the joint hull onto $H_A$. It preserves real values and
commutes with $L_a$ and multiplication by $D$ since
$\modu(a)+\modu(D)\subseteq\Lambda$. For every $b$ satisfying
\eqref{eq:polytest}, the identity $Db=F-L_aU$ established above
has $\spb(F)\subseteq\Gamma\subseteq\Lambda$. Consequently
\[
 D(I-\Pi_\Lambda)b=-L_a(I-\Pi_\Lambda)U,\qquad
 (I-\Pi_\Lambda)b=L_A\left(-\frac{(I-\Pi_\Lambda)U}{D}\right).
\]
The function on which $L_A$ acts is almost periodic, as is its
derivative, since $(1/D)'=-D'/D^2$. Hence the real trigonometric
polynomial $(I-\Pi_\Lambda)b$ admits an almost periodic solution.
If it were nonzero, necessity would give \eqref{eq:polytest} and
sufficiency would exclude such a solution. Thus $b=\Pi_\Lambda b$.
For $b=\operatorname{Re}\psi$, $\psi\in\mathcal C$, we have
$\spb(b)\cap(0,\infty)=\spb(\psi)$. Taking the union gives
$\mathcal T=\bigcup_{\psi\in\mathcal C}\spb(\psi)\subseteq\modu(A)$.

\Proofstep{The dimension at a given phase}
Fix $B\in H_A$ and write
\[
 Z_B(t)=\exp\left(\int_0^t B(v)\dd v\right),\qquad
 e^{i\theta_j}=\chi_B(\kappa_j),\quad -\pi<\theta_j\le\pi .
\]
We have just proved $\widehat A(\kappa_j)\ne0$ for all $j$.
Since $\kappa_j=2\kappa_{j+1}$, \eqref{eq:phasechar} gives
$2\theta_{j+1}\equiv\theta_j$ modulo $2\pi$. Set
\[
 M_m=\prod_{j=0}^m Q(\theta_j),\qquad
 N_m(t)=\prod_{j=0}^m Q(\theta_j+\kappa_j t).
\]
For $T_{s_n}A\to B$ uniformly we have
\[
 Z_{T_{s_n}A}(t)=\frac{p(s_n)D(s_n)}{p(s_n+t)D(s_n+t)},\qquad
 \frac{P_{m+1}(s_n)}{P_{m+1}(s_n+t)}
 \longrightarrow\frac{M_m}{N_m(t)} .
\]
The ratio of the two values of $D$ lies between $K^{-1}$ and $K$.
The tail estimate used for \eqref{eq:scalarreturn} bounds the
absolute logarithm of the ratio of the remaining factors by
$\kappa_m|t|/4$. Passing to the limit first in $n$, with $m,t$
fixed, gives
\[
 K^{-1}e^{-\kappa_m|t|/4}\frac{M_m}{N_m(t)}
 \le Z_B(t)\le
 K e^{\kappa_m|t|/4}\frac{M_m}{N_m(t)} .
\]
Put $t_m=-\theta_m/\kappa_m$. For $j\le m$ we have
$\theta_j+\kappa_j t_m=\theta_j-2^{m-j}\theta_m\equiv0$
modulo $2\pi$. Hence $N_m(t_m)=1$ and
\[
           Z_B(t_m)\ge K^{-1}e^{-\pi/4}M_m .
\]
If $d_B=1$, then $Z_B$ is bounded. Since $Q\ge1$, the nondecreasing
sequence $M_m$ has a finite positive limit. Consequently
$Q(\theta_j)\to1$ and $\theta_j\to0$. For some $J$ we have
$|\theta_j|<\pi/2$ for $j\ge J$, so the congruences become
equalities $2\theta_{j+1}=\theta_j$ on this tail. With
$u=\theta_J/\kappa_J$ we obtain $\theta_j=\kappa_j u$ for $j\ge J$.
The congruences give $e^{i\theta_j}=e^{i\kappa_j u}$ also for $j<J$.

Conversely, if such a $u$ exists then $M_m=P_{m+1}(u)\le p(u)$.
Since $N_m(t)\ge1$, letting $m\to\infty$ for fixed $t$ in the
upper bound gives $Z_B(t)\le Kp(u)$ for every $t$. Thus $d_B=1$.
All homogeneous solutions are multiples of $Z_B$, which proves
the alternative $d_B=0$ in the remaining cases.

\Proofstep{The size of the two sets of phases}
For each positive integer $l$ let $F_l$ be the set of phases
satisfying the character condition with $|u|\le l$. It is the
projection of a closed subset of the compact space
$H_A\times[-l,l]$, hence compact. Let $\mu$ be normalized Haar
measure on $H_A$. Under $B\mapsto\chi_B(\kappa_m)$ its image is
normalized arc length on the circle. Indeed, the invariance of
$\mu$ under $T_t$ gives invariance of the image under every
rotation $e^{i\kappa_m t}$. The image of $F_l$ lies on the arc
traced by $e^{i\kappa_m u}$ for $|u|\le l$, whence
\[
                \mu(F_l)\le 2l\kappa_m/(2\pi)\longrightarrow0 .
\]
Every nonempty open set has positive measure since finitely many
translates cover $H_A$. Thus each $F_l$ is nowhere dense.
The union $\bigcup_l F_l$ has measure zero and contains the dense
orbit of $A$. Its complement is a $G_\delta$ of full measure
and meets every nonempty open set.

One can also exhibit a phase at which $Z_B$ is unbounded on both
half-lines. Take any uniform limit $B$ of a subsequence of
$T_{\tau_{2n}/3}A$. For fixed $j$ and $2n\ge j$,
$2^{2n-j}\equiv(-1)^j$ modulo $3$. It follows that
$\theta_j=(-1)^j2\pi/3$. Thus $M_m=(11/8)^{m+1}$ and the lower
bound at $t_m$ reads
\[
 Z_B\big((-1)^{m+1}\tau_m/3\big)
       \ge K^{-1}e^{-\pi/6}(11/8)^{m+1}.
\]
The two parities give the assertion.

The condition for $d_B=1$ concerns only the dyadic frequencies.
In fact, the set of these phases strictly contains the orbit of
$A$. Fix $\lambda=\lambda_{1,0}$. As $\Gamma\cap G=\{0\}$,
$\lambda/\kappa$ is irrational. Given any $|\zeta|=1$ with
$\zeta\ne1$, choose integers $k_m$ so that
$|e^{i\lambda k_m\tau_m}-\zeta|<1/(m+1)$, using the density of
the multiples of $2^m\lambda/\kappa$ modulo one. At a limit
$B$ of a subsequence of $T_{k_m\tau_m}A$ we have
$\chi_B(\lambda)=\zeta$ and $\chi_B(\kappa_j)=1$ for every $j$,
since $\kappa_j k_m\tau_m\in2\pi\Z$ for $m\ge j$. Thus $d_B=1$
with $u=0$. If $B=T_v A$, then $\kappa_j v\in2\pi\Z$ for all $j$.
Letting $j\to\infty$ forces $v=0$, contrary to
$\chi_B(\lambda)\ne1$.
\end{proof}

We next keep the polynomial $b$ fixed and vary the coefficient
over $H_A$. A change of phase preserves the set of admissible
single frequencies. For a block, the relative phases of the
Fourier coefficients enter the test.

\begin{Corollary}[The polynomial test on the hull]\label{co:phasetest}
Let $A$ be as in Theorem~\ref{th:one}, $A_*\in H_A$ and
$\chi_*=\chi_{A_*}$ as in \eqref{eq:phasechar}.
For a nonzero real trigonometric polynomial $b$, $L_{A_*}x=b$
has a bounded solution if and only if
\begin{equation}\label{eq:hulltest}
 \begin{gathered}
 \widehat b(0)=0,\qquad
 \spb(b)\cap(0,\infty)\subseteq\mathcal T,\\
 (-1)^k\overline{\chi_*(\lambda_{i,k})}\,\widehat b(\lambda_{i,k})
   =\overline{\chi_*(\lambda_{i,0})}\,\widehat b(\lambda_{i,0})
         \qquad(i\ge1,\ 0\le k<q).
 \end{gathered}
\end{equation}
In this case there is no almost periodic solution. The set of
bounded solutions is an affine space of dimension $d_{A_*}$.
For $d_{A_*}=1$ all solutions are bounded, and for $d_{A_*}=0$
the bounded solution is unique. In particular,
$W_{\sin}(A_*,1)=W(A_*,1)=E$.

For a fixed nonzero real trigonometric polynomial $b$ let
$\mathcal H_b$ be the set of phases $B\in H_A$
at which $L_Bx=b$ has a bounded solution. Then $\mathcal H_b=H_A$
if and only if $\widehat b(0)=0$ and all positive exponents of
$b$ belong to $E$. Otherwise $\mathcal H_b$ is empty or a closed
nowhere dense coset of Haar measure zero.
\end{Corollary}

\begin{proof}
Choose $T_{t_j}A\to A_*$. Passing to a subsequence we may assume
that $T_{-t_j}b\to b_0$ uniformly, since the frequencies are
finite in number and the coefficients have fixed moduli.
Since $\un{T_{-t_j}A_*-A}=\un{A_*-T_{t_j}A}$, we have
$T_{-t_j}(A_*,b)\to(A,b_0)$ uniformly. At each frequency $\xi$,
$\widehat{T_{-t_j}b}(\xi)=e^{-i\xi t_j}\widehat b(\xi)$. Thus
$\spb(b_0)=\spb(b)$, $\widehat{b_0}(0)=\widehat b(0)$ and
\[
 \widehat{b_0}(\xi)=\overline{\chi_*(\xi)}\,\widehat b(\xi)
                       \qquad(\xi\in\modu(A)).
\]
By Lemma~\ref{le:transfer}, bounded solvability and almost
periodic solvability are each preserved in passing from
$(A_*,b)$ to $(A,b_0)$. The latter pair is covered by
Theorem~\ref{th:one}. Since $\mathcal T\subseteq\modu(A)$,
an exponent outside the module violates the support condition
in both \eqref{eq:polytest} and \eqref{eq:hulltest}. Otherwise
the displayed identity transforms the block relations for $b_0$
in \eqref{eq:polytest} into those for $b$ in \eqref{eq:hulltest}.
As $b_0\ne0$, a bounded solution in this case precludes an almost
periodic one.

Given a bounded solution $x_0$, every solution is
$x_0+cZ_{A_*}$, $c\in\R$, where $Z_{A_*}(0)=1$.
If $d_{A_*}=1$ all these functions are bounded. If $d_{A_*}=0$
and $c\ne0$, the inequality
$|x_0(t)+cZ_{A_*}(t)|\ge |c|Z_{A_*}(t)-\un{x_0}$
excludes boundedness. Finally each block has at least two
frequencies, and the factors $\chi_*$ preserve the moduli of the
coefficients. Hence a single sinusoid passes the test precisely
at the frequencies in $E$.

By \eqref{eq:hulltest} the conditions on the mean and
the spectrum are independent of $B$. If they hold and every
positive exponent lies in $E$, the block identities hold at
every phase. Suppose now that $B_0\in\mathcal H_b$ and some
positive exponent lies outside $E$. Then at least one block
occurs and every block that occurs has all its coefficients
nonzero. For every such block, multiply the corresponding identity
in \eqref{eq:hulltest} by
$\chi_B(\lambda_{i,k})/\widehat b(\lambda_{i,0})$. This gives
\[
 \chi_B(\lambda_{i,k}-\lambda_{i,0})
   =(-1)^k\frac{\widehat b(\lambda_{i,k})}
                   {\widehat b(\lambda_{i,0})}
        \qquad(1\le k<q).
\]
The finitely many equations for the blocks present in $b$
characterize $\mathcal H_b$, since $\widehat b(0)=0$ and the
spectrum condition already holds at $B_0$.
Each left-hand side is a continuous character of $H_A$, by
\eqref{eq:phasechar} and the density of the orbit. Dividing by
its value at $B_0$ shows that $\mathcal H_b$ is the translate
by $B_0$ of the intersection of the kernels of these characters.
For any one of these characters the frequency difference is
nonzero, so translations induce all rotations of the circle.
Haar measure therefore maps to normalized arc length. A single
level set has measure zero and hence empty interior, since
every nonempty open subset of $H_A$ has positive Haar measure.
\end{proof}

For example, fix any $\lambda\in E$ when $E$ is nonempty.
The \emph{same} forcing $\sin(\lambda t)$ gives a bounded solution
at every phase. This solution is unique on a set of full Haar
measure, whereas at the original phase every solution is bounded.
For a block $\Lambda_i$ the relative phases matter. At $A_*$ an
admissible polynomial on this block is the real part of
\[
             \sum_{k=0}^{q-1}(-1)^k\chi_*(\lambda_{i,k})
                                    \mathcal E_{\lambda_{i,k}} .
\]
At the positive frequency $\lambda_{i,k}$ the coefficient
of this real polynomial is $(-1)^k\chi_*(\lambda_{i,k})/2$.
The coefficient at $-\lambda_{i,k}$ is its complex conjugate.
Thus both sides of the block identity in \eqref{eq:hulltest}
equal $1/2$ on $\Lambda_i$ and vanish on every other block.
The example applies also when $E=\varnothing$.

If $A\in\mathcal H_b$ and a block is present,
then $T_t A\in\mathcal H_b$ precisely when
$(\lambda_{i,k}-\lambda_{i,0})t\in2\pi\Z$ for every block present
and $1\le k<q$. These times form a discrete subgroup of $\R$ since
they lie in $(2\pi/|\lambda_{i,1}-\lambda_{i,0}|)\Z$ for any
one of the blocks present.

\subsection{The frequency module and the least number of frequencies}

The coefficient just constructed satisfies $G\subseteq\modu(A)$.
We can also exclude a prescribed countable set of frequencies
outside $G$. The choice of the coefficient may depend on this set.

\begin{Corollary}[Control of the frequency module]\label{co:modcontrol}
Let $G$ be the additive group generated by $\mathcal T$.
Given a countable subgroup $\Xi$ of $\R$ containing $G$, we can
choose the coefficient $A$ in Theorem~\ref{th:one} so that
\[
                         \modu(A)\cap\Xi=G .
\]
For the construction below,
$\operatorname{span}_{\mathbb Q}\modu(A)/
 \operatorname{span}_{\mathbb Q}G$ has countably infinite dimension
over $\mathbb Q$.
\end{Corollary}

\begin{proof}
Choose $\kappa$ as in the proof of the theorem, with the additional
condition $\Gamma\cap\Xi=\{0\}$. This excludes only countably many
positive ratios of elements of $\Xi$ to nonzero dyadic rationals.
Take $W_0=\operatorname{span}_{\mathbb Q}(\Gamma\cup\Xi)$.
Each $W_n$ is countable. Since $G\subseteq\Xi$, we still
have $\Gamma\cap G=\{0\}$ and $G+\Gamma\subseteq W_0$. Thus the
construction gives $G\subseteq\modu(A)$.

Set $\mathcal G_0=\Gamma+G$ and let $\mathcal G_n$ be the
additive group generated by $\mathcal G_{n-1}$ and $S_n$.
We have $\mathcal G_n\subseteq W_n$. At stage $n$,
$\spb(l_n)\subseteq\Delta_n\subseteq \mathcal G_{n-1}$ and
$\spb(J_n)\subseteq(S_n\cup(-S_n))+\Gamma\subseteq \mathcal G_n$.
By induction $\spb(D_n)\subseteq\mathcal G_n$.
The union $\mathcal G=\bigcup_{n\ge0}\mathcal G_n$ is an additive
group since the groups are nested. For $\xi\notin\mathcal G$,
\[
 |\widehat D(\xi)|=|\widehat D(\xi)-\widehat D_n(\xi)|
 \le\un{D-D_n}\to0,\qquad \widehat{D'}(\xi)=i\xi\widehat D(\xi)=0 .
\]
By Bohr approximation, products of functions with exponents in
$\mathcal G$ have all their exponents in $\mathcal G$.
Applying this to the partial sums of the geometric series for $1/D$
and then taking the uniform limit gives $\modu(1/D)\subseteq\mathcal G$.
Since $\modu(a)=\Gamma$ and $A=a-D'/D$, we have
$\modu(A)\subseteq\mathcal G$.

In fact $\modu(A)=\mathcal G$. We already know that
$\mathcal G_0$ and $\modu(D)$ are contained in $\modu(A)$.
Consider a node $\omega=u+\theta+jd\in S_n$ in $I=[u,v]$
and put $m=m_n$. The exponents of $P_m(D_{n-1}+l_n)$ all lie in
$\mathcal G_{n-1}\subseteq W_{n-1}$, whereas $\omega\notin W_{n-1}$.
Using $P_mJ_n=c_*^m B_n$ and $0<d_n^*\le d$ gives
\[
 \begin{aligned}
 \mathcal A_{m,\omega}(D_n)
 &=c_*^{-m}\widehat{P_m(D_{n-1}+l_n)}(\omega)
   +\widehat B_n(\omega)=nd\,\sigma_j\chi_I,\\
 |\mathcal A_{m,\omega}(D)|
 &\ge nd-\un{D-D_n}
 \overset{\eqref{eq:budget}}{\ge}nd-d_n^*/8>0 .
 \end{aligned}
\]
Expanding the weighted mean, we find
\[
 0\ne c_*^m\mathcal A_{m,\omega}(D)
 =\widehat{P_mD}(\omega)
 =\sum_{\nu\in\spb(P_m)}\widehat P_m(\nu)\widehat D(\omega-\nu).
\]
For some $\nu\in\spb(P_m)\subseteq\Gamma$ we therefore have
$\widehat D(\omega-\nu)\ne0$, whence
$\omega\in\Gamma+\modu(D)\subseteq\modu(A)$. This proves the
reverse inclusion since the node was arbitrary.

Choose one $\omega_n\in S_n$ for each $n\ge1$. By
\eqref{eq:fresh}, $\omega_n\notin W_{n-1}$, whereas
$W_{n-1}$ contains $G$ and $\omega_1,\ldots,\omega_{n-1}$.
If a finite rational linear combination of the $\omega_n$ lay in
$\operatorname{span}_{\mathbb Q}G$ and had a nonzero coefficient,
solving for the last such $\omega_n$ would put it in $W_{n-1}$.
Thus the classes of these nodes are linearly independent modulo
$\operatorname{span}_{\mathbb Q}G$. This gives a countably infinite independent family in the
quotient. Conversely, the image of the countable group
$\mathcal G=\modu(A)$ spans that quotient over $\mathbb Q$,
so its dimension is exactly countably infinite.

It remains to show that
$\mathcal G_n\cap W_{n-1}=\mathcal G_{n-1}$ for $n\ge1$.
Since $\mathcal G_{n-1}\subseteq W_{n-1}$, we need only consider
an integer combination of nodes of $S_n$ belonging to $W_{n-1}$.
The terms from an interval $I=[u_I,v_I]$ have sum
\[
 \sum_{j=0}^{N-1} b_{I,j}(u_I+\theta_I+jd_I)
     =b_Iu_I+b_I\theta_I+c_Id_I,
\]
where $b_{I,j}\in\Z$, $b_I=\sum_j b_{I,j}$ and
$c_I=\sum_j j b_{I,j}$. The distinct offsets and meshes are linearly
independent over $\mathbb Q$ modulo the span of $W_{n-1}$ and the
endpoints. Hence $b_I=c_I=0$ unless $I$ is one of the $I_{i,k}$,
and for each $i\le n$,
\[
 \sum_{k=0}^{q-1} b_{I_{i,k}}=\sum_{k=0}^{q-1} c_{I_{i,k}}=0 .
\]
The contribution from these $q$ intervals is therefore
\[
 \sum_{k=0}^{q-1} b_{I_{i,k}}(\lambda_{i,k}-h_n)
 =\sum_{k=0}^{q-1} b_{I_{i,k}}\lambda_{i,k}\in G .
\]
Summing over $i$ gives an element of $\mathcal G_{n-1}$, as claimed.

Since $\Xi\subseteq W_{n-1}$, we obtain for each $n\ge1$
\[
 \mathcal G_n\cap\Xi
 =(\mathcal G_n\cap W_{n-1})\cap\Xi
 =\mathcal G_{n-1}\cap\Xi.
\]
Iteration and the relations $G\subseteq\Xi$, $\Gamma\cap\Xi=\{0\}$
give
\[
 \modu(A)\cap\Xi=\bigcup_{n\ge0}(\mathcal G_n\cap\Xi)
 =\mathcal G_0\cap\Xi=(\Gamma+G)\cap\Xi=G .
\]
\end{proof}

In particular, given a countable set $F\subseteq\R\setminus G$,
take $\Xi$ to be the group generated by $G\cup F$. Then
$\modu(A)\cap F=\varnothing$. This assertion is for each prescribed
$F$. The construction introduces infinitely many frequencies
independent over $\mathbb Q$ modulo the rational span of $G$, and
does not give $\modu(A)=G$.

We now place a complete block in each open interval of positive
frequencies.

\begin{Corollary}[The least number of positive frequencies]\label{co:count}
Given $E,q,h,\epsilon$ as in Theorem~\ref{th:one}, one can choose
the sets $\Lambda_i$ and a single coefficient $A$ as in that
theorem so that, for every nonempty open interval $J\subseteq(0,\infty)$,
\[
 \min_b\#\big(\spb(b)\cap(0,\infty)\big)
 =\begin{cases}
  1,&J\cap E\ne\varnothing,\\
  q,&J\cap E=\varnothing .
 \end{cases}
\]
Here $b$ ranges over all real almost periodic witnesses with
$\spb(b)\subseteq J\cup(-J)$. The same minimum holds at every
phase of $A$. At each phase it is attained by a trigonometric
polynomial with $\modu(b)\subseteq\modu(A)$.
\end{Corollary}

\begin{proof}
Enumerate the open intervals with positive rational endpoints.
In the $i$th choose $q$ distinct points forming $\Lambda_i$,
avoiding the countable set $E\cup\bigcup_{j<i}\Lambda_j$.
Apply Theorem~\ref{th:one} once to this sequence of blocks.

It suffices to prove the formula for trigonometric polynomials.
Indeed, a witness with infinitely many positive exponents cannot
lower either finite minimum. If a real almost periodic $b$ has
only finitely many positive exponents, conjugate symmetry gives
a finite spectrum. All Bohr coefficients of
$b-\sum_{\xi\in\spb(b)}\widehat b(\xi)\mathcal E_\xi$ then vanish.
Bohr uniqueness shows that $b$ equals this polynomial.

Every witness in the band has a positive exponent since its
spectrum is nonempty, symmetric and omits zero. For $\lambda\in J\cap E$,
$\sin(\lambda t)$ has spectrum $\{-\lambda,\lambda\}$ and
satisfies \eqref{eq:polytest}, so it attains this lower bound.

Suppose $J\cap E=\varnothing$. For any trigonometric polynomial
witness $b$ in the band, \eqref{eq:polytest} gives
$\widehat b(\lambda_{i,k})\ne0$ for some $i,k$. For that $i$,
\[
 |\widehat b(\lambda_{i,j})|
 =|\widehat b(\lambda_{i,0})|=|\widehat b(\lambda_{i,k})|>0
 \qquad (0\le j<q).
\]
Hence $\Lambda_i\subseteq J$ and $b$ has at least $q$ positive
frequencies. To attain the bound, choose an open subinterval of
$J$ with positive rational endpoints. By construction it contains
one of the sets $\Lambda_i$.
For $b=\operatorname{Re}\psi_i$ we have
\[
 \widehat b(0)=0,\qquad \spb(b)=\Lambda_i\cup(-\Lambda_i),\qquad
 (-1)^k\widehat b(\lambda_{i,k})=\tfrac12\quad(0\le k<q).
\]
The coefficients on every other $\Lambda_j$ vanish. By \eqref{eq:polytest}
this is a witness with exactly $q$ positive frequencies.
In either case the minimizer has spectrum in
$\mathcal T\cup(-\mathcal T)\subseteq\modu(A)$, so requiring
the forcing to be represented on $H_A$ leaves the minimum unchanged.

Fix $A_*\in H_A$ and put $\chi_*=\chi_{A_*}$. For each polynomial
witness $b$ at $A$, define a real trigonometric polynomial $b_*$
with zero mean by prescribing, for each $\xi\in\spb(b)\cap(0,\infty)$,
\[
 \widehat{b_*}(\xi)=\chi_*(\xi)\widehat b(\xi),\qquad
 \widehat{b_*}(-\xi)=\overline{\widehat{b_*}(\xi)} .
\]
All other coefficients are zero. Since $\spb(b)\subseteq\modu(A)$,
the character $\chi_*$ is defined at every frequency of $b$.
It has modulus one, so $\spb(b_*)=\spb(b)$ and
$\overline{\chi_*(\xi)}\,\widehat{b_*}(\xi)=\widehat b(\xi)$
for all $\xi\in\spb(b)$. Thus \eqref{eq:hulltest} for $b_*$ reduces to
\eqref{eq:polytest} for $b$. Conversely, multiplication by
$\overline{\chi_*(\xi)}$ at each positive frequency, followed by
conjugation at the corresponding negative frequency, recovers
$b$ from any polynomial witness at $A_*$. This bijection
preserves the band, the frequency module and the number of
positive frequencies. It therefore transfers both the lower
bound and its attainment to every phase.
\end{proof}

If $J$ misses $E$, each phase admits a witness with $q$ positive
frequencies in the band, yet no single polynomial in that band
works at every phase by Corollary~\ref{co:phasetest}.
If $E$ is dense, the minimum is one in every interval. The
integer $q$ still determines how many positive frequencies must
occur together whenever a witness polynomial uses a frequency
outside $E$, by \eqref{eq:hulltest}.

 \section*{Acknowledgments}
I would like to express my sincere gratitude to Professor Yong Li for the insightful discussions and valuable comments on an earlier version of this manuscript.

\section*{Declaration of AI use}
The authors developed the mathematical ideas underlying this work and, in particular, played a crucial role in simplifying the proof presented in the first version of the manuscript. In preparing the manuscript, they used OpenAI’ChatGPT to assist with mathematical calculations,
verification of the arguments, and language polishing. The authors take full responsibility for the correctness of the mathematical arguments.

\bookmarksetup{startatroot}

\end{document}